\documentclass[11pt,a4paper]{amsart}
\usepackage[a4paper,margin=0.8in,includefoot,footskip=0.45in]{geometry}
\usepackage{amssymb,graphicx,booktabs,mathrsfs}
\usepackage[T1]{fontenc}
\usepackage[utf8]{inputenc}
\usepackage{microtype}
\usepackage{enumitem}
\setlist[enumerate]{font=\normalfont}
\usepackage{needspace}
\usepackage{tikz-cd}
\usepackage[most]{tcolorbox}
\newtcolorbox{letterbox}{breakable,overlay middle and last={\node[anchor=north east,font=\scriptsize\sffamily,fill=white,inner sep=2pt] at (frame.north east) {Continued};},colback=white,colframe=black!65,boxrule=0.5pt,arc=0pt,left=9pt,right=9pt,top=7pt,bottom=7pt,fontupper=\small\sffamily,before skip=8pt,after skip=8pt}
\usepackage[hidelinks]{hyperref}
\swapnumbers
\newtheoremstyle{boldheadplain}
  {1.2\baselineskip}{0.7\baselineskip}
  {\itshape}{}{\bfseries}{.}{.5em}{}
\newtheoremstyle{boldheadupright}
  {1.2\baselineskip}{0.7\baselineskip}
  {\normalfont}{}{\bfseries}{.}{.5em}{}

\theoremstyle{boldheadplain}
\newtheorem{theorem}{Theorem}[section]
\newtheorem{lemma}[theorem]{Lemma}
\newtheorem{proposition}[theorem]{Proposition}

\newtheorem{corollary}[theorem]{Corollary}
\theoremstyle{boldheadupright}\newtheorem{remark}[theorem]{Remark}\newtheorem{definition}[theorem]{Definition}
\newcommand{\Aut}{\operatorname{Aut}}
\newcommand{\PA}{\mathsf{PA}}
\newcommand{\ZF}{\mathsf{ZF}}

\allowdisplaybreaks[1]
\author[]{Ali Enayat}
\address{Ali Enayat, Department of Philosophy, Linguistics, and Theory of Science, University of Gothenburg, Sweden}
\email{ali.enayat@gu.se}
\date{\today}
\makeatletter
\def\section{\@startsection{section}{1}{\z@}%
  {1.5\baselineskip}{0.8\baselineskip}%
  {\normalfont\large\bfseries\scshape\centering}}
\def\subsection{\@startsection{subsection}{2}{\z@}%
  {1.2\baselineskip}{0.5\baselineskip}%
  {\normalfont\normalsize\bfseries\scshape}}
\makeatother

\newcommand{\EA}{I\Delta_0+\mathrm{Exp}}
\newcommand{\Con}{\operatorname{Con}}
\newcommand{\Fix}{\operatorname{Fix}}
\newcommand{\SC}{\operatorname{SC}}
\newcommand{\AC}{\operatorname{Can}}
\newcommand{\CDC}{\mathsf{CDC}_{\mathrm{full}}}
\newtheorem*{mainI}{Theorem I}
\newtheorem*{mainII}{Theorem II}
\newtheorem*{unrcharacter}{Theorem (Solovay)}
\newtheorem*{acknumerical}{Numerical cardinality lemma}
\newtheorem*{mainIII}{Theorem III}
\newtheorem*{mainIV}{Theorem IV}
\newtheorem*{mainV}{Theorem V}
\newtheorem*{mainVI}{Theorem VI}
\newtheorem*{mainVII}{Theorem VII}
\newcommand{\Add}{\operatorname{Add}}
\newcommand{\Mult}{\operatorname{Mult}}
\newcommand{\NFU}{\mathsf{NFU}}

\newcommand{\Set}{\operatorname{Set}}
\newcommand{\Pow}{\mathcal P}
\newcommand{\si}{\iota}
\newcounter{letteritem}
\newcommand{\letterheading}[2]{\par\medskip\refstepcounter{letteritem}\label{#1}\noindent\textbf{Letter \theletteritem.} #2\par}

\usepackage{mathtools}
\usetikzlibrary{arrows.meta,positioning}
\newcommand{\EAp}{\EA+\mathrm{Supexp}}
\newcommand{\Prf}{\operatorname{Prf}}

\newcommand{\chaptermarklocal}{I}
\renewcommand{\thesection}{\chaptermarklocal.\arabic{section}}

\makeatletter
\def\toclevel@monographchapter{0}
\newcommand{\l@monographchapter}[2]{\par\addvspace{1.2em}\noindent\textbf{#1}\hfill\textbf{#2}\par\nobreak\smallskip}
\makeatother
\makeatletter
\renewcommand{\theHsection}{\chaptermarklocal.\arabic{section}}

\makeatother
\makeindex
\begin{document}
\begin{titlepage}
\centering
\vspace*{1cm}
\fbox{\strut\scshape Preliminary Draft}
\vfill
{\Huge\bfseries Finite \textsf{NFU} and Arithmetic\par}
\vspace{2cm}
{\Large Ali Enayat\par}
\vspace{0.8cm}
Department of Philosophy, Linguistics, and Theory of Science\\
University of Gothenburg, Sweden\\
\href{mailto:ali.enayat@gu.se}{ali.enayat@gu.se}
\vfill
December 2026
\end{titlepage}
\pagenumbering{roman}
\section*{Preface}
That three simply stated set theories, all admitting a universal set and thus decidedly unorthodox from the perspective of Zermelo--Fraenkel set theory, should be so intimately connected with Peano arithmetic, a weak fragment thereof, and full second-order arithmetic is a remarkable phenomenon. These set theories have their intellectual roots in the foundational ideas of Frege, Russell, Quine, and Jensen. The elucidation of their connections with arithmetic is the principal theme of Chapter I of this monograph.

The set theories in question are the finite version of Jensen's New Foundations with urelements ($\mathsf{NFU}$) and two natural extensions thereof. A set is called \emph{Cantorian} if it is equinumerous with its singleton image. Axiom A, particularly natural in this setting, asserts that for every such set the singleton correspondence is itself a set-coded function. Axiom B supplements Axiom A with a scheme of unrestricted comprehension over Cantorian cardinals. We denote the base theory and its two successive extensions by $\mathsf S$, $\mathsf S_{\mathsf A}$, and $\mathsf S_{\mathsf B}$, respectively. The following diagram summarizes the respective equiconsistencies:
\[
\begin{array}{ccc}
\mathsf S&\longleftrightarrow&\EA\\[3pt]
\mathsf S_{\mathsf A}&\longleftrightarrow&\mathsf{PA}\\[3pt]
\mathsf S_{\mathsf B}&\longleftrightarrow&\mathsf Z_2
\end{array}
\]
Here $\EA$ is elementary arithmetic, where $\mathrm{Exp}$ asserts totality of the exponential function $\exp(x)=2^x$, $\mathsf{PA}$ is Peano arithmetic, and $\mathsf Z_2$ is full second-order arithmetic.

The connections explored in this monograph go well beyond equiconsistency: the type-raising operation of $\mathsf{NFU}$ and automorphisms of models of arithmetic provide a structural link between the two settings.

The investigations presented here originated in my extensive correspondence with Robert Solovay in 2002. Chapter I, which is primarily model-theoretic, builds on the machinery developed in my two subsequent papers, \emph{Automorphisms of models of bounded arithmetic} \cite{I:FM} and \emph{From bounded arithmetic to second order arithmetic via automorphisms} \cite{I:Tehran}, both published in 2006. Some of the results concerning finite $\mathsf{NFU}$ were announced in the latter paper, where a detailed treatment of the set-theoretic applications was deferred. Chapter I supplies this treatment and develops further structural characterizations of Cantorian and strongly Cantorian arithmetic, through arithmetic and set-theoretic unrolling constructions and their counterparts in the reverse direction.

Chapter II is primarily proof-theoretic. It reconstructs a series of results obtained by Solovay concerning the consistency strength of finite $\mathsf{NFU}$, the strength of the arithmetical metatheories needed to establish the consistency implications, and the limitations on the realization of models of arithmetic as strongly Cantorian arithmetic. Since Solovay's complete proofs are unavailable, the reconstruction draws on both his correspondence and subsequent mathematical developments.

The relationship between the two chapters is asymmetric. Chapter I is mathematically independent of Chapter II, whereas Chapter II makes essential use of the model-theoretic results of Chapter I. Together, they illuminate the distinction between the arithmetic recovered from finite $\mathsf{NFU}$ by unrolling and the arithmetic of its strongly Cantorian cardinals. While the common arithmetic theory of the unrollings is precisely $\EA$, the corresponding question for strongly Cantorian arithmetic remains open.

The two chapters retain their separate introductions. The historical correspondence reproduced in Chapter I documents the genesis of the investigations and provides a basis for the attribution of the individual results.

I owe a special debt of gratitude to Robert Solovay for the patience and generosity with which he shared his many ideas. I am also indebted to Melvin Randall Holmes, Thomas Forster, and Zachiri McKenzie for guiding me through the intricacies of $\mathsf{NFU}$, and to Albert Visser for inspiring discussions, probing questions, and oracular interventions.

This monograph is the product of an extensive collaboration between me and ChatGPT. I formulated the overall mathematical programme, supplied the relevant resources, guided the development of the arguments, and provided corrections at critical junctures. ChatGPT played a substantial role in working out the details of the proofs, developing auxiliary arguments, and drafting the mathematical exposition. The present text emerged through a sustained process of dialogue, involving numerous successive rounds of criticism, correction, refinement, and revision.

\par\smallskip\hfill\textit{Ali Enayat}, December 2026\par
\clearpage
\setcounter{tocdepth}{1}
\tableofcontents
\clearpage
\clearpage\section*{Notation and abbreviations}
The following list records recurring notation; the page references lead to the relevant definitions or discussions.
\subsection*{Theories and axiom schemes}
\begin{description}[leftmargin=3.5cm,style=nextline,itemsep=3pt]
\item[$\mathsf{NFU},\ \mathsf{NFUA},\ \mathsf{NFUB}$] Jensen's NFU (without Infinity), NFU with Axiom A, and NFU with Axioms A and B (pp.~\pageref{I:def:nfu}, \pageref{I:def:extensions}).
\item[$\mathsf S,\ \mathsf S_{\mathsf A},\ \mathsf S_{\mathsf B}$] These theories augmented by the negation of Infinity (p.~\pageref{I:def:extensions}).
\item[$\EA,\ \EAp$] Elementary arithmetic; its extension by total superexponentiation ($\mathrm{Supexp}$) (p.~\pageref{II:subsec:principal}).
\item[$\mathsf V_{\mathsf{EA}},\ \mathsf V_{\mathsf{PA}}$] Elementary Visser arithmetic; Visser arithmetic (p.~\pageref{I:def:eva}).
\item[$\mathsf F$] Fixed finite axiomatization of elementary arithmetic (p.~\pageref{II:subsec:principal}).
\item[$B\Sigma_1$] $\Sigma_1$-collection scheme (p.~\pageref{II:subsec:principal}).
\item[$\PA,\ \mathsf Z_2$] Peano arithmetic; full second-order arithmetic (p.~\pageref{I:def:extensions}).
\item[$\mathsf{ACA}_0,\ \mathsf{WKL}_0^*$] Arithmetical comprehension; weak König's lemma over the weaker base with exponentiation (p.~\pageref{I:sec:fixed}).
\item[$\ZF_{\rm fin},\ \mathsf{TC}$] ZF with Infinity replaced by its negation; transitive containment (p.~\pageref{I:sec:extensions}).
\item[$\mathsf{EF}$] Exponentially finite sets (p.~\pageref{I:ch:ef}).
\item[$\CDC$] Full Cantorian dependent choice (p.~\pageref{I:def:ivcdc}).
\item[$\Pi^1_\infty\text{-}\mathsf{DC}$] Full dependent choice (p.~\pageref{I:def:dc}).
\end{description}
\subsection*{Languages and general conventions}
\begin{description}[leftmargin=3.5cm,style=nextline,itemsep=3pt]
\item[$\mathrm{Inf},\ \Set$] Jensen's Infinity (some nonempty set-coded linear order has no least element); sethood predicate (p.~\pageref{I:def:nfu}).
\item[$\mathcal L_1,\ \mathcal L_2$] First-order and two-sorted arithmetic languages (p.~\pageref{I:def:nfu}).
\item[$\mathcal L_1(\exp),\ \mathcal L_1(j)$] Arithmetic expanded by exponentiation or an automorphism symbol (p.~\pageref{I:def:nfu}).
\item[$\mathcal M\subseteq_e\mathcal N,\ \mathcal M\prec_e\mathcal N$] End extension; elementary end extension (p.~\pageref{I:def:nfu}).
\end{description}
\clearpage
\subsection*{Set-theoretic and model-theoretic notation}
\begin{description}[leftmargin=3.5cm,style=nextline,itemsep=3pt]
\item[$X^\iota,\ T$] Singleton image; cardinal type raising (p.~\pageref{I:def:cantorian}).
\item[$D,\ \kappa$] Cardinal domain; cardinality of the universal set (p.~\pageref{I:sec:prelim}).
\item[$\AC(\mathcal A),\ \SC(\mathcal A)$] Cantorian and strongly Cantorian cardinals (p.~\pageref{I:def:cantorian}).
\item[$\mathfrak X_H$] Represented traces on H (p.~\pageref{I:def:traces}).
\item[$\mathcal C(\mathcal A),\ \mathcal S(\mathcal A)$] Two-sorted Cantorian and strongly Cantorian structures (p.~\pageref{I:def:traces}).
\item[$d_n,\ D_n,\ N$] Arithmetic unrolling maps, stages and limit (p.~\pageref{I:sec:direct}).
\item[$\tau,\ e_n,\ Z_n$] Singleton lifting; set-theoretic unrolling maps and stages (p.~\pageref{I:ch:zunroll}).
\item[$\Fix(f),\ I_{\rm fix}(f)$] Fixed points; greatest pointwise fixed initial segment (p.~\pageref{I:def:fixedtrace}).
\item[$E_{\rm Ack},\ \operatorname{SSy}_H$] Ackermann membership; relative standard system (p.~\pageref{I:def:fixedtrace}).
\item[$I,\ \Fix(f),\ H,\ N$] Greatest pointwise fixed initial segment, fixed points, their downward closure, and full arithmetic domain (p.~\pageref{II:subsec:domains}).
\item[$\mathcal M_{\mathcal A},\ \mathcal N_{\mathcal A}$] Zermelian and canonical arithmetic unrollings (p.~\pageref{I:sec:comparison}).
\item[$CZ^{\mathcal A},\ \mathcal H_C(\mathcal A)$] Cantorian Zermelian structure and Ackermann membership structure of Cantorian arithmetic (p.~\pageref{I:prop:cantorian-membership}).
\item[$Z,E$] Topped relation types and their membership relation (p.~\pageref{I:ch:ztypes}).
\item[$\Lambda$] Ordinal-label identification of ordered direct limits (p.~\pageref{I:sec:comparison}).
\item[$f,j$] Automorphisms induced by type raising in the arithmetic and Zermelian unrollings (p.~\pageref{I:sec:comparison}).
\end{description}
\subsection*{Proof-theoretic notation}
\begin{description}[leftmargin=3.5cm,style=nextline,itemsep=3pt]
\item[$e(i,x),\ J(i)$] Iterated exponentiation: $e(0,x)=x$, $e(i+1,x)=2^{e(i,x)}$; $J(i)=e(i,1)$ (p.~\pageref{II:subsec:coding}).
\item[$\Con(R),\ \Prf_R$] Consistency sentence; proof predicate (p.~\pageref{II:subsec:principal}).
\item[$\mathrm{SC},\ \mathrm{QC}$] Strongly Cantorian domain and downward closure of the Cantorian cardinals (p.~\pageref{II:subsec:domains}).
\item[$J(a)\downarrow,\ J^r(a)$] Definedness and iteration of partial superexponentiation (p.~\pageref{II:subsec:coding}).
\item[$Q(a,b,w)$] Bounded test for a coded superexponential computation (p.~\pageref{II:subsec:coding}).
\item[$C_i(x),\ \Phi_k$] Cut predicates and local consistency sentence (p.~\pageref{II:thm:sc-sentence}).
\item[$T_{\rm unr}$] Common first-order theory of canonical arithmetic unrollings (p.~\pageref{II:sec:intro}).
\item[$T_{\rm SC}$] Common first-order arithmetic theory of strongly Cantorian arithmetic (p.~\pageref{mon:conclusion}).
\end{description}
\clearpage
\pagenumbering{arabic}
\clearpage\phantomsection\addcontentsline{toc}{monographchapter}{Chapter I: Model-theoretic aspects}\markboth{Chapter I}{Chapter I}\begin{center}{\Large\bfseries Chapter I\par}\medskip{\large\bfseries Model-theoretic aspects\par}\end{center}\medskip\noindent\textbf{Synopsis. }
Let \(\mathsf{NFU}\) (New Foundations with urelements)
be Jensen's modification of Quine's New Foundations.
We follow Jensen's convention of not including the
axiom of Infinity in \(\mathsf{NFU}\). In the context of
\(\mathsf{NFU}\), a set is \emph{Cantorian} if it is equinumerous
with its singleton image, and \emph{strongly Cantorian} if the
singleton map on it is a set-coded function. The theory
\(\mathsf{NFUA}\) augments \(\mathsf{NFU}\) by the axiom that
every Cantorian set is strongly Cantorian, and \(\mathsf{NFUB}\)
further adds the scheme of unrestricted comprehension over
Cantorian cardinals. Let \(\mathsf{S}\), \(\mathsf{S}_{\mathsf{A}}\), and
\(\mathsf{S}_{\mathsf{B}}\) be the finite versions of these three theories,
obtained by adjoining the negation of the axiom of Infinity.

This chapter complements my earlier papers on
the model theory of arithmetic. We develop in full the $\mathsf{NFU}$
aspects of those investigations, which originated in a 2002
correspondence with Robert Solovay, supplying detailed proofs
of previously announced results and establishing further
structural characterizations. \emph{Cantorian arithmetic} is the
arithmetic of cardinals fixed by singleton type raising,
with the two-sorted version including the traces of sets
on these cardinals. Our principal results are as follows.
\medskip

\noindent\textbf{Theorem A.}
\emph{The following pairs of theories are equiconsistent:}
\begin{enumerate}[label=(\alph*)]
\item $\mathsf{S}$ and $\mathsf{I}\Delta_0+\mathsf{Exp}$
      (Solovay).
\item $\mathsf{S}_{\mathsf{A}}$ and $\mathsf{PA}$ (E--Solovay).
\item $\mathsf{S}_{\mathsf{B}}$ and $\mathsf{Z}_2$ (E).
\end{enumerate}
\medskip

\noindent\textbf{Theorem B (E--Solovay).}
\emph{The following characterizations hold up to isomorphism:}
\begin{enumerate}[label=(\alph*)]
\item \emph{The first-order Cantorian arithmetic structures
of countable models of $\mathsf{S}_{\mathsf{A}}$ are precisely the
countable models of $\mathsf{PA}$.}
\item \emph{The two-sorted Cantorian arithmetic structures
of countable models of $\mathsf{S}_{\mathsf{A}}$ are precisely the
countable models of $\mathsf{ACA}_0$.}
\end{enumerate}
\medskip

\noindent\textbf{Theorem C (E).}
\begin{enumerate}[label=(\alph*)]
\item \emph{The two-sorted Cantorian arithmetic structure
associated with every model of $\mathsf{S}_{\mathsf{B}}$ is a model
of full second-order arithmetic $\mathsf{Z}_2$.}
\item \emph{The two-sorted Cantorian structures of countable
models of $\mathsf{S}_{\mathsf{B}}$ with full Cantorian dependent choice
are precisely the countable models of $\mathsf{Z}_2$ with
full dependent choice.}
\end{enumerate}
\section{Introduction}
\subsection{Historical background and mathematical motivation}\label{I:sec:letters}\index{Solovay--Enayat correspondence}\index{consistency!equiconsistency}This chapter complements two of my papers on
automorphisms of models of arithmetic \cite{I:FM,I:Tehran}.
As indicated in the introduction to \cite{I:Tehran}, the
detailed treatment of the applications to $\mathsf{NFU}$ was deferred
to a subsequent paper; the results concerning finite $\mathsf{NFUA}$
and $\mathsf{NFUB}$ were summarized in Section~5.1 of that paper.
The principal purpose of this chapter is to supply
this treatment. We give detailed proofs of the previously announced $\mathsf{NFU}$ results and develop further structural characterizations. In doing so, we also make use of results from my joint
work with Lawrence Wong \cite{I:EW} on the model theory of
$\mathsf{WKL}_0^*$, and adapt the dimensional approach to the construction of
iterated ultrapowers developed in my joint work with Matt Kaufmann
and Zachiri McKenzie \cite{I:EKM}. 

These investigations originated in my correspondence with Robert Solovay between January and October 2002, prompted by my reading of his manuscript on the consistency strength of $\mathsf{NFUB}$ \cite{I:Solovay}. The two letters below describe the original questions posed to Solovay by the author, and Solovay's division of credit for their resolution. Further selected letters are reproduced in Appendix~\ref{I:app:letters}.

\medskip
\letterheading{I:let:jan4}{4 January 2002. Ali Enayat to Robert Solovay.}
\begin{letterbox}
Dear Professor Solovay:

I have recently been studying your fascinating manuscript on NFUB. In light of the fact that the systems NFUA/B include the axiom of infinity, one might wonder about the status of the system (NFUA/B)$\setminus$\{the axiom of infinity\} + \{the negation of the axiom of infinity\}[let's call these systems for the time being SA/B].

It seems to me that your construction of a model of NFUB from a model of KM + \{``ORD is weakly compact''\} can be carried out verbatim for models of SECOND ORDER ARITHMETIC [with a detour through the ramified analytic hierarchy] so at to yield of model of SB, thereby implying:

THEOREM A: Con(Second order arithmetic)implies Con(SB).

I have not checked the details for the reversal of the above, but unless I am missing an obvious point they should go through in a straightforward manner, hence:

(SUSPECTED)THEOREM B: The following theories are equiconsistent:

(a) Second Order Arithmetic

(b) SA

(c) SB

Presumably one should be able to pin down the exact consistency strength of the system S = NFU$\setminus$\{infinity\}+ \{negation of infinity\} as that of a weak system of arithmetic such as I-DELTA-0.

I appreciate hearing your opinion on this matter.

Sincerely,

Ali Enayat
\end{letterbox}
\medskip
\letterheading{I:let:credit}{25 February 2002, 23:36 PST. Robert Solovay to Ali Enayat.}
\begin{letterbox}
\textbf{Robert M. Solovay} \texttt{\textless solovay@Math.Berkeley.EDU\textgreater}

Ali,

I now understand strong cuts; no need to explain why they are models of PA.

It looks routine to turn your argument [and my argument for the converse] into proofs in PA.

Division of credit:

Here is how it seems to me.

SB: The result that this is equiconsistent with 2nd order arithmetic is due entirely to you.

SA: I proved Con(PA) implies Con(SA); you proved Con(SA) implies Con(PA).

S: The results here are due to me. [I won't recall them in detail.]

For future generations:

There seems to be a speedup phenomenon between SA and PA. So the result should be that the proof of Con(SA) $\longrightarrow$ Con(PA) is provable in Exp; but the converse needs Superexp.

My result that Con(S) $\longrightarrow$ Con(Exp) can probably be carried out in $I\Delta_0 + \Omega_1$ or even Buss's $S^1_2$.

But my curiosity re all this is now satisfied. Of course, as always, it remains to write these things up and get them to a journal [a task I am notably inefficient about].

Here is an old [unpublished] theorem of mine that says that two natural definitions of consistency strength do not coincide in general.

There is a sentence theta [in the language of ZFC] such that the following holds. [All this is provable in the metatheory ZFC + ``there are two inaccessibles'']

1) ZFC + theta proves no new theorems of second order number theory beyond those provable in ZFC.

2) Similarly for ZFC + not theta.

3) PA proves: Con(ZFC + theta) iff Con(ZFC + there is an inaccessible cardinal).

4) Theta is true.

1) says that according to one definition of consistency strength, ZFC + theta has the same consistency strength as ZFC; 3) says that according to another measure it has strictly greater consistency strength than ZFC. I used a measure of the first type to show that S and Exp ``have the same consistency strength''; my other result scotched a similar proof of equiconsistency of the second type [except in an overly strong metatheory].

--Bob
\end{letterbox}
As specified in Letter~\ref{I:let:credit}, the equiconsistency of finite $\mathsf{NFU}$ and $\mathsf{I}\Delta_0+\mathsf{Exp}$ is due to Solovay; for finite $\mathsf{NFUA}$ the implication from the consistency of $\mathsf{PA}$ is due to Solovay and its converse to the author; the equiconsistency of finite $\mathsf{NFUB}$ and full second-order arithmetic is due to the author.

Chapter II takes up the proof-theoretic questions raised by the equiconsistency of $\mathsf S$ and elementary arithmetic: in which weak arithmetical theories can the consistency implications be proved? It also investigates the limitations on the realization of models of arithmetic as strongly Cantorian arithmetic and on the end extensions of such structures. Chapter II draws on the model-theoretic results established here; the proofs in Chapter I are independent of Chapter II.

\medskip
The central theme of this monograph is the relationship between the type-raising operation of $\mathsf{NFU}$ and automorphisms of models of arithmetic. In finite $\mathsf{NFU}$, every set is a subset of the universal set $V$, and the cardinal domain $D$ has a greatest element $\kappa=|V|$. Stratification prevents the singleton correspondence on an arbitrary set $X$ from necessarily being a set-coded function. Nevertheless, the operation $T(|X|)=|X^\iota|$, where $X^\iota=\{\{x\}:x\in X\}$, is well-defined and embeds $D$ onto a proper initial segment of itself (Section~\ref{I:sec:prelim}). In particular,
\[
 T(\kappa)<|\mathcal P(V)|\leq\kappa.
\]

\emph{Unrolling.}
Fix a model $\mathcal A$ of finite $\mathsf{NFU}$, and let $D$ and $T$ be its cardinal domain and its $T$-operation, respectively. We work in the metatheory. Since $T$ is an order isomorphism of $D$ onto a proper initial segment of $D$, we can use it to embed successive copies of $D$ into one another:
\[
 D\xrightarrow{T}D\xrightarrow{T}D\xrightarrow{T}\cdots.
\]
Let $N$ be the direct limit of this sequence, and let $d_n:D\to N$ be the embedding of the $n$th copy, for $n<\omega$. The identification of $a$ in one copy with $T(a)$ in the next is expressed by
\[
 d_n(a)=d_{n+1}(T(a)).
\]
Writing $D_n=d_n[D]$, we obtain
\[
 D_0\subsetneq D_1\subsetneq D_2\subsetneq\cdots,
 \qquad N=\bigcup_{n<\omega}D_n,
\]
where each $D_n$ is an initial segment of $N$. Although each copy has a greatest element, the union has none. This passage from a bounded domain to an unbounded one is what we call \emph{unrolling}.

The map $f(d_n(a))=d_n(T(a))$ is an automorphism of the limit. The direct construction of arithmetic on this limit is given in Appendix~\ref{I:app:arithmetic}. Section~\ref{I:sec:forward} takes a second route, through a universe of ordinary finite set theory obtained from well-founded extensional relations. The two constructions yield canonically isomorphic arithmetic structures satisfying $\EA$.

The Cantorian cardinals are those fixed by $T$; the strongly Cantorian cardinals are those below which every cardinal is fixed. In the unrolling these correspond to the fixed points of $f$ and its greatest pointwise fixed initial segment, respectively. Including the downward closure $H$ of the fixed points, we obtain four arithmetic domains:
\[
 I_{\rm fix}(f)\subseteq\Fix(f)\subseteq H\subsetneq N.
\]
Their relationships are discussed in Subsection~\ref{I:sec:fixed}. Axiom A makes the first three coincide. The common theory of the full unrollings is exactly $\EA$ (Subsection~\ref{I:sec:unrcommon}); the corresponding question for strongly Cantorian arithmetic is taken up in Chapter II.

The reverse constructions use an automorphism of a membership structure to identify successive types. The finite Jensen construction produces such an automorphism over elementary arithmetic, whereas the finite Boffa construction exploits an automorphism given in advance to control the Cantorian cardinals and their represented traces (Section~\ref{I:sec:reverse}). This interplay between unrolling and the reverse constructions underlies our first- and second-order characterizations.

\subsection{Basic definitions and principal results}
We use $\mathsf{ZFC}$ as our metatheory for convenience. For countable structures, full second-order arithmetic is a natural weaker framework; we do not undertake a formalization of all the arguments in that framework here. Arguments within a theory are distinguished from external arguments about its models. In particular, the stage indices of our direct limits are external standard natural numbers. We generally denote structures by calligraphic letters and their universes by the corresponding Roman letters. Fraktur letters denote second-order domains. We reserve $\mathcal U$ for ultrafilters. We write $\mathcal M\subseteq_e\mathcal N$ for an end extension and $\mathcal M\prec_e\mathcal N$ for an elementary end extension. We use elementary arithmetic $\EA$, where $\mathrm{Exp}$ asserts totality of $\exp(x)=2^x$. We write $\mathcal L_1$ for the first-order language of arithmetic with constants $0,1$, binary functions $+,\cdot$ and order relation $\le$, and $\mathcal L_2$ for its two-sorted expansion with a set sort and a number--set membership relation. The notation $\mathcal L_1(\exp)$ denotes the expansion by a unary exponential function symbol $\exp$, interpreted by $\exp(x)=2^x$, and $\mathcal L_1(j)$ the expansion by a unary automorphism symbol $j$. We write $\mathcal L_{\in}$ for the language with membership as its sole nonlogical symbol, $\mathcal L_{\mathsf{NFU}}$ for its expansion by the unary sethood predicate $\Set$, and $\mathcal L_{\in}(\mathcal P)$ for its expansion by a unary power-set function symbol.

We write $\mathsf{B}\Sigma_1$ for the \emph{$\Sigma_1$-collection scheme}
\[
\forall x<a\,\exists y\,\varphi(x,y,\bar p)\ \longrightarrow\ \exists b\,\forall x<a\,\exists y<b\,\varphi(x,y,\bar p),
\]
where $\varphi$ ranges over $\Sigma_1$-formulae of $\mathcal L_1$, with parameters allowed.

\begin{definition}[$\mathsf{NFU}$]\label{I:def:nfu}\index{NFU!language and pairing}\index{NFU!stratified comprehension}\index{Infinity, Jensen's}\index{NFU}\index{stratified comprehension}
Equality is logical. Jensen's original presentation \cite{I:Jensen} uses $\mathcal L_{\in}$ and does not assume Infinity. We denote by $\mathsf{NFU}$ the theory in $\mathcal L_{\mathsf{NFU}}$ consisting of the axioms
\begin{gather*}
 x\in y\to\Set(y),\\
 \Set(x)\land\Set(y)\land
 \forall z(z\in x\leftrightarrow z\in y)\to x=y,
\end{gather*}
and the scheme of \emph{stratified comprehension}
\[
 \exists a\bigl(\Set(a)\land
 \forall x(x\in a\leftrightarrow\varphi(x,\bar p))\bigr),
\]
where $\varphi$ is a stratified $\mathcal L_{\mathsf{NFU}}$-formula and $a$ is not free in $\varphi$. Universal closures are understood. A formula is \emph{stratified} if integers can be assigned to its variables (after renaming bound variables) so that equality atoms have equal types and membership atoms $x\in y$ satisfy $\sigma(y)=\sigma(x)+1$. Sethood atoms impose no type constraint.
We use \emph{Jensen's axiom of Infinity} ($\mathrm{Inf}$): some nonempty set-coded linear order has no least element. Our convention is
\[
\mathsf{NFU}^{+\infty}=\NFU+\mathrm{Inf},\qquad
\mathsf{S}=\mathsf{NFU}+\neg\mathrm{Inf}.
\]
The theory $\mathsf{NFU}$ is a conservative extension of Jensen's original theory, as explained in Subsection~\ref{I:ch:language}. \emph{Ordered pairs} are defined by $K(x,y)=\{\{x\},\{x,y\}\}$. See Subsection~\ref{I:ch:language} for the language and pairing conventions.
\end{definition}

When working in a model $\mathcal A$ of $\mathsf{NFU}$, set-theoretic notions, including well-foundedness and finiteness, are understood internally unless otherwise specified. We distinguish objects of $A$ from their extensions in the metatheory.

The next two definitions are formulated in $\mathsf{NFU}$.

\begin{definition}\label{I:def:cantorian}\index{Cantorian cardinals}\index{strongly Cantorian cardinals}\index{type raising}
For a set $X$, let $|X|$ be its \emph{cardinal}, i.e., the set of sets internally bijective with $X$. The \emph{singleton image} is $X^\si=\{\{x\}:x\in X\}$ and the \emph{$T$-operation} is given by $T(|X|)=|X^\si|$. A set $X$ is \emph{Cantorian} if $T(|X|)=|X|$, and \emph{strongly Cantorian} if the graph of $x\mapsto\{x\}$ on $X$, coded by Kuratowski pairs, is a set. For a model $\mathcal A$ of $\mathsf{NFU}$, write $D$ for its domain of cardinal objects and put
\[
\AC(\mathcal A)=\{a\in D:T(a)=a\},\qquad
\SC(\mathcal A)=\{|X|:X\text{ is strongly Cantorian in }\mathcal A\}.
\]
Their members are called \emph{Cantorian and strongly Cantorian cardinals}, respectively.
\end{definition}
\begin{definition}\label{I:def:extensions}\index{NFU!finite versions}\index{NFU!Cantorian extensions}\index{Axiom A}\index{Axiom B}\index{finite NFU}
\emph{Axiom A} asserts that every Cantorian set is strongly Cantorian. \emph{Axiom B} is the scheme
\[
\forall\bar p\,\exists b\bigl(\Set(b)\land\forall a\,(\AC(a)\to(a\in b\leftrightarrow\varphi(a,\bar p)))\bigr),
\]
where $\AC(a)$ abbreviates the formula asserting that $a$ is a Cantorian cardinal, and $\varphi$ ranges over all $\mathcal L_{\mathsf{NFU}}$-formulae, not necessarily stratified, with $b$ not free in $\varphi$. Put $\mathsf{NFUA}=\NFU+\mathsf A$ and $\mathsf{NFUB}=\NFU+\mathsf A+\mathsf B$. Likewise put $\mathsf{S}_{\mathsf{A}}=\mathsf{S}+\mathsf A$ and $\mathsf{S}_{\mathsf{B}}=\mathsf{S}+\mathsf A+\mathsf B$. These are the finite versions of $\mathsf{NFUA}$ and $\mathsf{NFUB}$.
\end{definition}
We now specialize to models of finite $\NFU$.
For a binary relation $R$ on a domain $D$ and $H\subseteq D$, the \emph{trace of $b$ on $H$ with respect to $R$} is $\{a\in H:aRb\}$, where $b\in D$. We use this notion for $\mathsf{NFU}$ membership and for Ackermann membership.
\begin{definition}\label{I:def:traces}\index{represented traces}
For $\mathcal A\models \mathsf{S}$, $b\in A$, and an external subset $H\subseteq D$, put
\[
b_{\in^{\mathcal A}}=\{x\in A:x\in^{\mathcal A}b\},\qquad
\mathfrak X_H=\{H\cap b_{\in^{\mathcal A}}:\mathcal A\models\Set(b)\}.
\]
The ambient model is understood. The members of $\mathfrak X_H$ are the \emph{represented traces} on $H$. Write
\[
\mathcal C(\mathcal A)=(\AC(\mathcal A),\mathfrak X_{\AC(\mathcal A)}),\qquad
\mathcal S(\mathcal A)=(\SC(\mathcal A),\mathfrak X_{\SC(\mathcal A)}),
\]
with the arithmetic and order transported from the ordinal arithmetic via the cardinal labels (Subsection~\ref{I:sec:fixed}). The former structure is considered under Axiom A.
\end{definition}
\begin{definition}\label{I:def:unrolling}
An \emph{unrolling} is a direct limit under successive applications of an injective self-embedding of the relevant structure (with partial operations represented by their graphs), indexed externally by $\omega$. The \emph{arithmetic unrolling} uses $(D,T)$; its stage-zero map is denoted by $d_0$. The \emph{Zermelian unrolling} uses isomorphism types of \emph{topped} well-founded extensional relations and their singleton lifts. A topped relation has a distinguished node whose downward closure is the entire carrier. The constructions are given in Subsections~\ref{I:sec:direct} and~\ref{I:sec:hinnion}.
\end{definition}
\begin{definition}\label{I:def:fixedtrace}\index{fixed points}\index{relative standard systems}\index{Ackermann membership}
For an arithmetic automorphism $f$, its \emph{fixed-point set} is $$\Fix(f)=\{x:f(x)=x\}$$ and its \emph{greatest pointwise fixed initial segment} is $$I_{\rm fix}(f)=\{x:\forall y\le x\ (f(y)=y)\}.$$ For a model $\mathcal N$ of $\EA$ with universe $N$, the \emph{Ackermann membership} relation $E_{\rm Ack}$ is defined by: $a E_{\rm Ack} b$ iff the $a$th binary digit of $b$ is 1, with digits indexed from zero. For $H\subseteq N$, the \emph{traces} on $H$ are the sets $\{a\in H:a E_{\rm Ack} b\}$ for $b\in N$. When $H$ is a cut, their collection is the \emph{relative standard system} $\operatorname{SSy}_H(\mathcal N)$.
\end{definition}

\begin{definition}\label{I:def:dc}\index{dependent choice}
\emph{Full dependent choice}, denoted $\Pi^1_\infty\text{-}\mathsf{DC}$, is the scheme asserting that if $\forall X\exists Y\,\theta(X,Y,\bar p)$, then for every $X_0$ there is a set coding a sequence $(X_n)_{n\in M}$ starting with $X_0$ and satisfying $\theta(X_n,X_{n+1},\bar p)$ for every $n$. Here $M$ is the numerical domain of the model, $\theta$ is any $\mathcal L_2$-formula, and sequences are coded by columns using arithmetic pairing.
\end{definition}

\begin{mainI}[Solovay]
$\Con(\mathsf{S})\leftrightarrow\Con(\EA)$.
\end{mainI}
\begin{mainII}[Canonical comparison and traces]
For every $\mathcal A\models \mathsf{S}$, the direct arithmetic unrolling $\mathcal N$ is a model of $\EA$ with a nontrivial automorphism $f$. The ordinal arithmetic of the Zermelian unrolling is canonically isomorphic to $\mathcal N$, equivariantly with respect to the shifts. Under the stage-zero embedding $d_0$ of the cardinal domain,
\[
 d_0[\AC(\mathcal A)]=\Fix(f),\qquad d_0[\SC(\mathcal A)]=I_{\rm fix}(f).
\]
For every external $H\subseteq\AC(\mathcal A)$, the images under $d_0$ of the represented traces on $H$ are precisely the traces on $d_0[H]$ of elements of $N$.
Conversely, every model of $\EA$ is elementarily equivalent to the canonical arithmetic unrolling of a countable model of $\mathsf S$ (Solovay's common-theory characterization; Subsection~\ref{I:sec:unrcommon}). Thus the common arithmetic theory of these unrollings is exactly $\operatorname{Th}(\EA)$.
\end{mainII}
\begin{mainIII}[Strongly Cantorian arithmetic]
For every $\mathcal A\models \mathsf{S}$, $\mathcal S(\mathcal A)\models\mathsf{WKL}_0^*$. In particular its $\mathcal L_1$-reduct satisfies $\mathsf{I}\Delta_0+\mathsf{B}\Sigma_1+\mathsf{Exp}$.
\end{mainIII}
\begin{mainIV}[Finite $\mathsf{NFUA}$]
The Cantorian arithmetic structures of countable models of $\mathsf{S}_{\mathsf{A}}$ are, up to isomorphism, precisely the countable models of $\PA$. Their two-sorted Cantorian structures are, up to isomorphism, precisely the countable models of $\mathsf{ACA}_0$. The extraction assertions hold without countability restrictions. In particular $\Con(\mathsf{S}_{\mathsf{A}})\leftrightarrow\Con(\PA)$.
\end{mainIV}
\begin{mainV}[Finite $\mathsf{ZF}$]
Let $\ZF_{\rm fin}$ be obtained by replacing Infinity in $\ZF$ by its negation, and let $\mathsf{TC}$ assert transitive containment. The Cantorian parts of the Zermelian structures, or equivalently the Ackermann membership structures of the Cantorian arithmetics, of countable models of $\mathsf{S}_{\mathsf{A}}$ are precisely, up to isomorphism, the countable models of $\ZF_{\rm fin}+\mathsf{TC}$.
\end{mainV}
\begin{mainVI}[Finite $\mathsf{NFUB}$]
Every model $\mathcal A$ of $\mathsf{S}_{\mathsf{B}}$ has $\mathcal C(\mathcal A)\models\mathsf{Z}_2$. Conversely every countable model of $\mathsf{Z}_2+\Pi^1_\infty\text{-}\mathsf{DC}$ is isomorphic to $\mathcal C(\mathcal A)$ for some countable $\mathcal A\models \mathsf{S}_{\mathsf{B}}$. Moreover $\Con(\mathsf{S}_{\mathsf{B}})\leftrightarrow\Con(\mathsf{Z}_2)$.
\end{mainVI}
Here $\CDC$ is the scheme of dependent choice for arbitrary $\mathcal L_{\mathsf{NFU}}$-formulae defining total transitions on Cantorian traces, invariant under equality of traces in the set arguments, with arbitrary ambient parameters (Definition~\ref{I:def:ivcdc}).
\begin{mainVII}[Cantorian dependent choice]
For every model $\mathcal A$ of $\mathsf{S}_{\mathsf{B}}+\CDC$, its Cantorian structure satisfies $\mathsf{Z}_2+\Pi^1_\infty\text{-}\mathsf{DC}$. Conversely every countable model of the latter theory is isomorphic to the Cantorian structure of a countable model of $\mathsf{S}_{\mathsf{B}}+\CDC$.
\end{mainVII}

\subsection{Organization of the chapter}
We first pass from finite $\mathsf{NFU}$ to ordinary finite set theory and arithmetic. Section~\ref{I:sec:prelim} supplies the finite-order theory needed for this passage; Section~\ref{I:sec:forward} constructs the Zermelian universe and identifies the arithmetic and the traces associated with its automorphism. In Section~\ref{I:sec:reverse} we isolate the general cardinal-inequality construction and develop its two finite adaptations, first over elementary arithmetic to establish equiconsistency and then over $\mathsf{PA}$ to control the resulting Cantorian structure. Sections~\ref{I:sec:extensions} and~\ref{I:sec:cdc} combine these constructions with the arithmetic results of my earlier papers. Appendix~\ref{I:app:arithmetic} gives the direct arithmetic construction and compares it with the Zermelian one; Appendix~\ref{I:app:letters} contains further correspondence.

\section{Preliminaries on finite $\mathsf{NFU}$}\label{I:sec:prelim}\index{finite cardinal theory}

The purpose of this section is to develop the finite cardinal theory needed for unrolling, without presupposing arithmetic or induction on natural numbers. The arguments are internal to $\mathsf{NFU}$ or its finite extension $\mathsf S$, as indicated below. We proceed in four stages.
\begin{enumerate}[label=\textup{Stage \arabic*.},leftmargin=*]
\item \emph{Pairing and stratification.} In Subsection~\ref{I:ch:language} we explain why unrestricted type-level pairing is incompatible with negated Infinity and how Kuratowski pairing provides an alternative. Its two-type displacement accounts for the type calculations in the subsequent constructions. We also clarify the scope of the Cantorian comprehension schemes.
\item \emph{Finite-order theory.} In Subsection~\ref{I:ch:orders} we derive well-orderability and Dedekind finiteness from negated Infinity and stratified comprehension. These results supply the means of comparing cardinalities and choosing representatives without appealing to arithmetic.
\item \emph{The cardinal domain and type raising.} We establish cardinal comparison, successors and predecessors, and stratified cardinal induction. The stratified Cantor inequality then shows that $T$ maps the cardinal domain onto a proper initial segment of itself, the essential prerequisite for unrolling.
\item \emph{Characterizing strongly Cantorian cardinals.} Proposition~\ref{I:prop:sc} characterizes the strongly Cantorian cardinals as those below which every cardinal is fixed by $T$ (including the cardinal itself). This prepares their identification with the greatest pointwise fixed initial segment of the arithmetic automorphism in Section~\ref{I:sec:forward}.
\end{enumerate}

\subsection{Language, pairing and stratification}\label{I:ch:language}\index{Kuratowski pairing}\index{stratification}

We work over $\mathsf{NFU}$ in this subsection, unless otherwise indicated. A common translation of all types makes them nonnegative if desired. Parameters are assigned types just like variables. A formula can have several stratifications; the one used in a construction must be compatible with the other formulae in that construction.

The empty set is the unique set with no members; its existence follows from stratified comprehension and its uniqueness from weak extensionality. In Jensen's original language, stratified abstraction applied to $x\ne x$ supplies a memberless object $e$. Choose such an object and interpret $\Set(x)$ by $x=e\lor\exists y(y\in x)$. In translating a stratified formula, use a fresh parameter variable for $e$ at each required type, assigning all these variables the same object. The translated formula is stratified. Abstraction gives a representative of its extension, which is a set under the new predicate if the extension is nonempty; otherwise use $e$. Weak extensionality for nonempty objects and the choice of a unique empty set give extensionality for sets. Conversely, forgetting sethood yields Jensen's weak extensionality and stratified abstraction. Thus $\mathsf{NFU}$ is conservative over Jensen's original theory for $\mathcal L_{\in}$-sentences. This expansion is not in general a parameter-free definitional expansion: when there are several memberless objects, each can serve as the empty set. 

The universal set $V=\{x:x=x\}$ exists. So do singleton sets, unordered pairs, intersections, unions and the power set of every set. In the presence of atoms, $\Pow(X)$ denotes the set of \emph{sets} all of whose members belong to $X$; atoms are not subsets. We always use $X\subseteq Y$ for sets, or explicitly include sethood in the defining formula.

For arbitrary objects $x,y$, let
\[
K(x,y)=\{\{x\},\{x,y\}\}.
\]
The formula defining $z=K(x,y)$ is
\begin{align*}
\exists u,v\bigl[&\Set(u)\land\Set(v)\land\Set(z)\\
&\land\forall w(w\in u\leftrightarrow w=x)\\
&\land\forall w(w\in v\leftrightarrow(w=x\lor w=y))\\
&\land\forall s(s\in z\leftrightarrow(s=u\lor s=v))\bigr].
\end{align*}
Here is the type assignment:
\[
\begin{array}{c|c}
\text{variables}&\text{type}\\\hline
x,y,w&i\\u,v,s&i+1\\z&i+2
\end{array}
\]
Comprehension and extensionality give existence and uniqueness. The usual injectivity proof works for atoms as coordinates: the intersection of the members of $K(x,y)$ is $\{x\}$, and their union is $\{x,y\}$. These recover $x$ and then $y$ uniquely, including the case $x=y$.

We write $xRy$ for $K(x,y)\in R$. This abbreviation requires the following relative types:
\[
\sigma(x)=\sigma(y)=i,\quad \sigma(R)=i+3.
\]
Thus a relation can be treated as a homogeneous predicate on its nodes, provided its code is assigned the correct higher type.

To distinguish type-level pairing from pairing compatible with finite $\mathsf{NFU}$, expand $\mathcal L_{\mathsf{NFU}}$ by a ternary predicate $P$ with the axioms
\begin{align*}
&\forall x,y\ \exists!z\ P(x,y,z),\\
&P(x,y,z)\land P(x',y',z)\to(x=x'\land y=y').
\end{align*}
By uniqueness we write $P(x,y)$ for the unique $z$ satisfying $P(x,y,z)$. For the finite presentation the stratification rule is
\[
\boxed{\sigma(x)=\sigma(y),\qquad\sigma(z)=\sigma(x)+2.}
\]
Letter~\ref{I:let:may15} excludes type-level pairing but does not prescribe this replacement.
\begin{proposition}[Conservative expansion]\label{I:prop:pairing}
Every model of $\mathsf{NFU}$ expands to an $\mathcal L_{\mathsf{NFU}}(P)$-structure satisfying $\mathsf{NFU}$, the displayed pairing axioms and stratified comprehension with the displayed type rule. The same holds after adjoining either Infinity or its negation.
\end{proposition}
\begin{proof}
Interpret $P(x,y,z)$ by $z=K(x,y)$. Totality and injectivity were proved above. In any stratified comprehension instance in the expanded language replace each pairing atom by its defining formula, using fresh bound variables. The type table above extends the original stratification. Hence comprehension follows from the comprehension scheme of $\mathsf{NFU}$. Infinity is a sentence in the language $\mathcal L_{\mathsf{NFU}}$, so its truth value is unchanged. 
\end{proof}
Conservativity follows by completeness. Throughout we use Kuratowski pairing, even in expansions with primitive pairing.

The following constructions are used repeatedly. If $X,Y,Z$ are carriers, assign all their nodes type $i$, the carriers type $i+1$, and the relation codes type $i+3$. Then each of the following formulae defining a graph is stratified:
\begin{align*}
x(R\restriction X)y&\iff xRy\land x\in X\land y\in X,\\
xR^{-1}y&\iff yRx,\\
x(S\circ R)z&\iff\exists y(xRy\land ySz),\\
x\operatorname{Id}_X y&\iff x=y\land x\in X.
\end{align*}
The graph of each relation is formed by comprehension on the pair $K(x,y)$, not by assigning that pair the type of $x$. Functionality, injectivity and surjectivity are expressed by quantifying nodes at type $i$. Images and inverse images of subsets are formed by comprehension on nodes, for example
\[
R``B=\{y:\exists x\in B\ (xRy)\}.
\]
A family of relations on fixed-type carriers has type $i+4$. Its union exists by ordinary union, and is a relation on the same node type. This permits the union of compatible partial isomorphisms without any collection axiom.

For a well-founded relation on $X$, induction for a stratified property $\psi(x,\bar p)$ follows by forming the set of counterexamples in $X$. If it is nonempty, a minimal counterexample contradicts the induction step. In particular the property may involve quantification over homogeneous relations, subsets of $X$, or isomorphisms between components, provided the type assignments agree. No induction for arbitrary unstratified formulae is asserted.

In Jensen's axiom of Infinity (Definition~\ref{I:def:nfu}), the order includes an explicit carrier, so empty and singleton orders are distinguished. This is a stratified sentence.

\begin{proposition}\label{I:item:editorial-2}
Unrestricted primitive type-level injective pairing implies Infinity over $\mathsf{NFU}$.
\end{proposition}
\begin{proof}
There are two distinct objects, for example the empty set and its singleton. Suppose $P$ has the same-type rule for all three variables. Fix distinct $a,b$. Comprehension gives the graph (using definable $K$ for the graph itself) of the function $g(x)=P(x,a)$ on $V$. Its graph is stratified since $x$ and the output have the same type. Injectivity of pairing implies injectivity of $g$, and its range omits $P(a,b)$. Thus $V$ is Dedekind infinite. The purely relational argument of Proposition~\ref{I:prop:dedekind} below proves that such an injection implies Jensen's Infinity. That argument uses only $\mathsf{NFU}$ and the hypothetical negation of Infinity, so there is no circularity.
\end{proof}
For the two-type-raising convention the corresponding graph on $V$ is not stratified by this argument. The graph on double singletons is stratified:
\[
\si^2(x)\longmapsto P(x,a).
\]
It gives an injection from the double singleton image of $V$, not an injection from $V$ itself. The conservative expansion theorem shows that the two-type-raising rule introduces no new obstruction to the finite alternative.

\subsubsection{The Cantorian extensions and their trace schemes}\label{I:sec:trace-schemes}
The domain of Axiom B in Definition~\ref{I:def:extensions} consists of Cantorian cardinal objects, not arbitrary Cantorian sets. This distinction is essential when reading the formulation in \cite[Section 5.1]{I:Tehran}. The scheme asserts existence of representatives of traces, not necessarily of sets whose entire extensions are contained in the Cantorian domain.

Over $\mathsf S$, by Proposition~\ref{I:prop:sc}, Axiom A of Definition~\ref{I:def:extensions} is equivalent to downward closure of the Cantorian cardinals.
\Needspace{7\baselineskip}
\begin{proposition}\label{I:prop:russelltrace}The scheme of Definition~\ref{I:def:extensions} becomes inconsistent if its trace domain is replaced by any definable class containing every singleton.
\end{proposition}
\begin{proof}Apply the scheme to $\exists x\,(v=\{x\}\land x\notin x)$ to obtain $b$ with $\{x\}\in b\leftrightarrow x\notin x$. Stratified comprehension gives $R=\{x:\{x\}\in b\}$. Then
\[
 R\in R\iff\{R\}\in b\iff R\notin R.
\]
\end{proof}
Every singleton is strongly Cantorian: its singleton graph is $\{K(x,\{x\})\}$, formed using independently supplied parameters. Thus Proposition~\ref{I:prop:russelltrace} applies even to the class of strongly Cantorian sets. Canonical Kuratowski expansion eliminates the primitive predicate in arbitrary formulae; no invariance of Axiom B under arbitrary changes of primitive pairing is asserted.

To unroll the cardinals we first need their order and its interaction with type raising. Negated Infinity supplies least and greatest elements of nonempty set-coded linear orders, from which we can develop the requisite finite-order theory without presupposing arithmetic. The following arguments therefore derive well-orderability, Dedekind finiteness and cardinal induction directly from relations and stratified comprehension. The final goal of this subsection is to show that $T$ is a proper initial embedding.

\subsection{Elementary finite-order theory}\label{I:ch:orders}

From this point onward in Section~\ref{I:sec:prelim} we work in $\mathsf S$.

A \emph{strict well-order} is a strict linear order such that every nonempty internal subset of its carrier has a least element. By restriction to nonempty internal subsets and reversal, negated Infinity implies that every internal linear order and its reverse are well-orders. This says nothing about external well-foundedness.
\begin{lemma}[Initial-segment comparison]\label{I:lem:comparison}
Given two internal well-orders $(X,<_{X})$ and $(Y,<_{Y})$, exactly one of the following holds: they are isomorphic; the first is isomorphic to a proper initial segment of the second; the second is isomorphic to a proper initial segment of the first.
\end{lemma}
\begin{proof}
First, an isomorphism between initial segments of a well-order and itself must be the identity on its domain. If it is not, take the least moved point $x$ of its domain. All predecessors of $x$ are fixed. Since the range is an initial segment, the predecessors of its image are precisely the images of the predecessors of $x$. Thus $x$ and its image have identical predecessor sets, and linearity implies equality, a contradiction. The set of moved points exists by stratified comprehension. In particular no well-order is isomorphic to a proper initial segment of itself.

Now consider all isomorphisms between initial segments of $X$ and $Y$, allowing the empty and full segments. Their graphs form a set by stratified comprehension. Any two agree on the intersection of their domains: otherwise the least point of disagreement has the same image under both, because its predecessors have identical images. Their domains are comparable by inclusion, as are their ranges. The union $h$ of all these graphs is therefore an isomorphism between initial segments. To verify this directly, any two points in its domain occur together in one of the graphs, so order preservation and injectivity hold. The domain and range are initial segments because they are unions of initial segments.

If both domain and range are proper, choose the least omitted points $x$ and $y$. Adjoining $(x,y)$ gives another initial-segment isomorphism, contrary to the definition of the union. Thus at least one segment is full. Exclusivity follows from the first paragraph, by composing or restricting the competing isomorphisms. All graph and family constructions are homogeneous: nodes have type $i$, graph codes type $i+3$, and the family of graphs type $i+4$.
\end{proof}

\begin{proposition}\label{I:prop:wo}
Every set admits an internal well-order.
\end{proposition}
\begin{proof}
Fix a set $X$. Form the collection of all pairs $(Y,R)$ with $Y\subseteq X$ and $R$ a well-order on $Y$. To code these pairs homogeneously, use $K(\si^2(Y),R)$: with nodes at type $i$, both coordinates have type $i+3$, and the code has type $i+5$. The decoding and the well-order condition are stratified. Form the isomorphism classes of these codes (restricted to this collection). They have type $i+6$; the collection of classes has type $i+7$.

By Lemma~\ref{I:lem:comparison}, proper-initial-segment comparison is independent of representatives and defines a strict linear ordering of the classes. Its graph exists by stratified comprehension, since both classes have the same type. The collection is nonempty (it includes the empty ordering). By negated Infinity applied to its reverse order, it has a greatest element. Choose a representative $(Y,R)$ of that element. If $Y\ne X$, choose $p\in X\setminus Y$ and extend $R$ by declaring every element of $Y$ smaller than $p$. This is a well-order of $Y\cup\{p\}$ and its class is strictly greater than the chosen class, a contradiction. Thus $Y=X$.
\end{proof}
This proof is a direct version of the finite-order observation in Jensen's paper. It also gives choice for a family of nonempty sets: well-order their union and choose the least member of each. The choice set exists by stratified comprehension. 

\subsubsection{Dedekind finiteness without arithmetic}\label{I:sec:dedekind}\index{Dedekind finiteness}
\begin{proposition}\label{I:prop:dedekind}
No internal set is bijective with a proper subset of itself.
\end{proposition}
\begin{proof}
Suppose $g:X\to X$ is an injective set-coded function and $p\in X\setminus g``X$. Let $C$ be the intersection of all $g$-closed subsets of $X$ containing $p$. It exists by stratified comprehension and is itself closed. It is the least such subset. In particular, every stratified property of points of $C$ that holds at $p$ and is preserved by $g$ holds throughout $C$: its truth set is a closed subset containing $p$.

For $x\in C$, let $C_x$ be the least $g$-closed subset of $C$ containing $x$. Define
\[
x\preceq y\quad\Longleftrightarrow\quad y\in C_x.
\]
All these definitions are stratified with $x,y$ at the same type. Reflexivity is immediate; transitivity follows because $y\in C_x$ implies $C_y\subseteq C_x$. We have
\[
C_x=\{x\}\cup C_{g(x)},
\]
since the right side is closed, contains $x$, and is contained in $C_x$.

We first show $x\notin C_{g(x)}$ for all $x\in C$. For $x=p$, the closed set $C\setminus\{p\}$ contains $g(p)$, so the assertion holds. For the induction step observe that $g``C_x=C_{g(x)}$: the image is closed and contains $g(x)$; conversely the inverse image in $C$ of $C_{g(x)}$ is closed and contains $x$. If $g(x)\in C_{g^2(x)}=g``C_{g(x)}$, injectivity implies $x\in C_{g(x)}$. Thus the assertion is preserved by $g$, and the least-closed-set principle proves it for all $x$.

If $x\ne y$ and $y\in C_x$, then $y\in C_{g(x)}$. Hence $C_y\subseteq C_{g(x)}$ and $x\notin C_y$. This proves antisymmetry. For linearity, fix $x\in C$ and consider the property of $y$ that $y\in C_x$ or $x\in C_y$. It holds at $p$ since $C_p=C$. If $y\in C_x$, then $g(y)\in C_x$. Otherwise $x\in C_y$ and $x\ne y$, so $x\in C_{g(y)}$. The property is preserved by $g$ and hence holds throughout $C$. We have proved that $\preceq$ is a linear order.

Finally $g(x)\in C_x$ and $x\notin C_{g(x)}$, so $x\prec g(x)$ for every $x\in C$. Its strict part is a nonempty set-coded linear order with no greatest element. Reversal contradicts negated Infinity. This proves the proposition.
\end{proof}
Every set used in this proof is defined by comprehension with homogeneous node variables; quantification over closed subsets is at one higher type and $g$ at three higher types. In particular the least-closed-set argument is not induction on natural numbers.

The cardinal definition of Definition~\ref{I:def:cantorian} is stratified: if nodes have type $i$, the representatives have type $i+1$, and the cardinal has type $i+2$. The domain $D$ of these cardinals is itself a set. By Proposition~\ref{I:prop:wo} and negated Infinity, all these cardinals are finite in Jensen's sense. Define $a\le b$ by existence of an injection between representatives. Transport by bijections shows independence of representatives. Comparison of well-orders proves totality. If both injections exist and one has proper range, their composition in the appropriate direction is an injection of a set into a proper subset of itself. Proposition~\ref{I:prop:dedekind} excludes this. Thus antisymmetry holds. Transitivity follows by composition. The comparison relation is homogeneous in the cardinal variables, so its Kuratowski graph exists by stratified comprehension.

\begin{corollary}\label{I:cor:finiteorders}
Equinumerous finite well-orders are isomorphic. A proper subset of a set has strictly smaller cardinality.
\end{corollary}
\begin{proof}
Comparison gives an initial-segment isomorphism in one direction. If it is proper, equality of cardinalities would give a bijection with a proper subset, contrary to Proposition~\ref{I:prop:dedekind}. The second assertion follows from the inclusion injection and the same proposition.
\end{proof}
The greatest cardinal is $\kappa=|V|$ and the least is $0=|\varnothing|$. Every nonempty internal subset of $D$ has a least and a greatest element, since the cardinal comparison relation is homogeneous and linear. In particular the use of a least cardinal in a stratified argument is legitimate without an arithmetic induction axiom.

If $a<\kappa$, choose a representative $X$ and $p\in V\setminus X$. Define $s(a)=|X\cup\{p\}|$. Any bijection between two representatives extends by matching the two new points, so the definition is independent of choices. We have $a<s(a)$ by Corollary~\ref{I:cor:finiteorders}. If $a<b$, choose a representative $Y$ of $b$ and a subset $Z\subseteq Y$ of cardinality $a$ (using an injection). This subset is proper, so adjoining one point of $Y\setminus Z$ shows $s(a)\le b$. Thus $s(a)$ is the immediate successor.

If $b>0$, choose a nonempty representative $Y$ and remove a point $q$. The cardinal $a=|Y\setminus\{q\}|$ satisfies $s(a)=b$, so $a$ is the immediate predecessor of $b$. This also shows that $1=s(0)$ exists. The successor graph is stratified with its two cardinal variables at the same type.

\begin{lemma}[Stratified finite-cardinal induction]\label{I:lem:induction}
Let $\theta(a,\bar p)$ be stratified. If it holds at $0$ and passes from $a$ to $s(a)$ whenever the latter exists, then it holds for every $a\in D$.
\end{lemma}
\begin{proof}
The counterexample set $\{a\in D:\neg\theta(a,\bar p)\}$ exists by comprehension. If nonempty it has a least element $b$. This is not zero, and its predecessor $a$ satisfies $\theta$. The successor step contradicts the choice of $b$.
\end{proof}

Recall the type-raising operation $T$ of Definition~\ref{I:def:cantorian}. An injection $g:X\to Y$ lifts to the graph $\{x\}\mapsto\{g(x)\}$, and an injection between singleton images lowers by taking unique members of the coordinates. Both graphs are stratified. Hence
\[
a\le b\quad\Longleftrightarrow\quad T(a)\le T(b).
\]
In particular $T$ is well-defined and injective. Its graph formula raises type by one; $T$ is used as an external map on $D$.

If $b\le T(a)$, choose $X$ of cardinality $a$ and a subset $B\subseteq X^\si$ of cardinality $b$. Since every member of $B$ is a singleton, $W=\bigcup B$ satisfies $W\subseteq X$ and $B=W^\si$. Thus $b=T(|W|)$. Consequently
\[
T[D]=[0,T(\kappa)].
\]
Also $T(0)=0$, $T(1)=1$, and lifting a representative with one point adjoined gives $T(s(a))=s(T(a))$ whenever $s(a)$ exists.

\begin{lemma}[Stratified Cantor inequality]\label{I:item:editorial-3}
For every set $X$, $|X^\si|<|\Pow(X)|$.
\end{lemma}
\begin{proof}
The singleton image is a subset of the power set. If there were a bijection $h:X^\si\to\Pow(X)$, the diagonal set
\[
B=\{x\in X:x\notin h(\{x\})\}
\]
would exist by comprehension. Indeed $x$ has type $i$, both the input singleton and output subset have type $i+1$, and $h$ has type $i+4$. Since $B\subseteq X$, surjectivity gives $h(\{p\})=B$ for some $p\in X$. Then $p\in B$ iff $p\notin B$, a contradiction. Total cardinal comparison yields the strict inequality.
\end{proof}
Applying this to $V$ gives
\[
\boxed{T(\kappa)<|\Pow(V)|\le\kappa.}
\]
The second inequality holds because every subset of $V$ is an object in $V$. Thus $T$ is a proper initial embedding. This establishes the strictness needed in both unrolling constructions, without using arithmetic operations.

The following characterization avoids unstratified comprehension for the singleton graph.
\begin{proposition}[Finite characterization]\label{I:prop:sc}\index{strongly Cantorian cardinals!finite characterization}
For a set $X$ of cardinality $a$, the following are equivalent: $X$ is strongly Cantorian; every subset of $X$ is Cantorian; every $b\le a$ satisfies $T(b)=b$.
\end{proposition}
\begin{proof}
Restricting an existing singleton graph to a subset gives the first implication. Every smaller cardinal has a representative inside $X$, so the last two conditions are equivalent. Conversely suppose every $b\le a$ is fixed. Choose a well-order $\prec$ on $X$ and its singleton lift on $X^\si$. They are equinumerous because $T(a)=a$, and hence isomorphic by Corollary~\ref{I:cor:finiteorders}. Let $h$ be the internal order isomorphism. For $x\in X$ write $h(x)=\{y\}$. Restriction of $h$ to the initial segment below $x$ gives
\[
|X_{<x}|=T(|X_{<y}|)=|X_{<y}|.
\]
Distinct initial segments have different cardinalities by Dedekind finiteness. Hence $x=y$. Thus the existing graph $h$ is exactly the singleton correspondence. Thus $X$ is strongly Cantorian, without invoking comprehension for an unstratified formula.
\end{proof}
This proves the finite characterization mentioned in Letter~\ref{I:let:may13}. In Subsection~\ref{I:sec:fixed} it identifies the greatest pointwise fixed initial segment of the arithmetic automorphism. No assumption about the totality of addition, multiplication or exponentiation has entered the proof.

\section{The Zermelian unrolling and its arithmetic}\label{I:sec:forward}
Working in the metatheory, we fix a model of $\mathsf S$. Our aim is to recover a universe of ordinary finite set theory and thereby obtain an unbounded arithmetic domain with an automorphism. The ordered direct limit described in the introduction provides the underlying arithmetic domain:
\[
\begin{array}{ccccccc}
D & \xrightarrow{T} & D & \xrightarrow{T} & D & \xrightarrow{T} & \cdots \\
\scriptstyle d_0 \searrow & & \scriptstyle d_1 \downarrow & & \scriptstyle d_2 \swarrow & & \\
& & N & & & &
\end{array}
\quad
\bigcup_{k \ge 0} D_k, \;\; D_0 \subsetneq D_1 \subsetneq D_2 \subsetneq \cdots
\]
The maps satisfy $d_n(a)=d_{n+1}(T(a))$. Rather than introduce a separate type correction for each arithmetic operation, we first recover ordinary set-theoretic operations. The construction and its applications proceed as follows.
\begin{enumerate}[label=\textup{Stage \arabic*.},leftmargin=*]
\item \emph{Representing individual sets.} In Subsection~\ref{I:ch:ztypes} we use isomorphism types of topped well-founded extensional relations as objects of a new membership structure. Rigidity ensures that distinct nodes of a presentation represent distinct objects; extensionality ensures that the represented objects are determined by their members.
\item \emph{Assembling represented sets.} To represent a family of objects by a single object, we attach tagged copies of their presentations to a new top and identify duplicate components by extensional collapse (Subsections~\ref{I:ch:collapse} and~\ref{I:ch:representation}). Stratification requires a type displacement; the crucial point is that a fixed displacement suffices for every internally represented family. This also enables us to represent relations between objects.
\item \emph{Absorbing type displacements.} In Subsection~\ref{I:ch:zunroll} we show that singleton lifting preserves membership and introduces no new members or subsets of objects already represented. Passing to the direct limit identifies a presentation with its lift at the next stage. Thus the finite displacements needed in Stage 2 cease to obstruct the formation of sets, and singleton lifting induces an automorphism of the resulting universe.
\item \emph{Recovering finite set theory.} In Subsections~\ref{I:ch:ambient} and~\ref{I:sec:ambientfinite} we establish the set-existence axioms, bounded Separation, Foundation, transitive containment and the finite-order properties of the unrolled universe. Every set is equinumerous with a unique ordinal. We can therefore define arithmetic by ordinary set-theoretic constructions rather than by manipulating the original relation codes.
\item \emph{Recovering elementary arithmetic.} Subsections~\ref{I:ch:ef} and~\ref{I:ch:ambientarith} establish power-set bounded induction and elementary arithmetic, respectively. For the latter, the key step is to bound the set-theoretic witnesses needed to translate a bounded arithmetic formula, so that Separation supplies arithmetic induction directly. Appendix~\ref{I:sec:comparison} identifies this arithmetic with the direct arithmetic unrolling.
\item \emph{Extracting Cantorian arithmetic.} In Subsection~\ref{I:sec:fixed} we identify Cantorian and strongly Cantorian cardinals with the fixed points and the greatest pointwise fixed initial segment of the induced automorphism, respectively. We also identify the represented traces with arithmetic traces. These two identifications allow us to apply the arithmetic fixed-cut and relative standard-system results to obtain Theorem~\ref{I:item:editorial-43} on strongly Cantorian arithmetic.
\item \emph{Moved tails and superexponentiation.} Finally, Subsection~\ref{I:sec:superexp} examines the action of the canonical automorphism above the image of the greatest cardinal. The resulting moved-tail property yields a moved argument at which partial superexponentiation is defined, and motivates elementary Visser arithmetic and the winding-up result considered before the reverse constructions.
\end{enumerate}

\subsection{The Zermelian unrolling}\label{I:sec:hinnion}\index{unrolling!Zermelian}\index{Zermelian unrolling}

The idea of the interpretation developed by Hinnion and Holmes \cite{I:Hinnion,I:HolmesBook} is to regard a well-founded extensional relation with a distinguished top as a presentation of a set. In ordinary set theory the Mostowski collapse identifies the nodes with sets, and the top with the set being presented. For instance, the three-node relation below presents the ordinal $2$; arrows point from a member to the set containing it.
\[
\begin{array}{ccc}
&2=\{0,1\}&\\[-2pt]
\nearrow&&\nwarrow\\[-2pt]
0=\varnothing&\longrightarrow&1=\{0\}
\end{array}
\]
In $\mathsf{NFU}$ we use isomorphism types rather than assuming the existence of an ordinary transitive collapse. The immediate predecessors of the top describe the members of the represented set. Singleton lifting changes the types of the nodes without changing the pattern of membership. It is this operation that will play the role of $T$ in the set-theoretic direct limit.

\subsubsection{Well-founded extensional relation types}\label{I:ch:ztypes}\index{well-founded extensional relations}
\begin{definition}\label{I:item:editorial-19}
A \emph{presentation} is a triple $(X,R,t)$ with $X$ a set, $R$ a binary relation on $X$, and $t\in X$. It is \emph{well-founded} if every nonempty subset of $X$ has an $R$-minimal element. It is \emph{extensional} if equal predecessor sets imply equal nodes. It is \emph{topped} if every downward-closed subset of $X$ containing $t$ equals $X$.
\end{definition}
A subset $D$ is \emph{downward closed} if $y\in D$ and $xRy$ imply $x\in D$. This definition avoids any reliance on an internally coded sequence of arbitrary length. For $x\in X$ define
\[
 D_x=\bigcap\{D\subseteq X:x\in D,\ D\text{ downward closed}\}.
\]
The intersection exists by stratified comprehension, since $x$ and the nodes have the same type. The \emph{component at $x$} is $r_x=(D_x,R\restriction D_x,x)$. It is topped, well-founded and, if the original relation is extensional, extensional. The last assertion holds because every predecessor of a node in $D_x$ belongs to $D_x$.

\begin{lemma}\label{I:lem:componentunion}
For every node $x$,
\[
 D_x=\{x\}\cup\bigcup_{yRx}D_y.
\]
If $R$ is well-founded, no predecessor $yRx$ has $x\in D_y$.
\end{lemma}
\begin{proof}
The right side is downward closed and contains $x$; conversely each of its constituent sets is contained in $D_x$. All collections in this argument are defined by homogeneous formulae on nodes. For the second assertion, let $H=\{z\in D_y:x\in D_z\}$. If $x\in D_y$, this set contains $y$. Each $z\in H$ other than $x$ has a predecessor in $H$ by the displayed identity. If $x\in H$, it too has a predecessor in $H$, namely $y$. Thus $H$ has no minimal element, a contradiction.
\end{proof}
In particular the top has no successor in its carrier. This follows since every node belongs to its component and an edge from the top to another node would contradict the lemma. A one-node carrier with empty relation represents the empty set; an explicit carrier avoids ambiguity about the domain of an empty relation.

Fix the relative type of a node to be zero. The carrier has type one and the relation has type three. Set
\[
 q(X,R,t)=K(K(\iota^2(X),R),
 \iota^5(t)).
\]
The relative types are as follows.
\begin{center}\begin{tabular}{lc}\toprule Expression&Type\\\midrule
$x,t$&0\\ $X,D_x$&1\\ $K(x,y)$&2\\ $R,\iota^2(X)$&3\\
$\langle\iota^2(X),R\rangle_K,\iota^5(t)$&5\\ $q(X,R,t)$&7\\
$[q]$&8\\ $Z$&9\\\bottomrule\end{tabular}\end{center}
The decoding formula is stratified, and uniqueness follows from injectivity of singleton and Kuratowski pairing. Let $\mathcal R$ be the set of codes of topped well-founded extensional presentations. Each of the defining conditions is stratified: the quantifiers over subsets have type one, those over nodes type zero, and relation membership uses pairs of type two. An isomorphism of presentations is a set-coded bijection of carriers preserving edges and tops. Its graph has type three, with both carriers at type one. Hence isomorphism of codes is a homogeneous stratified equivalence relation.

For $q\in\mathcal R$ form its isomorphism class $[q]$ by comprehension. A second comprehension forms $Z$, the set of all such classes. Equality of classes is equivalent to isomorphism. We freely write $[r]$ for $[q(r)]$. For a fixed presentation $r$, the formula $z=[r_x]$ assigns $z$ type eight relative to $x$ of type zero. 

Define $aEb$ if for some presentation $r=(X,R,t)$ of $b$ and some $xRt$, $a=[r_x]$. Isomorphisms transport components, so the choice of representative is immaterial. The definition is homogeneous in $a,b$ and gives a set-coded relation on $Z$ (its Kuratowski graph has relative type eleven).

\begin{lemma}[Rigidity]\label{I:lem:rigid}
In a well-founded extensional presentation, $[r_x]=[r_y]$ implies $x=y$.
\end{lemma}
\begin{proof}
Use internal well-founded induction on $x$ for the stratified property that every node with component isomorphic to $r_x$ equals $x$. An isomorphism from $r_x$ to $r_y$ sends each predecessor $u$ of $x$ to a predecessor $v$ of $y$, and restricts to an isomorphism of their components. By the induction hypothesis $u=v$. Conversely every predecessor of $y$ arises this way. Extensionality gives $x=y$. The induction is justified by taking a minimal element of the set of counterexamples, formed by comprehension.
\end{proof}
The same argument shows that isomorphisms between two extensional components are unique: the composite of one with the inverse of the other is an automorphism, and an automorphism preserves component types, hence fixes each node.

\begin{proposition}[Extensionality]\label{I:prop:zext}
The structure $(Z,E)$ is extensional.
\end{proposition}
\begin{proof}
Suppose $a,b$ have identical members. Choose presentations $r,s$. Each immediate predecessor of the top of $r$ matches a unique immediate predecessor of the top of $s$ by rigidity, and conversely. By Lemma \ref{I:lem:componentunion}, the proper nodes are covered by these components. Match proper nodes precisely when their component types agree. Every proper node has a match by restriction of one of the component isomorphisms. Rigidity makes the matching unique in both directions. On each immediate component the matching agrees with its isomorphism, so it preserves and reflects edges between proper nodes: for an edge, choose a component containing its upper node, which also contains its lower node. Extend the matching by sending top to top. Edges into the top are preserved by the original matching of immediate predecessors; no edges leave the top. The resulting graph exists by homogeneous comprehension and is an isomorphism, so $a=b$.
\end{proof}
\begin{proposition}[Internal foundation]\label{I:prop:zfoundation}
Every nonempty $\mathsf{NFU}$ subset $B$ of $Z$ has an $E$-minimal member.
\end{proposition}
\begin{proof}
Choose $a\in B$ and a presentation $r=(X,R,t)$ of $a$. The set $C=\{x\in X:[r_x]\in B\}$ exists with $B$ at type nine and contains $t$. Choose an $R$-minimal $x\in C$. If $bE[r_x]$ belongs to $B$, it is the component type of some $yRx$, so $y\in C$, a contradiction.
\end{proof}
This is internal foundation, compatible with nonstandard finite ordinals in the unrolling.

\subsubsection{Bisimulation and extensional collapse}\label{I:ch:collapse}\index{bisimulation}\index{extensional collapse}
When several presentations are put on disjoint tagged carriers, different nodes may represent the same object. For example each nonempty well-founded component has a minimal node, and all minimal nodes have empty predecessor sets. The resulting disjoint union is not generally extensional. We require a collapse that preserves the existing components without increasing the relative type of their nodes. Holmes discusses a collapsing lemma in Section 31 of \cite{I:HolmesBook}; the following largest-bisimulation proof is convenient for the present application.

\begin{definition}\label{I:item:editorial-20}
For a relation $Q$ on a carrier $Y$, a \emph{bisimulation} is a relation $F$ on $Y$ such that $xFy$ implies both
\begin{align*}
 &\forall u\,(uQx\Rightarrow\exists v\,(vQy\land uFv)),\\
 &\forall v\,(vQy\Rightarrow\exists u\,(uQx\land uFv)).
\end{align*}
\end{definition}
Here all node variables have type zero and both relation parameters have type three. The collection of bisimulations exists by comprehension. Define $x\sim y$ if some bisimulation relates them. This is a homogeneous relation, and its graph is a set.
\begin{lemma}\label{I:lem:bisim}
The relation $\sim$ is the largest bisimulation and is an equivalence relation. Moreover $x\sim y$ if and only if the predecessor classes of $x$ and $y$ coincide.
\end{lemma}
\begin{proof}
The identity relation is a bisimulation, as is the converse of any bisimulation. The composition of two bisimulations is a bisimulation: given a predecessor of the first node, find a matching predecessor of the intermediate node and then one of the last node; reverse the process for the other direction. Thus $\sim$ is reflexive, symmetric and transitive. If $x\sim y$, choose a witnessing bisimulation; its matching predecessors also belong to $\sim$. Hence $\sim$ itself is a bisimulation.

For the final assertion, the forward direction is exactly the matching property. Conversely, if the predecessor classes agree, adjoining $(x,y)$ to $\sim$ gives another bisimulation: old pairs retain their witnesses, and the new pair has witnesses by the assumed equality. Maximality yields $x\sim y$. The class notation is only shorthand for the homogeneous matching conditions, so no type-changing class map is required.
\end{proof}
\begin{theorem}[Collapse]\label{I:thm:collapse}
Let $Q$ be internally well-founded on $Y$. There is an internally well-founded extensional relation $Q^*$ on a subset $Y^*$ of $Y$ and a surjective set-coded map $\pi:Y\to Y^*$ such that
\begin{equation}\label{I:eq:collapse}
 \{v:vQ^*\pi(y)\}=\{\pi(x):xQy\}.
\end{equation}
If $Q$ is topped, so is $Q^*$. On each downward-closed extensional subrelation the map $\pi$ is an isomorphism onto a downward-closed subrelation.
\end{theorem}
\begin{proof}
By Proposition \ref{I:prop:wo}, choose an internal well-ordering $\preceq$ of $Y$. Define $\pi(x)$ to be the least node equivalent to $x$. The formula
\[
 x\sim y\ \land\ \forall z\,(x\sim z\Rightarrow y\preceq z)
\]
is stratified with $x,y,z$ at the same type, and defines the graph of a function. Its range $Y^*$ is a subset of $Y$. This choice of representatives, rather than classes as nodes, is what avoids a further type displacement.

Define $uQ^*v$ iff there are $xQy$ with $\pi(x)=u$ and $\pi(y)=v$. The graph exists by homogeneous comprehension. To prove (\ref{I:eq:collapse}), the right-to-left inclusion follows from the definition. For the converse, a witnessing edge $x'Qy'$ with $\pi(y')=\pi(y)$ can be matched to an edge $xQy$ with $x\sim x'$. Thus $\pi(x)=\pi(x')$. This proves the equation.

If two quotient nodes have identical predecessor sets, their preimages have identical predecessor classes. Lemma \ref{I:lem:bisim} implies that their preimages are equivalent, so the quotient nodes coincide. This is extensionality.

For well-foundedness, take a nonempty subset $B$ of $Y^*$. Its inverse image is a nonempty subset of $Y$ and has a $Q$-minimal node $x$. If $vQ^*\pi(x)$ with $v\in B$, equation (\ref{I:eq:collapse}) supplies $yQx$ with $\pi(y)=v$, contradicting minimality. Thus $\pi(x)$ is minimal in $B$.

Suppose $C\subseteq Y$ is downward closed and extensional. By well-founded induction on $x\in C$, prove that $x\sim y$ and $y\in C$ imply $x=y$. For each predecessor of either node the bisimulation supplies a matching predecessor of the other. The induction hypothesis applied to the predecessor of $x$ identifies the two. Extensionality on $C$ then identifies $x$ and $y$. The induction property is stratified, and its counterexample set is available by comprehension. Thus $\pi$ is injective on $C$. Equation (\ref{I:eq:collapse}) now shows that its image is downward closed and that the restriction preserves and reflects edges.

Finally, if $t$ is a top, any downward-closed subset of $Y^*$ containing $\pi(t)$ has a downward-closed inverse image containing $t$. That inverse image is all of $Y$, so the subset is all of $Y^*$.
\end{proof}
The collapse requires only a well-ordering of the carrier, not recursion along the relation.

We have now obtained a membership structure and a way of identifying duplicate presentations. The next question is whether a collection of represented objects can itself be represented by a single object. This is the analogue of forming a set of sets. The natural construction is to put copies of the presentations below a new top and collapse the duplicates. Stratification prevents us from doing this at the original type in general; the following construction shows that a fixed finite displacement suffices, independently of the size of the family.

\subsubsection{Uniform representation of families}\label{I:ch:representation}\index{uniform representation}
A family of relation types need not have a common carrier large enough to accommodate disjoint copies at the original relative type. In finite $\mathsf{NFU}$ we therefore construct tagged copies at a higher relative type, without cardinal multiplication or type-level pairing.

For a type $a=[r]$, let $\tau(a)$ be the type of the singleton lift of $r$: replace every node $x$ by $\{x\}$ and transport all edges. Section~\ref{I:sec:hinnion} verifies that this is a well-defined injective end embedding. For the present construction only its definition and its preservation of isomorphism are needed; both follow from lifting or lowering the coordinates of an isomorphism.

The following example illustrates the assembly and collapse. Two copies of the presentation of $1$ are attached to a new top; the collapse identifies corresponding nodes. The quotient presents $\{1\}$. Arrows point from members to their containing sets.
\[
\begin{tikzpicture}[>=stealth,every node/.style={font=\small}]
\node (t) at (0,2) {$t^*$};
\foreach \x/\k in {-1/1,1/2}{
 \node[draw,dashed,minimum width=1.4cm,minimum height=1.55cm] at (\x,.45) {};
 \node (a\k) at (\x,.9) {$1_{\k}$};
 \node (b\k) at (\x,0) {$0_{\k}$};
 \draw[->] (b\k)--(a\k); \draw[->] (a\k)--(t);}
\draw[->] (1.9,1)--node[above]{collapse}(4,1);
\node (u) at (5,2) {$\{1\}$}; \node (v) at (5,.9) {$1$}; \node (w) at (5,0) {$0$};
\draw[->] (w)--(v); \draw[->] (v)--(u);
\end{tikzpicture}
\]

\begin{theorem}[Uniform representation]\label{I:thm:represent}
For every $\mathsf{NFU}$ set $B\subseteq Z$ there exists a unique $b\in Z$ with
\begin{equation}\label{I:eq:represent}
 \{z:zEb\}=\{\tau^{11}(a):a\in B\}.
\end{equation}
Moreover the defining relation between $B$ and $b$ is stratified with $b$ ten relative types above $B$.
\end{theorem}
\begin{proof}
Let $\mathcal R_B=\{q\in\mathcal R:[q]\in B\}$. This uses all representatives, not a selection of one per class. With original nodes at type zero, $q$ has type seven, $[q]$ type eight and $B$ type nine. For each code $q$ of $(X_q,R_q,t_q)$ form the tagged nodes
\[
 u(q,x)=K(q,\iota^7(x))\qquad(x\in X_q).
\]
The coordinates have type seven and the tagged node has type nine. The set of all such nodes exists by comprehension. Distinct codes give disjoint carriers, and the map $\iota^9(x)\mapsto u(q,x)$ has a homogeneous graph. Choose distinct objects $p_0,p_1$ at type nine. Define
\[
 v(q,x)=K(p_0,u(q,x)),
 \qquad t^*=K(p_1,p_1).
\]
All final nodes have type eleven. The new top is not a tagged node. The existence of two distinct objects follows already from the empty set and its singleton.

Let $Y$ consist of all final tagged nodes and $t^*$. Define $Q$ by the following two kinds of edges and no others:
\begin{align*}
 v(q,x)Qv(q,y)&\iff xR_qy,\\
 v(q,t_q)Qt^*&\quad(q\in\mathcal R_B).
\end{align*}
The relation is obtained by stratified comprehension, with its pairs at type thirteen and its graph at type fourteen. Each tagged component is isomorphic to the elevenfold singleton lift of its original presentation: the bijection $\iota^{11}(x)\mapsto v(q,x)$ has coordinates at type eleven and preserves the edges and the top.

To verify well-foundedness, take a nonempty subset of $Y$. If it contains a tagged node, intersect it with that tagged component. The intersection is a nonempty set, and an internal minimal node there is minimal in the whole subset, since no edge from another component or the new top enters it. Otherwise the subset consists only of the top. To verify toppedness, any downward-closed subset containing $t^*$ contains each tagged top and hence every node of each component. This also covers the empty family, for which $Y=\{t^*\}$.

Apply Theorem \ref{I:thm:collapse} to $(Y,Q,t^*)$. The quotient is well-founded, extensional and topped. Every tagged component is downward closed and extensional, so its image is an isomorphic downward-closed component of the quotient. In detail, its image is the component at the image of its top: the inverse image within the original component of a downward-closed subset of the image containing that top must be the whole component. Equation (\ref{I:eq:collapse}) says that the immediate predecessors of the quotient top are exactly the images of the tagged tops. Repeated representatives may collapse to the same node, which is harmless and necessary.

The isomorphism type $b$ of the quotient therefore satisfies (\ref{I:eq:represent}). Extensionality (Proposition \ref{I:prop:zext}) proves uniqueness. Finally the defining formula for (\ref{I:eq:represent}) can be written as
\[
 \forall z\in Z'\ (zEb\leftrightarrow\exists a\in B\;z=\tau^{11}(a)),
\]
where $Z'$ is a fresh parameter denoting the same set $Z$, but assigned the type appropriate to $z$. Alternatively expand the domain predicate without a parameter. Here $a$ has type eight, $z,b$ type nineteen, and $B$ type nine. Singleton lifting has exactly the indicated type displacement, as verified by decoding the presentations. Thus $b$ has type ten above $B$. No single parameter symbol is required to occur at two incompatible types.
\end{proof}
The bound eleven depends on the coding. The resulting type is independent of the carrier, tags and well-ordering chosen in the collapse.
The following construction is uniform in the two inputs. For $a,b\in Z$ write $S(a,b)$ for the unique type whose members are $\tau^{11}(a),\tau^{11}(b)$. The graph formula has output type eleven above the inputs: apply Theorem \ref{I:thm:represent} to the two-element set of types. The same formula with $a=b$ gives the singleton construction.

Define
\[
 K_Z(a,b)=S(S(a,a),S(a,b)).
\]
This expression abbreviates two successive existential graph definitions. Its output is twenty-two types above $a,b$. Its members are the two types $\tau^{11}(S(a,a))$ and $\tau^{11}(S(a,b))$. In the direct limit, at stage $n+22$, it represents the ordinary Kuratowski pair of the images of $a,b$ at stage $n$. Indeed the first application represents the singleton and doubleton at stage $n+11$, and the second application represents their doubleton at stage $n+22$. This verification uses only the direct-limit identifications and membership end extension proved in Proposition~\ref{I:prop:end}.

\begin{proposition}[Uniform relation realization]\label{I:prop:relationreal}
Let $F$ be an $\mathsf{NFU}$ set-coded binary relation on $Z$. At stage $n$ regard its pairs as an external relation between the corresponding elements of the direct limit. This relation is represented by an ordinary set of Kuratowski pairs at stage $n+33$.
\end{proposition}
\begin{proof}
Form by comprehension the set
\[
 B_F=\{c:\exists a,b\ (aFb\land c=K_Z(a,b))\}.
\]
The output $c$ is twenty-two types above $a,b$, so this is a stratified comprehension; $F$ has type three above $a,b$. The graph formula for $K_Z$ is expanded using fresh intermediate variables. Theorem \ref{I:thm:represent} applied to $B_F$ yields an object whose members are exactly $\tau^{11}``B_F$. At stage $n+33$ these are exactly the ordinary ordered pairs described above. Membership end extension ensures that there are no additional members at later stages.
\end{proof}
In particular a homogeneous definable correspondence between two families of component types can be realized as a function in the unrolling. Its being a function, injection or bijection is a statement about its actual extension and is not affected by the stage shift.  

The direct limit absorbs the finite displacement needed to assemble a family: a lifted presentation at a later stage represents the same object as the original presentation. We must first check that this process does not change the members or subsets of objects already present.

\subsubsection{Type raising and set-theoretic unrolling}\label{I:ch:zunroll}\index{singleton lifting}\index{direct limits}
For $r=(X,R,t)$ define
\[
 r^\iota=(X^\iota,R^\iota,\{t\}),\qquad
 \{x\}R^\iota\{y\}\iff xRy.
\]
The defining formulae are stratified. Subsets of $X^\iota$ correspond to subsets of $X$ by union and singleton image. This correspondence preserves downward closure and minimality. Hence well-foundedness and toppedness are preserved and reflected. Extensionality is preserved and reflected directly by the edge definition. Isomorphisms lift by applying singleton to each coordinate and lower by taking unique members of coordinates. Both operations are stratified. Thus $\tau([r])=[r^\iota]$ is well-defined and injective, and its graph formula assigns its output one type above its input. We therefore use $\tau$ as an external map on $Z$.

\begin{proposition}[Membership end embedding]\label{I:prop:end}\index{membership end embeddings}
For $a,b,c\in Z$,
\begin{align*}
 aEb&\iff\tau(a)E\tau(b),\\
 cE\tau(b)&\iff\exists a\,(aEb\land c=\tau(a)).
\end{align*}
\end{proposition}
\begin{proof}
The component of $r^\iota$ at $\{x\}$ is exactly the singleton lift of the component of $r$ at $x$. This follows from the correspondence of downward-closed subsets just described. The immediate predecessors of the lifted top are precisely the singletons of the immediate predecessors of the original top. Thus every member of $\tau(b)$ is the lift of a member of $b$, and every such lift is a member. Injectivity gives the first equivalence.
\end{proof}
\begin{lemma}\label{I:lem:local}
Let $r=(X,R,t)$ represent $a$ and let $C$ be any $\mathsf{NFU}$ subset of $\{x:xRt\}$. There is $b\in Z$ with
\[
 \{z:zEb\}=\{[r_x]:x\in C\}.
\]
The construction requires no singleton lift of the original nodes.
\end{lemma}
\begin{proof}
Let $D=\bigcup_{x\in C}D_x$, defined by homogeneous comprehension. This is downward closed and excludes $t$ by Lemma \ref{I:lem:componentunion}. On $D\cup\{t\}$ keep the old edges on $D$, and add precisely the edges $xRt$ for $x\in C$. The resulting relation is well-founded: any nonempty subset meeting $D$ has a minimal node there, and otherwise contains only the top. It is topped because any downward-closed subset containing the top contains $C$ and each $D_x$. Each retained component is unchanged. Apply Theorem~\ref{I:thm:collapse}; each such component remains isomorphic to itself and the immediate predecessors of the quotient top are exactly the images of $C$. The quotient type is the required $b$.
\end{proof}
\begin{proposition}[No new subsets]\label{I:prop:subend}
If $b\subseteq_E\tau(a)$, then $b=\tau(c)$ for some $c\subseteq_E a$.
\end{proposition}
\begin{proof}
Here $b\subseteq_E d$ means $\forall z(zEb\Rightarrow zEd)$. Choose $r$ representing $a$ and form
\[
 C=\{x:xRt\land \tau([r_x])Eb\}.
\]
This is stratified: $x$ has type zero, $[r_x]$ type eight, and $b$ type nine. The relation parameter $R$ has type three. Lemma \ref{I:lem:local} supplies $c$ with members exactly the component types of $C$. Proposition \ref{I:prop:end} shows that $\tau(c)$ has exactly their lifts as members. Every member of $b$ is such a lift because $b\subseteq_E\tau(a)$ and the range of $\tau$ is downward closed. Extensionality gives $b=\tau(c)$.
\end{proof}

Working in the metatheory, use the standard natural numbers as stage indices. On $Z\times\omega$ define $(a,n)\equiv(b,m)$ iff for some $\ell\geq n,m$,
\[
 \tau^{\ell-n}(a)=\tau^{\ell-m}(b).
\]
Because $\tau$ is injective, equality at one common stage is equivalent to equality at every sufficiently late common stage. This proves reflexivity, symmetry and transitivity (for transitivity move both equalities to a common later stage). Write $e_n(a)$ for the equivalence class of $(a,n)$. Each $e_n$ is injective, and
\[
 e_n(a)=e_{n+k}(\tau^k(a)).
\]
Define membership between two classes by testing $E$ at any common stage. Preservation and reflection in Proposition \ref{I:prop:end} show independence of the stage and representatives. Write $\mathcal M_{\mathcal A}$ for the resulting membership structure and $Z_n=e_n[Z]$ for its stages. Thus
\[
 Z_0\subseteq Z_1\subseteq\cdots,\qquad
 \operatorname{dom}(\mathcal M_{\mathcal A})=\bigcup_{n<\omega}Z_n.
\]
If $b\in Z_n$ and $c\in b$ in the union, move to a common later stage. Repeated application of Proposition \ref{I:prop:end} lowers $c$ to stage $n$. Hence the inclusions are membership end extensions. Likewise if $c\subseteq b$ in the union, the inclusion is already true at the common stage, since membership of the two objects is absolute there. Repeated application of Proposition \ref{I:prop:subend} lowers $c$ to stage $n$. No stage introduces new subsets of earlier objects.

\begin{proposition}[The induced automorphism]\label{I:prop:zauto}
The formula $j(e_n(a))=e_n(\tau(a))$ defines an automorphism of $\mathcal M_{\mathcal A}$ with inverse $j^{-1}(e_n(a))=e_{n+1}(a)$.
\end{proposition}
\begin{proof}
Both definitions respect equivalence of representatives by the defining equality at a common stage. Their two composites send $e_n(a)$ to $e_{n+1}(\tau(a))=e_n(a)$. Membership is preserved and reflected by the first map because it is tested at a common stage and $\tau$ is an embedding. Thus the two maps are inverse automorphisms.
\end{proof}
\begin{theorem}\label{I:thm:powerabsolute}
Every formula in $\mathcal L_{\in}$ whose quantifiers are bounded by membership or subset is absolute between a stage $Z_n$ and $\mathcal M_{\mathcal A}$, for parameters in $Z_n$.
\end{theorem}
\begin{proof}
Atomic formulae are absolute by the definition of the direct limit. Boolean operations preserve absoluteness. In the existential membership-bounded case, all possible witnesses in the union already belong to the stage by the end-extension property. Apply the induction hypothesis to each witness. In the existential subset-bounded case, all possible witnesses already belong to the stage by the no-new-subsets property, and the subset relation itself is absolute by membership end extension. Universal quantifiers follow by negation. The induction is external, on the fixed formula.
\end{proof}
The stages contain all individual subsets of their elements, but need not contain their power-set objects. Power-set terms therefore require separate bounds (Subsection~\ref{I:ch:ambient}).

\begin{corollary}\label{I:cor:collectionreal}
Every internally represented collection $B\subseteq Z$ at stage $n$ is the extension of a set of $\mathcal M_{\mathcal A}$.
\end{corollary}
\begin{proof}
Take $b$ from Theorem \ref{I:thm:represent}. The members of $e_{n+11}(b)$ are precisely $e_{n+11}(\tau^{11}(a))=e_n(a)$ for $a\in B$. End extension excludes additional members.
\end{proof}
\subsubsection{The set theory of the unrolled universe}\label{I:ch:ambient}\index{finite set theory}
Working in the metatheory, fix a model $\mathcal A\models\mathsf{S}$. Write $Z$ for the homogeneous set of topped relation types of Section \ref{I:ch:zunroll}, $E$ for its membership relation, and $M=\operatorname{dom}(\mathcal M_{\mathcal A})$ for the external direct limit. We use $\in$ for membership in $M$ and retain $E$ when working in a single stage. All assertions about finiteness are internal to the indicated structure. In particular, no external enumeration of a nonstandard finite carrier is intended.

By Corollary \ref{I:cor:collectionreal}, if $B\subseteq Z$ is a set in $A$, then at any stage $n$ there is an object of $M$ with extension exactly $e_n[B]$. The witness may be taken at stage $n+11$. Theorem \ref{I:thm:powerabsolute} gives absoluteness for membership- and subset-bounded formulae.

Write $\Delta_0^{\mathcal P}$ for formulae in $\mathcal L_{\in}$ with quantifiers bounded by membership or subset.
\Needspace{7\baselineskip}
\begin{theorem}\label{I:thm:ambientsep}
The Zermelian unrolling satisfies Extensionality, Empty Set, Pairing, Union, Power Set, Foundation and $\Delta_0^{\mathcal P}$-Separation.
\end{theorem}
\begin{proof}
\emph{Extensionality and Empty Set.} Suppose $a,b$ have the same members in $M$. Choose $n$ with $a=e_n(a_0)$ and $b=e_n(b_0)$. Every member of either object lies in $Z_n$, and membership agrees with $E$ there. Hence $a_0,b_0$ have the same $E$-extension. Proposition \ref{I:prop:zext} gives equality. The empty collection of relation types is realized by Corollary \ref{I:cor:collectionreal}; alternatively the one-node edgeless relation represents the empty set. End extension ensures that it remains empty.

\emph{Pairing and Union.} For $a=e_n(a_0),b=e_n(b_0)$ form the $\mathsf{NFU}$ set $\{a_0,b_0\}$. Its realization has precisely $a,b$ as members, including the case $a=b$. For Union, form
\[
 B=\{z\in Z:\exists y\in Z\ (zEy\land yEa_0)\}.
\]
All three type variables are homogeneous, so this is a stratified comprehension. Every member of a member of $a$ belongs to $Z_n$ by two applications of end extension. The realization of $B$ is therefore exactly $\bigcup a$. No collection of arbitrarily chosen witnesses is needed.

\emph{Power Set.} For $a=e_n(a_0)$ form the $\mathsf{NFU}$ set
\[
 B=\{b\in Z:\forall z\in Z\ (zEb\Rightarrow zEa_0)\}.
\]
This is stratified because $E$ is homogeneous. Realize $B$ at stage $n+11$. Proposition \ref{I:prop:subend} and its iteration show that every subset of $a$ in $M$ is already in $Z_n$. Conversely, the subset relation at that stage is absolute. The realized set is therefore the power set of $a$.

\emph{Foundation.} Let $a=e_n(a_0)$ be nonempty. Its extension at stage $n$ is an $\mathsf{NFU}$ set $B=\{z:zEa_0\}$. Proposition \ref{I:prop:zfoundation} supplies an $E$-minimal member $b_0$ of $B$. End extension implies that $e_n(b_0)$ has no member in common with $a$ in the union. This proves the usual set form of Foundation, not unrestricted external well-foundedness.

\emph{Separation.} Fix a standard formula $\varphi(x,\bar p)$ in this class and a set $a$. Choose a stage containing $a,\bar p$. Replace each membership atom by $E$ and restrict all interpreted variables to $Z$. The result is stratified: each variable denoting a relation type is assigned type eight in the coding of Section~\ref{I:sec:hinnion}; every auxiliary variable in the expansion of $E$ can be renamed and assigned its prescribed relative type. In particular, a subset-bounded quantifier expands to a homogeneous formula. Form the $\mathsf{NFU}$ set
\[
 B=\{z\in Z:zEa_0\land Z\models\varphi(z,\bar p_0)\}.
\]
The satisfaction notation abbreviates the homogeneous translation of the fixed formula. Theorem \ref{I:thm:powerabsolute} identifies its extension with the desired selection in $M$. Realize $B$ by Corollary \ref{I:cor:collectionreal}.
\end{proof}
\begin{lemma}\label{I:lem:transcontain}\index{transitive containment}Every object of $M$ belongs to a transitive set.\end{lemma}
\begin{proof}
Represent $a=e_n([r])$ by $r=(X,R,t)$. Form $B=\{[r_x]:x\in X\}$ by stratified comprehension. Its realization $u$ contains $a$ because $r_t=r$. If $v\in w\in u$, then $w=e_n([r_x])$ for some $x\in X$ and $v=e_n([r_y])$ for some $yRx$. Thus $v\in u$. This uses end extension to exclude any additional members. Hence $u$ is transitive.
\end{proof}
\begin{corollary}\label{I:item:editorial-29}Every object has a least transitive set containing it as an element, and a least transitive set containing it as a subset.\end{corollary}
\begin{proof}Use the component family $u$ constructed in Lemma~\ref{I:lem:transcontain}. If $v$ is transitive and contains $a$, move the presentation and $v$ to a common stage. The homogeneous test that the component of a node belongs to $v$ defines a downward-closed subset of the lifted carrier containing its top. Toppedness makes it the entire carrier. Thus $u\subseteq v$. The proper components of the top form a downward-closed collection by well-foundedness, so $u\setminus\{a\}$ is transitive. If $v$ is transitive and $a\subseteq v$, then $v\cup\{a\}$ is transitive and contains $a$, whence $u\setminus\{a\}\subseteq v$. This proves the second assertion.\end{proof}
\Needspace{7\baselineskip}
\begin{lemma}\label{I:lem:powerterms}Bounded Separation in $\mathcal L_{\in}(\mathcal P)$ follows from Theorem \ref{I:thm:ambientsep}.\end{lemma}
\begin{proof}
For a fixed instance of Separation, choose a transitive set $u$ containing the separation domain and all parameters. Such a set exists by Lemma \ref{I:lem:transcontain} and finitely many applications of Pairing and Union. Put $u_0=u$ and $u_{i+1}=\mathcal P(u_i)$ externally for standard $i$. Each $u_i$ is transitive and $u_i\subseteq u_{i+1}$. If $x\in u_i$, then $x\subseteq u_i$, so $\mathcal P(x)\subseteq u_{i+1}$ and $\mathcal P(x)\in u_{i+2}$. If $y\in x\in u_i$, then $y\in u_i$. These observations bound every term and every bounded variable in a fixed formula by some $u_j$, using external recursion on syntax. Replace a power-set term by a variable bounded by the corresponding $u_j$ and the formula
\[
 \forall z\subseteq x\ (z\in y)\ \land\ \forall z\in y\ (z\subseteq x).
\]
This formula uniquely specifies $y=\mathcal P(x)$ and is subset-bounded. Repeat for each subterm. The resulting formula belongs to $\Delta_0^{\mathcal P}$ with finitely many additional parameters. Apply Theorem \ref{I:thm:ambientsep}. Only a standard finite number of iterations is needed.
\end{proof}
Pairing, Union, Power Set and bounded Separation suffice for Cartesian products. Given $a,b$, put $s=a\cup b$. Every Kuratowski pair of a member of $a$ and a member of $b$ belongs to $\mathcal P(\mathcal P(s))$. Separate the desired pairs from this bound. The assertion $p=\langle x,y\rangle$ is bounded: there are $u,v\in p$ with $u=\{x\}$, $v=\{x,y\}$ and every member of $p$ equal to $u$ or $v$. The singleton and unordered-pair tests themselves use only bounded quantifiers and membership. This works also for $x=y$.

It follows that the assertions that a given set is a relation, a function, an injection, a surjection or a bijection between specified sets have bounded formulations. For example, the function test says that every member is a pair with coordinates in the specified domain and range and that every domain element has exactly one corresponding range element. All pair witnesses can be sought in the given graph. We shall use this bounded formulation when pulling back relations to $\mathsf{NFU}$ carriers.
\subsubsection{Internal finiteness}\label{I:sec:ambientfinite}
\begin{proposition}[Finite-order properties]\label{I:item:editorial-30}\label{I:item:editorial-31}
The Zermelian unrolling satisfies the following:
\begin{enumerate}[label=(\alph*)]
\item Every nonempty set-coded linear order has a least and a greatest element.
\item Every set is well-orderable.
\end{enumerate}
\end{proposition}
\begin{proof}
For $a=e_n([r])$, where $r=(X,R,t)$, put $C=\{x\in X:xRt\}$. By Lemma~\ref{I:lem:rigid} and membership end extension, the external map
\[
 x\longmapsto e_n([r_x])
\]
is a bijection from the extension of $C$ in $\mathcal A$ onto the extension of $a$ in $M$. We use this correspondence in both directions.

(a) Given a linear order of a nonempty $a$ in $M$, choose a common stage $n$ for $a$ and its order code. Pull the order back to $C$ by testing whether the ordinary Kuratowski pair of the two component types belongs to the order code. This bounded membership test is absolute to $Z_n$ by Theorem~\ref{I:thm:powerabsolute}. Its homogeneous translation assigns both nodes type zero and both component types type eight, so the pulled-back graph is an $\mathsf{NFU}$ set. Negated Infinity in $\mathcal A$ supplies least and greatest elements, whose images are the required endpoints in $M$.

(b) By Proposition~\ref{I:prop:wo}, choose an internal well-order of $C$. Its image on component types is a homogeneous set-coded relation, realized on $a$ in $M$ by Proposition~\ref{I:prop:relationreal}. It is a linear order by the displayed bijection. By (a), applied to its restriction to each nonempty internal subset of $a$ (which exists by bounded Separation), it is a well-order in $M$.
\end{proof}

Use the bounded definition of ordinal as a transitive set of transitive sets linearly ordered by membership. Foundation and Separation give the usual well-ordering property. If $a=e_n([X,R,t])$ is an ordinal, the component map is injective on all of $X$ and preserves and reflects edges. Every proper component is a member of $a$: the nodes whose components are either $a$ or members of $a$ form a downward-closed subset containing $t$, by transitivity and stratified comprehension. Toppedness makes this subset all of $X$. Thus $R$ is a strict well-ordering with greatest node $t$. Conversely, such a well-ordering represents an ordinal, since its components are its initial segments ending at their respective nodes. This proves the equivalence without assuming that all hierarchy levels exist.

Let $D$ be the $\mathsf{NFU}$ cardinal domain, $\kappa=|V|$, and define for an ordinal type $z=[X,R,t]$
\[
 \lambda(z)=|X\setminus\{t\}|.
\]
The finite-order results of Section~\ref{I:sec:prelim} imply that this is independent of representative and strictly order-preserving. Its range is exactly the cardinals strictly below $\kappa$: every such cardinal has a well-ordered representative to which one can adjoin a new greatest node; conversely removing the top strictly decreases cardinality. Singleton lifting gives $\lambda(\tau z)=T(\lambda(z))$.

Writing $Z_{\rm ord}$ for the ordinal relation types, the compatibility of the labels with singleton lifting is expressed by the commuting diagram
\[
\begin{tikzcd}[column sep=large]
Z_{\rm ord}\arrow[r,"\tau"]\arrow[d,"\lambda"'] & Z_{\rm ord}\arrow[r,"\tau"]\arrow[d,"\lambda"'] & Z_{\rm ord}\arrow[d,"\lambda"']\arrow[r,"\tau"] & \cdots\\
D\arrow[r,"T"'] & D\arrow[r,"T"'] & D\arrow[r,"T"'] & \cdots
\end{tikzcd}
\]
Although the vertical maps omit $\kappa$, the induced map on the direct limits is surjective, as we now verify.

Let $N=\varinjlim(D,T)$ as an ordered set, with embeddings $d_n$; no arithmetic on $N$ is needed here. The formula
\[
 \Lambda(e_n(z))=d_n(\lambda(z))
\]
defines an order embedding of the ordinals of $M$ into $N$. Ordinalhood is bounded and absolute, so every ordinal has a representative of the indicated form. For surjectivity, given $d_n(b)$, use $T(b)\leq T(\kappa)<\kappa$ and choose $z$ with $\lambda(z)=T(b)$. Then $\Lambda(e_{n+1}(z))=d_n(b)$. In particular the ordinal domain has no greatest element. The automorphism $j$ corresponds under $\Lambda$ to the shift $d_n(b)\mapsto d_n(T(b))$, which moves $d_0(\kappa)$. This proves nontriviality on the ordinal domain itself.
\begin{proposition}\label{I:prop:ordcard}Every set of $M$ is equinumerous with a unique ordinal.\end{proposition}
\begin{proof}
For $a=e_n([X,R,t])$ let $C$ be its immediate-predecessor carrier. Move to stage $n+1$ if necessary, so its lifted cardinal is below $\kappa$. Choose an ordinal representative at that stage with the same cardinal label as this carrier. A set-coded $\mathsf{NFU}$ bijection between the two immediate-predecessor carriers exists by equality of cardinalities. Its correspondence on component types is homogeneous and internally represented. Relation realization produces the required ambient bijection. For uniqueness, suppose two ordinals are equinumerous. Move their representatives and the witnessing bijection to a common stage. Pull the bijection back by the bounded graph test used above; it is an $\mathsf{NFU}$ bijection between the immediate-predecessor carriers. Their labels are equal, and finite well-order comparison in Section~\ref{I:sec:prelim} makes the ordinal types equal. Hence the ordinals in $M$ are equal.
\end{proof}
The ordinal identification respects order and automorphisms; Appendix~\ref{I:sec:comparison} establishes arithmetic compatibility. We have not asserted existence of every rank $V_\alpha$.

The set-existence results give us familiar finite set constructions, but they do not by themselves justify arbitrary recursion or induction. The next argument exploits the fact that every set has a transitive container: a minimal transitive counterexample can be reduced by removing a membership-maximal element. This provides a set-theoretic form of induction without assuming arithmetic induction in advance.

\subsubsection{Power-set bounded induction}\label{I:ch:ef}\index{power-set bounded induction}
The following principles are motivated by the theory of exponentially finite ($\mathsf{EF}$) sets of Gaifman and Dimitracopoulos \cite[pp.~196--198]{I:GD}. We establish the displayed principles directly.

The principles considered here are Extensionality, Pairing, Union, Power Set, the containment axiom
\begin{equation}\label{I:eq:efcontain}
 \forall x\exists y\bigl(x\subseteq y\land
 \forall z\in y\ (z\cup\mathcal P(z)\subseteq y)\bigr),
\end{equation}
bounded comprehension in $\mathcal L_{\in}(\mathcal P)$, and the scheme
\begin{equation}\label{I:eq:efind}
 \left[\varphi(\varnothing)\land
 \forall x\left(\forall v\in\mathcal P(x)\,\varphi(v)
 \Rightarrow\forall v\in\mathcal P(\mathcal P(x))\,\varphi(v)\right)\right]
 \Rightarrow\forall x\,\varphi(x),
\end{equation}
for bounded formulae $\varphi$ (allowing parameters).  The existence axioms and comprehension follow from the results of Subsection~\ref{I:ch:ambient}. We now prove the two remaining principles without appealing to arithmetic.

\Needspace{9\baselineskip}
\begin{proposition}\label{I:item:editorial-34}Transitive containment and Power Set imply \eqref{I:eq:efcontain}.\end{proposition}
\begin{proof}Choose transitive $u$ containing $x$ as an element. Then $x\subseteq u\subseteq\mathcal P(u)$. Take $y=\mathcal P(u)$. For $w\in u$, transitivity gives $w\subseteq u$, hence $w\in\mathcal P(u)$. If $z\in\mathcal P(u)$ and $w\in z$, then $w\in u$ and so $w\in\mathcal P(u)$. If instead $w\subseteq z$, then $w\subseteq u$, hence again $w\in\mathcal P(u)$. Thus for every $z\in\mathcal P(u)$,
\[
 z\cup\mathcal P(z)\subseteq\mathcal P(u).
\] If strict containment is required, $u\notin u$ by Foundation while $u\in\mathcal P(u)$, so $x\subsetneq y$.\end{proof}

The following argument is useful beyond the present application. It replaces cardinality minimization by inclusion minimization, avoiding any presupposition of arithmetic induction. In the next two lemmas and the induction theorem we use the finite-order properties stated in Proposition~\ref{I:item:editorial-30}.
\begin{lemma}\label{I:lem:inclmin}In a structure with the existence axioms of Section~\ref{I:sec:hinnion}, membership-bounded Separation and the finite-order properties of Proposition~\ref{I:item:editorial-30}, every nonempty set $F$ of sets has an inclusion-minimal member.\end{lemma}
\begin{proof}
Put $s=\bigcup F$ and choose a well-ordering $<$ of $s$. For distinct $a,b\in F$ the symmetric difference exists by bounded Separation and is nonempty by Extensionality. Let $d(a,b)$ be its least member. Define
\[
 a\triangleleft b\quad\Longleftrightarrow\quad a\ne b\ \land\ d(a,b)\in b.
\]
The graph exists by bounded Separation on $F\times F$: the least-difference test quantifies only over $s$ and the given ordering. Trichotomy follows because the least difference belongs to exactly one of the two sets. For transitivity suppose $a\triangleleft b\triangleleft c$, and let $p=d(a,b)$, $q=d(b,c)$. We cannot have $p=q$, since $p\in b$ but $q\notin b$. If $p<q$, then $b,c$ agree at and below $p$, and $a,b$ agree below $p$; hence $p=d(a,c)$ and $p\in c$. If $q<p$, the analogous argument gives $q=d(a,c)$ and $q\in c$. Thus $a\triangleleft c$. This proves that the ordering is linear. Moreover,
\[
 a\subsetneq b\quad\Longrightarrow\quad a\triangleleft b,
\]
since every element of the symmetric difference then belongs to $b$. The existence of least and greatest elements gives a least member of $F$ in this ordering. It is inclusion-minimal.\end{proof}
\begin{lemma}\label{I:lem:memmax}Under the same hypotheses and Foundation, every nonempty set $v$ has a membership-maximal element: some $m\in v$ belongs to no element of $v$.\end{lemma}
\begin{proof}
Form by bounded Separation on $\mathcal P(v)$ the family
\[
 F=\{w\subseteq v:w\ne\varnothing\land
 \forall x\in w\ \forall y\in v\ (x\in y\Rightarrow y\in w)\}.
\]
It contains $v$. Choose an inclusion-minimal $w\in F$ by Lemma \ref{I:lem:inclmin}. Foundation supplies $m\in w$ with $m\cap w=\varnothing$. If $w'=w\setminus\{m\}$ is nonempty, it remains upward closed: for $x\in w'$ and $x\in y\in v$, upward closure of $w$ gives $y\in w$, and $y=m$ is impossible because $x\in m\cap w$. Thus $w'\in F$, contradicting minimality. Hence $w=\{m\}$. If $m\in y\in v$, upward closure gives $y=m$, contrary to Foundation.\end{proof}
\Needspace{7\baselineskip}
\begin{theorem}\label{I:thm:efind}The existence axioms, transitive containment, power-set bounded Separation, Foundation and the finite-order properties of Proposition~\ref{I:item:editorial-30} imply the $\mathsf{EF}$ induction scheme \eqref{I:eq:efind}.\end{theorem}
\begin{proof}
Fix a bounded formula $\varphi$ in $\mathcal L_{\in}(\mathcal P)$, with its parameters, satisfying the premises of \eqref{I:eq:efind}. Put
\[
 G(x)\iff\forall v\subseteq x\ \varphi(v).
\]
Then $G(\varnothing)$ holds, $G(x)$ implies $G(\mathcal P(x))$, and $G$ is downward monotone under inclusion. Suppose $\neg\varphi(a)$. Choose transitive $u$ with $a\in u$. Since $a\subseteq u$, we have $\neg G(u)$.

Form the family
\[
 F=\{v\subseteq u:v\text{ is transitive and }\neg G(v)\}.
\]
This is a set: transitivity is membership-bounded, and $G$ is bounded in $\mathcal L_{\in}(\mathcal P)$, with its initial quantifier written as $\forall v\in\mathcal P(x)$. Lemma \ref{I:lem:powerterms} supplies the necessary Separation instance. Since $u\in F$, choose an inclusion-minimal $v\in F$. It is nonempty because $G(\varnothing)$. Choose a membership-maximal $m\in v$ by Lemma \ref{I:lem:memmax}, and put
\[
 w=v\setminus\{m\}.
\]
Then $w$ is transitive: if $x\in w$ and $y\in x$, transitivity of $v$ gives $y\in v$, and maximality of $m$ excludes $y=m$. Since $w\subsetneq v$, minimality implies $G(w)$. Also $w\subseteq\mathcal P(w)$ by transitivity, and $m\subseteq w$ because $m\subseteq v$ and $m\notin m$. Hence
\[
 \boxed{v=w\cup\{m\}\subseteq\mathcal P(w).}
\]
The induction premise gives $G(\mathcal P(w))$, and downward monotonicity gives $G(v)$, a contradiction. Thus every set satisfies $\varphi$.\end{proof}
\begin{theorem}\label{I:thm:efmodel}For every $\mathcal A\models\mathsf{S}$ the Zermelian unrolling constructed in Subsection~\ref{I:ch:zunroll} satisfies the principles in \eqref{I:eq:efcontain} and \eqref{I:eq:efind} and the existence and Separation axioms of Subsection~\ref{I:ch:ambient} and has an external automorphism nontrivial on its ordinal domain.\end{theorem}
\begin{proof}Apply the existence and Separation results of Section \ref{I:ch:ambient}, Lemma~\ref{I:lem:transcontain} and Theorem \ref{I:thm:efind}. Nontriviality was proved by the ordinal-label argument in Section \ref{I:ch:ambient}.\end{proof}

\subsubsection{Elementary arithmetic in the unrolled universe}\label{I:ch:ambientarith}
Write $\mathcal N_{\mathcal M_{\mathcal A}}$ for the ordinal arithmetic of the Zermelian unrolling $\mathcal M_{\mathcal A}$; $\mathcal N$ denotes the direct arithmetic unrolling of $\mathcal A$ when the two are compared. Its universe is $\operatorname{Ord}(M)$; we retain $N$ for the universe of the direct arithmetic unrolling. By Proposition \ref{I:prop:ordcard}, write $|x|_M$ for the unique ordinal equinumerous with $x$. Define
\begin{align*}
 a+b&=|(a\times\{0\})\cup(b\times\{1\})|_M,\\
 a\cdot b&=|a\times b|_M,\\
 \exp(a)&=|\mathcal P(a)|_M.
\end{align*}
By Subsection~\ref{I:sec:hinnion}, these operations are total and uniquely determined. The ordinals are discretely ordered by membership, with zero the empty set and successor $a\cup\{a\}$. The ordinal comparison and successor facts also follow from the ordered-domain identification of Subsection~\ref{I:sec:hinnion}. In particular there is no greatest ordinal.

The usual bijections for tagged disjoint unions, products, and subsets are available by bounded Separation on products of the sets involved. To be explicit, if $X\approx X'$ and $Y\approx Y'$ via $f,g$, the product correspondence sends $(x,y)$ to $(f(x),g(y))$; the graph is selected from the product of the two product sets. For power sets, the induced correspondence sends $B\subseteq X$ to the image $f[B]$, which exists by bounded Separation on $X'$. Its graph is selected from $\mathcal P(X)\times\mathcal P(X')$. The inverse is obtained using $f^{-1}$. Thus these constructions depend only on cardinality.

The remaining issue is induction. Although the ordinal operations are total, we must still show that a bounded arithmetic predicate can be used in Separation. The key is that a fixed formula, with its free variables restricted to a bounded interval, requires only finitely many set-theoretic constructions of bounded complexity. Transitive containment and Power Set provide a common bound for their witnesses.

The operations are monotone: inclusions of ordinals induce injections of the corresponding tagged sums, products and power sets. An injection of ambient sets pulls back, at a common stage containing its graph, to an $\mathsf{NFU}$ injection of their immediate-predecessor carriers. Thus the order on ordinal cardinalities respects injections, by the finite-cardinal comparison and the ordinal-label map.

\begin{lemma}[Bounded arithmetic translation]\label{I:lem:zboundedtranslation}
For every fixed bounded $\mathcal L_1(\exp)$-formula $\varphi$ and ordinal $b$, there is a bounded $\mathcal L_{\in}(\mathcal P)$-formula with finitely many additional ambient set parameters which agrees with $\varphi$ on all tuples of ordinals at most $b$.
\end{lemma}
\begin{proof}
First bound the values of terms externally by recursion on their syntax. For variables use their assigned ordinal bounds, for constants use $0,1$, and for a compound term apply the corresponding total monotone operation to the bounds for its arguments. At a bounded quantifier, assign the bound obtained for its bounding term to the newly quantified variable, and continue with the matrix. Renaming bound variables first ensures that each bound depends only on variables already in scope. There are only finitely many bounds in this calculation. Choose an ordinal $h$ strictly above all of them and a transitive set $u$ containing $h,0,1$ as elements.

Put $u_0=u$ and $u_{k+1}=\mathcal P(u_k)$ for standard $k\le 8$. These sets are transitive and increasing. For inputs and outputs in $h$, each tagged sum and Cartesian product is a subset of $u_2$ and hence belongs to $u_3$; each power set of an input belongs to $u_2$. A bijection between any such set and an output ordinal is a set of Kuratowski pairs of elements of $u_3$, and hence belongs to $u_6$. These generous bounds also contain the tags and all constituents of the pairs. The defining tests for tagged sums, products and bijections are bounded: for example, a product is specified by requiring each of its members to be a pair of elements of the two factors and each such pair to occur. A power set can be specified by the subset-bounded test in Lemma~\ref{I:lem:powerterms}, or by equality with a power-set term. Thus the three operation graphs, restricted to $h$, have bounded definitions with the indicated set parameters. 

Translate terms by existentially quantifying their intermediate values in $h$ and using these graph tests. Atomic formulae are then translated by equality or ordinal order of the resulting values. Boolean connectives commute with translation. For a bounded existential quantifier, evaluate its bounding term by the same graph test and quantify the new variable in $h$, retaining the original ordinal bound as a conjunct. The bound calculation ensures that every possible witness is included; functionality ensures that no spurious term values are introduced. Universal quantifiers follow by negation. External induction on the formula proves agreement, including for nonstandard ordinal arguments.
\end{proof}

\begin{theorem}[Arithmetic in the Zermelian universe]\label{I:thm:independentEA}
The ordinal arithmetic of $\mathcal M_{\mathcal A}$ satisfies $\mathsf{I}\Delta_0+\mathsf{Exp}$.
\end{theorem}
\begin{proof}
We use the existence and uniqueness of ordinal cardinalities proved above. The usual decompositions of tagged sums and products, and the decomposition of the subsets of $a+1$ according to whether they contain $a$, give the recursive laws for addition, multiplication and exponentiation. The witnessing bijections are formed by bounded Separation on products. The ordinal order is discrete, with zero and successor, and $a\le b$ iff $a+c=b$ for some ordinal $c$: use the cardinality of $b\setminus a$ in one direction and the injection of the first summand in the other. A proper subset has smaller cardinality by pulling back to the immediate-predecessor carriers and using Corollary~\ref{I:cor:finiteorders}. In particular the operations are monotone (for exponentiation use the inclusion of power sets).

Apply Lemma~\ref{I:lem:zboundedtranslation} with a bound containing the proposed witness and all parameters.

Bounded Separation now forms the set of witnesses at most $b$. If nonempty it has a least element by the ordinal ordering. Hence every nonempty bounded-arithmetic definable class of ordinals has a least element (start with any witness $b$). Applying this to counterexamples gives bounded induction in the exponential language. Together with the recursive laws and the discrete order this yields the usual elementary arithmetic axioms, using the arithmetic definitional-extension results in \cite[Section 3]{I:GD}.
\end{proof}
Bounded Separation thus supplies arithmetic induction directly. The $\mathsf{EF}$ induction scheme established above is a further property of the Zermelian universe.

\subsection{Fixed points and relative standard systems}\label{I:sec:fixed}\index{fixed points}\index{relative standard systems}

We now return to the arithmetic of Cantorian and strongly Cantorian cardinals. The ordinal-label map $\Lambda$ identifies the ordered domain of the Zermelian universe with the direct limit of the $\mathsf{NFU}$ cardinals. From now on in the main text, $\mathcal N$ denotes the arithmetic transported to this ordered limit by $\Lambda$, and $f$ denotes the transported automorphism. By Theorem~\ref{I:thm:independentEA}, $\mathcal N\models\EA$. Appendix~\ref{I:sec:comparison} establishes agreement with the independently constructed arithmetic. The first result explains the distinction between Cantorian and strongly Cantorian cardinals in terms of this automorphism.

The two identifications to be proved can be pictured as follows, with the vertical arrows denoting inclusions:
\[
\begin{tikzcd}[column sep=huge]
\SC(\mathcal A)\arrow[r,"d_0"]\arrow[d,hook] & I_{\rm fix}(f)\arrow[d,hook]\\
\AC(\mathcal A)\arrow[r,"d_0"'] & \Fix(f)
\end{tikzcd}
\]

\begin{proposition}\label{I:prop:fixedidentities}\index{automorphisms!fixed points}\index{automorphisms!fixed initial segments}\index{Cantorian cardinals!fixed points}\index{strongly Cantorian cardinals!fixed initial segments}
$d_0[\AC(\mathcal A)]=\Fix(f)$ and $d_0[\SC(\mathcal A)]=I_{\rm fix}(f)\subsetneq N$.
\end{proposition}
\begin{proof}For $a\in D$ and $n<\omega$, we have
\begin{align*}
 d_n(a)\in\Fix(f)&\iff f(d_n(a))=d_n(a)\\
 &\iff d_n(T(a))=d_n(a)\\
 &\iff T(a)=a\\
 &\iff a\in\AC(\mathcal A).
\end{align*}
By coherence, $T(a)=a$ implies $d_n(a)=d_0(a)$. Hence
\[
 \Fix(f)=d_0[\AC(\mathcal A)].
\]
Put $I_{\rm fix}(f)=\{x\in N:\forall y\le x\ (f(y)=y)\}$. Since $d_0(D)$ is an initial segment of $N$, Proposition~\ref{I:prop:sc} gives, for $a\in D$,
\begin{align*}
 a\in\SC(\mathcal A)&\iff \forall b\le a\ (T(b)=b)\\
 &\iff \forall y\le d_0(a)\ (f(y)=y)\\
 &\iff d_0(a)\in I_{\rm fix}(f).
\end{align*}
Since $I_{\rm fix}(f)\subseteq\Fix(f)\subseteq d_0(D)$,
\[
 I_{\rm fix}(f)=d_0[\SC(\mathcal A)]\subsetneq N.
\]
Properness follows from $f(d_0(\kappa))\ne d_0(\kappa)$. \end{proof}
\emph{Four arithmetic structures.}
The fixed points need not form an initial segment. It is therefore useful to distinguish the Cantorian cardinals from their downward closure, which we call the \emph{quasi-Cantorian cardinals}:
\[
 \operatorname{QC}(\mathcal A)=\{a\in D:\exists b\in\AC(\mathcal A)\ (a\le b)\}.
\]
In the unrolling put $I=I_{\rm fix}(f)$, $C=\Fix(f)$ and $H=\{x\in N:\exists y\in C\ (x\le y)\}$. By Proposition~\ref{I:prop:fixedidentities} and initiality of $d_0[D]$, the stage-zero map identifies these domains as follows (in particular, $d_0[\operatorname{QC}(\mathcal A)]=H$).
\begin{center}
\begin{tabular}{lll}\toprule
Arithmetic & Domain in $\mathcal A$ & Domain in $\mathcal N$\\\midrule
Strongly Cantorian & $\SC(\mathcal A)$ & $I$\\
Cantorian & $\AC(\mathcal A)$ & $C$\\
Quasi-Cantorian & $\operatorname{QC}(\mathcal A)$ & $H$\\
Unrolled & direct limit of $(D,T)$ & $N$\\\bottomrule
\end{tabular}
\end{center}
Here the arithmetic is induced from $\mathcal N$. Both $I$ and $H$ are initial segments; $C$ need not be. The fixed points are closed under the arithmetic operations, and their downward closure is closed under these operations by monotonicity. Bounded absoluteness and least-counterexample induction in $\mathcal N$ show that $H\models\EA$. The same conclusion for $I$ is strengthened in Theorem~\ref{I:item:editorial-43}. We have
\[
 I\subseteq C\subseteq H\subsetneq N.
\]
\Needspace{12\baselineskip}
The last inclusion follows from Proposition~\ref{I:prop:fixedidentities}: every fixed point lies in $d_0[D]$, and its greatest element $d_0(\kappa)$ is moved. The following picture is schematic; the gaps among the fixed points need not occur.
\[
\begin{tikzpicture}[x=1cm,y=.65cm]
\draw[->] (0,0)--(10,0) node[right] {$N$};
\draw[very thick] (0,0)--(3,0);
\foreach \x in {3.7,4.2,5.1,6.2,6.8}{\fill (\x,0) circle (2pt);}
\draw (0,.2)--(0,.6)--(3,.6)--(3,.2);\node at (1.5,.9) {$I$};
\draw[dashed] (0,-.2)--(0,-.7)--(7,-.7)--(7,-.2);\node at (3.5,-1.05) {$H$};
\node[above] at (5.5,.15) {fixed points $C$};
\node[below] at (0,0) {$0$};
\end{tikzpicture}
\]
Under Axiom A, $I=C=H$. The domain of partial superexponentiation is discussed separately in Subsection~\ref{I:sec:superexp}.

What arithmetic sentences hold in each of these structures for every model of $\mathsf S$? For the full unrolling the answer is precisely $\EA$, as Solovay announced in his letter of 16 October 2002 (\cite[lines 2279--2282]{I:Letters}); the proof is given in Subsection~\ref{I:sec:unrcommon}. The corresponding questions for the other three domains are natural. Chapter II studies in particular the common theory of strongly Cantorian arithmetic and its relation to $\EA+\mathsf B\Sigma_1$.

On the Cantorian cardinals we use the arithmetic transported by $d_0$ from $\mathcal N$, restricting to the strongly Cantorian cardinals or, under Axiom A, to all Cantorian cardinals. Closure under the operations follows from the fixed-cut results invoked below. The following observation is useful for interpreting formulae in $\mathsf{NFU}$ itself.

\begin{lemma}[Definability on fixed cardinals]\label{I:lem:fixedgraph}
The transported arithmetic graphs on Cantorian cardinals are definable in $\mathcal L_{\mathsf{NFU}}$.
\end{lemma}
\begin{proof}
For each operation write its ordinary set-theoretic graph as an existential quantification of finitely many sets (the tagged sum, product or power set and a bijection), followed by a membership- and subset-bounded formula. For fixed cardinal inputs and proposed output, quantify over ordinal types in $Z$ with these cardinal labels and over types witnessing the existential set quantifiers. Test the bounded matrix in $(Z,E)$ by translating its fixed formula into $\mathsf{NFU}$. This is first-order: labels are cardinalities of immediate-predecessor carriers and interpreted variables range over $Z$.

If the test succeeds, bounded absoluteness makes it true in the unrolling at stage zero. Conversely, if the arithmetic equation holds in the unrolling, choose a common stage for the ordinals and all witnessing sets. The ordinal labels at that stage are exactly the original fixed cardinals, by $d_n(a)=d_0(a)$ and injectivity of $d_n$. Bounded absoluteness makes the test true in $(Z,E)$ on these representatives. The same first-order definition therefore succeeds. Constants and order are already definable on the cardinal domain.
\end{proof}
The intrinsic partial cardinal operations agree with these graphs by the comparison in Appendix~\ref{I:sec:comparison} and preservation and reflection of the partial graphs. This compatibility is useful in the reverse Boffa construction, where the intrinsic operations are computed directly.

\medskip
\Needspace{5\baselineskip}
\noindent\textit{General fixed-cardinal trace comparison.}\par
For example, the number $13=2^0+2^2+2^3$ codes the set $\{0,2,3\}$ under Ackermann membership. Restricting such binary supports to a specified numerical domain gives the arithmetic traces of Definition~\ref{I:def:fixedtrace}; the domain itself need not be represented by a set.

The fixed-point identities identify the numerical domain, but they say nothing yet about the second sort. We must compare two ways of specifying subsets of that domain: by membership in an $\mathsf{NFU}$ set and by digits of an arithmetic number. Both directions pass through ordinary subsets of ordinals: bounded Separation turns digits into a subset, and the binary ordering of a power set turns a subset into a number. The ordinal labels transport the subsets between the Zermelian universe and $\mathsf{NFU}$.
Fix an arbitrary external subset $C$ of $\AC(\mathcal A)$. Write $\mathfrak X_C=\{b_{\in^{\mathcal A}}\cap C:\mathcal A\models\Set(b)\}$ and $\operatorname{Tr}_{d_0[C]}(\mathcal N)$ for the traces on $d_0[C]$. When $d_0[C]$ is a cut the latter is the relative standard system.
\medskip
The following diagram summarizes the two directions of the comparison. The arrows denote existence of representatives of the same trace, not canonical maps between codes.
\[
\begin{tikzcd}[column sep=large]
\text{sets of }\mathcal A \arrow[r,shift left=.6ex,"\text{labels}"] &
\text{ambient ordinal subsets}\arrow[l,shift left=.6ex]\arrow[r,shift left=.6ex,"\text{binary coding}"] &
N\arrow[l,shift left=.6ex]
\end{tikzcd}
\]

\noindent\textit{From binary codes to $\mathsf{NFU}$ traces.}\par
\begin{lemma}\label{I:item:editorial-41}$\operatorname{Tr}_{d_0[C]}(\mathcal N)\subseteq\{d_0[X]:X\in\mathfrak X_C\}$.\end{lemma}
\begin{proof}
Take $c\in N$ and choose an ambient ordinal $h$ strictly above $\Lambda^{-1}(d_0(\kappa))$. The digit predicate is bounded in $\mathcal L_1(\exp)$: it is expressed by $c=q2^{x+1}+2^x+r$ with $q\le c$ and $r<2^x$. Lemma~\ref{I:lem:zboundedtranslation} and bounded Separation give the ambient set
\[
 S=\{i\in h:\Lambda(i) E_{\rm Ack} c\}.
\]
Choose a common stage $n$ containing $S=e_n(s)$ and $h=e_n([r])$, where $r=(X,R,t)$ is a topped well-order. Form in $\mathsf{NFU}$ the set
\[
 B=\{ |\{y:yRx\}|:xRt\ \land\ [r_x]Es\}.
\]
This is stratified: nodes have type zero, predecessor sets type one, their cardinals type two, and component classes and $s$ type eight. Membership end extension ensures that the selected components are precisely the members of $S$. Their labels give $d_n[B]=\Lambda[S]$. For each $a\in C$, $d_n(a)=d_0(a)$, and $d_0(a)$ lies below $\Lambda(h)$. Hence
\[
 a\in B\iff d_0(a)\in\Lambda[S]\iff d_0(a) E_{\rm Ack} c.
\]
This proves the inclusion without unstratified comprehension or arithmetic reflection.
\end{proof}

\medskip
\noindent\textit{From $\mathsf{NFU}$ traces to subsets of ambient ordinals.}\par
\begin{lemma}\label{I:lem:ambienttrace}For each $A$-set $b$ there is an ambient ordinal subset  $S$ such that $\Lambda^{-1}(d_0(a))\in S\iff a\in_A b$ for all $a\in C$.\end{lemma}
\begin{proof}Write $\mathcal M$ for the set-theoretic unrolling and $\Lambda$ for its ordinal-label isomorphism with $N$. Fix an $A$-set $b$. Choose an ordinal representative $r=(X,R,t)$ at stage 1 whose label is $T(\kappa)$, where $\kappa=|V|$. Such a representative exists by Subsection~\ref{I:sec:hinnion}. Its image in $\mathcal M$ is the ordinal corresponding to $d_0(\kappa)$; it contains every ordinal corresponding to a member of $C$. For each $xRt$, the component $r_x$ represents an ordinal, and its label is the cardinality of the set of predecessors of $x$. The predicate
\[
 xRt\ \land\ |\{y:yRx\}|\in b
\]
is stratified: the predecessor set has type one above the nodes, its cardinal two above, and $b$ three above. Local subset realization produces a subset of the represented ordinal with exactly these components. Its image $S$ in $\mathcal M$ satisfies, for every $a\in C$,
\[
 \Lambda^{-1}(d_0(a))\in S\iff a\in_A b,
\]
since the stage-1 label of that ordinal is $T(a)=a$. This argument does not require a set of all Cantorian cardinals.\end{proof}

\medskip
\noindent\textit{Binary coding of ambient subsets without Replacement.}\par
We give a useful elementary coding lemma in the finite ambient set theory of Subsection~\ref{I:sec:hinnion}. Use ordinal cardinalities transported by $\Lambda$, so that sizes are numbers in $N$ and the size of a power set is $2^{|X|}$ by definition.
\Needspace{8\baselineskip}
\begin{lemma}\label{I:item:editorial-42}If $S\subseteq h$ for an ambient ordinal $h$, there is $c\in N$ whose binary digits below $\Lambda(h)$ are exactly the membership predicate of $S$ on $h$.\end{lemma}
\begin{proof}Order the ambient power set of $h$ by the largest point of symmetric difference, with the subset containing that point the larger one. The symmetric difference is a set by bounded Separation and has a greatest member by internal finiteness. The ordering is linear by the usual largest-difference comparison: for three distinct subsets compare the two largest differing positions, and if the positions coincide the two successive strict comparisons cannot both change a zero to a one at that same position. Its graph exists by bounded Separation on the Cartesian square. Put $c$ equal to the cardinality of the strict predecessors of $S$ in this order.

Fix $i\in h$, write $l=\Lambda(i)$, and partition the predecessor family according to its intersection with the tail strictly above $i$. The tails strictly smaller than the tail of $S$ form a set $Q$ by bounded Separation on the power set of the tail. Each such tail admits every choice of the bit at $i$ and every subset of $i$. The bijection from $Q\times\mathcal P(i+1)$ to these predecessors is given by union of disjoint pieces, and its graph exists by bounded Separation on the product of the domain and the power set of $h$. Thus these predecessors number $|Q|2^{l+1}$. For the equal tail, if $i\in S$ there are $2^l$ predecessors with bit zero at $i$; if $i\notin S$ there are none with a smaller bit. The remaining predecessors have the same tail and bit and correspond to strict predecessors of $S\cap i$ in the power set of $i$. Their number $r$ is strictly below $2^l$: the family omits $S\cap i$ itself, and the cardinality of a proper subset is strictly smaller. For the latter assertion, pull the inclusion back to the immediate-predecessor carriers at a common stage, as in Proposition~\ref{I:prop:ordcard}, and apply Corollary~\ref{I:cor:finiteorders} and the order preservation of $\Lambda$. These disjoint pieces exhaust the predecessor family, so
\[
 c=|Q|2^{l+1}+\epsilon 2^l+r,
 \qquad 0\le r<2^l,\qquad \epsilon=1\iff i\in S.
\]
By the definition of the transported ordinal operations this is an equation in $\mathcal N$. Uniqueness of division with remainder proves the binary digit assertion. The proof uses only fixed finite set constructions and cardinal arithmetic; it does not require an internally iterated recursion of length $h$.\end{proof}

\begin{theorem}[Forward trace comparison]\label{I:thm:generaltrace}
For every $\mathcal A\models\mathsf{S}$ and every external subset $C\subseteq\AC(\mathcal A)$,
\[
 \{d_0[X]:X\in\mathfrak X_C\}=\operatorname{Tr}_{d_0[C]}(\mathcal N).
\]
\end{theorem}
\begin{proof}Lemma~\ref{I:item:editorial-41} gives $\operatorname{Tr}_{d_0[C]}(\mathcal N)\subseteq\{d_0[X]:X\in\mathfrak X_C\}$. Conversely, given $b$ with $\Set_A(b)$, apply Lemmas~\ref{I:lem:ambienttrace} and~\ref{I:item:editorial-42} to obtain $S$ and its binary code $c$. For $a\in C$,
\begin{align*}
 a\in_A b&\iff \Lambda^{-1}(d_0(a))\in S\\
 &\iff \mathcal N\models d_0(a)\mathrel{E_{\rm Ack}}c.
\end{align*}
Thus $\{d_0[X]:X\in\mathfrak X_C\}\subseteq\operatorname{Tr}_{d_0[C]}(\mathcal N)$.\end{proof}

\subsection{Strongly Cantorian arithmetic}
The first-order fixed-cut characterization is \cite[Theorem A]{I:FM}; its two-sorted counterpart was announced in \cite[Theorem C]{I:FM} and developed in \cite[Theorem 4.6 and Remark 4.7]{I:EW}. For extraction we need only the forward fixed-cut lemmas and the relative standard-system proposition cited in the following proof.
\begin{theorem}\label{I:item:editorial-43}\index{strongly Cantorian arithmetic}\index{arithmetic!strongly Cantorian}For every $\mathcal A\models \mathsf{S}$,
\[
\mathcal S(\mathcal A)\models\mathsf{WKL}_0^*.
\]
Its $\mathcal L_1$-reduct satisfies $\mathsf{I}\Delta_0+\mathsf{B}\Sigma_1+\mathsf{Exp}$.
\end{theorem}
\begin{proof}Let $(\mathcal N,f)$ be the transported ordinal arithmetic of Theorem~\ref{I:thm:independentEA}, and put $I=I_{\rm fix}(f)$. By \cite[Lemmas A.0--A.2]{I:FM}, the induced arithmetic $\mathcal I$ satisfies $\mathsf{I}\Delta_0+\mathsf{B}\Sigma_1+\mathsf{Exp}$. Since $\mathcal I\subsetneq_e\mathcal N$, \cite[Proposition 2.6]{I:EW} gives
\[
(\mathcal I,\operatorname{SSy}_I(\mathcal N))\models\mathsf{WKL}_0^*.
\]
By Proposition~\ref{I:prop:fixedidentities}, $d_0[\SC(\mathcal A)]=I$. The definition of the transported arithmetic and Theorem~\ref{I:thm:generaltrace} give
\[
\mathcal S(\mathcal A)\cong(\mathcal I,\operatorname{SSy}_I(\mathcal N)).
\]
\end{proof}

\subsection{Moved tails and partial superexponentiation}\label{I:sec:superexp}\index{superexponentiation}\index{moved tails}
The fixed-point and trace results above are the ingredients needed for the Cantorian characterizations. Before turning to the reverse constructions, we consider a further feature of the canonical automorphism, prompted by the questions about superexponentiation in Letter~\ref{I:let:oct5}. Here the distinction between a total operation and a partial operation with cofinal range is essential.
\begin{definition}[\textit{Partial superexponentiation}]\label{I:def:partialJ}
In a model $\mathcal N$ of $\EA$, let $J$ be the partial function defined by coded computations of the recursion
\[
 J(0)=1,\qquad J(n+1)=2^{J(n)}.
\]
Write $K_J=\operatorname{dom}(J)$. The assertion $K_J=N$ is denoted by $\mathsf{SuperExp}$.
\end{definition}
Uniqueness follows by bounded induction comparing two coded computations. Truncation and appending one entry show that $K_J$ is an initial segment closed under successor. Bounded induction on a coded computation gives $J(n)\ge n+1$ and strict increase. For $f\in\Aut(\mathcal N)$, parameter-free definability gives
\begin{equation}\label{I:eq:Jequiv}
 f[K_J]=K_J,\qquad f(J(a))=J(f(a))\quad(a\in K_J).
\end{equation}
\begin{lemma}[Cofinality of the range]\label{I:lem:Jcofinal}
If $\mathcal N\models\EA$, then for every $x\ge1$ there is $y\le x$ in $K_J$ with
\[
 x\le J(y)<2^x.
\]
\end{lemma}
\begin{proof}
For $x=1$ take $y=0$. Suppose $x\ge2$. A sequence of at most $x+1$ entries, each at most $2^x$, can be coded in $x+1$ binary blocks of width $x+1$, with code less than $2^{(x+1)^2}$. The assertion that such a code witnesses the recursion through index $i\le x$ with all entries at most $2^x$ is bounded in $\mathcal L_1(\exp)$. Choose the greatest such $i$. If its final entry $v$ is below $x$, then $i+1\le v<x$, and appending $2^v<2^x$ contradicts maximality. Thus some entry reaches $x$. By bounded minimization within the chosen coded computation, let $y$ be the least such index. Then $y>0$ and $J(y-1)<x$, whence $J(y)<2^x$.
\end{proof}
\begin{proposition}[Moved-tail observation]\label{I:prop:movedtailgeneral}
Suppose $\mathcal N\models\EA$ and $f\in\Aut(\mathcal N)$ moves every element of a final segment. Then $I_{\rm fix}(f)\subsetneq K_J$.
\end{proposition}
\begin{proof}
By Lemma~\ref{I:lem:Jcofinal}, choose $a\in K_J$ with $J(a)$ in the moved final segment. By \eqref{I:eq:Jequiv}, $f(a)\ne a$. Hence every element of $I_{\rm fix}(f)$ is below $a$, and initiality of $K_J$ gives the result.
\end{proof}
I communicated this observation to Solovay, who independently obtained the same argument. The assertion concerns existence in the ambient model, not closure of its fixed initial segment under $J$.
\Needspace{13\baselineskip}
\begin{theorem}\label{I:thm:canonicaltail}\index{automorphisms!moved tails}\index{superexponentiation}
Let $(\mathcal N,f)$ be the canonical arithmetic unrolling of $\mathcal A\models \mathsf{S}$, and put $\kappa_n=d_n(\kappa)$, where $\kappa=|V|_{\mathcal A}$. Then
\begin{enumerate}[label=(\alph*)]
\item $x>f(\kappa_0)\Rightarrow f(x)<x$;
\item for every $x>f(\kappa_0)$, the sequence $(f^{-n}(x))_{n<\omega}$ is cofinal in $N$;
\item there is $a\in K_J$ such that $f(a)<a$ and $(f^{-n}(J(a)))_{n<\omega}$ is cofinal in $N$. In particular, $I_{\rm fix}(f)\subsetneq K_J$.
\end{enumerate}
\end{theorem}
\begin{proof}
By the ordered direct limit and the definition of its shift,
\[
 D_n=[0,\kappa_n],\quad f(\kappa_{n+1})=\kappa_n,
 \quad f(\kappa_0)<\kappa_0,\quad N=\bigcup_{n<\omega}D_n.
\]
If $f(\kappa_0)<x\le\kappa_0$, then $f(x)\le f(\kappa_0)<x$. Otherwise choose the least $n>0$ with $x\in D_n$; then $f(x)\le\kappa_{n-1}<x$. This proves (a). For (b),
\[
 f^{-n-1}(x)>f^{-n}(\kappa_0)=\kappa_n.
\]
For (c), use Theorem~\ref{I:thm:independentEA} and Lemma~\ref{I:lem:Jcofinal} to choose $a$ with $J(a)>f(\kappa_0)$. By (a) and \eqref{I:eq:Jequiv}, $J(f(a))<J(a)$, so $f(a)<a$. Apply (b) to $J(a)$ and Proposition~\ref{I:prop:movedtailgeneral}.
\end{proof}
Clause (c), with $j=f^{-1}$, gives the three conditions in Letter~\ref{I:let:oct5}. It does not imply totality of $J$: cofinality of the values of a partial function does not imply cofinality of its domain.
\begin{remark}\label{I:rem:Jscope}
In the reverse constructions of Subsection~\ref{I:ch:boffacard} and Section~\ref{I:sec:cdc}, the ambient arithmetic satisfies $\mathsf{PA}$, so $K_J=N$. For the canonical unrolling of an arbitrary model of $\mathsf S$, Theorem~\ref{I:thm:canonicaltail} proves existence of a moved argument, not totality. The next subsection shows that the moved-argument hypothesis suffices for winding up the given arithmetic model. Recovery of the original model by subsequent unrolling, the exact realization problem for strongly Cantorian arithmetic, and the intrinsic characterization by hierarchy levels remain separate questions. Transitive containment does not by itself supply an internally indexed hierarchy in the weaker set-theoretic unrolling.
\end{remark}

\begin{corollary}
The following are equivalent:
\begin{enumerate}[label=(\alph*)]
\item $\mathsf S$ is consistent.
\item There is a model $\mathcal M\models\EA$ with an automorphism $j$ and an element $a\in M$ such that $j(a)\ne a$ and $J(a)$ is defined.
\item There is a model $\mathcal M\models\EA$ with an automorphism $j$ and an element $a\in M$ such that $j(a)>a$, $J(a)$ is defined, and $\{j^n(J(a)):n<\omega\}$ is cofinal in $M$.
\end{enumerate}
\end{corollary}
\begin{proof}In the metatheory, (a) implies (c) by completeness and Theorem~\ref{I:thm:canonicaltail}, taking $j=f^{-1}$. Clearly (c) implies (b). The implication from (b) to (a) follows from Theorem~\ref{I:thm:reverseexternal} below, without using the automorphism or the defined value of $J$.\end{proof}
\subsection{Elementary Visser arithmetic and interpretability}\label{I:sec:eva}\index{elementary Visser arithmetic}\index{Visser arithmetic}\index{interpretability}
Motivated by Visser arithmetic, denoted here by $\mathsf V_{\mathsf{PA}}$,\footnote{Visser arithmetic was denoted by $\mathsf{VA}$ in \cite{I:Tehran}.} formulated by Albert Visser and discussed in \cite[Section 3.3]{I:Tehran}, we introduce the following theory. $\mathsf V_{\mathsf{PA}}$ augments $I\Delta_0$ by the assertion that $j$ is a nontrivial arithmetic automorphism whose fixed-point set is closed downwards.
\begin{definition}\label{I:def:eva}
\emph{Elementary Visser arithmetic} ($\mathsf V_{\mathsf{EA}}$) is the theory in $\mathcal L_1(j)$ consisting of $\EA$, the assertion that $j$ is an arithmetic automorphism, and the axiom
\[
 \exists a\,(J(a)\downarrow\land j(a)>a).
\]
Induction is restricted to the original arithmetic language. No downward-closure condition on the fixed-point set is imposed. The subscripts in $\mathsf V_{\mathsf{EA}}$ and $\mathsf V_{\mathsf{PA}}$ indicate their respective arithmetical consistency strengths, rather than their literal base axioms.
\end{definition}
\begin{proposition}\label{I:prop:eva}
\begin{enumerate}[label=(\alph*)]
\item Every model of $\mathsf S$ gives rise by canonical arithmetic unrolling and inversion of the induced automorphism to a model of $\mathsf V_{\mathsf{EA}}$.
\item $\mathsf V_{\mathsf{EA}}$ interprets $\mathsf S$ with parameters, uniformly in any $b$ satisfying $2^b\le j(b)$.
\item Every model of $\mathsf V_{\mathsf{EA}}$ admits a winding-up construction in its Ackermann universe using its given automorphism.
\item $\mathsf S$ and $\mathsf V_{\mathsf{EA}}$ are equiconsistent.
\end{enumerate}
\end{proposition}
\begin{proof}
Part (a) follows from Theorem~\ref{I:thm:canonicaltail}(c), taking $j=f^{-1}$. For (b), let $(\mathcal N,j)\models\mathsf V_{\mathsf{EA}}$ and choose $a$ with $J(a)\downarrow$ and $j(a)>a$. By definability of $J$, its domain and graph are invariant under $j$. Putting $b=J(a)$, monotonicity and the recursion for $J$ give
\[
 j(b)=J(j(a))\ge J(a+1)=2^{J(a)}=2^b.
\]
Fix any $b$ satisfying this inequality. On $A_b=[0,b)$ define
\[
\begin{aligned}
 \Set_b(y)&\iff j(y)<2^b,\\
 x\in_b y&\iff \Set_b(y)\land\operatorname{Bit}(x,j(y)),
\end{aligned}
\]
where $\operatorname{Bit}(x,z)$ asserts that the $x$th binary digit of $z$ is one. Equality is ordinary equality. Each internal subset of $A_b$ has a unique code $z<2^b\le j(b)$, and hence is represented by the unique object $j^{-1}(z)<b$. Sethood and weak extensionality follow.

For stratified comprehension, put $b_i=j^i(b)$ for each external integer $i$. Fix a stratified formula with the comprehension variable at type zero. Transport a variable $x$ of type $i$ to $\widehat x=j^i(x)$ ranging over $[0,b_i)$. Equality becomes equality of transported variables; membership with $x$ of type $i$ and $y$ of type $i+1$ becomes
\[
 \widehat y<2^{b_i}\land\operatorname{Bit}(\widehat x,\widehat y),
\]
and sethood of a variable $x$ of type $i$ becomes $\widehat x<2^{b_{i-1}}$. Expand defined pairing before translation. Quantifiers are bounded by the corresponding $b_i$, and Boolean connectives commute with translation. Induction on the fixed formula establishes truth preservation. The translated formula is bounded in the exponential language, with the finitely many shifted bounds and shifted parameters supplied as ordinary arithmetic parameters. Bounded induction in $\EA$ supplies the binary code of its extension on $[0,b)$ (by successively appending the appropriate digit). Its inverse image under $j$ witnesses comprehension. No induction involving $j$ is used.

For negated Infinity, the carrier and relation tests of a set-coded linear order are stratified, with nodes at type zero, carrier at type one, Kuratowski pairs at type two, and relation code at type three. The preceding translation gives bounded arithmetic predicates for the carrier and relation, which therefore have internal binary codes. Bounded induction on $n\le b$ shows that the restriction to carrier elements below $n$, if nonempty, has a least element: at a successor step retain the old least element or replace it by the newly encountered element according to the order. This gives a least element of the original order. Thus $\mathcal A_b\models\mathsf S$. The formulas defining the interpretation are uniform in $b$, and the existential closure of the parameter condition is provable in $\mathsf V_{\mathsf{EA}}$.

For (c), in the Ackermann universe $\mathcal H(\mathcal N)$ take $c$ to be the set with code $2^b-1$. Its members are the numbers below $b$, and its internal subsets have codes below $2^b$. The members of $j(c)$ are the numbers below $j(b)$. Consequently inclusion gives an internal injection $\mathcal P(c)\to j(c)$: its graph exists by the Cartesian-product and bounded-Separation resources established in Subsection~\ref{I:ch:ackermann}. Proposition~\ref{I:prop:inequality}(a),(b) applies to this very universe and automorphism. Part (d) follows from (a) and (b) by completeness.
\end{proof}
The winding-up assertion does not say that subsequent canonical unrolling recovers the whole original arithmetic model.

By Theorem~\ref{I:item:editorial-43} and Proposition~\ref{II:prop:fixedinterpret}, $\mathsf S$ interprets $\EA+B\Sigma_1$ without parameters. The canonical unrolling in part (a), however, is external and does not itself provide a first-order interpretation of $\mathsf V_{\mathsf{EA}}$ in $\mathsf S$.

This question has a precursor in the author's earlier work: \cite[Theorem 3.9]{I:Tehran} establishes a faithful interpretation of $\mathsf{ACA}_0$ in $\mathsf V_{\mathsf{PA}}$, and Question 1 of Section 5.3 asks whether $\mathsf V_{\mathsf{PA}}$ is in turn interpretable in $\mathsf{ACA}_0$. To the best of the author's knowledge, this question remains unanswered.

The interpretability relationships are summarized below, with arrows directed from the interpreting theory to the interpreted theory. Solid arrows denote established interpretations and the dashed arrow denotes an open question.
\[
\begin{tikzcd}[column sep=huge,row sep=large]
\mathsf V_{\mathsf{EA}}\arrow[r,shift left=1.2ex,"\text{with parameters}"] &
\mathsf S\arrow[l,shift left=1.2ex,dashed,"\text{open}"]\arrow[d,"\text{without parameters}"]\\
&\EA+\mathsf B\Sigma_1
\end{tikzcd}
\]
\begin{enumerate}[label=\textup{Question \arabic*.}]
\item Is $\mathsf V_{\mathsf{EA}}$ interpretable, possibly with parameters, in $\mathsf S$?
\item Is there a natural extension of $\mathsf S$ by finitely many axioms that is mutually interpretable, possibly with parameters, with $\mathsf V_{\mathsf{EA}}$?
\item Can the parameters in the interpretation of $\mathsf S$ in $\mathsf V_{\mathsf{EA}}$ be eliminated?
\end{enumerate}

\section{From arithmetic to finite $\mathsf{NFU}$}\label{I:sec:reverse}

The preceding section turns type raising into an automorphism. We now reverse the direction, using an automorphism of an ordinary set-theoretic universe to identify successive types. We distinguish two objectives: constructing a model of finite $\mathsf{NFU}$ from elementary arithmetic, and constructing one whose Cantorian arithmetic is prescribed in advance. The arguments are model-theoretic constructions in the metatheory, with the requisite set-theoretic properties verified in the ambient models. We proceed in six stages.
\begin{enumerate}[label=\textup{Stage \arabic*.},leftmargin=*]
\item \emph{The general construction principle.} Subsection~\ref{I:sec:inequality} isolates the common mechanism of the Jensen and Boffa constructions. An internal injection from the power set of a domain into its image under an automorphism supplies the sets of the next type. Identifying successive types yields stratified comprehension, and the ambient finite-order property ensures negated Infinity.
\item \emph{Finite sets over elementary arithmetic.} In Subsection~\ref{I:ch:ackermann} we use binary coding to obtain an ambient membership structure satisfying the hypotheses needed for the general construction. Only standard finite iterations of the power-set operation are required; no total rank hierarchy is assumed.
\item \emph{The finite Jensen construction.} We use indiscernibles to manufacture a sequence of domains and a shift automorphism, rather than assume an automorphism of the original arithmetic model. The Skolem hull extends the shift to the ambient structure, and the domains accommodate the power sets of their predecessors. Theorem~\ref{I:thm:reverseexternal} gives the reverse consistency implication; Subsection~\ref{I:sec:unrcommon} strengthens it to the common-theory characterization.
\item \emph{The finite Boffa construction.} In Subsection~\ref{I:ch:boffacard} we start instead with an automorphism of a model of $\mathsf{PA}$ whose fixed points form a prescribed proper initial segment. The rank hierarchy of its Ackermann universe supplies suitable domains without a new indiscernible construction. This allows us to retain information about the given automorphism.
\item \emph{Transport of cardinals and traces.} We identify the cardinal objects of the resulting model and relate the $T$-operation to the given automorphism. The explicit cardinal-object map of Definition~\ref{I:def:cardmap} is needed to identify represented traces, not merely numerical cardinalities. Theorem~\ref{I:thm:reversecode} recovers the relative standard system on the fixed points.
\item \emph{Amenability and Axiom B.} Theorem~\ref{I:thm:reverseB} uses amenability to represent predicates on the fixed points defined with arbitrary ambient parameters. The cardinal-object map transports these predicates to traces on Cantorian cardinals, yielding Axiom B and the realization theorem (Theorem~\ref{I:thm:boffarealization}).
\end{enumerate}

\subsection{The cardinal-inequality construction}\label{I:sec:inequality}\index{cardinal-inequality construction}

The following formulation isolates the common mechanism of the two reverse constructions. We call this passage \emph{winding up}, without implying that it is inverse to unrolling. The hypotheses below are sufficient, not claimed to be minimal.

To visualize the construction, write $c_i=j^i(c)$ and $h_i=j^i(h)$ for an internal injection $h:\mathcal P(c)\to j(c)$. The successive types have domains $c_i$, with membership represented by $xE_i y$ iff $y=h_i(X)$ for some $X\subseteq c_i$ containing $x$.

The compatibility $j(h_i)=h_{i+1}$ is expressed by the commuting square (all domains are viewed externally):
\[
\begin{tikzcd}[column sep=large]
\mathcal P(c_i)\arrow[r,hook,"h_i"]\arrow[d,"j"'] & c_{i+1}\arrow[d,"j"]\\
\mathcal P(c_{i+1})\arrow[r,hook,"h_{i+1}"'] & c_{i+2}.
\end{tikzcd}
\]

\Needspace{12\baselineskip}
\begin{proposition}[The cardinal-inequality construction]\label{I:prop:inequality}
Let $\mathcal M$ be a model of Extensionality, Empty Set, Pairing, Union, Power Set, and membership-bounded Separation, and let $j$ be an automorphism of $\mathcal M$. Suppose that for some $c\in M$,
\[
 \mathcal M\models |\mathcal P(c)|\leq |j(c)|,
\]
where the inequality asserts the existence of an internal injection. Then:
\begin{enumerate}[label=(\alph*)]
\item There is a model $\mathcal A$ of $\mathsf{NFU}$ whose universe is the external extension of $c$ in $\mathcal M$.
\item If every nonempty internal linear order in $\mathcal M$ has a least element, then $\mathcal A\models\mathsf S$.
\item If $\mathcal M\models |\mathcal P(c)|=|j(c)|$, where equality asserts the existence of an internal bijection, then the injection can be chosen so that the $\mathcal L_{\in}$-reduct of $\mathcal A$ is a model of $\mathsf{NF}$.
\end{enumerate}
\end{proposition}
\begin{proof}
We work in the metatheory, interpreting set notation and function evaluation in $\mathcal M$ unless otherwise indicated. Choose an internal injection $h:\mathcal P(c)\to j(c)$. Let $A$ be the external extension of $c$. For $x,y\in A$ define
\[
\begin{aligned}
 \Set_A(y)&\iff \mathcal M\models\exists X\in\mathcal P(c)\ (h(X)=j(y)),\\
 x\in_A y&\iff \mathcal M\models\exists X\in\mathcal P(c)\ (h(X)=j(y)\land x\in X).
\end{aligned}
\]
Here $j(y)$ in a satisfaction assertion denotes an externally supplied parameter, not a term of the ambient language. Only sets have members. If two sets $y,z$ have the same members in $\mathcal A$, their unique decoded subsets of $c$ have the same members in $\mathcal M$. Ambient Extensionality makes these subsets equal, and injectivity of $j$ then gives $y=z$.

\emph{Stratified comprehension.}
For each external integer $i$, put $c_i=j^i(c)$, $h_i=j^i(h)$ and $p_i=\mathcal P(c_i)$. Thus $h_i:p_i\to c_{i+1}$ is an internal injection. Fix a stratified formula $\varphi(v,\bar a)$ and a stratification $\sigma$, normalized so that $v$ has type zero. A variable $x$ of type $i$ is translated to a variable $\widehat x$ ranging over $c_i$; an assignment $x=u$ in $\mathcal A$ corresponds to $\widehat x=j^i(u)$ in $\mathcal M$. The atomic translations are
\[
\begin{aligned}
 (x=y)^*&\equiv \widehat x=\widehat y,\\
 (x\in y)^*&\equiv\exists X\in p_i\ (h_i(X)=\widehat y\land\widehat x\in X),\\
 (\Set(x))^*&\equiv\exists X\in p_{i-1}\ (h_{i-1}(X)=\widehat x),
\end{aligned}
\]
where $i$ is the type of $x$. Boolean connectives commute with translation, and $(\exists x\,\psi)^*$ is $\exists\widehat x\in c_i\,\psi^*$. Function evaluation is a membership-bounded graph test: quantify over pairs in the given graph and use the bounded formula defining a Kuratowski pair. The finitely many $c_i,p_i,h_i$ needed for the fixed formula are ambient parameters. In particular, no subset-bounded quantifier is needed.

Applying $j^i$ to the defining membership test, and $j^{i-1}$ to the sethood test, verifies the atomic translations. Since $j^i$ maps the extension of $c$ bijectively onto that of $c_i$, external induction on formula complexity gives
\[
 \mathcal A\models\varphi(x,\bar a)
 \iff \mathcal M\models\varphi^*(x,\widehat{\bar a}),
\]
where the parameters on the right are shifted according to their assigned types. By membership-bounded Separation there is an internal subset $B$ of $c$ with precisely the extension specified by the right-hand side. Put $b=j^{-1}(h(B))$. Then $b\in A$, $\Set_A(b)$ holds, and
\[
 x\in_A b\iff \mathcal M\models x\in B
 \iff \mathcal A\models\varphi(x,\bar a).
\]
This proves (a). The translation is performed externally for each fixed formula; no internal satisfaction predicate is required.

\emph{Negated Infinity.}
Suppose $a,r$ are the carrier and relation code of a nonempty set-coded linear order in $\mathcal A$. The tests $x\in_A a$ and $K_{\mathcal A}(x,y)\in_A r$ are stratified, with nodes at type zero, carrier at type one, pairs at type two and relation code at type three. Expand the pairing abbreviation before applying the translation above. Membership-bounded Separation on $c$ gives an internal carrier $B$ with the same external extension as $a$ in $\mathcal A$.

The ambient Cartesian product $c\times c$ exists: its Kuratowski pairs belong to $\mathcal P(\mathcal P(c))$, from which they can be separated by a membership-bounded formula. Separation on this product gives an internal relation $R$ consisting of the ambient pairs $K_{\mathcal M}(x,y)$ for $x,y\in B$ satisfying the translated relation test. Thus, for nodes of the carrier,
\[
 \mathcal M\models K_{\mathcal M}(x,y)\in R
 \iff \mathcal A\models K_{\mathcal A}(x,y)\in_A r.
\]
The two pairing operations need not agree as objects. The extensions of the two carriers and the corresponding binary relations agree, so $\mathcal M$ regards $(B,R)$ as a nonempty linear order. Its least element, supplied by hypothesis, is also least in the original order. This proves (b).

\emph{The equality case.}
Choose $h$ to be a bijection. Then every $j(y)$ for $y\in A$ lies in its range, so every object of $\mathcal A$ is a set. Extensionality is therefore unrestricted, and stratified comprehension has already been established. The membership reduct satisfies $\mathsf{NF}$, proving (c).
\end{proof}

The equality case is impossible under the least-element hypothesis of (b): by Proposition~\ref{I:prop:wo} and the subsequent choice argument, negated Infinity implies Choice, whereas Specker \cite{I:Specker} proved that $\mathsf{NF}$ refutes Choice (and hence proves Infinity). The two applications below use inclusion as the injection and retain their separate proofs in order to make the weak arithmetic requirements and the cardinal transport explicit.

\subsection{The Ackermann interpretation}\label{I:ch:ackermann}\index{Ackermann interpretation}

The natural way to obtain a universe of finite sets from arithmetic is Ackermann's interpretation \cite{I:Ackermann}. A number is regarded as the set of positions at which its binary expansion has digit one, and those positions are themselves regarded as sets in the same way. For instance, the numbers $0,1,3$ represent the von Neumann ordinals $0,1,2$, respectively: $3=2^0+2^1$. The point of the following development is that this interpretation needs remarkably little arithmetic for our purposes. We need neither a total rank hierarchy nor a recursion of arbitrary internal length to construct the domains used in Jensen's argument.

Let $\mathcal M\models\EA$. Unlike the $\mathsf{PA}$ interpretation used in Subsection~\ref{I:ch:boffacard}, this construction requires only standard finite iterations of the power-set operation.

We shall show that the pure membership structure $\mathcal H(\mathcal M)$ satisfies Extensionality, Empty Set, Pairing, Union, Power Set and bounded Separation, and that every nonempty set-coded linear order has a least and a greatest element. These are the resources needed for the finite version of Jensen's construction. The set-existence portion is closely related to Theorem 2.6 of \cite{I:FM}, whose conditional existence assertions become unconditional in the presence of Exp. 

We use the presentation of elementary arithmetic with bounded induction in $\mathcal L_1(\exp)$. The equivalence with the relational presentation is the standard arithmetic fact invoked also in Section 3. All boundedness assertions below refer to this expanded language.

For $a,b\in M$ put
\[
 a\mathrel{\varepsilon}b\quad\Longleftrightarrow\quad
 \exists q\leq b\,\exists r<2^a\,
 (b=q2^{a+1}+2^a+r).
\]
Thus membership is the test for a nonzero binary digit at position $a$. Write $\mathcal H(\mathcal M)=(M,\varepsilon)$. In this subsection, set notation applied to elements of $M$ is interpreted via $\varepsilon$.

The elementary division algorithm for positive divisors is available by bounded maximization: for $d>0$ choose the largest $q\leq b$ such that $qd\leq b$, and put $r=b-qd$. Then $r<d$, since otherwise $q+1$ is a larger candidate (the boundary $q=b$ causes no difficulty). Uniqueness follows from the ordering and cancellation laws. This justifies the digit test, including its use at nonstandard positions.

Two elementary facts will be used repeatedly:
\[
 a\varepsilon b\ \Longrightarrow\ 2^a\leq b\ \Longrightarrow\ a<b,
 \qquad b<2^k\ \Longrightarrow\ \forall a\geq k\ (a\not\varepsilon b).
\]
The first uses $a<2^a$, proved by bounded induction. The second follows from monotonicity of exponentiation. For $c<2^k$, adding $2^k$ changes the digit at $k$ from zero to one and preserves all lower digits: for $i<k$, $2^{i+1}$ divides $2^k$, so the remainder modulo $2^{i+1}$ is unchanged. These observations suffice for the following coding lemma.

\begin{lemma}[Bounded binary comprehension]\label{I:lem:binarycomp}
For every bounded $\mathcal L_1(\exp)$-formula $\theta(i,\bar p)$ and every $h\in M$, there is a unique $c<2^h$ such that
\[
 \forall i<h\ (i\varepsilon c\leftrightarrow\theta(i,\bar p)).
\]
\end{lemma}
\begin{proof}
For $k\leq h$ consider the bounded formula
\[
 \exists c<2^k\ \forall i<k\ (i\varepsilon c\leftrightarrow\theta(i,\bar p)).
\]
At zero use $c=0$. At the successor step retain the old code if $\theta(k,\bar p)$ is false and add $2^k$ otherwise. The digit observations above prove the induction step and the bound $c'<2^{k+1}$. Bounded induction yields existence at $h$.

For uniqueness, prove by bounded induction on $k$ that two numbers below $2^k$ with the same first $k$ digits are equal. At $k+1$, divide each number by $2^k$; the quotient is zero or one and is determined by digit $k$. The remainders below $2^k$ have the same lower digits, so are equal by induction. The two original numbers are equal. All variables in this induction can be bounded by $2^{k+1}$.
\end{proof}

\begin{lemma}[Comparison of binary supports]\label{I:lem:supportcompare}
If every occupied digit of $a$ is occupied in $b$, then $a\leq b$.
\end{lemma}
\begin{proof}
For numbers below $2^k$ the assertion follows by bounded induction on $k$. At the successor step, compare their digits at $k$. If the digit of $a$ is zero and that of $b$ is one, the inequality is immediate. Otherwise the two digits agree (the opposite strict inequality is excluded by the hypothesis); subtract the common contribution at $k$ and apply the induction hypothesis to the remainders. For arbitrary $a,b$ take $k=a+b+1$, so both numbers are below $2^k$. This argument also shows that equality of all digits entails equality of the numbers.
\end{proof}

\begin{proposition}\label{I:item:editorial-44} $\mathcal H(\mathcal M)$ satisfies Extensionality, Empty Set, Pairing, Union and Power Set.\end{proposition}
\begin{proof}
\emph{Extensionality and Empty Set}. If $a,b$ have the same members, their binary supports agree. Lemma~\ref{I:lem:supportcompare} in both directions gives $a=b$. The number zero has no occupied digits, and hence represents the empty set.

\emph{Pairing}. The code for the unordered pair of $a,b$ is
\[
 \begin{cases}2^a+2^b,&a\ne b,\\2^a,&a=b.\end{cases}
\]
The division algorithm and the identities for powers of two show that precisely the indicated positions are occupied. Alternatively apply Lemma~\ref{I:lem:binarycomp} with $h=\max(a,b)+1$ and the predicate $i=a\lor i=b$. For equal inputs the singleton code uses just one digit.

\emph{Union}. Fix a code $b$. Every member of a member of $b$ is numerically below $b$, because membership strictly decreases numerical value. Apply Lemma~\ref{I:lem:binarycomp} with $h=b$ to the bounded predicate
\[
 \theta(i)\equiv\exists y<b\ (y\varepsilon b\land i\varepsilon y).
\]
The resulting code has exactly the members of the union. The case $b=0$ gives the empty set as required.

\emph{Power Set}. The assertion $x\subseteq b$ is equivalent to
\[
 \forall i<x\ (i\varepsilon x\to i\varepsilon b).
\]
This is bounded. By Lemma~\ref{I:lem:supportcompare}, $x\subseteq b$ implies $x\leq b$. Use bounded binary comprehension with $h=b+1$ and this subset predicate. The resulting code $p<2^{b+1}$ has as members exactly the codes of all subsets of $b$. This proves Power Set.
\end{proof}

\begin{proposition}[Bounded translation]\label{I:prop:acktranslation}
Every membership-bounded set-theoretic formula translates to a bounded $\mathcal L_1(\exp)$-formula under Ackermann membership.
\end{proposition}
\begin{proof}
Replace membership by the digit predicate and leave equality unchanged. Boolean connectives commute with translation. A bounded existential quantifier becomes
\[
 (\exists x\in y)\psi\quad\longmapsto\quad
 \exists x<y\ (x\varepsilon y\land\psi^{\varepsilon}).
\]
The analogous universal translation uses implication. The equivalence follows from the strict numerical decrease along membership. Induction on the standard finite formula establishes the assertion.
\end{proof}
\begin{corollary}\label{I:item:editorial-48}
$\mathcal H(\mathcal M)$ satisfies the full scheme of membership-bounded Separation.
\end{corollary}
\begin{proof}
For a set $b$ and a bounded formula $\varphi(x,\bar p)$ apply Lemma~\ref{I:lem:binarycomp} with $h=b$ to
\[
 i\varepsilon b\land\varphi^{\varepsilon}(i,\bar p).
\]
No member of $b$ lies outside the chosen bound, so the resulting code is the required subset.
\end{proof}

The usual elementary set constructions are now available. For example, for sets $X,Y$ put $u=X\cup Y$ (using Pairing and Union). Every Kuratowski pair of a member of $X$ and a member of $Y$ belongs to $\Pow(\Pow(u))$. Separate from this bounding set using the bounded predicate saying that an object is such a pair. The resulting set is $X\times Y$. Restrictions, converses and images of relations are likewise bounded separations from explicit products or existing sets. No Replacement is required. This observation will be used in the typed construction and in verifying its relation codes.

A nonstandard code may have externally infinitely many occupied positions. To verify negated Infinity, we show that every represented nonempty linear order has extrema.

\begin{proposition}\label{I:prop:ackfinite}
In $\mathcal H(\mathcal M)$ every nonempty set equipped with a set-coded strict linear ordering has both a least and a greatest element.
\end{proposition}
\begin{proof}
Let $b$ code the carrier and $r$ the ordering. For clarity the arithmetic code of the Kuratowski pair of $x,y$ is
\[
 K_{\rm Ack}(x,y)=\begin{cases}
 2^{2^x}+2^{2^x+2^y},&x\ne y,\\
 2^{2^x},&x=y.
 \end{cases}
\]
Indeed the singleton of $x$ has code $2^x$, and the unordered pair of distinct $x,y$ has code $2^x+2^y$. The outer pair then gives the displayed formula. In particular $x\prec y$, meaning $K_{\rm Ack}(x,y)\varepsilon r$, is bounded in $\mathcal L_1(\exp)$. Write $x\preceq y$ for $x=y\lor x\prec y$.

For $k\leq b$ consider
\begin{align*}
 (\exists x<k\ x\varepsilon b)\ \longrightarrow\
 \exists m<k\bigl[m\varepsilon b\land
 \forall x<k\,(x\varepsilon b\to m\preceq x)\bigr].
\end{align*}
This is a bounded formula, with parameters $b,r$. At $k=0$ it is vacuous. If the next position $k$ is not occupied, the old least element remains least. If it is occupied but the old portion is empty, $k$ is least. Otherwise let $m$ be the old least element. If $k\prec m$, transitivity makes $k$ least in the enlarged portion. If not, linearity gives $m\preceq k$ and $m$ remains least. Bounded induction gives the assertion at $k=b$. Since every member of $b$ is numerically below $b$, this gives a least element of the whole carrier. Reverse the order to obtain a greatest element.
\end{proof}

The assertion of Proposition~\ref{I:prop:ackfinite} is a single first-order sentence of the membership language, using the usual definition of ordered pairs. It therefore survives elementary equivalence and passage to elementary substructures.

\subsection{Jensen's construction}\index{Jensen construction, finite}

Imagine a sequence of domains $(c_i)_{i\in\mathbb Z}$, each large enough to contain the subsets of its predecessor, together with an automorphism carrying $c_i$ onto $c_{i+1}$. We can regard these domains as the types of a simple theory of types. The automorphism identifies each type with the next, so that a stratified formula can be interpreted by assigning its variables to the appropriate domains. The essential picture is
\[
\begin{array}{ccccc}
 c_{-1}&\longrightarrow&c_0&\longrightarrow&c_1\\[-2pt]
 \rotatebox{90}{$\subseteq$}&&\rotatebox{90}{$\subseteq$}&&\rotatebox{90}{$\subseteq$}\\[-2pt]
 \mathcal P(c_{-2})&&\mathcal P(c_{-1})&&\mathcal P(c_0)
\end{array}
\]
where the horizontal arrows are restrictions of the shift. The vertical containments provide the sets required by typed comprehension. Indiscernibles supply the shift without requiring an automorphism of the original arithmetic model. The role of the Skolem hull is to ensure that shifting the indiscernibles extends to an automorphism of the entire structure in which the domains live.

Jensen's proof uses a weak set theory with bounded Separation, Skolem functions and indiscernibles whose domains accommodate the power sets of earlier domains. See \cite[pp.~255--257, Lemmas 5--6]{I:Jensen}. We give a finite adaptation with explicit sethood and Kuratowski relation coding. The shift will be oriented upwards on the domains; this is the inverse of the downward-moving convention used in Holmes's account of Boffa models \cite[pp.~5--7]{I:HolmesRecovery}. The construction below does not require that the domains be cumulative hierarchy ranks indexed by internally existing ordinals.

Let $\mathcal H=\mathcal H(\mathcal M)$ be the structure of Section~\ref{I:ch:ackermann}. We write its membership as ordinary membership in this subsection. Choose $u_0=\{\varnothing\}$ and, externally for each standard $n$, let
\[
 u_{n+1}=\Pow(u_n).
\]
Each of these sets exists by the Power Set axiom. The sequence is not asserted to be coded by an element of $H$. The set $u_0$ is transitive. If $u$ is transitive then $u\subseteq\Pow(u)$ and $\Pow(u)$ is transitive: if $x\in y\subseteq u$, then $x\in u$ and $x\subseteq u$. It follows by external induction that all $u_n$ are transitive and nested. Hence for standard $i<j$,
\[
 \Pow(u_i)\subseteq u_j.
\]
The domains are nonempty. They are distinct: $u_i\in\Pow(u_i)$, while $u_i\notin u_i$ by numerical decrease of Ackermann membership. This supplies an externally infinite sequence of distinct objects even if the starting arithmetic model is the standard one.

Expand the membership language to a countable Skolem language $L^s$. One may do this in countably many steps, adding a witness function for each existential formula of the preceding language, so that the union language has Skolem functions for all its formulae. Choose an expansion $\mathcal H^s$ satisfying the corresponding Skolem axioms by external choice. In particular, if $\exists x\,\theta(x,\bar y)$ holds then its chosen witness function supplies such an $x$. We do not claim that the Skolem functions are definable or set-coded in $H$.

Adjoin constants $c_i$ for $i\in\mathbb Z$. Consider the theory consisting of $\operatorname{Th}(\mathcal H^s)$ together with the following requirements:
\begin{align*}
 &c_i\ne\varnothing,\qquad c_i\ne c_j\quad(i\ne j),\\
 &\Pow(c_i)\subseteq c_j\quad(i<j),\\
 &\theta(c_{i_1},\ldots,c_{i_m})\leftrightarrow
 \theta(c_{j_1},\ldots,c_{j_m})
\end{align*}
for every $L^s$-formula $\theta$ and every two increasing tuples of indices of length $m$. Here power set and empty set are abbreviations for their uniquely defining membership formulae. The last scheme is order indiscernibility in the entire Skolem language, not merely in the membership language.

\Needspace{7\baselineskip}
\begin{lemma}\label{I:lem:indiscerniblesfinite}
Every finite subset of these requirements is satisfiable in an expansion of $\mathcal H^s$.
\end{lemma}
\begin{proof}
List the finitely many formulae $\theta_1,\ldots,\theta_l$ occurring in the indiscernibility requirements. For each $\theta_s$ of arity $m_s>0$, color the $m_s$-element subsets of the external set $\omega$ by the truth value of
\[
 \mathcal H^s\models\theta_s(u_{n_1},\ldots,u_{n_{m_s}}),
 \qquad n_1<\cdots<n_{m_s}.
\]
Apply the ordinary infinite Ramsey theorem successively to these finitely many colorings, each time restricting the next coloring to the infinite homogeneous set obtained previously. The final infinite set is homogeneous for all the formulae. Sentences of arity zero require no coloring.

List the finitely many indices of constants appearing in the fragment in increasing order and interpret them by the corresponding number of distinct $u_n$ from this homogeneous set, in increasing order. The containments $\mathcal P(u_i)\subseteq u_j$ hold for $i<j$. All the specified indiscernibility equivalences hold by homogeneity. The original theory $\operatorname{Th}(\mathcal H^s)$ holds without change. This proves finite satisfiability.
\end{proof}

By compactness there is a model of the full theory. Take the Skolem hull of the constants in its $L^s$-reduct. By the Tarski--Vaught criterion the hull is elementary: whenever an existential formula with parameters in the hull has a witness, the corresponding Skolem function applied to those parameters gives a witness in the hull. Call this hull $\mathcal N^s$, and its $\mathcal L_{\in}$-reduct $\mathcal N$. Thus
\[
 \mathcal N\equiv\mathcal H(\mathcal M).
\]
In particular, $\mathcal N$ satisfies all the set-existence axioms of Section~\ref{I:ch:ackermann} and the sentence asserting the existence of least and greatest elements of Proposition~\ref{I:prop:ackfinite}.

Every element of $N$ is the value of a term in finitely many of the constants. Define
\[
 s\bigl(t(c_{i_1},\ldots,c_{i_m})\bigr)
 =t(c_{i_1+1},\ldots,c_{i_m+1}).
\]
This definition is independent of the term representing the element. Indeed, if two terms have equal values, collect all their indices into one increasing tuple and express their equality as a formula in that tuple. Indiscernibility preserves its truth after shifting every index by one. The same argument for arbitrary formulae proves that the shift preserves all relations and functions of $L^s$. Shifting indices by minus one defines its inverse. Consequently $s$ is an automorphism of $\mathcal N^s$ and hence of $\mathcal N$, with
\[
 s(c_i)=c_{i+1}.
\]
Since $\mathcal N\models\mathcal P(c_0)\subseteq s(c_0)$, Proposition~\ref{I:prop:inequality}(a),(b) applies with $c=c_0$, automorphism $s$, and inclusion as the internal injection. We retain the explicit typed construction below to exhibit the collapse. The automorphism is external. Separation in $\mathcal N$ is not asserted for formulae involving $s$. In the comprehension proof below all uses of $s$ are confined to the external translation of parameters and domains.

For each integer $i$ put
\[
 D_i=\{x\in N:\mathcal N\models x\in c_i\}.
\]
Regard the $D_i$ as separate sorts, even when their underlying sets overlap. For $x\in D_i$, $y\in D_{i+1}$ define
\[
 xE_i y\quad\Longleftrightarrow\quad \mathcal N\models y\subseteq c_i\land x\in y.
\]
Define sethood at type $i+1$ by $\mathcal N\models y\subseteq c_i$. The condition $\Pow(c_i)\subseteq c_{i+1}$ ensures that every ambient subset of $c_i$ is available as a set at the next type. In particular the ambient empty set is available at every type (the indices run through all integers). An object failing the sethood condition has no typed members.

\begin{lemma}[Typed extensionality]\label{I:item:editorial-49}
Two sets of type $i+1$ with the same typed members are equal.
\end{lemma}
\begin{proof}
Both objects are ambient subsets of $c_i$, and every ambient member is therefore in $D_i$. Their typed extensions are their full ambient extensions. Ambient Extensionality gives equality.
\end{proof}

\Needspace{7\baselineskip}
\begin{lemma}[Typed comprehension]\label{I:lem:typedcomp}
For every typed formula $\varphi(x,\bar p)$ with $x$ of type $i$, there is a set $y$ of type $i+1$ such that
\[
 \forall x\in D_i\ (xE_i y\leftrightarrow\varphi(x,\bar p)).
\]
\end{lemma}
\begin{proof}
Translate typed equality to ambient equality, typed membership to the displayed definition of $E_i$, and typed sethood to the corresponding subset predicate. Replace each typed quantifier by a quantifier bounded by the appropriate $c_j$. Every resulting formula is membership-bounded in the ambient language: the subset condition is itself a bounded universal formula. This assertion follows by induction on the typed formula, including formulae with quantification over arbitrarily many different sorts.

Apply bounded Separation in $\mathcal N$ to $c_i$ using the translated formula. The resulting set $y$ is a subset of $c_i$ and belongs to $c_{i+1}$ by power-set containment. It is a typed set and has precisely the required members.
\end{proof}

The shift is compatible with the sorts and their relations:
\begin{align*}
 s``D_i&=D_{i+1},\\
 xE_i y&\iff s(x)E_{i+1}s(y).
\end{align*}
The same holds for typed sethood. This is a direct consequence of the fact that $s$ is an ambient automorphism and sends $c_i$ to $c_{i+1}$.

Define a one-sorted structure $A$ with universe $D_0$, equality inherited from $N$, and
\begin{align*}
 x\in_A y&\iff xE_0 s(y),\\
 \Set_A(y)&\iff \mathcal N\models s(y)\subseteq c_0.
\end{align*}
The latter condition is equivalently $y\subseteq c_{-1}$ in $N$. Membership implies sethood. If $y,z$ are sets of $A$ with the same members, $s(y),s(z)$ have the same typed members at type zero. Typed extensionality and injectivity of $s$ give $y=z$.

\begin{lemma}[Stratified truth lemma]\label{I:lem:collapsetruth}
Let $\varphi$ be a stratified formula in $\mathcal L_{\mathsf{NFU}}$, with a fixed integer stratification $\sigma$. Replace each variable $v$ by a typed variable of sort $\sigma(v)$ and interpret its atomic formulae in the typed structure. For any assignment $a_v\in D_0$ to its free variables, the truth of $\varphi$ in $A$ agrees with the truth of the typed formula under the assignment
\[
 v\longmapsto s^{\sigma(v)}(a_v).
\]
\end{lemma}
\begin{proof}
At equality the two variables have the same assigned type, and the assertion follows from injectivity of the corresponding iterate of $s$. At membership, write $\sigma(v)=i$ and $\sigma(w)=i+1$. Then
\begin{align*}
 a_v\in_A a_w
 &\iff a_vE_0s(a_w)\\
 &\iff s^i(a_v)E_i s^{i+1}(a_w).
\end{align*}
At sethood the same calculation uses preservation of the typed sethood predicates by $s$. Boolean connectives cause no change. At an existential quantifier over $v$, the map $s^{\sigma(v)}:D_0\to D_{\sigma(v)}$ is bijective, so the induction hypothesis applies to every possible witness in both directions. Universal quantifiers follow similarly. This completes induction on the formula.
\end{proof}

\begin{proposition}\label{I:item:editorial-50}
$A$ satisfies stratified comprehension in $\mathcal L_{\mathsf{NFU}}$.
\end{proposition}
\begin{proof}
Given a stratified $\varphi(x,\bar p)$, shift all assigned types by a common integer so that $x$ has type zero. Translate the parameters as in Lemma~\ref{I:lem:collapsetruth}. By typed comprehension choose a typed set $b\in D_1$ whose typed members are exactly the solutions. Put $a=s^{-1}(b)\in D_0$. Then $a$ is a set of $A$ and, for every $x\in D_0$,
\[
 x\in_A a\iff xE_0 b\iff \mathcal A\models\varphi(x,\bar p).
\]
This proves the scheme, including instances with parameters at different relative types. No instance of Separation in the ambient model mentions the external shift.
\end{proof}

The displayed definitions of $\in_A$ and $\Set_A$ agree exactly with those of Proposition~\ref{I:prop:inequality}, taking $c=c_0$, $j=s$, and $h$ the inclusion of $\mathcal P(c_0)$ into $c_1$. By Proposition~\ref{I:prop:ackfinite} and elementary equivalence, $\mathcal N$ satisfies the least-element hypothesis of clause (b). Thus $\mathcal A\models\neg\mathrm{Inf}$. This is an internal finiteness assertion, not a claim about the external cardinalities of the sorts.

The collapsed model so far is an $\mathcal L_{\mathsf{NFU}}$-structure. Apply Proposition~\ref{I:prop:pairing} to expand it by the primitive ternary predicate $P$, interpreted by its own Kuratowski pairing. The comprehension scheme in the expanded language follows by stratified elimination of the pairing predicate. Its two-type displacement is essential. The $\mathcal L_{\mathsf{NFU}}$-reduct is unchanged, so negated Infinity is preserved. In particular no compatibility of the external shift with a separately chosen primitive pairing needs to be imposed at the indiscernible stage.

\begin{theorem}[External reverse consistency implication]\label{I:thm:reverseexternal}
If $\mathsf{I}\Delta_0+\mathsf{Exp}$ has a model, then $\mathsf{S}$ in the agreed finite presentation has a model. Hence, in the ordinary external metatheory,
\[
 \Con(\mathsf{I}\Delta_0+\mathsf{Exp})\ \Longrightarrow\ \Con(\mathsf{S}).
\]
\end{theorem}
\begin{proof}
Starting with a model $\mathcal M$, form $\mathcal H(\mathcal M)$, then $\mathcal N$ with its shifting automorphism, then the typed universe, and finally its collapse and pairing expansion. Lemmas~\ref{I:lem:typedcomp} and~\ref{I:lem:collapsetruth}, together with Propositions~\ref{I:prop:inequality}(b) and~\ref{I:prop:pairing}, give the required comprehension, finiteness and pairing assertions. The consistency formulation follows by completeness.
\end{proof}

\subsection{The common theory of the arithmetic unrollings}\label{I:sec:unrcommon}\index{unrolling!common theory}\index{elementary arithmetic}\index{consistency!equiconsistency}\index{common theory of unrollings}
Solovay observed in his letter of 16 October 2002 (\cite[lines 2279--2282]{I:Letters}) that the arithmetic theory common to the unrollings is precisely $\EA$. We prove a slightly more explicit realization assertion by modifying the choice of indiscernibles in the preceding construction.

\begin{acknumerical}
In the Ackermann structure of a model of $\EA$, every set $B$ has an elementary numerical cardinality $\#B$ and an internally represented bijection with $u(\#B)$, where $u(r)=2^r-1$ (including $r=0$). Internal bijections preserve numerical cardinality. Moreover,
\[
 \#(B\mathbin{\dot\cup}C)=\#B+\#C,\quad
 \#\mathcal P(B)=2^{\#B},\quad
 \#\bigcup\mathcal G=(\#\mathcal G)b,
\]
where the last identity applies to a pairwise disjoint family of sets of size $b$.
\end{acknumerical}
\begin{proof}
For $i\le B$ form the partial sums
\[
 q_0=0,\qquad q_{i+1}=q_i+\mathbf1_{iE_{\rm Ack}B},\qquad q_i\le i.
\]
A list of $B+1$ entries of width $B+1$ has code below $2^{(B+1)^2}$; bounded induction constructs the list, and $\#B=q_B$. The increasing enumeration of the occupied positions is obtained by the same bounded recursion. Its graph and the graphs of the bijections below are represented by binary comprehension (Lemma~\ref{I:lem:binarycomp}): for coordinates bounded by $h$, Kuratowski pair codes are bounded by $2^{2^{h+3}}$, and one further exponentiation bounds a set of such codes. Internal bijections preserve size by bounded induction on finite lists (delete a matched pair at each step).
For the disjoint sum, concatenate the two enumerations. For the power-set identity, encode a subset by its digits along the increasing enumeration; binary comprehension gives the inverse correspondence. For the family identity enumerate the blocks and then their members, using the index $ib+j$ for member $j$ of block $i$. The block codes and their members are bounded by the supplied family code, and the lists and graphs have elementary bounds in that code. The empty cases follow from the same identities. No internal rank recursion is needed.
\end{proof}

\begin{unrcharacter}
For every $\mathcal M\models\EA$ there is a countable $\mathcal A\models\mathsf S$ whose canonical arithmetic unrolling is elementarily equivalent to $\mathcal M$. In particular,
\[
 \bigcap_{\mathcal A\models\mathsf S}\operatorname{Th}_{\mathcal L_1}(\mathcal N_{\mathcal A})=\operatorname{Th}_{\mathcal L_1}(\EA).
\]
\end{unrcharacter}
\begin{proof}
\emph{Choosing the indiscernibles.} Retain the arithmetic language (including exponentiation) in the Ackermann expansion of $\mathcal M$, and Skolemize this expanded structure as in the finite Jensen construction. For $b>0$ put $u(b)=2^b-1$. Its members are exactly the numbers below $b$, and
\[
 \mathcal P(u(b))=u(2^b).
\]
In addition to the indiscernibility and power-set containment requirements of the preceding subsection, require each $c_i$ to be of the form $u(b)$ and require
\begin{equation}\label{I:eq:cofinalterms}
 t(c_{i_1},\ldots,c_{i_m})\in c_j\qquad(i_1<\cdots<i_m<j)
\end{equation}
for every Skolem term $t$ (including closed terms). For a finite fragment let $\mathcal T$ be its finite collection of terms. Choose externally an increasing sequence $(b_n)_{n<\omega}$ in $M$, with $b_0>0$, such that $b_{n+1}>2^{b_n}$ and
\[
 t(u(b_{i_1}),\ldots,u(b_{i_m}))<b_{n+1}
 \quad(t\in\mathcal T,\ i_1<\cdots<i_m\le n).
\]
There are only finitely many values to bound at each stage. Infinite Ramsey thinning, exactly as in the preceding construction, preserves these inequalities and gives the required finite indiscernibility conditions. Compactness followed by taking the Skolem hull yields a countable arithmetic model $\mathcal N\equiv\mathcal M$, with its Ackermann structure $\mathcal H$ and shift $s$. Write $c_i=u(\kappa_i)$ and $D_i=\{x:x\in^{\mathcal H}c_i\}$. Equation~\eqref{I:eq:cofinalterms} gives
\[
 N=\bigcup_{i<\omega}D_i=\bigcup_{i<\omega}[0,\kappa_i)=\bigcup_{i<\omega}[0,\kappa_i],\qquad s(\kappa_i)=\kappa_{i+1}.
\]
The collapse of the preceding subsection gives $\mathcal A\models\mathsf S$ on $D_0$.

\emph{Cardinal transport.} We use the numerical cardinality lemma just proved.

For an $\mathcal A$-set $X$ put $\widehat X=s(X)$. Its ambient members are exactly the members of $X$ in $\mathcal A$, and every ambient subset of $c_0$ has such a representative. In particular the collapsed Kuratowski pair is $K_A(x,y)=s^{-2}(K_H(x,y))$. An ambient graph $G$ on subsets of $c_0$ satisfies $G\subseteq\mathcal P^2(c_0)\subseteq c_2$; hence $s^{-3}(G)\subseteq c_{-1}$ and $s^{-3}(G)\in\mathcal P(c_{-1})\subseteq c_0$. It represents the same graph in $\mathcal A$. Conversely, applying $s^3$ to a collapsed graph recovers the ambient graph. This proves preservation and reflection of injections and bijections. Therefore
\[
 \rho(|X|^A)=\#\widehat X
\]
is an order isomorphism of the cardinal domain $D$ onto $[0,\kappa_0]$. The singleton image has ambient extension $s^{-1}(\{\{x\}:x\in\widehat X\})$, so
\begin{equation}\label{I:eq:unrtransport}
 \rho(T(a))=s^{-1}(\rho(a)).
\end{equation}

\emph{Arithmetic transport.} We use the partial graphs of Definitions~\ref{I:item:editorial-4} and~\ref{I:item:editorial-10}. Disjoint unions commute with $X\mapsto\widehat X$, so $\Add(a,b,c)$ implies $\rho(c)=\rho(a)+\rho(b)$. For multiplication with $b\ne0$, let $\mathcal F$ be a witnessing collapsed family. Its ambient family of extensions is $\mathcal G=s^2(\mathcal F)$, with disjoint blocks of size $\rho(b)$. By \eqref{I:eq:unrtransport},
\[
 \#\mathcal G=s(\rho(|\mathcal F|^A))=s(\rho(T(a)))=\rho(a).
\]
Since $\widehat{\bigcup^A\mathcal F}=\bigcup^H\mathcal G$, we get $\rho(c)=\rho(a)\rho(b)$. The zero case is immediate. Finally $s^2(\mathcal P^A(X))=\mathcal P^H(\widehat X)$, since every ambient subset of $\widehat X$ is represented. Thus if $\operatorname{Exp}_2(a,b)$ holds with witness $X$,
\[
 2^{\rho(a)}=\#\mathcal P^H(\widehat X)
 =s(\rho(|\mathcal P^A(X)|^A))=s(\rho(T(b)))=\rho(b).
\]
The two type corrections in the partial graphs are precisely what cancels the additional shift in these calculations.

Define $\Lambda(d_i(a))=s^i(\rho(a))$. Equation~\eqref{I:eq:unrtransport} gives $\Lambda(d_{i+1}(T(a)))=\Lambda(d_i(a))$. The stage maps are order isomorphisms onto $[0,\kappa_i]$, whose union is $N$. Hence $\Lambda$ is an order isomorphism. Each arithmetic equation in the direct limit is witnessed by a partial graph at a common later stage (Appendix~\ref{I:app:arithmetic}). The preceding calculations and the fact that $s$ is an arithmetic automorphism show that $\Lambda$ preserves all three operations. It preserves zero and one by order, and satisfies $\Lambda f=s^{-1}\Lambda$. We have proved
\[
 (\mathcal N_{\mathcal A},f)\cong(\mathcal N,s^{-1}),\qquad \mathcal N\equiv\mathcal M.
\]
Every unrolling satisfies $\EA$ by Theorem II. If $\EA\nvdash\varphi$, choose $\mathcal M\models\EA+\neg\varphi$ and apply the construction. Its unrolling falsifies $\varphi$, proving the common-theory assertion.
\end{proof}
This argument does not recover an arbitrary prescribed arithmetic model with its given automorphism: we were free to replace the original arithmetic model by an elementarily equivalent one and to choose the shift. Proposition~\ref{I:prop:eva} supplies winding up under the moved-argument hypothesis, but does not establish recovery by unrolling.

\begin{definition}\label{I:def:amenable}
For $\mathcal M\prec_e\mathcal N$, an automorphism $j$ of $\mathcal N$ is \emph{$M$-amenable} if $\Fix(j)=M$ and for every $\mathcal L_1(j)$-formula $\theta(x,\bar p,j)$ with parameters $\bar p\in N$,
\[
\{m\in M:(\mathcal N,j)\models\theta(m,\bar p,j)\}\in\operatorname{SSy}_M(\mathcal N).
\]
\end{definition}
Amenability is invariant under inversion of $j$, since $j^{-1}$ is definable from $j$.
\subsection{Finite Boffa models and cardinal transport}\label{I:ch:boffacard}\index{automorphisms of models of arithmetic}\index{Boffa construction}
The construction is based on Boffa \cite{I:Boffa}.

For the structural results, merely producing a model of finite $\mathsf{NFU}$ is not enough. We want to know which of its cardinals are Cantorian and which subsets of them are represented. The fixed-point interpretation in Section~\ref{I:sec:fixed} suggests starting with an arithmetic automorphism whose fixed points are precisely the desired numerical domain. In contrast to the preceding construction, the shift is now given to us in advance.

The ordinary rank hierarchy of the Ackermann universe supplies the domains. Choosing a moved rank index and orienting the automorphism downwards gives the picture
\[
 V_{j^2(\alpha)}^H\ \subsetneq\ V_{j(\alpha)}^H\ \subsetneq\ V_\alpha^H,
 \qquad V_\alpha^H\xrightarrow{j}V_{j(\alpha)}^H
 \xrightarrow{j}V_{j^2(\alpha)}^H.
\]
The twisted membership relation makes the subsets of the largest domain available as sets of the collapsed universe. The remaining task is to identify its actual cardinal objects, rather than merely attach numerical labels to them. This distinction matters because the second sort of Cantorian arithmetic consists of traces on those very objects. The transport arguments below establish the correspondence at both sorts.

Let $\mathcal M\prec_e \mathcal N\models\mathsf{PA}$ and let $j$ be an automorphism of $\mathcal N$ with $\Fix(j)=M$, a proper initial segment. Such extensions are furnished by Gaifman's theorem, as recalled in \cite[Theorem 1.1]{I:Tehran}. For the second-order realization we use Theorem B of that paper instead. Write $\mathcal H=H(\mathcal N)$ for the Ackermann structure with universe $H$. $\mathsf{PA}$ supplies the ordinary finite set theory with transitive containment, including the rank hierarchy at every internal ordinal. We distinguish arithmetic numbers from their von Neumann ordinal representatives in $H$; cardinalities and rank indices below are expressed as arithmetic numbers. The Ackermann interpretation and all these operations commute with $j$.

Choose $\alpha\in N\setminus M$ and replace $j$ by its inverse if necessary so that $j(\alpha)<\alpha$. Write $D=V_\alpha^H$ and $D'=V_{j(\alpha)}^H$. The finite Boffa structure $\mathcal A$ has domain the external extension of $D$ and predicates
\[
 \Set_A(y)\iff y\subseteq_H D',\qquad
 x\in_A y\iff \Set_A(y)\land j(x)\in_H y.
\]
In particular $D'$ and its power set are accommodated in $D$, since $j(\alpha)+1\le\alpha$. Applying $j^{-1}$ to the power-set containment gives $\mathcal P(D)\subseteq_H j^{-1}(D)$. Proposition~\ref{I:prop:inequality}(a),(b), with $c=D$, automorphism $j^{-1}$ and inclusion as the injection, therefore yields exactly the displayed structure and its negated Infinity axiom. All references to ambient subsets in this subsection mean subsets represented in $H$, not arbitrary external subsets.

For completeness, the typed domains can be taken to be $V_{j^{-i}(\alpha)}$ for $i\in\mathbb Z$. Each contains the power set of the preceding domain: the indices increase strictly, by order preservation. The shift $j^{-1}$ maps each domain onto the next. Typed comprehension follows from Separation in $H$ after restricting quantifiers to the respective domains. Typed extensionality holds for the objects representing subsets of the preceding domain; the other objects are urelements. Lemma~\ref{I:lem:collapsetruth} gives precisely the displayed collapsed predicates. Its finite-order argument applies because all typed linear orderings are ambient finite linear orderings. The pairing predicate is expanded by the two-type Kuratowski definition. Thus $\mathcal A\models\mathsf{S}$ without any assumption of a type-level pairing function.

For an $A$-set $y$, put $\widetilde y=j^{-1}(y)$. Then $\widetilde y\subseteq_H D$, and
\[
 x\in_A y\iff x\in_H\widetilde y\qquad(x\in D).
\]
Conversely every ambient subset $B\subseteq_H D$ has representative $j(B)$ in $A$, because $j(B)\subseteq_H D'$ and $\mathcal P(D')\subseteq_H D$. This is an exact correspondence between sets, not a correspondence between arbitrary external classes.

\begin{lemma}\label{I:item:editorial-51}For $A$-sets $y,z$, equinumerosity in $A$ is equivalent to ambient equinumerosity of $\widetilde y,\widetilde z$.\end{lemma}
\begin{proof}The collapsed singleton and unordered pair are $j(\{x\})$ and $j(\{x,w\})$. Applying these formulae twice gives
\[
 K_A(x,w)=j^2(K_H(x,w)).
\]
For an ambient graph $F$ between subsets of $D$, $j^2(F)$ consists of collapsed pair objects in $D$. Indeed $j^2(F)\subseteq_H\mathcal P^2(D\prime\prime)\subseteq_H D$, where $D\prime\prime=V_{j^2(\alpha)}^H$. Hence $j^3(F)$ is an $A$-set representing exactly that graph. Conversely an $A$-graph has ambient extension consisting of collapsed pairs, and applying $j^{-2}$ to the extension recovers its ambient graph. Functionality, injectivity and surjectivity are preserved because the pairs are injective and the domains and ranges agree under extension. This proves both implications.
\end{proof}
Put $\kappa_H=|D|_H$. The map
\[
 \rho(|y|_A)=|\widetilde y|_H
\]
is therefore well-defined and injective. It maps the entire cardinal domain onto $[0,\kappa_H]^N$: every size in this interval is realized by an ambient subset of $D$, and the extension correspondence represents that subset. It preserves and reflects order by the same graph transport for injections.

\begin{lemma}\label{I:item:editorial-52}On the entire finite cardinal domain, $\rho(T(a))=j(\rho(a))$.\end{lemma}
\begin{proof}Let $a=|y|_A$. The extension of the singleton image of $y$ is $j(\{\{x\}:x\in\widetilde y\})$. Hence
\begin{align*}
 \rho(T(a))&=|j(\{\{x\}:x\in\widetilde y\})|_H\\
 &=j(|\{\{x\}:x\in\widetilde y\}|_H)\\
 &=j(|\widetilde y|_H)=j(\rho(a)).
\end{align*}
\end{proof}
In particular $\rho``\AC(\mathcal A)=M$, since $\kappa_H\ge\alpha$ is above $M$. The fixed cardinals form an initial segment. Proposition~\ref{I:prop:sc} gives Axiom A. Notice that an $A$-set is Cantorian exactly when its ambient size belongs to $M$. It need not have ambient rank in $M$: the collapsed singleton of an object of rank outside $M$ is a counterexample. This distinction will matter for the formulation of Axiom B.

For addition the extension correspondence transports disjoint decompositions in both directions. For multiplication suppose $\mathcal F$ is an $A$-family of disjoint nonempty blocks of size $b$. Its ambient extension $G=\widetilde{\mathcal F}$ consists of the block objects. The ambient family of actual block extensions is $j^{-1}(G)$, so its size is $j^{-1}(\rho(|\mathcal F|_A))$. The union in $A$ has ambient extension the ordinary union of these actual blocks. Thus the defining equation $|\mathcal F|_A=T(a)$ gives exactly $\rho(a)$ blocks of size $\rho(b)$, and
\[
 \rho(c)=\rho(a)\rho(b).
\]
The zero case is immediate. Conversely, if the product is at most $\kappa_H$, choose a subset of $D$ of that size and partition it into the requisite ambient blocks. Applying $j$ to each block gives an ambient family of $A$-sets in $D$, and applying $j$ once more to that family represents it in $A$. This proves reflection as well as preservation. The power set of $y$ in $A$ has extension $j(\mathcal P_H(\widetilde y))$; its ambient size is $j(2^{\rho(a)})$. The type-corrected exponential graph therefore gives $\rho(2^a)=2^{\rho(a)}$ whenever the graph is defined. Conversely if $2^{\rho(a)}\le\kappa_H$, the cardinal with that label exists and satisfies the defining equation. Since $M$ is closed under these operations, all are total on the fixed segment. By the intrinsic compatibility established in Appendix~\ref{I:sec:comparison} (and reflection of the partial graphs), $\rho$ restricts to an arithmetic isomorphism onto $M$ for the transported arithmetic as well.

The label $\rho$ is not itself an ambient membership code. We need an explicit map to the actual objects of $A$ that represent cardinals. Let $D''=V_{j^2(\alpha)}^H$. \begin{definition}[\textit{Cardinal-object map}]\label{I:def:cardmap}
For $k\le |D''|_H$ define the ordinary ambient function
\[
 g(k)=\{z\subseteq_H D'': |z|_H=k\}.
\]
\end{definition}
Its values belong to $D$ because $j^2(\alpha)+2\le\alpha$. It is injective on the stated interval: each family is nonempty, and families of different sizes are disjoint. For $m\in M$, the family $F_m=\{y\subseteq_H D':|y|_H=m\}$ consists exactly of the $A$-sets of transported size $m$. The $A$-cardinal object of that size is $j(F_m)$, by extension transport. Since $j(m)=m$, this is $g(m)$. Hence
\begin{equation}\label{I:eq:cardfixed}
 g(m)=\rho^{-1}(m)\quad(m\in M).
\end{equation}
More generally, for every cardinal object $a$, its ambient extension is the family of subsets of $D'$ of size $j(\rho(a))$. Applying $j$ gives
\begin{equation}\label{I:eq:cardall} a=g(j^2(\rho(a))). \end{equation}
The definition of $g$ uses the ambient parameter $j^2(\alpha)$, but not the automorphism predicate. This is essential for applying ordinary ambient Separation and Replacement.

\begin{theorem}[Reverse cardinal-code transport]\label{I:thm:reversecode}
Let $C=\AC(\mathcal A)$ and $\mathfrak X_C=\{b^A\cap C:b\in A,\ \Set_A(b)\}$, where $b^A$ denotes the extension of $b$. Then
\[
 \{\rho``X:X\in\mathfrak X_C\}=\operatorname{SSy}_M(\mathcal N).
\]
\end{theorem}
\begin{proof}Choose $\beta\in N\setminus M$ with $\beta\le |D''|_H$ (for example the latter size itself). Indeed $j^2(\alpha)\notin M$, since $j$ fixes $M$ pointwise, and $V_{j^2(\alpha)}^H$ contains all ordinals below $j^2(\alpha)$, so its size is at least $j^2(\alpha)$. For an $A$-set $b$, use arithmetic comprehension in $\mathsf{PA}$ on the bounded interval $[0,\beta)$ to code the predicate $g(k)\in_H j^{-1}(b)$. Here $g(k)$ is read as its Ackermann code and its defining graph is an ordinary arithmetic formula. The binary code exists by full induction in $\mathsf{PA}$. Its trace on $M$ is precisely $\rho``(b^A\cap C)$. Urelements give the empty trace.

Conversely let $c\in N$ code a subset of $M$. In $H$ form the set
\[
 B=\{g(k):k<\beta\text{ and the }k\text{-th bit of }c\text{ is }1\}.
\]
The index $k$ is an arithmetic number; the corresponding ordinal can be used as index in $H$. Separation on $D$ using the ordinary definition of $g$ gives this set. It is a subset of $D$. Its representative $b=j(B)$ is an $A$-set. Injectivity of $g$ on the entire interval, not just on $M$, gives
\[
 g(m)\in_A b\iff g(m)\in_H B\iff \operatorname{Bit}(m,c)
 \qquad(m\in M).
\]
This proves the reverse inclusion.\end{proof}
Theorem~\ref{I:thm:reversecode} applies without amenability. In the $\mathsf{NFUB}$ application, amenability will supply the code $c$ for an arbitrary definable trace; the present theorem will then transport it back to the collapsed universe.

The collapse is definable in $(\mathcal N,j)$ with parameter $\alpha$. For each $\mathcal L_{\mathsf{NFU}}$-formula $\varphi$, translate atomic membership and sethood by the displayed collapse definitions, equality by equality, and the primitive pairing predicate by its definitional expansion using the collapsed Kuratowski pair. Relativize all quantifiers to the extension of $D$ and commute with Boolean operations. Induction on formulae gives
\[
 \mathcal A\models\varphi(\bar a)\iff (\mathcal N,j)\models\varphi^*(\bar a,\alpha).
\]
The arithmetic interpretation of ambient membership is Ackermann's binary digit predicate. The translation permits unstratified formulae; it is an ordinary interpretation, not an application of stratified comprehension. All parameters are elements of $N$, including the hierarchy index and its iterates under $j$.

\begin{theorem}[Reverse Axiom B]\label{I:thm:reverseB}
The finite Boffa model of Subsection~\ref{I:ch:boffacard} satisfies Axiom B whenever $j$ is $M$-amenable.
\end{theorem}
\begin{proof}
Fix an arbitrary formula $\varphi(v,\bar p)$ with parameters from $A$. By the translation and the definition of $g$, the class
\[
 W=\{m\in M:(\mathcal N,j)\models\varphi^*(g(m),\bar p,\alpha)\}
\]
is the trace on $M$ of a parametrically definable predicate of $(\mathcal N,j)$. If desired replace the function notation $g(m)$ by an existential quantifier over its defining graph. Amenability gives a code $c\in N$ for $W$. Theorem~\ref{I:thm:reversecode} supplies an $A$-set $b$ whose transported trace is $W$. For every $v\in C$ write $m=\rho(v)$. Then
\begin{align*}
 v\in_A b&\iff g(m)\in_A b\\
 &\iff m\in W\\
 &\iff (\mathcal N,j)\models\varphi^*(g(m),\bar p,\alpha)\\
 &\iff \mathcal A\models\varphi(v,\bar p).
\end{align*}
This is the required instance of Axiom B. The formula and parameters were arbitrary.
\end{proof}

The restriction to Cantorian cardinals is essential. A Cantorian set need not have ambient rank in $M$; even a singleton of a high-rank object is Cantorian. Amenability codes predicates on $M$, and the map $g$ identifies that domain with the cardinal objects, not with the class of all small-cardinality sets.

\begin{theorem}[Finite Boffa realization]\label{I:thm:boffarealization}
Suppose $\mathcal M\prec_e\mathcal N\models\mathsf{PA}$ and $j\in\operatorname{Aut}(\mathcal N)$ satisfies $\Fix(j)=M\subsetneq N$. Then there is $\mathcal A\models \mathsf{S}_{\mathsf{A}}$ with
\[
\mathcal C(\mathcal A)\cong(\mathcal M,\operatorname{SSy}_M(\mathcal N)).
\]
If $j$ is $M$-amenable, then $\mathcal A\models \mathsf{S}_{\mathsf{B}}$. If $N$ is countable, so is $A$.
\end{theorem}
\begin{proof}Use the collapse of Subsection~\ref{I:ch:boffacard}, its arithmetic isomorphism $\rho\restriction\AC(\mathcal A)$ and Theorem~\ref{I:thm:reversecode}. The additional assertion follows from Theorem~\ref{I:thm:reverseB}. The domain of the collapse is a subset of $N$.
\end{proof}

\section{The Cantorian extensions of finite $\mathsf{NFU}$}\label{I:sec:extensions}\index{Peano arithmetic}\index{full second-order arithmetic}\index{arithmetic!Cantorian}\index{Cantorian extensions}

We now combine the forward and reverse constructions with the results on arithmetic automorphisms from my earlier papers. The objective is to characterize the arithmetic structures arising from the Cantorian extensions, rather than merely compare consistency strengths. There are four stages.
\begin{enumerate}[label=\textup{Stage \arabic*.},leftmargin=*]
\item \emph{Finite $\mathsf{NFUA}$.} Axiom A makes the fixed points of the unrolling automorphism an initial segment. The arithmetic fixed-point and relative standard system theorems of \cite{I:Tehran}, together with the trace theorem and the finite Boffa realization, give the characterizations in terms of $\mathsf{PA}$ and $\mathsf{ACA}_0$ (Theorem~\ref{I:item:editorial-54} and its consequences).
\item \emph{Finite $\mathsf{ZF}$.} The Ackermann interpretation and its converse convert the first-order characterization into one of finite set theory with transitive containment. The canonical identification with the Cantorian part of the Zermelian structure is established below. No further construction of a model of $\mathsf{NFU}$ is needed.
\item \emph{Finite $\mathsf{NFUB}$.} In the forward direction we interpret second-order formulae using Cantorian cardinals and representatives of traces; Axiom B then supplies full comprehension (Theorem~\ref{I:thm:nfubforward}). In the reverse direction, amenable automorphisms furnished by \cite{I:Tehran} realize countable models of $\mathsf Z_2$ with full dependent choice (Theorem~\ref{I:thm:nfubrealization}).
\item \emph{Equiconsistency and the realization problem.} The ramified analytical hierarchy suffices to obtain equiconsistency with $\mathsf Z_2$ (Corollary~\ref{I:item:editorial-56}), but does not show that every countable model of $\mathsf Z_2$ is realizable. Section~\ref{I:sec:cdc} addresses a related, more precise characterization by imposing a corresponding dependent-choice scheme on the finite $\mathsf{NFUB}$ models.
\end{enumerate}

\subsection{Finite $\mathsf{NFUA}$ and finite $\mathsf{ZF}$}

Under Axiom A the fixed points of the associated arithmetic automorphism form an initial segment, and conversely. The results on such fixed sets in \cite{I:Tehran} explain the appearance of $\mathsf{PA}$ and $\mathsf{ACA}_0$. The connection with finite $\mathsf{ZF}$ then follows from the Ackermann interpretation and its converse, rather than from a separate $\mathsf{NFU}$ construction.

\begin{theorem}[Cantorian arithmetic of finite $\mathsf{NFUA}$]\label{I:item:editorial-54}
For every $\mathcal A\models \mathsf{S}_{\mathsf{A}}$, $\mathcal C(\mathcal A)\models\mathsf{ACA}_0$. Conversely every countable model of $\mathsf{ACA}_0$ is isomorphic to $\mathcal C(\mathcal A)$ for some countable $\mathcal A\models \mathsf{S}_{\mathsf{A}}$.
\end{theorem}
\begin{proof}Let $(\mathcal N,f)$ be the arithmetic unrolling. By Axiom A and Proposition~\ref{I:prop:fixedidentities},
\[
 I=d_0[\AC(\mathcal A)]=\Fix(f)=I_{\rm fix}(f)\subsetneq N.
\]
Theorem A of \cite{I:Tehran} and Theorem~\ref{I:thm:generaltrace} give
\[
 \mathcal C(\mathcal A)\cong (\mathcal I,\operatorname{SSy}_I(\mathcal N))\models\mathsf{ACA}_0,
\]
where $\mathcal I$ is the induced arithmetic on $I$.
Conversely, for a countable $(\mathcal M,\mathfrak X)\models\mathsf{ACA}_0$, Theorem B of \cite{I:Tehran} supplies $\mathcal M\prec_e\mathcal N$ and $j\in\operatorname{Aut}(\mathcal N)$ with
\[
 \Fix(j)=M\subsetneq N,\qquad \operatorname{SSy}_M(\mathcal N)=\mathfrak X.
\]
If necessary, restrict to a countable elementary substructure of $(\mathcal N,j)$ containing $M$, a moved element and a code for each member of $\mathfrak X$. The fixed set and relative standard system are unchanged, by elementarity and the retained codes. Theorem~\ref{I:thm:boffarealization} yields a countable $\mathcal A\models \mathsf{S}_{\mathsf{A}}$ with $\mathcal C(\mathcal A)\cong(\mathcal M,\mathfrak X)$.
\end{proof}
In particular the $\mathcal L_1$-reduct satisfies $\mathsf{SuperExp}$, since $\mathsf{PA}$ proves totality of $J$.

\begin{corollary}\label{I:item:editorial-53}The first-order Cantorian arithmetic structures of countable models of $\mathsf{S}_{\mathsf{A}}$ are precisely, up to isomorphism, the countable models of $\mathsf{PA}$.\end{corollary}
\begin{proof}Extraction follows from Theorem~\ref{I:item:editorial-54}. Conversely, for countable $\mathcal M\models\mathsf{PA}$, apply that theorem to $(\mathcal M,\operatorname{Def}(\mathcal M))\models\mathsf{ACA}_0$, where $\operatorname{Def}(\mathcal M)$ consists of the parametrically definable subsets of $M$. Substitution of the definitions of the set parameters reduces arithmetic comprehension and induction to instances in $\mathcal M$.\end{proof}
The $\mathsf{NFU}$ constructions of Theorems~\ref{I:thm:generaltrace} and \ref{I:thm:boffarealization}, combined with the arithmetic Theorems A and B of \cite{I:Tehran}, refine the complete-theory characterization of \cite[Theorem 5.1]{I:Tehran} to realization of the structures themselves and yield its Corollary 5.1.1.

Write $\mathsf{ZF}^{-\infty}+\mathsf{TC}$ for $\mathsf{ZF}$ with Infinity replaced by its negation and with the axiom that every set is contained in a transitive set. The definitional equivalence with $\mathsf{PA}$ is Kaye and Wong \cite[Theorem 6.6]{I:KayeWong}. Transitive containment is not provable in finite $\mathsf{ZF}$ (\cite[Theorem 5.5]{I:KayeWong}).

For a model $\mathcal A$ of finite $\mathsf{NFUA}$ define $\mathcal H_C(\mathcal A)=H(\AC(\mathcal A))$ by Ackermann membership on its Cantorian arithmetic. Theorem~\ref{I:item:editorial-54} and the definitional equivalence give
\[
 \mathcal H_C(\mathcal A)\models\mathsf{ZF}^{-\infty}+\mathsf{TC}.
\]
\begin{proposition}[Canonical identification of Cantorian membership structures]\label{I:prop:cantorian-membership}\index{Cantorian part of the Zermelian structure}\index{Ackermann membership!canonical identification}
Let $\mathcal A\models\mathsf S_{\mathsf A}$, and let $CZ^{\mathcal A}$ denote the restriction of $(Z,E)$ to the fixed points of singleton lifting $\tau$. Then there are canonical membership isomorphisms
\[
 CZ^{\mathcal A}\cong (\Fix(j),\in^{\mathcal M_{\mathcal A}})
 \cong H(\Fix(f))\cong \mathcal H_C(\mathcal A).
\]
Moreover, $\Fix(j)$ is transitive in $\mathcal M_{\mathcal A}$.
\end{proposition}
\begin{proof}
Write $\mathcal M=\mathcal M_{\mathcal A}$ and identify its ordinals with the arithmetic unrolling via $\Lambda$. Put $C=\Fix(f)=I_{\rm fix}(f)$, a model of $\PA$ by Theorem~\ref{I:item:editorial-54}. By injectivity of $e_n$, the equality $j(e_n(z))=e_n(z)$ is equivalent to $\tau(z)=z$; in that case $e_n(z)=e_0(z)$. Thus $e_0$ gives the first isomorphism.

We use the following coding observation. Every ambient subset of an ordinal $h\in C$ has a unique binary code below $2^h$, by Lemma~\ref{I:item:editorial-42} (truncate the code if necessary). This code belongs to $C$ by initiality and exponential closure. Conversely every such code determines an ambient subset by bounded Separation. The same holds for relations on bounded ordinal domains, using rectangular numerical indices, and hence for graphs of maps between such domains. The numerical indexing maps and their inverses have ambient graphs by bounded Separation, using the bounded arithmetic translations of Subsection~\ref{I:ch:ambientarith}. In particular, internal well-foundedness of a relation on $h$ is equivalent to well-foundedness with respect to subsets coded in $C$.

Let $a\in\Fix(j)$ and let $u$ be its least transitive container as an element (Corollary~\ref{I:item:editorial-29}). Uniqueness gives $j(u)=u$. By Proposition~\ref{I:prop:ordcard}, choose an ambient bijection $g:h\to u$ from the unique equinumerous ordinal. Uniqueness gives $j(h)=h$, so $h\in C$. Transport membership on $u$ to a relation $R$ on $h$ via $g$. It is extensional by transitivity and internally well-founded by Foundation and bounded Separation. Its binary code belongs to $C$ by the coding observation.

Within $C$, perform finite well-founded recursion on $R$, assigning to each node $k$ the number $q(k)$ whose binary support is precisely the set of values $q(i)$ for $iRk$. This recursion is available in $\PA$: successively remove minimal nodes of the remaining finite relation and assign their codes using finite sums of distinct powers of two. Induction on the resulting topological enumeration proves existence and uniqueness. Extensionality implies injectivity: by induction on the maximum of the two positions in that enumeration, equality of codes implies equality of predecessor sets (all predecessor positions are earlier), and hence equality of nodes. Thus $q$ is an isomorphism onto an Ackermann-transitive coded set. Define $\theta(a)=q(g^{-1}(a))$.

Changing the enumeration does not change the result: the transition bijection has a code in $C$, and uniqueness of the recursion there gives agreement. More generally, for an inclusion of transitive containers of cardinalities in $C$, the transported inclusion has a code in $C$ and the smaller relation is downward closed in the larger. Restriction of the recursion therefore gives agreement. Two such containers can be compared in their union, whose cardinality is bounded by the sum of their cardinalities and thus belongs to $C$. Applying this to the containers of any two fixed objects shows that $\theta$ preserves and reflects equality and membership.

Also $g^{-1}\circ j(g)$ is an ambient permutation of $h$ (all ordinals below $h$ are fixed). Its code belongs to $C$, and it preserves $R$. Uniqueness and injectivity of $q$ imply that this permutation is the identity. Hence every member of $u$ is fixed, proving transitivity of $\Fix(j)$.

For surjectivity let $c\in C$. In $C$ form the least Ackermann-transitive container of $c$ as an element, by intersecting the coded downward-closed subsets of $[0,c+1)$ containing $c$. This is possible in $\PA$, since $xE_{\rm Ack}y$ implies $x<y$. Enumerate this container by an ordinal $h\in C$, transport its membership relation to $h$, and mark the index corresponding to $c$. The resulting coded relation is well-founded, extensional and topped in $C$. Realize it as an ambient relation on $h$ by the coding observation; all three properties transfer, including toppedness because every ambient subset of $h$ has a code in $C$.

Choose a common stage $Z_n$ containing the ordinal $h$ and the relation code in the ambient membership sense. Represent $h$ by a topped ordinal presentation, and pull the relation back to the immediate-predecessor carrier $X$ of its top, as in the proof of Proposition~\ref{I:item:editorial-30}. Every internal subset of $X$ corresponds to an ambient subset of $h$ by Lemma~\ref{I:lem:local} and membership end extension. Hence the pulled-back relation is internally well-founded and topped, and extensionality transfers by the bijection. Mark the node corresponding to $c$. Let $z$ be the resulting presentation type. The component construction identifies its carrier with the least transitive container of $e_n(z)$, by the proof of Corollary~\ref{I:item:editorial-29}. The cardinal of $X$ has image $h$ under $d_n$, by the ordinal-label formula. Since $h$ is fixed and $d_n$ is injective, that cardinal is Cantorian. Axiom A makes $X$ strongly Cantorian, so the singleton map is an internal isomorphism of the presentation with its lift. Thus $\tau(z)=z$ and $a=e_n(z)$ is fixed. The original numerical labels on the decoded container satisfy the Ackermann recursion, so uniqueness gives $\theta(a)=c$.

Finally $d_0$ identifies Cantorian arithmetic with $C$ and preserves binary membership, giving the last isomorphism. All recursions above take place in $C$; no external well-foundedness or unrestricted recursion in $\mathcal M$ is needed.
\end{proof}

Conversely every countable model of this finite set theory corresponds, by the definitional equivalence (up to the canonical definable isomorphisms), to a countable model $\mathcal M$ of $\mathsf{PA}$. Realize $\mathcal M$ as Cantorian arithmetic by Corollary~\ref{I:item:editorial-53} and transport the Ackermann relation. By Proposition~\ref{I:prop:cantorian-membership}, the same characterization holds for $CZ^{\mathcal A}$. This proves the countable-model characterization and, by taking countable models of completions, the complete-theory characterization. No further consistency construction is needed. In this finite $\mathsf{ZF}$ theory, full Separation on the power set of a transitive container gives the intersection of all its transitive subsets containing the given set as an element. This is the least transitive container globally, since intersecting any other container with the original one gives a candidate. Containment as a subset is equivalent by Pairing and Union. This argument does not supply internally indexed hierarchy levels in the weaker Zermelian unrolling.

\subsection{Finite $\mathsf{NFUB}$}

Axiom B extends comprehension on the Cantorian cardinals to arbitrary formulae, including unstratified ones. To see why this gives full second-order comprehension, think of a second-order variable as a set representative, with two representatives identified whenever they have the same Cantorian trace. Quantification over the second sort can then be translated into quantification over representatives. Axiom B supplies the trace defined by the translated formula. The reverse direction uses amenability to obtain the corresponding traces in the arithmetic model before transporting them into $\mathsf{NFU}$. These are different arguments, and neither requires us to infer amenability of the canonical forward automorphism from Axiom B.

Axiom B is the scheme of Definition~\ref{I:def:extensions}, with arbitrary ambient parameters. Taking $\varphi(a)\equiv a=a$ gives a set whose trace is the entire Cantorian domain, not necessarily a set whose extension equals that domain. The restriction to cardinal objects is essential (Proposition~\ref{I:prop:russelltrace}).

Let $\mathcal A\models\mathsf{S}_{\mathsf{B}}$ and put
\[
 C=\AC(\mathcal A)=\SC(\mathcal A),\qquad \mathfrak X_C=\{b^A\cap C:b\in A,\ \Set_A(b)\}.
\]
Write $\mathcal C(\mathcal A)=(C,\mathfrak X_C)$ with the transported arithmetic operations of Subsection~\ref{I:sec:fixed}. All sets and classes in this definition are understood externally. By the finite $\mathsf{NFUA}$ results, $C$ is a proper initial segment of the finite-cardinal ordering and is a model of $\mathsf{PA}$. Theorem~\ref{I:thm:generaltrace} identifies the second sort with the relative standard system of the arithmetic unrolling. 

Represent a second-order object by an arbitrary $A$-set $b$. Urelements can be omitted, since their empty traces have a set representative. Define
\[
 b\equiv_C c\quad\Longleftrightarrow\quad
 \forall a\in C\;(a\in_A b\leftrightarrow a\in_A c).
\]
This is a definable equivalence relation, with quotient naturally in bijection with $\mathfrak X_C$. It is not claimed to be an $\mathsf{NFU}$ set-coded relation. The first sort is the definable class of Cantorian cardinal objects. Arithmetic functions are interpreted by the definable graphs of Lemma~\ref{I:lem:fixedgraph}, which are total and functional on $C$. The cross-sort membership predicate is simply $a\in_A b$.

\begin{lemma}[Translation of formulae]\label{I:lem:nfubtranslation}
For each standard second-order arithmetic formula $\psi(\bar n,\bar X)$ there is an $\mathsf{NFU}$ formula $\psi^\dagger(\bar n,\bar b)$ such that, for $\bar n$ in $C$ and set representatives $\bar b$ of $\bar X$,
\[
 \mathcal C(\mathcal A)\models\psi(\bar n,\bar X)
 \quad\Longleftrightarrow\quad \mathcal A\models\psi^\dagger(\bar n,\bar b).
\]
The translation is invariant under replacement of any representative by an equivalent one.
\end{lemma}
\begin{proof}
First relationalize arithmetic terms using the graphs of the operations, with intermediate values restricted to $C$. Existence and uniqueness of these values follow from totality and functionality on $C$. Numerical equality and order use the cardinal equality and order. Set equality is replaced by $\equiv_C$ and membership by the cross-sort predicate above. Negation and conjunction commute with translation. For a numerical existential quantifier use $\exists a(a\in C\land\cdots)$; for a set existential quantifier use $\exists b(\Set(b)\land\cdots)$. Every second-order object has a set representative, and every set representative determines a second-order object. These two facts prove both implications at the set quantifier step. The numerical quantifier step follows from the definition of the first sort. External induction on the formula proves the assertion and invariance. 
\end{proof}

\begin{theorem}[Forward finite $\mathsf{NFUB}$ theorem]\label{I:thm:nfubforward}
Every model $\mathcal A\models\mathsf{S}_{\mathsf{B}}$ satisfies
\[
 \mathcal C(\mathcal A)\models \mathsf{Z}_2.
\]
\end{theorem}
\begin{proof}
The numerical axioms follow from the finite $\mathsf{NFUA}$ theorem. For any formula $\psi(n,\bar a,\bar X)$ choose set representatives $\bar b$. Apply Axiom B to $\psi^\dagger(n,\bar a,\bar b)$ to obtain a set $d$. For every $n\in C$,
\[
 n\in d^A\cap C\iff \mathcal A\models\psi^\dagger(n,\bar a,\bar b)
 \iff\mathcal C(\mathcal A)\models\psi(n,\bar a,\bar X).
\]
Thus $d^A\cap C$ witnesses the comprehension instance, including instances with arbitrary second-order quantifiers.

For induction, every nonempty represented trace has a least element: intersect its representative with the set of all cardinal objects by stratified comprehension. The resulting nonempty set of cardinals has a least member by the finite-order theorem. If the trace contains $a\in C$, this least member is at most $a$, hence belongs to $C$ by initiality. Apply this fact to the comprehension set of counterexamples to any induction instance. If zero satisfies the predicate and the predicate is successor closed, a least counterexample cannot be zero, and its predecessor is in $C$ and satisfies the predicate, a contradiction. This proves full induction (and in particular the set induction axiom of $\mathsf{Z}_2$).
\end{proof}

\begin{corollary}[Induction with ambient parameters]\label{I:cor:ambientind}
For each $\mathcal L_{\mathsf{NFU}}$-formula $\eta(n,\bar p)$, with arbitrary ambient parameters, induction on $C$ holds for $\eta$.
\end{corollary}
\begin{proof}
Apply Axiom B to $\neg\eta$ and use the least-trace argument just given. This does not imply induction on the entire cardinal domain for unstratified formulae.
\end{proof}

Unlike the extraction theorem for amenable automorphisms (\cite[Theorem D]{I:Tehran}), this proof uses Axiom B directly. The trace identity of Theorem~\ref{I:thm:generaltrace} alone does not establish amenability of the unrolling automorphism. Nor does the argument establish dependent choice.

\begin{lemma}[Countable arithmetic realization]\label{I:ch:nfubreverse} Every countable model $(\mathcal M,\mathfrak X)$ of $\mathsf{Z}_2+\Pi^1_\infty\text{-}\mathsf{DC}$ admits a countable proper elementary end extension $\mathcal N$ with an $M$-amenable automorphism $j$ and $\operatorname{SSy}_M(\mathcal N)=\mathfrak X$.\end{lemma}
\begin{proof}
We use Theorem C of \cite{I:Tehran}, Section 4.1. If $(\mathcal M,\mathfrak X)$ is a countable model of $\mathsf{Z}_2+\Pi^1_\infty\text{-}\mathsf{DC}$, there is a proper elementary end extension $\mathcal N$ of $\mathcal M$ with an automorphism $j$ such that
\[
 \Fix(j)=M,\qquad \operatorname{SSy}_M(\mathcal N)=\mathfrak X,
\]
and for every formula $\theta(v,\bar p,j)$ of arithmetic with the automorphism predicate and arbitrary parameters from $N$,
\[
 \{m\in M:(\mathcal N,j)\models\theta(m,\bar p,j)\}
 \in\operatorname{SSy}_M(\mathcal N).
\]
This is $M$-amenability (Definition~\ref{I:def:amenable}).  

Since $\mathcal M\models\mathsf{PA}$ and the extension is elementary, $\mathcal N\models\mathsf{PA}$. If necessary take a countable elementary substructure of $(\mathcal N,j)$ containing $M$, a moved element, and one code for each member of $\mathfrak X$. It remains an end extension of $M$, its fixed points are exactly $M$, and its relative standard system is unchanged. Amenability is preserved because truth of each expanded formula with parameters in the substructure is preserved by elementarity. Thus we may work with countable $N$.
\end{proof}

\begin{theorem}[Countable realization for finite $\mathsf{NFUB}$]\label{I:thm:nfubrealization}
For every countable model $(\mathcal M,\mathfrak X)$ of $\mathsf{Z}_2+\Pi^1_\infty\text{-}\mathsf{DC}$ there is a countable $\mathcal A\models\mathsf{S}_{\mathsf{B}}$ such that
\[
 \mathcal C(\mathcal A)\cong(\mathcal M,\mathfrak X).
\]
\end{theorem}
\begin{proof}
Apply Lemma~\ref{I:ch:nfubreverse}, and Theorem~\ref{I:thm:boffarealization}. Since $\operatorname{SSy}_M(\mathcal N)=\mathfrak X$, the conclusion follows.
\end{proof}

Let $\mathcal K_B$ be the class, up to isomorphism, of the two-sorted Cantorian structures of countable finite $\mathsf{NFUB}$ models. Theorems~\ref{I:thm:nfubforward} and \ref{I:thm:nfubrealization} yield
\[
 \operatorname{Mod}_{\aleph_0}(\mathsf{Z}_2+\Pi^1_\infty\text{-}\mathsf{DC})/{\cong}
 \ \subseteq\ \mathcal K_B
 \ \subseteq\ \operatorname{Mod}_{\aleph_0}(\mathsf{Z}_2)/{\cong}.
\]
Neither inclusion is asserted to be strict. The asymmetry reflects that between Theorems C and D of \cite{I:Tehran}. Whether dependent choice can be added to the conclusion of Theorem D is not settled here.

\begin{corollary}[{\cite[Theorem 5.2]{I:Tehran}}]\label{I:item:editorial-56}
The theories $\mathsf{S}_{\mathsf{B}}$ and $\mathsf{Z}_2$ are equiconsistent.
\end{corollary}
\begin{proof}
Theorem~\ref{I:thm:nfubforward} gives $\Con(\mathsf{S}_{\mathsf{B}})\Rightarrow\Con(\mathsf{Z}_2)$. In the other direction, the ramified analytical hierarchy (see \cite[before Theorem 4.1]{I:Tehran}) and Theorem~\ref{I:thm:nfubrealization} give
\[
 \Con(\mathsf{Z}_2)\Longrightarrow\Con(\mathsf{Z}_2+\Pi^1_\infty\text{-}\mathsf{DC})
 \Longrightarrow\Con(\mathsf{S}_{\mathsf{B}}).
\]
The second implication uses completeness and downward L\"owenheim--Skolem.
\end{proof}
The ramified hierarchy argument establishes equiconsistency, not realization of arbitrary models of $\mathsf{Z}_2$.

\section{Cantorian dependent choice}\label{I:sec:cdc}\index{full second-order arithmetic}\index{Cantorian dependent choice}

The difference between comprehension and dependent choice is especially important here. Comprehension supplies a set defined by a formula; dependent choice must supply an entire sequence of successive witnesses to a total relation. Even if each individual transition has a witness, it does not follow that the sequence of witnesses is represented in the second-order domain.

The Cantorian version concerns transitions on represented traces and allows arbitrary parameters from the ambient $\mathsf{NFU}$ model. Consequently, identifying the two sorts of the prescribed arithmetic is not enough: the realization must also transfer transitions defined using these additional parameters.

Our strategy is to arrange for dependent choice to hold in an expansion of the prescribed second-order arithmetic in which the eventual $\mathsf{NFU}$ model can be uniformly interpreted. The arithmetic construction is that of \cite[Theorem C, Stages 1 and 2]{I:Tehran}; the additional work concerns preservation and transfer of dependent choice. We proceed as follows.
\begin{enumerate}[label=\textup{Stage \arabic*.},leftmargin=*]
\item \emph{Generic expansion.} Starting with a countable model $(\mathcal M,\mathfrak X)$ of $\mathsf Z_2+\Pi^1_\infty\text{-}\mathsf{DC}$, construct a generic ultrafilter $\mathcal U$ on the represented subsets of its numerical domain. Neither ground sort is enlarged; the forcing relation allows us to analyze formulae involving the new predicate (Lemma~\ref{I:lem:ivforcing}).
\item \emph{Preservation of dependent choice.} The diagonal refinement lemma allows us to find a single condition stronger than every condition in a represented descending sequence. This is the key to preserving full comprehension and dependent choice in the expanded language, rather than merely in the original language (Theorem~\ref{I:thm:ivpreserve}).
\item \emph{Construction of the iterated ultrapower.} Using the dimensional approach of \cite{I:EKM}, represent elements by functions on tuples indexed by internally finite supports. Coherence of the ultrafilter powers permits comparison on a common support, and the resulting quotient satisfies the arithmetic truth lemma (Lemmas~\ref{I:lem:ivcoherence} and~\ref{I:lem:ivlos}). The internally finite supports are essential to the uniform presentation used below.
\item \emph{The shift automorphism.} Translation of supports induces an automorphism $j$ of the resulting arithmetic extension $\mathcal N$. Its fixed points are exactly $M$, its relative standard system over $M$ is $\mathfrak X$, and it is $M$-amenable (Theorems~\ref{I:thm:ivshift} and~\ref{I:thm:ivssy}). These are the hypotheses needed for the finite Boffa realization.
\item \emph{Interpreting the finite model.} Apply the finite Boffa construction to $(\mathcal N,j)$. The uniform quotient presentation in the expanded ground structure allows us to interpret the resulting $\mathsf{NFU}$ model, including arbitrary parameters, rather than merely its Cantorian arithmetic.
\item \emph{Transferring dependent choice.} Translate a total transition on Cantorian traces into a total transition on the ground second sort, using codes for the ambient parameters. Dependent choice in the expanded language supplies a represented sequence, which the trace correspondence transports back to the finite model.
\item \emph{The characterization.} Combine this realization with the forward extraction of dependent choice to obtain Theorem~\ref{I:thm:ivmain}. The question of whether amenability alone implies full dependent choice (\cite[Section 5.3, Question 2]{I:Tehran}) is not addressed by this construction.
\end{enumerate}

The following diagram summarizes the reverse construction. The right-hand arrow records the recovery of the original two-sorted structure, not an inverse to the iterated ultrapower construction.
\[
\begin{tikzcd}[row sep=large,column sep=large]
(\mathcal M,\mathfrak X) \arrow[d,"\text{generic expansion}"'] & \\
\mathcal M_{\mathcal U} \arrow[d,"\text{iterated ultrapower}"'] & \\
(\mathcal N,j) \arrow[d,"\text{finite Boffa construction}"'] & \\
\mathcal A\models\mathsf S_{\mathsf B}+\CDC
 \arrow[r,"\text{Cantorian arithmetic}"'{yshift=-4pt}] & \mathcal C(\mathcal A)\arrow[uuul,"\cong" description,dashed,bend right=35] 
\end{tikzcd}
\]
Here the dashed arrow is understood as the isomorphism with $(\mathcal M,\mathfrak X)$; the expansion retains both ground sorts. The preservation of dependent choice in the expanded language is what permits the last model to satisfy $\CDC$.

\subsection{Preservation under generic ultrafilter forcing}

The forcing is designed to decide which represented subsets of the numerical domain belong to the ultrafilter, without adding new objects to either ground sort. A condition is an unbounded represented set. A stronger condition is almost contained in it, in the sense that the difference is bounded. To preserve dependent choice, we must do more than decide individual formulae: we must arrange that a represented sequence of choices can be made simultaneously compatible with a single condition. The diagonal refinement argument below is the device that makes this possible.

For the reverse construction in this section, fix a countable model $(\mathcal M,\mathfrak X)$ of $\mathsf{Z}_2+\Pi^1_\infty\text{-}\mathsf{DC}$. Numerical tuples, functions and sequences of sets are coded in the usual arithmetic manner. All finite sequences in the ground structure are internally finite unless otherwise specified.

\begin{definition}\label{I:def:ivforcing}
Put $\mathbb P=\{p\in\mathfrak X:p\text{ is unbounded in }M\}$ and order it by $q\le p$ iff $q\subseteq^*p$, where $\subseteq^*$ denotes \emph{inclusion modulo a bounded set}. A \emph{generic filter} is a nonempty upward closed, downward directed subclass of $\mathbb P$ meeting every parametrically definable dense subclass of $\mathbb P$ in $(\mathcal M,\mathfrak X)$.
\end{definition}
Countability gives such a filter $G$ by an external descending sequence meeting the dense classes in turn. Put $\mathcal U=\{X\in\mathfrak X:\exists p\in G\ (p\subseteq^*X)\}$. This is an ultrafilter: for each $X$, the conditions almost contained in $X$ or its complement are dense. Directedness gives closure under intersections, and no bounded set belongs to $\mathcal U$. Write $\mathcal M_{\mathcal U}=(\mathcal M,\mathfrak X,\mathcal U)$ and $\mathcal L_2(\mathcal U)$ for its language.

\begin{lemma}[{Cf. \cite[Lemmas C.1--C.2]{I:Tehran}}]\label{I:lem:ivforcing}For each fixed formula of $\mathcal L_2(\mathcal U)$, forcing is definable in the ground structure, is monotone, and satisfies
\begin{align}
p\Vdash\varphi&\iff\forall q\le p\ \exists r\le q\ (r\Vdash\varphi),\label{I:eq:ivdensity}\\
p\Vdash\forall v\,\varphi(v)&\iff\forall v\ (p\Vdash\varphi(v)),\label{I:eq:ivuniv}\\
\mathcal M_{\mathcal U}\models\varphi&\iff\exists p\in G\ (p\Vdash\varphi).\label{I:eq:ivtruth}
\end{align}
Parameters may belong to either ground sort.
\end{lemma}
\begin{proof}For ground atomic formulae use ground truth; put $p\Vdash\mathcal U(X)$ iff $p\subseteq^*X$. The remaining clauses are
\begin{align*}
p\Vdash\varphi\land\psi&\iff p\Vdash\varphi\ \land\ p\Vdash\psi,\\
p\Vdash\neg\varphi&\iff\forall q\le p\ (q\not\Vdash\varphi),\\
p\Vdash\exists v\,\varphi(v)&\iff\forall q\le p\ \exists r\le q\ \exists v\ (r\Vdash\varphi(v)).
\end{align*}
Definability and monotonicity follow by external induction on formulae. In particular forcing is invariant under bounded symmetric difference. For \eqref{I:eq:ivdensity}, the only nontrivial atomic case is $\mathcal U(X)$: if $p\not\subseteq^*X$, then $p\setminus X$ is a condition no extension of which forces $\mathcal U(X)$. Conjunction follows by induction, negation by incompatibility of opposite decisions, and the existential case by its defining clause. Equation \eqref{I:eq:ivuniv} follows by negation and \eqref{I:eq:ivdensity}.

For \eqref{I:eq:ivtruth}, induct on formulae. The atomic and conjunction cases follow from the definition and directedness. Decisions of any formula are dense, since either an extension forces it or the condition forces its negation. This proves the negation step. For the existential step, if $p\in G$ forces an existential assertion, conditions below $p$ forcing a particular witness are dense below $p$. Adjoining the conditions incompatible with $p$ gives a definable dense class in $\mathbb P$ (compatibility means unbounded intersection). Genericity supplies a witness condition in $G$. Conversely a condition forcing an instance forces the existential assertion. Both sorts are unchanged.
\end{proof}

\begin{lemma}[{Diagonal refinement; cf. \cite[Lemma C.3]{I:Tehran}}]\label{I:lem:ivpseudo}If a member of $\mathfrak X$ codes a sequence $(P_i)_{i\in M}$ of conditions with $P_{i+1}\le P_i$, there is $Q\in\mathbb P$ with $Q\le P_i$ for all $i\in M$.
\end{lemma}
\begin{proof}Put $B_n=\bigcap_{i\le n}P_i$. Induction gives $P_n\subseteq^* B_n$, so $B_n$ is unbounded. By arithmetic recursion relative to the coded sequence, choose $q_0=\min B_0$ and $q_{n+1}=\min(B_{n+1}\setminus[0,q_n])$. The range $Q$ belongs to $\mathfrak X$ and is unbounded since $q_n\ge n$. For $n\ge i$, $q_n\in B_n\subseteq P_i$, so $Q\setminus P_i\subseteq[0,q_i)$.
\end{proof}

The following strengthens the comprehension preservation theorem of \cite[Lemma C.4]{I:Tehran}. We include the comprehension argument since the same refinement method is used for dependent choice.
\begin{theorem}\label{I:thm:ivpreserve}The expansion $\mathcal M_{\mathcal U}$ satisfies full comprehension and full dependent choice in $\mathcal L_2(\mathcal U)$, with arbitrary parameters.
\end{theorem}
\begin{proof}Fix $\varphi(n)$ in the expanded language and $p\in\mathbb P$. Ground dependent choice, applied to states consisting of an index and a condition, gives a coded sequence $P_0=p$, $P_{n+1}\le P_n$, with $P_{n+1}$ deciding $\varphi(n)$. Such states are coded by columns of sets; a total relation on admissible states is extended to all sets by sending inadmissible states to a fixed admissible state. By Lemma~\ref{I:lem:ivpseudo} choose $Q\le P_n$ for all $n$. Ground comprehension gives $X=\{n:P_{n+1}\Vdash\varphi(n)\}$. Monotonicity and \eqref{I:eq:ivuniv} give $Q\Vdash\forall n(n\in X\leftrightarrow\varphi(n))$. The conditions forcing a comprehension witness are definable and dense. Apply \eqref{I:eq:ivtruth}. Expanded induction follows by comprehension and set induction.

Now suppose $\mathcal M_{\mathcal U}\models\forall X\exists Y\,\theta(X,Y)$ and fix $X_0\in\mathfrak X$. By \eqref{I:eq:ivtruth} choose $p\in G$ forcing the premise. By monotonicity, \eqref{I:eq:ivuniv}, and the existential forcing clause, for every $q\le p$ and $X\in\mathfrak X$ there are $r\le q$ and $Y\in\mathfrak X$ with $r\Vdash\theta(X,Y)$. Apply ground dependent choice to the definable transition
\[
(q,X)\longmapsto(r,Y)\quad\iff\quad r\le q\le p\ \land\ r\Vdash\theta(X,Y),
\]
where $q,r$ are conditions. As in the comprehension argument, extend the transition to a total relation on all coded sets by assigning a fixed admissible state to inadmissible states. Starting with $(p,X_0)$, obtain a coded sequence $(P_n,X_n)_{n\in M}$. Lemma~\ref{I:lem:ivpseudo} gives $Q\le P_n$ for every $n$. If $W$ codes the sequence of $X_n$'s, then
\[
Q\Vdash W_0=X_0\land\forall n\,\theta(W_n,W_{n+1}).
\]
The construction works below every $q\le p$ with the same initial set. Thus conditions forcing a branch are definable and dense below $p$. Adjoin the conditions incompatible with $p$ to obtain a definable dense class in $\mathbb P$. Since $p\in G$, genericity gives a branch-forcing condition in $G$, and \eqref{I:eq:ivtruth} gives a branch in $\mathcal M_{\mathcal U}$. Indexed transitions reduce to this form by including the numerical index in the state.
\end{proof}

\subsection{Iterated ultrapowers with internally finite supports}

The familiar idea of an iterated ultrapower is to introduce a sequence of indiscernibles and represent elements by functions of finitely many of them. Translation of the index order then induces an automorphism. Here, however, finiteness is measured in the ground arithmetic model. For example, a support coded by an interval of length $n$ is allowed even when $n$ is nonstandard; it need not be a finite set in the metatheory. This is why we use numerical support codes and a uniform definition of the ultrafilter powers rather than a separate external recursion for each standard dimension.

The Ramsey property makes it possible to test a relation on tuples by restricting all coordinates to a single member of the ultrafilter. Coherence under coordinate projections then allows functions with different supports to be compared on their common enlarged support. These two facts are the basis of the quotient construction and its uniform interpretation.

The internally finite iteration, the Ramsey definition of the ultrafilter powers and the translation of the internal integer order are from \cite[Theorem C, Stage 2]{I:Tehran}. We construct the iterated ultrapower using the dimensional approach developed in \cite{I:EKM}. This approach is particularly useful here because it provides a uniform presentation of the elements by functions with internally finite supports, making the interpretation needed for the transfer explicit.
For $n\in M$, write $[A]^n$ for the numerical codes of increasing tuples of length $n$ from $A$. An unbounded represented set admits such tuples above any prescribed bound: take successive least elements and use arithmetic induction with the set parameter to code each internally finite restriction of the enumeration.
\begin{lemma}\label{I:lem:ivramsey}For every $n\in M$ and every represented two-coloring of $[M]^n$, some $A\in\mathcal U$ is homogeneous.
\end{lemma}
\begin{proof}First prove the uniformly expressible Ramsey assertion in the ground structure by full induction on $n$. The cases $0,1$ are immediate. Given a coloring $F$ in dimension $n+1$, use the induction hypothesis on the tail of each unbounded $A$ above $a=\min A$, with coloring $s\mapsto F(\langle a\rangle^\frown s)$. Transfer the induction hypothesis along the increasing enumeration of the tail. Dependent choice supplies a coded sequence of unbounded sets $A_i$ with $a_i=\min A_i$, $A_{i+1}\subseteq A_i\setminus[0,a_i]$, and a constant color $\epsilon_i$ for this coloring on $[A_{i+1}]^n$. The colors can be recovered by evaluating at the least coded tuple in each refinement. Choose an unbounded $J$ on which $\epsilon_i$ is constant. Then $\{a_i:i\in J\}$ is homogeneous: for $i_0<\cdots<i_n$ in $J$, the last $n$ entries belong to $A_{i_0+1}$ by internal induction. All tuples of indices are numerically coded by induction relative to the enumeration. This proves the induction step. Finally the homogeneous conditions for any given coloring are definable and dense, by transferring the ground Ramsey assertion along the increasing enumeration of any condition. Apply genericity.
\end{proof}

\begin{definition}\label{I:def:ivpowers}For represented $B\subseteq[M]^n$, put
\[
 B\in\mathcal U^{(n)}\iff\exists A\in\mathcal U\ ([A]^n\subseteq B).
\]
A \emph{support} is a numerically coded finite subset of the internal ordered integers $\mathbb Z^{\mathcal M}$. For $a\subseteq b$ let $\pi_a^b:[M]^{|b|}\to[M]^{|a|}$ be the \emph{coordinate projection} determined by the increasing enumerations.
\end{definition}
\begin{lemma}\label{I:lem:ivcoherence}Each $\mathcal U^{(n)}$ is an ultrafilter on the represented subsets of $[M]^n$, and
\[
 B\in\mathcal U^{(|a|)}\iff (\pi_a^b)^{-1}[B]\in\mathcal U^{(|b|)}\qquad(a\subseteq b).
\]
\end{lemma}
\begin{proof}Intersections follow by intersecting the witnessing members of $\mathcal U$; properness follows from the existence of internally finite tuples in unbounded sets. Dichotomy follows from Lemma~\ref{I:lem:ivramsey}. For coherence, the forward implication follows from $\pi_a^b[[A]^{|b|}]\subseteq[A]^{|a|}$. Apply the same implication to the complement of $B$ to obtain the reverse implication.
\end{proof}

\begin{definition}\label{I:def:ivquotient}An \emph{admissible representative} is a pair $(a,F)$ with $a$ a support and $F:[M]^{|a|}\to M$ a function represented in $\mathfrak X$. For $c=a\cup b$ put
\[
(a,F)\sim(b,G)\iff\{x:F(\pi_a^c(x))=G(\pi_b^c(x))\}\in\mathcal U^{(|c|)}.
\]
Let $N$ be the quotient by $\sim$, writing $[a,F]$ for a class. Arithmetic operations and order are defined pointwise on common supports modulo the corresponding ultrafilter power.
\end{definition}
The comparison of two representatives takes place on the union $c=a\cup b$ of their supports:
\[
\begin{tikzcd}[column sep=large,row sep=large]
 & {[M]^{|c|}} \arrow[dl,"\pi_a^c"'] \arrow[dr,"\pi_b^c"] & \\
{[M]^{|a|}} \arrow[dr,"F"'] && {[M]^{|b|}} \arrow[dl,"G"] \\
 & M &
\end{tikzcd}
\]
The two paths need not agree everywhere: equivalence means that their equality set belongs to $\mathcal U^{(|c|)}$. The projection lemma ensures that this test is unchanged on passing to a still larger support. This diagram applies also to internally nonstandard support sizes.

By Lemma~\ref{I:lem:ivcoherence}, the equality test is unchanged on enlarging the common support. Transitivity follows by intersecting the two equality sets on the union of three supports. The same argument proves independence of representatives for the arithmetic operations and order. All pointwise function graphs exist by arithmetic comprehension.

\begin{lemma}\label{I:lem:ivlos}For each arithmetic formula $\varphi$ and $c=\bigcup_{i=1}^r a_i$,
\begin{align*}
&\mathcal N\models\varphi([a_1,F_1],\ldots,[a_r,F_r])\\
&\iff\{x\in[M]^{|c|}:\mathcal M\models\varphi(F_1(\pi_{a_1}^c(x)),\ldots,F_r(\pi_{a_r}^c(x)))\}\in\mathcal U^{(|c|)}.
\end{align*}
\end{lemma}
\begin{proof}Induct externally on formulae. Atomic and Boolean cases follow from Definition~\ref{I:def:ivquotient} and Lemma~\ref{I:lem:ivcoherence}. For an existential formula, on its truth set choose the least numerical witness, and put the witnessing function equal to zero elsewhere. Its graph exists by arithmetic comprehension with the function parameters. Conversely a witness on another support gives a truth set on the union contained in the pullback of the existential truth set; apply Lemma~\ref{I:lem:ivcoherence}.
\end{proof}

\Needspace{7\baselineskip}
\begin{lemma}\label{I:lem:ivend}The constant classes identify $\mathcal M$ with a proper elementary end submodel of $\mathcal N$.
\end{lemma}
\begin{proof}Elementarity follows from Lemma~\ref{I:lem:ivlos}. Suppose $[a,F]<k\in M$, with $n=|a|>0$. Choose $A\in\mathcal U$ with $F[[A]^n]\subseteq[0,k)$. Color $2n$-tuples according as $F(z^-)=F(z^+)$, where the superscripts denote the first and last $n$ entries. By Lemma~\ref{I:lem:ivramsey} choose a homogeneous $B\in\mathcal U$, intersected with $A$. If the color is inequality, take a tuple of length $(k+1)n$ in $B$ and partition it into successive $n$-blocks. Their $k+1$ values under $F$ are pairwise distinct and below $k$, contrary to the finite pigeonhole principle. The sequence of values is numerically coded by induction with parameter $F$. Hence the color is equality. For $x,y\in[B]^n$, take $w\in[B]^n$ above both; then $F(x)=F(w)=F(y)$. Thus $[a,F]$ is a constant class. The empty support case is immediate. For each internal integer $i$, put $b_i=[\{i\},\operatorname{id}]$ (identifying one-element tuples with their entries). Every $b_i$ exceeds every $m\in M$, and $b_i<b_j$ for $i<j$, by Lemma~\ref{I:lem:ivlos}.
\end{proof}

Expanded induction gives a direct proof that a function of indiscernibles fixed by the shift represents a ground-model element.
\begin{theorem}\label{I:thm:ivshift}Translation of supports by one induces an automorphism $j$ of $\mathcal N$ with $\Fix(j)=M$. The expanded structure $(\mathcal N,j)$ has a uniform definable quotient presentation in $\mathcal M_{\mathcal U}$.
\end{theorem}
\begin{proof}Translation preserves coordinate positions, hence preserves $\sim$ and the pointwise arithmetic. Its inverse is translation by minus one. The empty support is fixed. Admissibility is arithmetic in the support code and function graph, and the defining test for $\sim$ is the single formula
\[
\exists A\bigl(\mathcal U(A)\land\forall x\in[A]^{|a\cup b|}\ F(\pi_a^{a\cup b}(x))=G(\pi_b^{a\cup b}(x))\bigr).
\]
The arithmetic graphs have analogous definitions; the graph of $j$ is $(a+1,F)\sim(b,G)$. Representatives can be coded as single sets with columns for the singleton support code and the function graph. These formulae give a quotient interpretation, not an internally represented set of equivalence classes.

Suppose $(a,F)\sim(a+1,F)$ and $a\ne\varnothing$. Translation invariance and transitivity give
\[
(a,F)\sim(a+k,F)\ \Longrightarrow\ (a,F)\sim(a+k+1,F).
\]
Here $k$ ranges over $M$, and translation by $k$ is computed directly on the numerical support code. The predicate is uniformly definable in $\mathcal L_2(\mathcal U)$, so expanded induction (Theorem~\ref{I:thm:ivpreserve}) gives it for every $k\in M$. Take $k=\max a-\min a+1$ and $n=|a|$. The supports are separated; hence some $A\in\mathcal U$ satisfies $F(z^-)=F(z^+)$ for all $z\in[A]^{2n}$. For any $x,y\in[A]^n$, choose $w\in[A]^n$ above both. Then $F(x)=F(w)=F(y)$, so the class is constant. Thus $\Fix(j)=M$.
\end{proof}

We recover the conclusions of \cite[Theorem C]{I:Tehran} using the uniform interpretation.
\begin{theorem}\label{I:thm:ivssy}The extension satisfies $\operatorname{SSy}_M(\mathcal N)=\mathfrak X$, and $j$ is $M$-amenable.
\end{theorem}
\begin{proof}For $c=[a,F]$ and $m\in M$, Lemma~\ref{I:lem:ivlos} gives
\[
\mathcal N\models m E_{\rm Ack} c\iff\exists A\in\mathcal U\ \forall x\in[A]^{|a|}\ m E_{\rm Ack} F(x).
\]
Expanded comprehension gives the trace in $\mathfrak X$. Conversely for $X\in\mathfrak X$, arithmetic comprehension and induction give the function $F_X(t)=\sum_{m<t,\ m\in X}2^m$. For $c_X=[\{0\},F_X]$, the final segment above $m$ belongs to $\mathcal U$, and thus $\mathcal N\models m E_{\rm Ack} c_X$ iff $m\in X$. This proves equality.

For an arbitrary $\mathcal L_1(j)$-formula $\theta(m,\bar p)$ choose representatives of $\bar p\in N$. The quotient interpretation of Theorem~\ref{I:thm:ivshift} translates it into $\mathcal L_2(\mathcal U)$, using the empty-support representative for $m$. Expanded comprehension gives its trace in $\mathfrak X=\operatorname{SSy}_M(\mathcal N)$. Together with $\Fix(j)=M$ this proves amenability. The representative domain is countable, being a subclass of $M\times\mathfrak X$.
\end{proof}

\subsection{Transfer to finite $\mathsf{NFUB}$}

The uniform interpretation of the ultrapower is needed because a transition on Cantorian traces may involve arbitrary ambient $\mathsf{NFU}$ parameters, not just parameters from the prescribed arithmetic. The uniform interpretation allows us to express the existence of representatives satisfying such a transition in the expanded ground language. Invariance under equality of traces ensures that the resulting relation is genuinely a relation on the second sort. Dependent choice in that language produces a sequence of traces, which can be transported back to the $\mathsf{NFU}$ universe as a single column code. There is no need to choose a coded sequence of the ambient representatives themselves.

\begin{definition}[\textit{Full Cantorian dependent choice}]\label{I:def:ivcdc}In a model of $\mathsf{S}_{\mathsf{B}}$, put $C=\AC(\mathcal A)$ and write $b\equiv_C c$ for equality of the traces of set objects. Fix an arithmetic pairing function $\pi$ on $C$ (the same numerical coding used in second-order arithmetic). Define
\[
\operatorname{Col}(w,n,b)\iff\Set(b)\land n\in C\land\forall a\in C\ (a\in b\leftrightarrow\pi(n,a)\in w).
\]
For each $\mathcal L_{\mathsf{NFU}}$-formula $\theta(b,c,\bar p)$, with arbitrary ambient parameters, $\CDC$ asserts that if $\theta$ is invariant under $\equiv_C$ in both set arguments and $\forall b(\Set(b)\to\exists c(\Set(c)\land\theta(b,c,\bar p)))$, then for each set $b_0$ there exists a set $w$ such that
\begin{align*}
&\operatorname{Col}(w,0,b_0)\land\forall n\in C\ \exists b,c\bigl(\operatorname{Col}(w,n,b)\\
&\hspace{35mm}\land\operatorname{Col}(w,n+1,c)\land\theta(b,c,\bar p)\bigr).
\end{align*}
Universal closures are understood. Invariance is expressed by quantifying over pairs of equivalent set representatives. All numerical operations are definable cardinal arithmetic; $\pi$ is not a primitive set-theoretic pairing operation.
\end{definition}
Axiom B gives a representative for every column, unique modulo $\equiv_C$. The scheme concerns relations on traces, not sequences of individual ambient set objects. Indexed transitions reduce to unindexed ones by coding the index together with the trace, using Axiom B and induction on $C$.

\begin{theorem}\label{I:thm:ivmain}For every $\mathcal A\models \mathsf{S}_{\mathsf{B}}+\CDC$, $\mathcal C(\mathcal A)\models \mathsf{Z}_2+\Pi^1_\infty\text{-}\mathsf{DC}$. Conversely every countable model of the latter theory is isomorphic to $\mathcal C(\mathcal A)$ for some countable $\mathcal A\models \mathsf{S}_{\mathsf{B}}+\CDC$.
\end{theorem}
\begin{proof}For the forward direction, Theorem~\ref{I:thm:nfubforward} gives $\mathsf{Z}_2$. By Lemma~\ref{I:lem:nfubtranslation}, translate any total second-order transition into the quotient of set representatives, replacing set equality by $\equiv_C$. The translated relation is total and invariant. Definition~\ref{I:def:ivcdc} supplies a branch, whose trace satisfies the original transition at every column.

Conversely apply Theorems~\ref{I:thm:ivpreserve}, \ref{I:thm:ivshift} and \ref{I:thm:ivssy}, and Lemma~\ref{I:lem:ivend}. Orient $j$ downwards (inversion is definable) and take $\alpha=b_0$ from Lemma~\ref{I:lem:ivend}. Form the finite Boffa model of Theorem~\ref{I:thm:boffarealization}, with $\mathcal H=H(\mathcal N)$ and $D_i=V_{j^i(\alpha)}^{\mathcal H}$ for $i=0,1,2$. Then $\mathcal A\models \mathsf{S}_{\mathsf{B}}$, and the cardinal isomorphism $\rho:C\to M$ satisfies
\begin{equation}\label{I:eq:ivtrace}
\{\rho[X]:X\in\mathfrak X_C\}=\mathfrak X.
\end{equation}
By \eqref{I:eq:cardfixed}, the actual cardinal object with label $m\in M$ is $g(m)=\rho^{-1}(m)$, where $g(k)=\{z\subseteq_{\mathcal H}D_2:|z|_{\mathcal H}=k\}$. The collapse and this map are definable in $(\mathcal N,j)$ with parameter $\alpha$ (Subsection~\ref{I:ch:boffacard}). Hence they are interpretable in $\mathcal M_{\mathcal U}$.

For a coded ultrapower representative $r$, define in $\mathcal L_2(\mathcal U)$
\[
\operatorname{Tr}(r,X)\iff [r]\in A\land\Set^{\mathcal A}([r])\land\forall m\in M\ (m\in X\leftrightarrow g(m)\in^{\mathcal A}[r]),
\]
with admissibility of $r$ understood. All interpreted predicates are replaced by their quotient definitions. By \eqref{I:eq:ivtrace}, this relation is onto $\mathfrak X$, and it assigns to each set representative its unique transported trace. For an arbitrary $\mathsf{NFU}$ formula $\theta(b,c,\bar p)$ choose ultrapower representatives of $\bar p$ and $\alpha$. The quotient interpretation translates $\theta$ to a formula $\widehat\theta(r,s)$ of $\mathcal L_2(\mathcal U)$ with these parameters. In particular, no restriction on the supports of the ambient parameters is imposed.

Suppose $\theta$ satisfies the premise of Definition~\ref{I:def:ivcdc}. Define
\[
R(X,Y)\iff\exists r,s\ (\operatorname{Tr}(r,X)\land\operatorname{Tr}(s,Y)\land\widehat\theta(r,s)).
\]
The passage from the interpreted transition to the transition on the ground second sort can be pictured as follows. Here $r,s$ range over admissible representatives of sets of $\mathcal A$; the vertical arrows denote the uniquely determined transported traces.
\[
\begin{tikzcd}[column sep=huge,row sep=large]
r \arrow[r,phantom,"{\widehat\theta(r,s)}"] \arrow[d,"\operatorname{Tr}"'] & s \arrow[d,"\operatorname{Tr}"] \\
X \arrow[r,phantom,"{R(X,Y)}"] & Y
\end{tikzcd}
\]
The horizontal labels denote relations, not functions. Invariance under equality of traces makes the lower relation independent of the choice of representatives. Dependent choice is applied to this lower relation, rather than to the upper one.

By surjectivity and totality, $\forall X\exists Y\,R(X,Y)$; invariance ensures that this is the relation induced by $\theta$ on traces. Given an initial set $b$, put $X_0=\rho[b_{\in^{\mathcal A}}\cap C]$. Theorem~\ref{I:thm:ivpreserve} gives $W\in\mathfrak X$ with $W_0=X_0$ and $R(W_n,W_{n+1})$ for all $n\in M$. By \eqref{I:eq:ivtrace} choose a set $w$ with $\rho[w_{\in^{\mathcal A}}\cap C]=W$. Arithmetic compatibility gives
\[
\rho[\{d\in C:\pi(a,d)\in^{\mathcal A}w\}]=W_{\rho(a)}\qquad(a\in C).
\]
The witnesses to $R(W_{\rho(a)},W_{\rho(a)+1})$ therefore give representatives of the two successive columns satisfying $\theta$. The initial column is the trace of $b$, so $\operatorname{Col}(w,0,b)$ holds. The representatives of successive columns supplied by $R$ need not form a coded sequence of ambient objects: the single set $w$ codes their traces, as required by Definition~\ref{I:def:ivcdc}. This proves $\CDC$. Countability follows from Theorem~\ref{I:thm:ivssy}, and \eqref{I:eq:ivtrace} together with arithmetic compatibility gives the required two-sorted isomorphism.
\end{proof}
\begin{corollary}The theories $\mathsf{S}_{\mathsf{B}}$, $\mathsf{S}_{\mathsf{B}}+\CDC$, $\mathsf{Z}_2$ and $\mathsf{Z}_2+\Pi^1_\infty\text{-}\mathsf{DC}$ are equiconsistent.
\end{corollary}
\begin{proof}Apply Theorem~\ref{I:thm:ivmain}, completeness and the ramified hierarchy implication used in Corollary~\ref{I:item:editorial-56}.
\end{proof}

\appendix
\renewcommand{\thesection}{\chaptermarklocal.\Alph{section}}
\section{The direct arithmetic unrolling and canonical comparison}\label{I:app:arithmetic}

The main text develops arithmetic by first recovering ordinary set-theoretic operations. Here we return to the cardinals themselves, developing the approach announced by Solovay in Letter~\ref{I:let:unroll}. The principal difficulty is to obtain total arithmetic and bounded induction from partial operations on a bounded cardinal domain. The argument proceeds in five stages.
\begin{enumerate}[label=\textup{Stage \arabic*.},leftmargin=*]
\item \emph{Partial cardinal arithmetic.} Define addition, multiplication and exponentiation intrinsically in finite $\mathsf{NFU}$, respecting the type corrections imposed by stratification. Establish functionality and the recursive laws without presupposing arithmetic induction.
\item \emph{Compatibility with type raising.} Show that $T$ preserves and reflects the graphs of these partial operations (Lemmas~\ref{I:item:editorial-5} and~\ref{I:item:editorial-12}). This ensures that computations agree when transported between stages.
\item \emph{Total arithmetic in the limit.} The accommodation bounds show that a fixed finite number of additional stages suffices for each basic operation. In the metatheory, use these bounds and the compatibility with $T$ to define total operations on the direct limit. Term weights then bound the stages needed for entire term computations.
\item \emph{Arithmetic axioms and induction.} Use uniform bounded reflection to reduce bounded formulae of arithmetic to stratified tests on a sufficiently late cardinal stage. The finite-cardinal induction of Section~\ref{I:sec:prelim} then yields bounded arithmetic induction in the limit (Theorem~\ref{I:item:editorial-17}), completing the direct construction of a model of $\EA$.
\item \emph{Canonical comparison.} Return to the Zermelian universe and compare its disjoint sums, products and power sets with the partial cardinal operations. This identifies the two arithmetic structures canonically, including the action of their automorphisms (Theorem~\ref{I:item:editorial-40}).
\end{enumerate}

\subsection{The arithmetic unrolling}\label{I:sec:direct}\index{unrolling!arithmetic}\index{type raising}\index{arithmetic unrolling}

\medskip
\noindent\textit{Partial finite cardinal arithmetic.}\par
Holmes's treatment of disjoint families (p.~89) retains a type correction before invoking the Axiom of Counting. In our finite setting that correction cannot be discarded. We use the following intrinsic definitions rather than defining multiplication by a same-type Cartesian product.
\begin{definition}[\textit{Partial cardinal addition and multiplication}]\label{I:item:editorial-4}
$\Add(a,b,c)$ holds if there exist disjoint sets $X,Y$ with
\[
|X|=a,\qquad |Y|=b,\qquad |X\cup Y|=c.
\]
For $b\ne0$, $\Mult(a,b,c)$ holds if there is a pairwise disjoint family $\mathcal F$ of nonempty sets with
\[
|\mathcal F|=T(a),\qquad
(\forall X\in\mathcal F)\ |X|=b,\qquad
\left|\bigcup\mathcal F\right|=c.
\]
For $b=0$ stipulate $c=0$.
\end{definition}
The empty family is allowed. The multiplication definition has the following explicit stratification:
\[
\begin{array}{lc}\toprule
\text{Object}&\text{Relative type}\\\midrule
\text{Elements of blocks}&0\\
X,\ \bigcup\mathcal F&1\\
\mathcal F&2\\
a,b,c&2\\
|\mathcal F|,T(a)&3\\\bottomrule
\end{array}
\]
The cardinal comparison and equipollence predicates are homogeneous in their cardinal or set arguments. A Kuratowski-coded graph of a bijection between elements of type $r$ has type $r+3$; the graph variable is bound and introduces no discrepancy in the free variables. Thus the displayed arithmetic predicates have a common stratification of their free cardinal variables.

\begin{lemma}[Preservation and reflection]\label{I:item:editorial-5}
For all $a,b,c\in D$,
\begin{align*}
\Add(a,b,c)&\iff\Add(T(a),T(b),T(c)),\\
\Mult(a,b,c)&\iff\Mult(T(a),T(b),T(c)).
\end{align*}
\end{lemma}
\begin{proof}
For addition, singleton images preserve disjoint unions. Conversely transport the raised disjoint union by a bijection to $Z^\si$, where $|Z|=c$, and lower each part by union. Injectivity of $T$ recovers the original cardinalities.

For multiplication, suppose $\mathcal F$ witnesses the original relation with $b\ne0$. Form
\[
\mathcal F^\si=\{X^\si:X\in\mathcal F\}.
\]
Its blocks are disjoint, nonempty and have cardinal $T(b)$. The map $\{X\}\mapsto X^\si$ is a stratified bijection from the singleton image of the family to the raised family. Hence
\[
|\mathcal F^\si|=T(|\mathcal F|)=T^2(a),\qquad
\bigcup\mathcal F^\si=(\bigcup\mathcal F)^\si.
\]
The latter union has cardinal $T(c)$.

Conversely, suppose $\mathcal G$ witnesses the raised relation. Choose $Z$ of cardinal $c$ and transport the partition of $\bigcup\mathcal G$ along a set-coded bijection to $Z^\si$. Transport of all blocks is stratified: the bijection has equal-type coordinates and the block image has the same type as the block. Each transported block consists of singletons. Lower each block by union, obtaining a family $\mathcal F$ partitioning $Z$. The raised family is equinumerous with $\mathcal G$, and the same singleton-family identity yields
\[
T(|\mathcal F|)=T^2(a),\qquad T(|X|)=T(b)\quad(X\in\mathcal F).
\]
Injectivity gives the required equalities. The zero case follows from $T(0)=0$ and injectivity.
\end{proof}

\begin{lemma}[Two-stage bounds]\label{I:item:editorial-6}
For any $a,b\in D$ there exist $c,d\in D$ such that
\[
\Add(T^2(a),T^2(b),c),\qquad
\Mult(T^2(a),T^2(b),d).
\]
\end{lemma}
\begin{proof}
Choose $X,Y$ with cardinalities $a,b$. For addition take distinct tags $u,v$ and the disjoint sets
\[
P_X=\{K(x,u):x\in X\},\qquad
P_Y=\{K(y,v):y\in Y\}.
\]
The maps from double singletons of the coordinates to the respective tagged pairs have equal-type inputs and outputs, and their graphs exist by stratified comprehension. Thus the two sets have cardinalities $T^2(a)$ and $T^2(b)$; their union witnesses addition.

For multiplication assume $b\ne0$ and form
\[
P=\{K(x,y):x\in X,y\in Y\},\qquad
R_x=\{K(x,y):y\in Y\},\qquad
\mathcal R=\{R_x:x\in X\}.
\]
If $x,y$ have type zero, pairs have type two, rows type three, and the family type four. The maps
\[
\si^2(y)\longmapsto K(x,y),
\qquad \si^3(x)\longmapsto R_x
\]
are equal-type bijections onto the row and the family respectively. In particular,
\[
|R_x|=T^2(b),\qquad |\mathcal R|=T^3(a).
\]
Nonemptiness of $Y$ ensures distinct rows. The rows partition $P$, so $\mathcal R$ witnesses
\[
\Mult(T^2(a),T^2(b),|P|).
\]
For $b=0$ the stipulated zero clause applies.
\end{proof}
We use the successor and predecessor operations and the induction principle of Lemma~\ref{I:lem:induction}.

\begin{lemma}[Functionality and transport]\label{I:item:editorial-7}
Addition is functional. A disjoint decomposition or partition witnessing an arithmetic equation can be transported to any equinumerous set.
\end{lemma}
\begin{proof}
For two disjoint unions witnessing the same inputs, choose bijections between the corresponding summands. Their union is a bijection of the unions, proving uniqueness. For transport choose a bijection of the entire union onto the new set and take images of the pieces. The image operation is homogeneous in the block variables, so the collection of images exists by stratified comprehension. The map between the old and new families is a set-coded bijection, preserving the cardinal of the family.
\end{proof}
\Needspace{7\baselineskip}
\begin{lemma}[Recursive laws]\label{I:item:editorial-8}
The following equivalences hold whenever the indicated successor exists:
\begin{align*}
\Add(a,0,c)&\iff c=a,\\
\Add(a,s(b),c)&\iff\exists d\,(\Add(a,b,d)\land s(d)=c),\\
\Mult(0,b,c)&\iff c=0,\\
\Mult(s(a),b,c)&\iff\exists d\,(\Mult(a,b,d)\land\Add(d,b,c)).
\end{align*}
\end{lemma}
\begin{proof}
For addition remove a point from the second summand to obtain the forward implication. Conversely take a set of size $c=s(d)$, delete a point, transport a decomposition witnessing $a+b=d$ to the remainder, and add the deleted point to the second summand.

For multiplication the zero case follows from the empty family and the stipulated zero clause. For $b\ne0$, a witnessing family for $s(a)\cdot b=c$ has cardinal $T(s(a))=s(T(a))$, because $T$ is an initial order embedding fixing zero. Remove one block $B$ of size $b$. The remaining family has cardinal $T(a)$ and its union has cardinal $d$, so $a\cdot b=d$ and $d+b=c$. Conversely transport a witnessing family for $a\cdot b=d$ to the first piece of a disjoint union of sizes $d,b$. Adjoin the second piece as a new block; it is nonempty, and the enlarged family has cardinal $s(T(a))$. This witnesses $s(a)\cdot b=c$. All operations on families and blocks are stratified as in the preceding table.
\end{proof}
\begin{proposition}\label{I:item:editorial-9}
Multiplication is functional.
\end{proposition}
\begin{proof}
Apply finite-cardinal induction to the homogeneous stratified property
\[
\theta(a):\quad\forall b,c,d\,
(\Mult(a,b,c)\land\Mult(a,b,d)\to c=d),
\]
with quantifiers restricted to $D$. The base case is the zero law. For the successor step the recursive law supplies $u,v$ with $a\cdot b=u$, $a\cdot b=v$, $u+b=c$ and $v+b=d$. The induction hypothesis gives $u=v$, and functionality of addition gives $c=d$. This uses internal stratified induction, not arithmetic induction in the unrolling.
\end{proof}

\begin{definition}[\textit{Partial cardinal exponentiation}]\label{I:item:editorial-10} Write $\operatorname{Exp}_2(a,b)$ if there is a set $X$ such that
\[
 |X|=a,\qquad |\Pow(X)|=T(b).
\]
Write $2^a=b$ only when this graph assertion holds.
\end{definition}
The explicit stratification is
\[
\begin{array}{lc}\toprule
\text{Object}&\text{Type}\\\midrule
x\in X&0\\ X&1\\ a,b&2\\ \Pow(X)&2\\ |\Pow(X)|,T(b)&3\\\bottomrule
\end{array}
\]
Here $T$ is expanded as its graph formula, not treated as a homogeneous function symbol. In particular the formula has both free cardinal variables at the same type. This is the type-corrected power-set definition (compare \cite[Section 17.1]{I:HolmesBook}).
\begin{lemma}[Functionality, preservation and reflection of exponentiation]\label{I:item:editorial-12} The exponential graph is functional and independent of the representative of its input. Moreover,
\[
 \operatorname{Exp}_2(a,b)\iff \operatorname{Exp}_2(T(a),T(b)).
\]
\end{lemma}
\begin{proof}A bijection $g:X\to Y$ induces the bijection $B\mapsto g``B$ between their power sets. Subsets of $X$ and $Y$ have equal relative types, so this induced graph exists by comprehension. Its inverse is induced by $g^{-1}$. Thus equinumerous representatives have equinumerous power sets. If two outputs $b,c$ exist, $T(b)=T(c)$ and injectivity gives $b=c$.

For $|X|=a$, the map
\[
 \{Y\}\longmapsto Y^\si\qquad(Y\subseteq X)
\]
is a bijection from $(\Pow(X))^\si$ to $\Pow(X^\si)$. Both coordinates have type two when the nodes of $X$ have type zero. Every subset $W$ of $X^\si$ is the singleton image of $\bigcup W$, proving surjectivity. Hence
\begin{equation}\label{I:eq:pow-lift}
 |\Pow(X^\si)|=T(|\Pow(X)|).
\end{equation}
The raised exponential equation is therefore equivalent to $T(|\Pow(X)|)=T^2(b)$, which by injectivity is equivalent to the original equation.\end{proof}
\begin{proposition}[One-stage bound]\label{I:prop:exp-accom}
For every $X$,
\[
 \boxed{2^{T(|X|)}=|\Pow(X)|.}
\]
\end{proposition}
\begin{proof}Put $b=|\Pow(X)|$. Equation \eqref{I:eq:pow-lift} gives $|\Pow(X^\si)|=T(b)$, exactly the required witness.\end{proof}
\begin{lemma}\label{I:item:editorial-13}We have $2^0=1$. Whenever $s(a)$ exists,
\[
 \operatorname{Exp}_2(s(a),c)\iff
 \exists b\,(\operatorname{Exp}_2(a,b)\land\Add(b,b,c)).
\]
\end{lemma}
\begin{proof}The base case follows from $\Pow(\varnothing)=\{\varnothing\}$ and $T(1)=1$. For the step choose $X$ of size $a$ and $p\notin X$. Put $Y=X\cup\{p\}$. The disjoint decomposition
\[
 \Pow(Y)=\Pow(X)\mathbin{\dot\cup}\{B\cup\{p\}:B\subseteq X\}
\]
has equinumerous summands, by the equal-type bijection $B\mapsto B\cup\{p\}$. Put $q=|\Pow(X)|$ and $r=|\Pow(Y)|$. Then $\Add(q,q,r)$.

Suppose first $\operatorname{Exp}_2(s(a),c)$. Then $r=T(c)$ and $q\le r$. Initiality of the range of $T$ gives $q=T(b)$ for some $b$. Thus $\operatorname{Exp}_2(a,b)$, and reflection of addition applied to $\Add(T(b),T(b),T(c))$ gives $\Add(b,b,c)$.

Conversely suppose $\operatorname{Exp}_2(a,b)$ and $\Add(b,b,c)$. Then $q=T(b)$ and preservation gives $\Add(q,q,T(c))$. Functionality of addition gives $r=T(c)$, proving the raised-input equation.\end{proof}
The forward direction needs initiality, not merely preservation of arithmetic by $T$. It is the existence of the predecessor exponential value that requires this argument.
The graph $\Add(a,1,b)$ holds exactly when $s(a)=b$: a singleton disjoint from a representative adds one point, and conversely the successor construction provides such a singleton. Also $a\le b$ iff some $c$ satisfies $\Add(a,c,b)$. For the forward implication choose a subset of a representative of $b$ of size $a$ and take its complement; the reverse follows from inclusion of the first summand. These arguments include the boundary $b=\kappa$ and use no totality assumption.

\medskip
\noindent\textit{Arithmetic unrolling and bounded induction.}\par
Let $N$ be the quotient of $D\times\omega$ (the second coordinate is external) by
\[
 (a,n)\sim(b,m)\iff \exists l\ge n,m\quad T^{l-n}(a)=T^{l-m}(b).
\]
Here and throughout this subsection the natural numbers indexing stages are standard. Equality at one common stage persists at every later stage. This proves transitivity by moving two equalities to a common later stage; reflexivity and symmetry are immediate. Write $d_n(a)=[a,n]$ and $D_n=d_n[D]$. Injectivity of $T$ implies injectivity of $d_n$. We have
\begin{equation}\label{I:eq:directcoherence}
 d_n(a)=d_{n+1}(T(a)),\qquad N=\bigcup_{n<\omega}D_n.
\end{equation}
Define order by comparison at any common stage. Preservation and reflection of order give independence of stage and representatives. Initiality of $T$ implies initiality of each $D_n$ in every later stage, and hence in $N$. Explicitly, if $d_m(b)\le d_n(a)$, move to $l\ge m,n$. Then $T^{l-m}(b)\le T^{l-n}(a)$, so by repeated initiality it belongs to the range of $T^{l-n}$. This gives a representative at stage $n$.

The maximum of $D_n$ is strictly below the maximum of $D_{n+1}$ since $T(\kappa)<\kappa$. Thus the chain is proper and $N$ has no greatest element. Its least element is $d_0(0)$, and every nonzero element has a predecessor by the corresponding fact in $D$. Every element has a successor at a later stage. These successors are immediate in the union by initiality. The successor and constants agree between stages.
Define each graph in $N$ by existence of a common stage at which its transported arguments satisfy the corresponding partial graph. Preservation ensures persistence; reflection ensures that whenever all arguments belong to an earlier stage, the graph holds there too. Functionality follows by moving any two alleged graph witnesses to a common stage. Lemma~\ref{I:item:editorial-6} and Proposition~\ref{I:prop:exp-accom} give totality and the uniform bounds
\[
\boxed{\begin{aligned}
 D_n+D_n&\subseteq D_{n+2},\\
 D_n\cdot D_n&\subseteq D_{n+2},\\
 \exp[D_n]&\subseteq D_{n+1},\qquad \exp(x)=2^x.
\end{aligned}}
\]
For example the inputs $d_n(a),d_n(b)$ are represented by $T^2(a),T^2(b)$ at stage $n+2$; the product witness at that stage defines their product in $N$. The same reasoning with Proposition \ref{I:prop:exp-accom} proves the exponential estimate.

Define $f([a,n])=[T(a),n]$. Equality at a common stage implies equality after applying $T$, so the definition is independent of representatives. Its inverse is $[a,n]\mapsto[a,n+1]$; both compositions are the identity by the transition equation. Preservation and reflection of the graphs and order show that $f$ is an automorphism of the full arithmetic structure $\mathcal N$. It is nontrivial because $f(d_0(\kappa))=d_0(T(\kappa))<d_0(\kappa)$.
\begin{definition}\label{I:item:editorial-15}For terms in $0,1,+,\cdot,\exp$ define a standard integer \emph{weight} by
\begin{align*}
 w(x)=w(0)=w(1)&=0,\\
 w(s+t)=w(s\cdot t)&=2+\max(w(s),w(t)),\\
 w(\exp(s))&=1+w(s).
\end{align*}
\end{definition}
\begin{lemma}\label{I:item:editorial-16}If the arguments of $t$ lie in $D_n$, all its intermediate values, including its final value, lie in $D_{n+w(t)}$, and all its graph computations hold there.\end{lemma}
\begin{proof}Induct externally on the syntax. Constants and variables are immediate. For a binary operation move the two subterm computations to the stage indexed by $n+\max(w(s),w(t))$. The two-step estimate supplies the result two stages later. For exponentiation use the one-step estimate. Preservation transports all subcomputations to the final stage.\end{proof}
A stage is not a model with total arithmetic operations. To avoid an ambiguous satisfaction notation, use the relational translation of terms: a variable is evaluated by equality, a constant by its defining value, and a compound term by existentially quantified subterm values and the appropriate graph. For example the value $z$ of $\exp(x+y)$ is expressed by
\[
 \exists v\in D\;(\Add(x,y,v)\land\operatorname{Exp}_2(v,z)).
\]
All such formulae have homogeneous free cardinal variables. The same is true of the translation of a bounded quantifier, using the graph of its bound and then the order relation. The existential graph witnesses need not be bounded in the arithmetic sense: their quantification is over the $\mathsf{NFU}$ set $D$, and stratification, not arithmetic boundedness, is the requirement here.
\begin{lemma}[Uniform bounded reflection]\label{I:lem:direct-reflection}
For every fixed bounded formula $\varphi$ in $\mathcal L_1(\exp)$ there is a standard integer $r_\varphi$ such that for parameters in $D_n$ the relational translation evaluated at $D_{n+r_\varphi}$ agrees with truth in $N$. The same holds at every later stage.
\end{lemma}
\begin{proof}For an atomic formula use the maximum weight of its terms. Functionality and the term bounds prove agreement in both directions. For Boolean combinations take the maximum of the bounds of the constituents; the induction assertion includes every later stage, so negation causes no problem.

For $\exists y\le t(\bar x)\,\psi(y,\bar x)$ put $k=n+w(t)$. The bound $t^N(\bar a)$ is in $D_k$. Since $D_k$ is initial, every possible witness in $N$ lies in $D_k$. Apply the induction hypothesis to the matrix on all these arguments at once, at stage $k+r_\psi$. The bound itself is evaluated correctly by the term bounds. Conversely any candidate at this later stage below the evaluated bound belongs to $D_k$ and is therefore tested correctly by the induction hypothesis. Thus $r_\varphi=w(t)+r_\psi$ works. The universal case follows either by the same argument or by negation. Strict bounds are treated by replacing the comparison by strict order.\end{proof}
\begin{theorem}\label{I:item:editorial-17}The unrolling satisfies bounded induction in $\mathcal L_1(\exp)$.\end{theorem}
\begin{proof}Suppose $\mathcal N\models\varphi(b,\bar a)$ for a bounded formula. Choose $n$ containing the witness and parameters, and put $m=n+r_\varphi$. Every $x\le b$ belongs to $D_n$. Pull back the relational translation at stage $m$ along $d_m$. The resulting formula is stratified: all arithmetic variables, including the intermediate graph values and parameters, are assigned the same cardinal type. Thus comprehension in $A$ gives the set
\[
 \{c\in D:c\le d_m^{-1}(b)\ \land\ \varphi^{\rm rel}(c,d_m^{-1}(\bar a))\}.
\]
This is nonempty by reflection. By Lemma~\ref{I:lem:induction} (or its least-counterexample proof), it has a least element $c_0$. By reflection and initiality $d_m(c_0)$ is the least witness in $N$, not merely in a stage. Applying the least-witness result to the negation of an induction formula proves induction, since a least counterexample cannot be zero or have a predecessor satisfying the formula.\end{proof}
The recursive laws of Section~\ref{I:sec:direct} transfer by moving the finitely many inputs, outputs and intermediate values to a common stage. We obtain
\begin{align*}
 x+0&=x,&x+(y+1)&=(x+y)+1,\\
 0\cdot y&=0,&(x+1)\cdot y&=x\cdot y+y,\\
 \exp(0)&=1,&\exp(x+1)&=\exp(x)+\exp(x).
\end{align*}
The successor is $x+1$, and $x\le y$ iff $\exists z\,(x+z=y)$ by the disjoint-decomposition argument. To relate the multiplication convention to the usual recursion in the second coordinate, first derive $0+x=x$ by induction on $x$, then associativity of addition by induction on the last argument. The identity $(x+1)+y=(x+y)+1$ follows by induction on $y$, and commutativity by induction on $y$ using that identity. All these inductions are quantifier-free. Induction on $x$ gives $x\cdot0=0$. For fixed $y$, induction on $x$ proves $x\cdot(y+1)=x\cdot y+x$: at the successor step use
\[
 (x+1)\cdot(y+1)=(x\cdot y+x)+(y+1)
 =((x+1)\cdot y)+(x+1).
\]
Thus the usual recursive arithmetic axioms hold. The ordered discrete successor axioms follow from the initial embeddings and the successor construction. This gives $\mathsf{I}\Delta_0$ in the $\mathcal L_1$-reduct and the exponential-language presentation with total $\exp$ and bounded induction. The standard identification with $\mathsf{I}\Delta_0+\mathsf{Exp}$ uses the arithmetic definitional-extension results in \cite[Section 3]{I:GD}.
\begin{theorem}[Direct forward unrolling]\label{I:item:editorial-18}
For every $\mathcal A\models\mathsf{S}$, its arithmetic unrolling satisfies
\[
 \mathcal N\models \mathsf{I}\Delta_0+\mathsf{Exp}.
\]
It carries the nontrivial automorphism $f$ extending type raising.
\end{theorem}

\subsection{Canonical comparison of the unrollings}\label{I:sec:comparison}\index{unrolling!canonical comparison}\index{represented traces}\index{canonical comparison}

The two constructions are related by the cardinality of the immediate-predecessor set of the top of a presentation. This is the cardinal label of the set represented by the presentation. Singleton lifting changes that label by $T$, so the label descends to the direct limit. We shall show that it measures ordinary cardinality there, and hence that the ordinal operations agree with the directly constructed arithmetic operations.

\medskip
\noindent\textit{The canonical arithmetic isomorphism.}\par
We retain the two direct limits $N=\varinjlim(D,T)$ and $M=\varinjlim(Z,\tau)$, with embeddings $d_n,e_n$. Their coherence equations are
\[
 d_n(a)=d_{n+k}(T^ka),\qquad e_n(z)=e_{n+k}(\tau^kz).
\]
For a representative $r=(X,R,t)$ put $C_r=\{x\in X:xRt\}$ and $\nu([r])=|C_r|$. Isomorphisms preserve this label, and singleton lifting gives $\nu(\tau z)=T\nu(z)$. Hence
\[
 \chi(e_n(z))=d_n(\nu(z))
\]
is well-defined. On ordinals this is precisely the order isomorphism $\Lambda$ of Subsection~\ref{I:sec:hinnion}. 
\begin{lemma}\label{I:item:editorial-37}For $u,v\in M$, $u\approx v$ in $M$ if and only if $\chi(u)=\chi(v)$.\end{lemma}
\begin{proof}Choose a common stage for $u,v$. If a bijection exists, enlarge the stage to contain its code. The assertion that a member of the graph is the ordinary ordered pair of two specified members is bounded: the pair is sought in the graph, and its singleton and doubleton constituents in the pair. Thus the assertion is absolute to the stage. Pull it back along the component maps of the two representatives. Both nodes have relative type zero, both component codes type seven, and both component classes type eight. The homogeneous translation of the graph test therefore defines an $\mathsf{NFU}$ Kuratowski relation on the two carriers. Rigidity and the bijection test make this relation a bijection of immediate-predecessor carriers. Their cardinal labels agree. Conversely, equality in the direct limit implies equality of the labels at a common stage, by injectivity of $T$. Choose an $\mathsf{NFU}$ bijection of the immediate-predecessor carriers there. Its homogeneous correspondence on component classes is internally represented. Section~\ref{I:sec:hinnion} realizes that correspondence as an ordinary graph in $M$, giving a bijection.\end{proof}
\begin{proposition}\label{I:prop:compareadd}For the tagged disjoint sum $p$ of $u,v\in M$, $\chi(p)=\chi(u)+\chi(v)$.\end{proposition}
\begin{proof}Let $u=e_n(a),v=e_n(b)$, with immediate-predecessor carriers $C,D$. For the ordinary tagged disjoint sum $p$, choose a common stage $n+k$, $k\ge2$, containing $p$ and the tags $0,1$. Write $H$ for the predecessor carrier of a representative of $p$. Choose distinct $\mathsf{NFU}$ objects $s,t$ as tags. The set
\[
 L=\{K(s,x):x\in C\}\cup\{K(t,y):y\in D\}
\]
is a disjoint union of sets of cardinalities $T^2|C|,T^2|D|$. The correspondence from the $(k-2)$-fold singleton image of $L$ to $H$ sends the tag $s$ to the interpreted tag $0$, and $t$ to $1$, matching each lifted component with the unique node representing that ordinary tagged member of $p$. The graph test is bounded in the interpreted membership language; the source node and target node both have relative type $k$, and component classes have type $k+8$. Thus this is a stratified bijection. It follows that
\[
 |H|=T^{k-2}|L|=T^k|C|+T^k|D|.
\]
The last equality uses preservation of partial addition, not totality at the original stage. Applying $d_{n+k}$ gives $\chi(p)=\chi(u)+\chi(v)$.\end{proof}
\begin{proposition}\label{I:item:editorial-38}For all $u,v\in M$, $\chi(u\times v)=\chi(u)\chi(v)$.\end{proposition}
\begin{proof}Write $u=e_n(a),v=e_n(b)$ with immediate-predecessor carriers $C,D$. Put $P=C\times_K D$. The row decomposition of Section~\ref{I:sec:direct} gives
\[
 |P|=T^2(|C|)\cdot T^2(|D|).
\]
This includes the empty-factor case. For nonempty $D$, each row has cardinality $T^2|D|$, and the family of rows has cardinality $T^3|C|$, exactly the indexing correction in the partition definition.

Choose $k\ge2$ such that $p=u\times v=e_{n+k}(c)$ and choose a representative $q$ of $c$, with predecessor carrier $H$. At that stage the factors are represented by the $k$-fold lifts of the original relations $r,s$. For $x\in C,y\in D$, there is a unique $h\in H$ satisfying
\[
 [q_h]=\langle\tau^k[r_x],\tau^k[s_y]\rangle_E.
\]
Here the right side means ordinary interpreted Kuratowski pairing, not the $\mathsf{NFU}$ pair of classes. The pair test is bounded, hence absolute to the common stage. The correspondence
\[
 \iota^{k-2}(K(x,y))\longmapsto h
\]
is bijective by rigidity, injectivity of ordinary pairing, and the definition of the product. Its stratification is as follows:
\begin{center}\begin{tabular}{lc}\toprule Object&Type\\\midrule Original nodes $x,y$&0\\ $\mathsf{NFU}$ pair&2\\ Lifted source pair&$k$\\ Lifted factor nodes and target $h$&$k$\\ Component codes&$k+7$\\ Component classes&$k+8$\\ Graph pairs&$k+2$\\\bottomrule\end{tabular}\end{center}
All occurrences of lifted classes can be expanded using the lifted relation and lifted node. The homogeneous interpreted pair test assigns the same type to its class variables. Thus comprehension produces the indicated graph. We obtain
\[
 |H|=T^{k-2}|P|=T^k|C|\cdot T^k|D|.
\]
The second equality uses preservation of the partial multiplication graph. Coherence now yields
\begin{align*}
 \chi(p)&=d_{n+k}(|H|)\\
 &=d_{n+k}(T^k|C|)\,d_{n+k}(T^k|D|)\\
 &=d_n(|C|)\,d_n(|D|)=\chi(u)\chi(v).
\end{align*}
\end{proof}
\begin{proposition}\label{I:item:editorial-39}$\chi(\mathcal P_M(u))=2^{\chi(u)}$.\end{proposition}
\begin{proof}Write $u=e_n([r])$, $C=C_r$, and choose $k\ge1$ such that $p=\mathcal P_M(u)=e_{n+k}([q])$. Put $H=C_q$. Local subset realization and rigidity give a bijective external correspondence between $\mathsf{NFU}$ subsets $B\subseteq C$ and subsets of $u$ at stage $n$. Subset preservation ensures that these are all the subsets in $M$. For each $B$ there is therefore exactly one $h\in H$ whose component has the extension prescribed by
\[
 \forall z\in Z\bigl(zE[q_h]\leftrightarrow
 \exists x\in B\ (z=\tau^k[r_x])\bigr).
\]
This condition is evaluated at stage $n+k$. The proposed bijection is
\[
 \iota^{k-1}(B)\longmapsto h.
\]
The type calculation is
\begin{center}\begin{tabular}{lc}\toprule Object&Type\\\midrule Original node&0\\ Subset $B$&1\\ Lifted subset&$k$\\ Lifted node and target $h$&$k$\\ Component classes and $z$&$k+8$\\\bottomrule\end{tabular}\end{center}
The graph is stratified. Its injectivity follows from extensionality and rigidity; surjectivity follows from subset preservation. Hence
\[
 |H|=T^{k-1}|\mathcal P_A(C)|.
\]
The identity of Proposition~\ref{I:prop:exp-accom} says $|\mathcal P_A(C)|=2^{T|C|}$. Preservation of the exponential graph gives
\begin{align*}
 \chi(p)&=d_{n+k}(T^{k-1}|\mathcal P_A(C)|)\\
 &=d_{n+k}(2^{T^k|C|})=2^{d_n(|C|)}.
\end{align*}
This proves the assertion.\end{proof}
\begin{theorem}\label{I:item:editorial-40}The canonical ordinal-label map $\Lambda$ is an isomorphism of ordered arithmetic structures with automorphisms,
\[
 (\operatorname{Ord}(M),0,1,+,\cdot,\exp,\le,j)
 \cong (N,0,1,+,\cdot,\exp,\le,f).
\]
\end{theorem}
\begin{proof}Section~\ref{I:sec:hinnion} proves the ordered-domain identification and equivariance. Every set is equinumerous with a unique ordinal. Propositions~\ref{I:prop:compareadd}, \ref{I:item:editorial-38}, and \ref{I:item:editorial-39}, together with Lemma~\ref{I:item:editorial-37}, identify the cardinalities of sums, products and power sets with the corresponding operations in $N$. Zero and one are preserved by the order isomorphism.\end{proof}

\begin{corollary}[Elementary arithmetic and the lower consistency bound]\label{I:cor:lower}
The ordinal arithmetic $\mathcal N_{\mathcal M_{\mathcal A}}$ satisfies $\EA$, and
\[
 \Con(\mathsf{S})\Longrightarrow\Con(\EA).
\]
\end{corollary}
\begin{proof}Apply Theorem~\ref{I:thm:independentEA} and completeness. Alternatively, use the direct arithmetic construction of Theorem~\ref{I:item:editorial-18}.\end{proof}

\section{Further correspondence}\label{I:app:letters}\index{Solovay--Enayat correspondence}
The following extracts are from my correspondence with Robert Solovay in 2002. Mathematical notation and quotation marks have been typeset anew. The first two extracts omit the remainder of the respective messages.

\letterheading{I:let:unroll}{25 February 2002, 15:58 PST. Robert Solovay to Ali Enayat.}
\begin{letterbox}
The point is that a model of S can be unrolled to a model of $I\Delta_0+\mathrm{Exp}$ with an automorphism $j$. The fixed points of $j$ are essentially the Cantorian cardinals; and a cardinal is strongly Cantorian just in case it and all its predecessors are fixed by $j$.

But one needs to think through that these remarks *and* your argument [which I have not yet thought through!] can be carried out in PA. [It's not very exciting to prove Con(SA) implies Con(PA) in ZFC !] This should be routine, but I lack the time at the instant to do this since I am prearing for a trip.
\end{letterbox}

\letterheading{I:let:may13}{13 May 2002, 00:32 PDT. Robert Solovay to Ali Enayat.}
\begin{letterbox}
On Sun, 12 May 2002, Ali Enayat wrote:

[snip]

``2. Now, presumably it is straightforward to prove in S that the longest initial segment of cantorian cardinals satisfies $I\Delta_0+\mathrm{Exp}$. Am I right?''

Yes, this is right. Note that for S, it is true that a cardinal all of whose predecessors are cantorian is strongly Cantorian. [As I remarked in a previous letter, the corresponding result is not a theorem in the NFU context.]
\end{letterbox}

\letterheading{I:let:may15}{15 May 2002, 00:05 PDT. Robert Solovay to Ali Enayat.}
\begin{letterbox}
First a minor remark. Unlike NFU, S has no type level ordered pair.

Still one can take Z to be the collection of sets whose transitive closure has cardinality at most that of V. This is a rather ungainly collection. But if I is a model of $I\Delta_0+\mathrm{Exp}$, the corresponding model is not so bad:

It satisfies

Extensionality, Foundation, Choice, Pairing, Union, Power Set, $\Delta_0$ Comprehension.

Infinity, of course fails. I don't see yet what form of replacement, if any, is valid. Perhaps the analogue of $\Delta_1$-admissibility is valid. Definitely, the analogue of $\Sigma_1$-admissibility need not hold.

I guess, I'm unclear when you thinking of S whether you want Z [and Z*] to be analogues of $\omega$ or the hereditarily finite sets.

--Bob
\end{letterbox}

\letterheading{I:let:oct5}{5 October 2002, 21:21:39 PDT. Robert Solovay to Ali Enayat.}
\begin{letterbox}
Ali,

In discussing your ``automorphism'' version of my ``S and J'' result, I may have agreed to something I don't see.

In what follows, i shall assume that all models are countable. [Probably I don't need this.]

Let M be a model of S. Then M can be unwound to a model of Exp equipped with an auto j such that for some $x\in M$:

1) $J(x)$ exists.

2) $j(x)>x$;

3) The set $\{j^n(J(x)):n\in\omega\}$ is cofinal in M.

Conversely, let M be a model of Exp equipped with an automorphism j such that, for some $x\in M$, 1) and 2) hold. We can cut M down to an initial segment such that 1) - 3) hold and that initial segment can be ``coiled up'' into a model of S.

HOWEVER:

I do not see how to get a model of S from a model of Exp equipped with an automorphism j such that the set of elements moved by j contains a tail of M.

Of course, I am always willing to be enlightened if I am just missing something.

--Bob
\end{letterbox}

\clearpage
\renewcommand{\chaptermarklocal}{II}
\setcounter{section}{0}\setcounter{subsection}{0}\setcounter{theorem}{0}\setcounter{equation}{0}
\renewcommand{\thesection}{\chaptermarklocal.\arabic{section}}
\makeatletter
\let\sectionname\@empty
\def\Hy@chapapp{section}
\renewcommand{\theHsection}{II.\arabic{section}}
\renewcommand{\theHequation}{II.\arabic{equation}}
\makeatother
\clearpage\phantomsection\addcontentsline{toc}{monographchapter}{Chapter II: Proof-theoretic aspects}\markboth{Chapter II}{Chapter II}\begin{center}{\Large\bfseries Chapter II\par}\medskip{\large\bfseries Proof-theoretic aspects\par}\end{center}\medskip\noindent\textbf{Synopsis. }
Let $\mathsf{S}$ be Jensen's \textsf{NFU} augmented by the negation of Infinity, and consider $\EA$ and $\EAp$, where $\mathrm{Supexp}$ asserts total superexponentiation. Building on the model-theoretic results of Chapter I, we reconstruct results of Robert Solovay originating in his correspondence with the author in 2002. For a fixed finite axiomatization $\mathsf F$ of elementary arithmetic, we establish the following assertions:
\[
\begin{aligned}
\EA&\vdash\Con(\mathsf{S})\to\Con({\mathsf F}),\\
\EAp&\vdash\Con(\mathsf{S}),\\
\EA+B\Sigma_1&\nvdash\Con({\mathsf F})\to\Con(\mathsf{S}).
\end{aligned}
\]
We also show that not every countable model of $\EA+B\Sigma_1$ is realizable as strongly Cantorian arithmetic, and that some countable model of $\mathsf{S}$ has strongly Cantorian arithmetic admitting no end extension satisfying $\EAp$.
\section{Introduction}\label{II:sec:intro}
\subsection{Historical background and mathematical motivation}
Write $\mathsf{S}=\mathsf{NFU}+\neg\mathrm{Inf}$ for finite \textsf{NFU} in Jensen\'s sense and $\EA$ for elementary arithmetic (see Subsection~\ref{II:subsec:principal}). In Chapter I, we gave a proof of Solovay's equiconsistency theorem for finite \textsf{NFU} and elementary arithmetic (Theorem I), and studied the arithmetic of the strongly Cantorian cardinals (Theorems II and III). This chapter takes up two questions left by these results. \emph{How much arithmetic is needed to prove the consistency implications? Which models of arithmetic can occur as the strongly Cantorian arithmetic of a model of finite \textsf{NFU}?}

Both questions go back to my correspondence with Robert Solovay in 2002 \cite{I:Letters}. In February (printed lines 244--250), Solovay pointed out that the two directions of the equiconsistency theorem behave quite differently: elementary arithmetic proves one implication but not the other. In his letter of 17 May (lines 1312--1316), he noted that arithmetic with total superexponentiation proves the consistency of finite \textsf{NFU} outright.

Two passages in the October correspondence are particularly relevant to the proofs developed here. In his letter of 8 October, entitled ``Herbrand's theorem and all that'' (lines 1902--1913), Solovay gives a weaker two-tower estimate in place of his earlier sharper numerical estimate, observing that the weaker bound suffices for separation. In his letter of 11 October, entitled ``Thoughts on Herbrand'' (lines 2264--2267), he explicitly invokes finite axiomatizability of elementary arithmetic and distinguishes the extra difficulty of using the full axiom scheme. We follow this finite-presentation convention throughout.

The structural questions are treated in the letter of 6 October, ``A counterexample'' (lines 1823--1872), and the corrected letter of 8 October, ``Let's try again'' (lines 2019--2028). The former uses cut incompleteness; the latter places an alleged contradiction proof for $\mathsf{S}$ inside the strongly Cantorian arithmetic of a model of $\mathsf{S}$. The present arguments reconstruct these results using the arithmetic constructions of Chapter I and the second-order framework of Enayat and Wong \cite{I:EW}. We do not establish all the quantitative and formalized assertions announced in the correspondence.\footnote{In the letter of 17 February (\cite[lines 253--256]{I:Letters}), Solovay announces a lower bound of $J(n)$ on the length of an arithmetic proof of $J^3(\bar n)\downarrow$, and a polynomial upper bound in $n$ for the corresponding proof in $\mathsf{S}$. Our Section~\ref{II:sec:separation} uses only elementary bounds on proof codes. In the letter of 6 February (\cite[lines 97--103]{I:Letters}), following the tentative retraction of 5 February (lines 84--90), he also announces that arithmetic with total superexponentiation proves agreement on translated $\Pi_1$ theorems; the translation is described in lines 62--73. We do not establish that uniform formalized assertion.}

Chapter I is independent of Chapter II: its equiconsistency theorem and its extraction and realization results do not use the proof-theoretic estimates established here. Our analysis of strongly Cantorian arithmetic draws on Proposition~\ref{I:prop:fixedidentities} and Theorems~\ref{I:item:editorial-43} and~\ref{I:thm:canonicaltail}(c) of Chapter I. Chapter I, Proposition~\ref{I:prop:inequality}, supplies the model-theoretic prototype for our upper consistency argument.

In his letter of 6 February 2002 (\cite[lines 97--103]{I:Letters}), Solovay describes his use of Herbrand's theorem in place of model theory. We retain Herbrand reduction in Sections~\ref{II:sec:local} and~\ref{II:sec:upper}. In the latter section, however, we use Enayat--Wong \cite[Lemma 3.2 and Proposition 2.6]{I:EW} to pass from the consistency of an auxiliary universal theory to a complete consistent extension in second-order arithmetic, and then use conservation to obtain the desired first-order consistency assertion. Since Solovay's complete proof is unavailable, we cannot identify precisely which of his syntactic arguments are replaced by this passage.

Write $\mathcal N_{\mathcal A}$ for the canonical arithmetic unrolling and $\SC(\mathcal A)$ for the strongly Cantorian arithmetic (Chapter I, Theorem II). Put
\[
 T_{\rm unr}=\bigcap_{\mathcal A\models \mathsf{S}}\operatorname{Th}_{L_1}(\mathcal N_{\mathcal A}),\qquad
 T_{\rm SC}=\bigcap_{\mathcal A\models \mathsf{S}}\operatorname{Th}_{L_1}(\SC(\mathcal A)).
\]
In his letter of 16 October 2002 (\cite[lines 2279--2282]{I:Letters}), Solovay announced that $T_{\rm unr}=\operatorname{Th}(\EA)$. Chapter I, Subsection~\ref{I:sec:unrcommon}, proves this characterization by strengthening the finite Jensen construction. The analogous question for strongly Cantorian arithmetic is natural: does $T_{\rm SC}$ admit an independently formulated arithmetic axiomatization? Theorem C gives a partial answer:
\[
 \operatorname{Th}(\EA+B\Sigma_1)\subsetneq T_{\rm SC}.
\]
We return to this question in Section~\ref{II:sec:structural}.

\subsection{Basic definitions and principal results}\label{II:subsec:principal}\index{finite axiomatization of EA}\index{elementary arithmetic}\index{consistency predicates}
We use ZFC for external model-theoretic arguments, distinguishing these from assertions proved in elementary arithmetic or its extensions. As in Chapter I, Subsection I.1.2, $\mathcal A$ denotes a structure and $A$ its universe. We write $M\subseteq_e N$ for an end extension. Stage indices and fixed tower margins are standard natural numbers unless explicitly quantified in arithmetic.

The language $L_1$ has constants $0,1$, binary functions $+,\cdot$, and order $\le$; $L_1(\exp)$ adds the unary function $\exp(x)=2^x$. We use the theories $\EA$ and $\EAp$, where $\mathrm{Exp}$ asserts totality of exponentiation.
Here $\mathrm{Supexp}$ asserts totality of $J$, with $e(0,x)=x$, $e(i+1,x)=2^{e(i,x)}$ and $J(i)=e(i,1)$. The computation convention and proof coding are specified in Section~\ref{II:sec:interpret}. We write $B\Sigma_1$ for the collection scheme
\[
 \forall x<a\,\exists y\,\varphi(x,y,\bar p)\ \longrightarrow\
 \exists b\,\forall x<a\,\exists y<b\,\varphi(x,y,\bar p),
\]
where $\varphi$ ranges over $\Sigma_1$ formulae of $L_1$.

We follow Chapter I, Definition~\ref{I:def:nfu}: $L_{\mathsf{NFU}}$ consists of membership and the unary sethood predicate, with logical equality. \textsf{NFU} has the sethood and weak extensionality axioms and stratified comprehension. A stratification assigns equal types in equality atoms and raises type by one across membership; sethood imposes no constraint. With $\mathrm{Inf}$ denoting Jensen's assertion that some nonempty set-coded linear order has no least element, put $\mathsf{S}=\mathsf{NFU}+\neg\mathrm{Inf}$. Ordered pairs are the defined Kuratowski pairs. For a set $X$, write $X^\iota=\{\{x\}:x\in X\}$ and $T(|X|)=|X^\iota|$. For $\mathcal A\models \mathsf{S}$ the strongly Cantorian cardinals are
\[
 \SC(\mathcal A)=\{a\in D:\forall b\le a\ (T(b)=b)\},
\]
where $D$ is its cardinal domain (Chapter I, Proposition~\ref{I:prop:sc}). Write $\mathcal S(\mathcal A)$ for the two-sorted structure of Chapter I, Definition~\ref{I:def:traces}, and use SC for its arithmetic reduct when no ambiguity arises.

By H\'ajek--Pudl\'ak \cite[Theorem V.5.6]{II:hp}, elementary arithmetic is finitely axiomatizable. Fix a finite subset $\mathsf F$ of its ordinary schematic presentation that axiomatizes elementary arithmetic. For a theory $R$ with the elementary proof recognizer specified in Section~\ref{II:sec:interpret}, put
\[
 \Con(R)=\forall p\,\neg\Prf_R(p,\ulcorner\bot_R\urcorner).
\]
External deductive equivalence of $\mathsf F$ and elementary arithmetic does not by itself establish internal equivalence of their finite and schematic consistency predicates.

Throughout this chapter, the proof predicates are those of Subsection~\ref{II:subsec:coding}.

\medskip\noindent\textbf{Theorem A (Consistency).} For the fixed finite axiomatization $\mathsf F$:
\[
\begin{aligned}
\text{(a)}\quad &\EA\vdash\Con(\mathsf{S})\to\Con({\mathsf F}),\\
\text{(b)}\quad &\EAp\vdash\Con(\mathsf{S}),\\
\text{(c)}\quad &\EA+B\Sigma_1\nvdash\Con({\mathsf F})\to\Con(\mathsf{S}).
\end{aligned}
\]
The proofs are Theorems~\ref{II:thm:lower}, \ref{II:thm:upper} and \ref{II:thm:separation}, respectively. Part (c) does not use part (b).

\medskip\noindent\textbf{Theorem B (Local consistency).} There is a fixed standard $k\ge1$ such that
\[
 \EA\vdash\forall p\bigl(J^2(e(k,p))\downarrow\to\neg\Prf_{\mathsf F}(p,\ulcorner0=1\urcorner)\bigr).
\]
The proof is Theorem~\ref{II:thm:lc-f}.

\medskip\noindent\textbf{Theorem C (Nonrealizability).} For $k$ as in Theorem B, define $C_0(x)$ by $J(x)\downarrow$ and
\[
 C_{i+1}(x)\longleftrightarrow C_i(2^x)\land
 \forall y(C_i(y)\to C_i(2^x+y)).
\]
Put $\Phi_k=\forall p(C_k(p)\to\neg\Prf_{\mathsf F}(p,\ulcorner0=1\urcorner))$.
\begin{enumerate}
\item[(a)] For every $\mathcal A\models \mathsf{S}$, the arithmetic on $\SC(\mathcal A)$ satisfies $\Phi_k$.
\item[(b)] There is a countable $K\models\EA+B\Sigma_1+\neg\Phi_k$. In particular $\EA+B\Sigma_1\nvdash\Phi_k$, and $K$ is not realizable as strongly Cantorian arithmetic.
\item[(c)] There is a countable $(K,\mathfrak X)\models\mathsf{WKL}_0^*$ such that $(K,\mathfrak X)\not\cong\mathcal S(\mathcal A)$ for every $\mathcal A\models \mathsf{S}$.
\end{enumerate}
The proofs are in Subsection~\ref{II:subsec:sc-positive} and Theorems~\ref{II:thm:sc-sentence}, \ref{II:thm:nonrealization}, including the two-sorted consequence following the latter theorem.

\medskip\noindent\textbf{Theorem D (End-extension obstruction).} There is a countable $\mathcal A\models \mathsf{S}$ such that
\[
 \neg\exists N\bigl(\SC(\mathcal A)\subseteq_e N\land N\models\EAp\bigr),
\]
where $\SC(\mathcal A)$ carries its transported arithmetic. The proof is Theorem~\ref{II:thm:actual-sc}, using Theorem A(b) and Lemma~\ref{II:lem:derivability}.

\subsection{Organization of the chapter}
Section~\ref{II:sec:interpret} establishes the two fixed arithmetic interpretations and the lower consistency implication. Section~\ref{II:sec:local} develops the local consistency estimate using a universal expansion and localized Herbrand reduction. Section~\ref{II:sec:upper} establishes the numerical ground valuations and develops the second-order winding-up argument. Section~\ref{II:sec:separation} constructs the separating model using parameter-dependent compactness and the transfer from SC to QC. Section~\ref{II:sec:structural} applies cut displacement and interpreted incompleteness to the two structural questions.

\section{Arithmetic interpretations and proof conventions}\label{II:sec:interpret}\index{arithmetic interpretations}
We shall use two interpretations of elementary arithmetic in finite \textsf{NFU}. The first is the arithmetic of the strongly Cantorian cardinals studied in Chapter I, Theorem~\ref{I:item:editorial-43}. For the proof of separation in Section~\ref{II:sec:separation}, we need a second, possibly larger, domain: the cardinals lying below some Cantorian cardinal. The reason for introducing it is that a superexponential computation may exist in the larger domain without existing in the smaller one. Before studying these domains, we fix our conventions for arithmetic and proofs.

\subsection{Arithmetic and coding}\label{II:subsec:coding}\index{proof coding}\index{superexponentiation}
We use the languages $L_1$ and $L_1(\exp)$ of Subsection~\ref{II:subsec:principal}. Bounded formulae in the latter language may contain exponential terms in their bounds. An elementary numerical function has a bounded graph provably total in elementary arithmetic in $L_1(\exp)$; we do not assume that this graph is bounded in $L_1$. We write $R^{\mathrm{rel}}$ for the relational translation of a fixed exponential-language formula $R$ into $L_1$, using the total functional graph of exponentiation. In particular, bounded absoluteness between exponential cuts applies to $R$ in the expanded language, and hence to its relational translation in models of elementary arithmetic.

We use the partial tower functions $e$ and $J$ of Subsection~\ref{II:subsec:principal}. To specify their computation convention, a list of $l$ entries below $2^h$ can be represented by a number $w<2^{hl}$, with its $i$th entry the remainder modulo $2^h$ of the quotient of $w$ by $2^{hi}$. The width and length are recorded separately, or packed with the code by elementary pairing. More explicitly, the entry relation is
\[
 \operatorname{Entry}(w,h,i,v)\iff v<2^h\land
 \exists q\le w\,\exists r<2^{hi}\,
 (w=q2^{h(i+1)}+v2^{hi}+r).
\]
All these tests are bounded in $L_1(\exp)$. Write $Q(a,b,w)$ for the resulting bounded test that $w$ records a list of length $a+1$ with entries $v_i$ satisfying
\[
 v_0=1,\qquad v_a=b,\qquad \forall i<a\ (v_{i+1}=2^{v_i}).
\]
Thus $J(a)=b$ abbreviates $\exists w\,Q(a,b,w)$, and $J(a)\downarrow$ abbreviates $\exists b,w\,Q(a,b,w)$. For $e(a,x)$ replace the initial entry by $x$. Bounded induction gives uniqueness of the final value and agreement of any two computations on their common initial segment. In particular, elementary arithmetic proves
\begin{align*}
 Q(a,b,w)\land Q(a,b',w')&\to b=b',\\
 Q(a,b,w)&\to\exists u\,Q(a+1,2^b,u),\\
 Q(a,b,w)\land i\le a&\to\exists v,u\,Q(i,v,u).
\end{align*}
Prefix extraction and appending one further entry are elementary operations on supplied codes and values. Since the entries in a $J$-computation are nondecreasing, a computation with final value $b$ can be recoded with width $b+1$ and length $a+1$, using a block code below $2^{(a+1)(b+1)}$ before packing. This elementary recoding bound will be used in Section~\ref{II:sec:structural}. No totality of $J$ is asserted in elementary arithmetic.

For the fixed finite axiomatization $\mathsf F$ selected in Subsection~\ref{II:subsec:principal} we use the sequential calculus of H\'ajek--Pudl\'ak \cite[Section V.5(d), in particular V.5.16]{II:hp}, with explicit equality axioms and elementary syntax coding. A proof is a coded finite sequence of sequents with references to earlier premises; its length $\ell(p)$ is distinguished from its numerical code $p$. We use canonical binary Horner numerals $B_0=0$, $B_1=1$, $B_{2m}=2\cdot B_m$ and $B_{2m+1}=2\cdot B_m+1$ for $m\ge1$, writing $\bar m=B_m$. Numeral substitution and recognition of the fixed finite axiom list are elementary. For $\mathsf{S}$, stratification is recognized by solving the integer difference constraints on the variables of a formula after bound-variable renaming. Each connected component can be assigned a potential by following a spanning tree and checking the remaining edges. Thus axiom recognition is elementary also for $\mathsf{S}$. Proof predicates refer to ordinary-language strings, with exponential-language displays understood as relational abbreviations where appropriate. When using a result stated for a different proof predicate, we must justify the passage to this convention.

\subsection{Strongly Cantorian and quasi-Cantorian arithmetic}\label{II:subsec:domains}\index{arithmetic!quasi-Cantorian}\index{arithmetic!strongly Cantorian}\index{quasi-Cantorian arithmetic}\index{strongly Cantorian arithmetic}
Fix $\mathcal A\models \mathsf{S}$ and let $(N,f)$ be its canonical arithmetic unrolling (Chapter I, Theorems~\ref{I:item:editorial-18} and~\ref{I:item:editorial-40}). With $D$ its cardinal domain and $\kappa=|V|$, write
\[
 D_n=d_n[D],\qquad N=\bigcup_{n<\omega}D_n,\qquad
 d_n(a)=d_{n+1}(T(a)),\qquad f(d_n(a))=d_n(T(a)).
\]
The stage indices are external. Put
\[
 I=\operatorname{Ifix}(f),\qquad H=\{x\in N:\exists y\in\operatorname{Fix}(f)\ (x\le y)\}.
\]
By Chapter I, Proposition~\ref{I:prop:fixedidentities}, $d_0[\SC(\mathcal A)]=I$ and $d_0[\operatorname{Can}(\mathcal A)]=\operatorname{Fix}(f)$. Define the auxiliary domain in $\mathcal A$ by
\[
 \mathrm{QC}(a)\ \Longleftrightarrow\ a\in D\land
 \exists b\in D\,(a\le b\land T(b)=b).
\]
Indeed, since $D_0$ is initial and contains all fixed points,
\begin{align*}
 a\in\mathrm{QC}(\mathcal A)
 &\iff \exists b\in D\,(a\le b\land T(b)=b)\\
 &\iff \exists y\in\operatorname{Fix}(f)\,(d_0(a)\le y)\\
 &\iff d_0(a)\in H.
\end{align*}
Thus $d_0[\mathrm{QC}(\mathcal A)]=H$. In the notation of Chapter I, Subsection~\ref{I:sec:fixed}, the four domains satisfy
\[
 I\subseteq C=\operatorname{Fix}(f)\subseteq H\subsetneq N.
\]
The distinction between $I$ and $H$ is important in Subsection~\ref{II:subsec:sep-transfer}: a double superexponential computation in SC can be extended to a triple computation in QC. We use QC solely for the domain defined here.

\begin{lemma}\label{II:lem:expcuts}Both $I$ and $H$ are proper exponential cuts of $N$, and $I\subseteq H\subseteq D_0$.\end{lemma}
\begin{proof}
For $I$ this follows from the fixed-cut argument in Chapter I, Theorem~\ref{I:item:editorial-43}. For $H$, if $x\le a$ and $y\le b$ with $a,b$ fixed by $f$, then
\[
 x+y\le a+b,\qquad xy\le ab,\qquad 2^x\le 2^a.
\]
The upper bounds are fixed because $f$ is an arithmetic automorphism. The fixed points include $0,1$, so these inequalities give successor and operation closure. By Chapter I, Theorem~\ref{I:thm:canonicaltail}(a), all fixed points are at most $f(d_0(\kappa))<d_0(\kappa)$. This gives properness and the claimed inclusions.
\end{proof}

\begin{lemma}\label{II:lem:cutcollection}Every proper exponential cut $K$ of a model $M\models\EA$ satisfies $\EA+B\Sigma_1$.\end{lemma}
\begin{proof}
Bounded formulae in $L_1(\exp)$ are absolute between $K$ and $M$, by induction on formulae using closure under the operations and initiality. A failure of bounded induction in $K$ would have a least counterexample in $M$ below a supplied counterexample in $K$, and its predecessor would contradict the induction step in $K$. The basic axioms and total exponentiation are inherited.
For collection, suppose $a\in K$ and $K\models\forall x<a\,\exists y\,\delta(x,y,\bar p)$ with $\delta$ bounded. Choose $c\in M\setminus K$. In $M$ put
\[
 L(x,y)\iff y<c\land\delta(x,y,\bar p)
       \land\forall z<y\,\neg\delta(x,z,\bar p).
\]
For each $x<a$ there is a unique $y$ satisfying $L(x,y)$, and $y\in K$ since a witness already exists in $K$. If $a>0$, bounded induction in $M$ gives $m<c$ such that
\[
 \exists x<a\,L(x,m)\quad\land\quad
 \forall x<a\,\forall y<c\,(L(x,y)\to y\le m).
\]
The first conjunct implies $m\in K$; the second and bounded absoluteness give
\[
 K\models\forall x<a\,\exists y<m+1\,\delta(x,y,\bar p).
\] The case $a=0$ is immediate. Packing the existential witnesses of a $\Sigma_1$ formula into a single number reduces collection for such formulae to this bounded case.
\end{proof}

\begin{center}
\begin{tikzpicture}[x=1cm,y=.52cm]
\foreach \y/\len/\lab in {3/3/$I$,2/5/$H$,1/7/$D_0$,0/9/$N$}{\draw (0,\y)--(\len,\y);\node[left] at (0,\y){\lab};\fill (0,\y) circle(1.3pt);}
\draw[-{Stealth}] (8.7,0)--(9.5,0);\fill (7,1) circle(1.5pt);\node[right] at (7,1){$d_0(\kappa)$};\node[below] at (0,0){$0$};
\end{tikzpicture}

The nested domains (schematically; $I$ and $H$ may coincide).
\end{center}
\subsubsection{Defining the arithmetic graphs}\label{II:subsec:graphs}
Although the unrolling gives arithmetic operations externally, an interpretation in $\mathsf{S}$ requires formulae defining those operations on the original cardinals. For this purpose we use the partial cardinal operations of Chapter I, Definitions~\ref{I:item:editorial-4} and~\ref{I:item:editorial-10}. Explicitly, with all cardinal arguments in $D$, the graphs are
\begin{align*}
 \operatorname{Add}(a,b,c)\iff {}&\exists X,Y\,[\operatorname{Set}(X)\land\operatorname{Set}(Y)\\
 &\quad\land X\cap Y=\varnothing\land |X|=a\land |Y|=b
 \land |X\cup Y|=c],\\
 \operatorname{Mult}(a,b,c)\iff {}&(b=0\land c=0)\lor\bigl(b\ne0\land\exists\mathcal F\,[\operatorname{Set}(\mathcal F)\\
 &\quad\land |\mathcal F|=T(a)\land |\bigcup\mathcal F|=c\\
 &\quad\land\forall X\in\mathcal F\,(\operatorname{Set}(X)\land X\ne\varnothing\land |X|=b)\\
 &\quad\land\forall X,Y\in\mathcal F\,(X\ne Y\to X\cap Y=\varnothing)]\bigr),\\
 \operatorname{Exp}_2(a,b)\iff {}&\exists X\,(\operatorname{Set}(X)\land |X|=a\land |\mathcal P(X)|=T(b)).
\end{align*}
The empty family is allowed. These are fixed \textsf{NFU} formulae, with the cardinal and type-raising notation expanded as in Chapter I, Definition~\ref{I:def:cantorian}. The type corrections in multiplication and exponentiation are essential. Chapter I, Lemmas~\ref{I:item:editorial-5} and~\ref{I:item:editorial-12}, proves preservation and reflection of these graphs under $T$; Lemma~\ref{I:item:editorial-7}, Proposition~\ref{I:item:editorial-9} and Lemma~\ref{I:item:editorial-12} give functionality. Chapter I, Lemma~\ref{I:item:editorial-6} and Proposition~\ref{I:prop:exp-accom}, show that the operations become total in the direct limit. To restrict them to SC and QC we need the following observation.

\begin{lemma}[Reflection to stage zero]\label{II:lem:reflection}
For a basic operation graph $G$ from the preceding list and a tuple $\bar a$ of cardinals,
\[
 N\models G(d_0(\bar a))\quad\Longleftrightarrow\quad \mathcal A\models G(\bar a),
\]
where on the left $G$ denotes the corresponding ambient arithmetic graph.
\end{lemma}
\begin{proof}
The right-to-left direction follows from the definition of the direct-limit graph (Chapter I, Subsection~\ref{I:sec:direct}). Conversely, a graph witness in the direct limit occurs at some standard stage $j$. The representatives of the tuple at that stage are $T^j(\bar a)$. Apply reflection (Chapter I, Lemmas~\ref{I:item:editorial-5} and~\ref{I:item:editorial-12}) $j$ times to obtain the graph at stage zero. This is external finite induction on $j$. The statement concerns basic graphs, not arbitrary terms with intermediate values outside the stage.
\end{proof}

Let $\sigma$ be the interpretation with domain $\SC$ and $\tau$ the interpretation with domain QC, both using the three graphs just defined, cardinal order, and the cardinals of the empty set and a singleton as constants. Equality is ordinary equality of cardinal objects. Here are the recursive clauses for either interpretation $\rho\in\{\sigma,\tau\}$. Write $D_\rho$ for its domain predicate and $V_\rho(t,z)$ for the formula asserting that $z$ is the value of the arithmetic term $t$. For a variable $x$, a constant $c\in\{0,1\}$, and a binary operation $\circ\in\{+,\cdot\}$, put
\begin{align*}
 V_\rho(x,z)&\equiv D_\rho(z)\land z=x,\\
 V_\rho(c,z)&\equiv D_\rho(z)\land z=c^{\rho},\\
 V_\rho(t\circ u,z)&\equiv D_\rho(z)\land\exists v,w\,
 (V_\rho(t,v)\land V_\rho(u,w)\land G_\circ(v,w,z)),\\
 V_\rho(\exp(t),z)&\equiv D_\rho(z)\land\exists v\,
 (V_\rho(t,v)\land\operatorname{Exp}_2(v,z)).
\end{align*}
Here $G_+=\operatorname{Add}$ and $G_{\cdot}=\operatorname{Mult}$; $z=c^\rho$ abbreviates the fixed cardinal definition of the constant. The last clause is used for exponential-language displays, with the relational convention of Subsection~\ref{II:subsec:coding}. For $R\in\{=,\le\}$ the formula translation is given by
\begin{align*}
 (tRu)^\rho&\equiv\exists v,w\,(V_\rho(t,v)\land V_\rho(u,w)\land vR^\rho w),\\
 (\neg\varphi)^\rho&\equiv\neg\varphi^\rho,\\
 (\varphi\land\psi)^\rho&\equiv\varphi^\rho\land\psi^\rho,\\
 (\exists x\,\varphi)^\rho&\equiv\exists x\,(D_\rho(x)\land\varphi^\rho).
\end{align*}
The other connectives and quantifiers are obtained by duality. All auxiliary variables are fresh. The graph totality and uniqueness required by these clauses follow from the next proposition.

\begin{proposition}[Fixed interpretations]\label{II:prop:fixedinterpret}
For each $\mathcal A\models \mathsf{S}$, the structures interpreted by $\sigma$ and $\tau$ are isomorphic via $d_0$ to $I$ and $H$, respectively. Both interpret elementary arithmetic, and for every fixed bounded $L_1(\exp)$-formula $\delta(\bar x)$,
\[
 \mathsf{S}\vdash\forall\bar x\left(\bigwedge_i\SC(x_i)\to(\delta^\sigma(\bar x)\leftrightarrow\delta^\tau(\bar x))\right).
\]
\end{proposition}
\begin{proof}
Lemma~\ref{II:lem:expcuts} supplies closure under the ambient operations, so their outputs lie in the respective domain and hence in $D_0$. Lemma~\ref{II:lem:reflection} supplies the required graph witnesses in $\mathcal A$. Functionality and agreement with the ambient operations follow from the same lemma. Thus the interpretations have the claimed arithmetic structures. Lemma~\ref{II:lem:cutcollection} gives elementary arithmetic on both domains, and bounded absoluteness gives the displayed equivalence in every model of $\mathsf{S}$. Since the displayed sentence holds in every model of $\mathsf{S}$, it is provable in $\mathsf{S}$ by completeness. In particular, for each of the finitely many axioms of $\mathsf F$ and each domain and graph condition there is a fixed $\mathsf{S}$-proof of its translation. Here the finiteness of $\mathsf F$ is important: only finitely many translated axiom proofs are needed.
\end{proof}

For later use, we record the uniform treatment of numerals in these relational interpretations. For each closed binary numeral $B_n$, the fixed proofs of totality and functionality of the interpreted operations give proofs of
\[
 \exists!z\,V_\sigma(B_n,z),\qquad
 \forall z\,(V_\sigma(B_n,z)\to V_\tau(B_n,z)).
\]
For the second assertion, the constants agree and the operation graphs on SC are the restrictions of those on QC, by Proposition~\ref{II:prop:fixedinterpret}. Starting with the constant clauses, construct the deductions along the subterm occurrences of $B_n$: at a compound occurrence instantiate the fixed totality and functionality deductions at the values of its immediate subterms, and use the defining clause for $V_\rho$. The same construction proves agreement of the two values. The numeral has $O(\log(n+2))$ symbols; even with duplication of the local deductions the resulting codes have an elementary bound in $n$. Bounded induction on the subterm list verifies the deductions, using the proof conventions of Subsection~\ref{II:subsec:coding}. Consequently, interpreted existential introduction at a numeral and transfer of that numeral from SC to QC are elementary proof transformations whose correctness is provable in elementary arithmetic. No uniform truth predicate is involved.

\subsection{Lower consistency}\label{II:subsec:lower}\index{consistency!lower implication}
\begin{theorem}[Lower consistency for the fixed finite presentation]\label{II:thm:lower}
Under the common elementary proof conventions of Subsection~\ref{II:subsec:coding},
\[
 \EA\vdash\Con(\mathsf{S})\to\Con({\mathsf F}).
\]
\end{theorem}
\begin{proof}
We give the proof for $\sigma$; the same argument applies to $\tau$. Since $\mathsf F$ is finite, Proposition~\ref{II:prop:fixedinterpret} allows us to choose, once and for all, proofs in $\mathsf{S}$ of the translated axioms of $\mathsf F$ and of the assertions that the interpreted operations are total and functional. It remains to see that the passage from an $\mathsf F$-proof to an $\mathsf{S}$-proof can be carried out in elementary arithmetic. For a sequent $\Gamma=\langle\varphi_0,\ldots,\varphi_{m-1}\rangle$, put
\begin{equation}\label{II:eq:guarded-arithmetic-sequent}
 G_\rho(\Gamma)=\forall\bar x\left(
 \bigwedge_{x\in\mathrm{FV}(\Gamma)}D_\rho(x)
 \to\bigvee_{i<m}\varphi_i^\rho\right),
\end{equation}
where $\bar x$ lists the free variables of $\Gamma$ and the empty disjunction is falsity. Translate a coded sequential deduction by deriving these guarded sentences in the order of the original sequents. Boolean inferences commute with translation; quantifier inferences use the guards, nonemptiness and the fixed functionality proofs for translated terms. Equality uses the fixed graph conditions. Insert the chosen axiom proofs at nonlogical initial sequents. Capture-avoiding substitution and these local proof operations have elementary bounds for a fixed relational interpretation (compare Visser \cite[Section 3.5, p.~137]{II:visser}). Let $p$ code the sequence $\langle\Gamma_i:i<r\rangle$. Construct a single sequential derivation by appending the local deductions, recording the line $a_i$ at which $G_\rho(\Gamma_i)$ occurs. Write $P_j$ for the deduction constructed after treating the first $j$ sequents. We prove by bounded induction that
\begin{equation}\label{II:eq:arithmetic-proof-invariant}
 \operatorname{Ded}_{\mathsf{S}}(P_j)\land
 \forall i<j\,(a_i<\operatorname{lh}(P_j)\land
 \operatorname{Line}(P_j,a_i)=\ulcorner G_\rho(\Gamma_i)\urcorner).
\end{equation}
Here $\operatorname{Ded}_{\mathsf{S}}$ checks a sequence of valid inference steps, $\operatorname{lh}$ counts its lines, and $\operatorname{Line}$ extracts a line (sentences are represented by singleton sequents). For example, the cut step uses the two guarded premises under the union of their free-variable guards and the propositional inference
\[
 \frac{\bigvee\Gamma^\rho\lor A^\rho\qquad
       \bigvee\Delta^\rho\lor\neg A^\rho}
      {\bigvee\Gamma^\rho\lor\bigvee\Delta^\rho}.
\]
Universal closure gives the new guarded sentence; variables absent from the conclusion can be instantiated by the interpreted zero, using nonemptiness. For a fixed interpretation, the lengths and codes of the translated formulae and of the deductions for individual inferences are bounded by elementary functions of $p$. Since earlier deductions may be cited rather than repeated, the concatenation of at most $r$ such deductions also has an elementary bound. This bound permits the construction of the sequence and the proof of \eqref{II:eq:arithmetic-proof-invariant} by bounded induction. Append the fixed deduction from the translated arithmetic contradiction to the selected contradiction of $\mathsf{S}$. The resulting elementary function $t$ satisfies
\[
 \EA\vdash\forall p\bigl(\Prf_{\mathsf F}(p,\bot_{\mathsf F})\to\Prf_{\mathsf{S}}(t(p),\bot_{\mathsf{S}})\bigr).
\]
Contraposition gives the theorem. The same construction through $\tau$ will be used in Section~\ref{II:sec:separation} to translate the proof obtained by the inconsistency injection.
\end{proof}

\section{Finite local consistency}\label{II:sec:local}\index{local consistency}
Here we follow the Herbrand-based strategy of Solovay's letter of 8 October 2002 (\cite[lines 1902--1913]{I:Letters}), using the cut-elimination results of H\'ajek--Pudl\'ak \cite[Lemma V.5.15 and Theorem V.5.19]{II:hp}. The second-order methods of Enayat--Wong are not needed in this section.
Why does the local consistency estimate in Theorem B (Subsection~\ref{II:subsec:principal}) involve two successive applications of superexponentiation? Suppose we are given a proof of $0=1$ from $\mathsf F$. Herbrand's theorem reduces the contradiction to a finite collection of ground instances of universal axioms, provided we first replace $\mathsf F$ by a suitable universal theory. We must then evaluate the terms occurring in these instances. The first tower bounds the passage to the Herbrand disjunction, and the second bounds the evaluation of its terms. Both arguments take place in elementary arithmetic, where the alleged proof may have nonstandard length. The signature and the constants in our estimates are chosen in the metatheory.

Recall the choice of $\mathsf F$ in Subsection~\ref{II:subsec:principal}. By H\'ajek--Pudl\'ak \cite[Theorem V.5.6]{II:hp}, we may take the union of the finite lists of schematic axioms used to derive the members of a finite axiomatization of elementary arithmetic. We use their sequential calculus and convention for proofs from a theory \cite[V.5.16]{II:hp}, including explicit equality axioms as needed. The finiteness of $\mathsf F$ allows us to choose a single finite list of auxiliary predicates and functions.
\subsection{Universal expansion and numerical evaluation}\label{II:subsec:universal}
The difficulty with applying Herbrand's theorem directly to $\mathsf F$ is the presence of induction axioms. We shall replace the finitely many bounded induction instances by universal sentences involving least-counterexample functions. First consider a fixed finite list of bounded formulae in the exponential language. For each bounded subformula introduce a predicate with its free variables as arguments. For atomic formulas and Boolean connectives use the defining equivalences, for example
\[
 P_{u=v}(\vec x)\leftrightarrow u=v,\qquad
 P_{\neg\psi}(\vec x)\leftrightarrow\neg P_\psi(\vec x),\qquad
 P_{\psi\land\chi}(\vec x)\leftrightarrow P_\psi(\vec x)\land P_\chi(\vec x).
\]
Unused arguments may be retained, and bound variables are renamed before introducing witness symbols. For $P(\bar x)$ representing $\exists y\le t(\bar x)\,Q(y,\bar x)$ include the universal closures of
\[y\le t\land P_Q(y,\bar x)\to P(\bar x),\qquad P(\bar x)\to w(\bar x)\le t\land P_Q(w(\bar x),\bar x).\] The numerical interpretation of the witness function is
\[
 w(\bar x)=\begin{cases}
 \min\{y\le t(\bar x):Q(y,\bar x)\},&\text{if }\exists y\le t(\bar x)\ Q(y,\bar x),\\
 0,&\text{otherwise}.
 \end{cases}
\] Its totality is proved by bounded minimization, and its value is bounded by the fixed term $t$. Universal bounded quantifiers are treated by negation.

For an induction instance for $\phi(x,\bar a)$, introduce a function $m(b,\bar a)$ selecting the least counterexample below or equal to $b$, or zero if there is none. Include the universal clauses
\begin{align*}
\neg P_\phi(b,\bar a)&\to m(b,\bar a)\le b\land\neg P_\phi(m(b,\bar a),\bar a),\\
\neg P_\phi(b,\bar a)\land y<m(b,\bar a)&\to P_\phi(y,\bar a).
\end{align*}
To recover induction, assume $P_\phi(0,\bar a)$ and $\forall x(P_\phi(x,\bar a)\to P_\phi(x+1,\bar a))$. If $\neg P_\phi(b,\bar a)$, put $u=m(b,\bar a)$. The two clauses give
\[
 u\le b,\qquad \neg P_\phi(u,\bar a),\qquad
 \forall y<u\ P_\phi(y,\bar a).
\]
The initial case implies $u>0$. Thus $P_\phi(u-1,\bar a)$, and the induction step gives $P_\phi(u,\bar a)$, a contradiction. Conversely elementary arithmetic proves these clauses for the intended least-counterexample function. The advantage of this expansion is that the new functions are elementary. For the remaining basic arithmetic axioms use their universal recursion and order clauses, with predecessor and difference witnesses for the existential order clauses. For relational exponentiation add the elementary exponential function and the universalized bounded graph definition, together with its graph assertion at the exponential value. The same construction accommodates any additional fixed bounded counterexample matrix. Let $U$ be the resulting finite universal theory, with axioms
\begin{equation}\label{II:eq:universal-list}
 \forall\vec x_i\,A_i(\vec x_i)\qquad(i<m),
\end{equation}
we have fixed derivations $U\vdash A$ for each $A\in \mathsf F$. Each matrix $A_i$ is quantifier-free. Under the intended numerical interpretations, elementary arithmetic proves each universal sentence in \eqref{II:eq:universal-list}. Here it is important that the list of axioms is fixed.

\subsubsection{Evaluation of ground terms}\label{II:subsec:ground-evaluation}
\begin{lemma}\label{II:lem:ground-evaluation}Fix a finite signature of elementary functions and predicates, with elementary arithmetic-provable elementary majorants for their defining computations. Given a ground list of size $l$ whose constants have values at most $B$, a supplied tower $e(dl+c,B+4)$, for suitable fixed $d,c$, suffices to construct its evaluation table in elementary arithmetic.\end{lemma}
\begin{proof}Enumerate the term occurrences so that proper subterms precede the terms containing them, say $t_0,\ldots,t_{l-1}$ (or use their actual number if smaller). For a compound occurrence write
\[
 t_i=f_i(t_{j_1},\ldots,t_{j_{a_i}}),\qquad j_1,\ldots,j_{a_i}<i.
\]
Let $G_f$ denote the elementary graph of the numerical interpretation of $f$, including the nullary case. Write $V_i=e(di,B+4)$, as given by the tower computation. Choose $d$ so that, for each symbol $f$ of arity $a$,
\[
 \EA\vdash \forall \bar x\,\forall y\bigl(
 (\bigwedge_{j<a}x_j\le V)\land G_f(\bar x,y)
 \to y\le e(d,V)\bigr)\qquad(V\ge B+4),
\]
with a fixed increase of $d$ to cover small inputs. The recurrence for the numerical values is
\[
 G_{f_i}(v_{j_1},\ldots,v_{j_{a_i}},v_i),\qquad
 v_i\le e(d,V_i)=V_{i+1}.
\]
For constants this means simply assigning their given values. Let $L$ be an elementary bound on packed tables of length at most $l$ with entries at most $V_l$. We prove by bounded induction on $k$, with the tower computation as a parameter, that
\begin{equation}\label{II:eq:lc-eval-invariant}
 \exists w<L\ \bigl[\operatorname{lh}(w)=k\land
 \forall i<k\,( (w)_i\le V_{i+1}\land \mathcal E(i,w))\bigr],
\end{equation}
where $\mathcal E(i,w)$ is the graph test above for occurrence $i$ (with the corresponding constant test at a leaf). Since the signature is fixed, this test is a finite disjunction of elementary graph tests. For $k=0$ take the empty sequence. Given a sequence witnessing the assertion for $k$, totality of the numerical functions gives the next value; the displayed estimate and the block coding of Subsection~\ref{II:subsec:coding} allow us to append it within the bound $L$. Functionality gives, by bounded induction on term depth, $t_i=t_j$ syntactically $\Rightarrow v_i=v_j$. For an atom $R(t_{i_1},\ldots,t_{i_a})$ assign the bit $1$ exactly when the fixed numerical predicate $R(v_{i_1},\ldots,v_{i_a})$ holds. Equality receives the bit $1$ exactly when the two numerical values coincide. Thus equality and congruence are respected.
\end{proof}
The distinction between the value bound and the table-code bound matters here: even if every term value is below $V_l$, the code of the list of values need not be below $V_l$. For example, with block width $V_l+1$ the table is bounded by $2^{(l+1)(V_l+1)}$ before packing. A fixed increase in $c$ suffices to bound this code as well as the syntactic computations and the evaluation of predicates.

We shall use the same argument in Section~\ref{II:sec:upper} for the indexed Ackermann signature, where we need an elementary bound uniform in the symbol code and its arguments. The code of the symbol may be included in the initial bound. For separation and bounded witnesses the output bounds are respectively the set code and the bounding argument, independently of formula complexity.

\subsection{Cut elimination and local consistency}\label{II:subsec:localized-reduction}\index{Herbrand reduction}\index{cut elimination}
For the passage to a cut-free proof we use H\'ajek--Pudl\'ak \cite[Lemma V.5.15, pp.~374--375]{II:hp}, which lowers positive cut rank by at least one with an elementary length bound. The point is to iterate the lemma within a given tower bound. Write $\operatorname{LogPrf}(D)$ for the elementary test that $D$ is a logical proof, $\operatorname{End}(D)$ for its end sequent and $\operatorname{cr}(D)$ for its cut rank, with zero denoting cut-free proofs. The published rank reduction and elementary witnessing \cite[Theorem V.1.4]{II:hp} give a fixed elementary bound $b$ for the following assertion in elementary arithmetic:
\begin{equation}\label{II:eq:lc-rank-step}
\begin{aligned}
 &\operatorname{LogPrf}(D)\land\operatorname{cr}(D)>0\ \to\\
 &\exists D'\le b(D)\bigl(\operatorname{LogPrf}(D')\land
 \operatorname{End}(D')=\operatorname{End}(D)\land
 \operatorname{cr}(D')<\operatorname{cr}(D)\bigr).
\end{aligned}
\end{equation}
Choose a fixed $d$ and an elementary initial height $a(D)$ so that, whenever the requisite tower is supplied,
\[
 D<J(a(D)),\qquad b(x)\le e(d,x)\quad(x\ge x_0),
 \qquad J(a(D))\ge x_0,
\]
where $x_0$ is a fixed threshold. Put $r=\operatorname{cr}(D)$ and $V_i=J(a(D)+di)$ for $0\le i\le r$. With a supplied computation of $J(a(D)+d(r+1))$, construct $D_0=D$ and, if $D_i$ is not cut-free, choose the least witness to \eqref{II:eq:lc-rank-step} at most $V_{i+1}$; otherwise retain $D_i$. Indeed, using monotonicity of the majorant (enlarge $b$ if necessary),
\[
 D_{i+1}\le b(V_i)\le e(d,V_i)=V_{i+1}
\]
in the positive-rank case. We require the successive proofs to satisfy
\begin{equation}\label{II:eq:lc-rank-invariant}
 \forall i\le j\bigl(\operatorname{LogPrf}(D_i)\land D_i\le V_i
 \land\operatorname{End}(D_i)=\operatorname{End}(D)
 \land\operatorname{cr}(D_i)\le r-i\bigr).
\end{equation}
To apply bounded induction, we assert the existence of a sequence of length $j+1$ satisfying \eqref{II:eq:lc-rank-invariant}, with its packed code bounded by a fixed elementary function of $V_r$ and $r$. This bound follows from Subsection~\ref{II:subsec:coding}. The base case is $D_0=D$; \eqref{II:eq:lc-rank-step} and the recurrence prove the successor case. At $j=r$ we obtain
\[
 \operatorname{cr}(D_r)=0,\qquad \operatorname{End}(D_r)=\operatorname{End}(D).
\]
The code of the sequence need not itself be below the final tower value. Thus the existence of the given tower computation is enough for this particular application of cut elimination.

\[
\begin{array}{c}
\text{Alleged contradiction proof}\\
\downarrow\ \text{cut elimination and Herbrand extraction}\\
\text{Ground instances of universal axioms}\\
\downarrow\ \text{numerical evaluation}\\
\text{Contradiction to propositional validity}
\end{array}
\]
\subsubsection{The local consistency theorem}\label{II:subsec:lc-theorem}
\begin{theorem}[LC-f]\label{II:thm:lc-f}\index{consistency!local consistency}
For the selected finite presentation and proof convention there is a standard $k\ge1$ such that
\[
\EA\vdash\forall p\bigl(J^2(e(k,p))\downarrow\to\neg\Prf_{\mathsf F}(p,\ulcorner0=1\urcorner)\bigr).
\]
\end{theorem}
\begin{proof}
Suppose $p$ codes a proof of $0=1$ from $\mathsf F$. Let $U$ be the universal theory of Subsection~\ref{II:subsec:universal}. Each bounded existential predicate has a witness function bounded by its bounding term; each induction instance is recovered from a least-counterexample function bounded by the supplied counterexample. elementary arithmetic proves the numerical interpretations of the universal clauses by bounded minimization. The exponential graph and equality clauses are interpreted by exponentiation and numerical equality. All functions in the finite signature have a common elementary majorant. Write the universal axioms as $\forall\vec x_i A_i(\vec x_i)$, with quantifier-free matrices.

Replace each axiom of $\mathsf F$ by its fixed derivation from the universal theory. Equality substitution is generated by recursion on syntax using the finitely many congruence axioms. Include $0\ne1$ among the universal axioms and combine the alleged derivation of $0=1$ with it to obtain the empty sequent. Discharge the closed universal assumptions by adding their negations as side formulas, preserving eigenvariable conditions. This gives a logical proof of the fixed existential sentence $\Xi=\exists\vec x_0\cdots\exists\vec x_{m-1}\bigvee_{i<m}\neg A_i(\vec x_i)$. These elementary transformations are checked by bounded induction on proof prefixes. Since $\mathsf F$ is finite, the derivations substituted for its axioms can be chosen once and for all.

We now apply the rank reduction of Subsection~\ref{II:subsec:localized-reduction} to this logical proof. The elementary initial proof and rank bounds give an elementary height $v_0(p)$ sufficient for the cut-free proof. For Herbrand extraction use \cite[Theorem V.5.19]{II:hp}: elementary arithmetic proves the implication from cut-free provability to Herbrand provability. With a supplied cut-free proof code $d$, this gives an existential witness assertion with elementary matrix (including the check of the Herbrand proof). By \cite[Theorem V.1.4]{II:hp}, elementary witnessing in the exponential language bounds the witness by an elementary function of $d$. For the fixed existential sentence the Herbrand matrices are instances of the displayed disjunction; replace residual free variables uniformly by zero. More explicitly, if the extracted disjunction is
\[
 \bigvee_{j<q}\bigvee_{i<m}\neg A_i(\vec t_{ji}),
\]
write $L$ for the list of all $A_i(\vec t_{ji})$ and $\operatorname{Val}(v,L)$ for the elementary test that $v$ assigns bits to its distinct atoms. If $\lbrack\!\lbrack A\rbrack\!\rbrack_v$ denotes propositional evaluation, the extracted validity asserts
\[
 \forall v\bigl(\operatorname{Val}(v,L)\to
 \exists j<q\,\exists i<m\ (\lbrack\!\lbrack A_i(\vec t_{ji})\rbrack\!\rbrack_v=0)\bigr).
\]
Thus no valuation makes every instance true. By increasing the elementary function $v_0$ to an elementary function $v$, we may bound the code of the resulting ground list by $H=J(v(p))$.

It remains to evaluate the terms in $L$. By Lemma~\ref{II:lem:ground-evaluation}, a tower of height $h(H)$ suffices, for some elementary function $h$, including the bound on the code of the sequence of values. All universal instances evaluate to true by the fixed numerical verifications of Subsection~\ref{II:subsec:universal}. Assign to each ground atom its numerical truth value; identical atoms receive the same value by functionality of the evaluation table. Writing $v_*$ for the numerical valuation, the fixed numerical verifications and the evaluation invariant \eqref{II:eq:lc-eval-invariant} give
\[
 \operatorname{Val}(v_*,L)\land
 \forall j<q\,\forall i<m\ (\lbrack\!\lbrack A_i(\vec t_{ji})\rbrack\!\rbrack_{v_*}=1).
\]
Bounded induction on propositional syntax identifies this evaluation with that of the Herbrand matrices. The displayed assertion contradicts the extracted validity. Choose standard $s$ and a standard threshold $a$ such that elementary arithmetic proves $h(x)\le e(s,x)$ for $x\ge a$. Increase $v$ by a fixed constant so that $J(v(p))\ge a$ whenever defined; the larger supplied tower still suffices for extraction. Choose standard $k$ so that $v(p)+s<e(k,p)$ for all $p$, increasing $k$ for the finitely many small inputs. Then
\[
h(J(v(p)))\le e(s,J(v(p)))=J(v(p)+s)<J(e(k,p)).
\]
Hence the existence of $J^2(e(k,p))$ ensures, by taking initial segments of the two computations, the existence of both $J(v(p))$ and $J(h(J(v(p))))$. The contradiction obtained above proves the theorem.
\end{proof}

Theorem~\ref{II:thm:lc-f} will be applied in Sections~\ref{II:sec:separation} and \ref{II:sec:structural}. Its proof uses the fixed finite presentation and the proof convention of Subsection~\ref{II:subsec:coding}; it does not establish the corresponding estimate for a schematic axiom predicate. 

\section{Upper consistency}\label{II:sec:upper}\index{consistency!upper bound}
Unlike the direct syntactic approach suggested by Solovay's letter of 6 February 2002 (\cite[lines 97--103]{I:Letters}), we use Herbrand's theorem only for the consistency of the auxiliary universal theory in this argument. Enayat--Wong's second-order methods then allow us to interpret finite \textsf{NFU} in a complete consistent theory and to descend to first-order arithmetic by conservation.
In Chapter I, Proposition~\ref{I:prop:inequality}, an automorphism of a membership structure allows us to identify successive types and thereby obtain a model of \textsf{NFU}. Our aim here is to turn this construction into a proof of consistency in $\EAp$. We shall do so in three steps:
\[
 \begin{gathered}
\EAp\vdash\Con(U_J^\dagger),\qquad W\vdash\Con(U_J^\dagger)\to\Con(\mathsf{S}),\\
W\vdash\Con(\mathsf{S})\ \Longrightarrow\ \EAp\vdash\Con(\mathsf{S}),
\end{gathered}
\]
where $W=\mathsf{WKL}_0^*+\mathrm{SuperExp}$ and $U_J^\dagger$ is the universal theory defined in Subsection~\ref{II:subsec:ambient-language}.

The first step (Subsections~\ref{II:subsec:ambient-language}--\ref{II:subsec:ambient-logic}) uses finite Ramsey theory. Instead of finding an automorphism of the Ackermann universe, we find finite collections of objects which cannot be distinguished by the finitely many tests relevant to a given deduction. Herbrand's theorem then gives consistency. For the second step (Subsections~\ref{II:subsec:second-order-framework}--\ref{II:subsec:winding-deductions}), we use a complete consistent theory in place of a model: this is where the second-order methods of Enayat and Wong enter. Finally, relative standard systems allow us to return to first-order arithmetic (Subsection~\ref{II:subsec:conservation}).

\[
\begin{array}{c}
\EAp\vdash\Con(U_J^\dagger)\\
\downarrow\ \text{Enayat--Wong, Lemma 3.2 (in }W\text{)}\\
H\text{ complete and consistent}\\
\downarrow\ \text{interpretation of }\mathsf{S}\\
W\vdash\Con(\mathsf{S})\\
\downarrow\ \text{conservation via Proposition 2.6}\\
\EAp\vdash\Con(\mathsf{S})
\end{array}
\]
\subsection{The auxiliary universal theory}\label{II:subsec:ambient-language}
The intended interpretation of our language is the Ackermann $\in$-structure associated with an $\mathcal L_1$-structure satisfying $\EAp$. The ambient language has a binary relation $E$, a constant $Z$, functions $Q,U,P,d,w,v,m$, and a binary predicate $I$. Equality is treated as a predicate with the universal equality and congruence axioms. The intended meaning of $I(x,y)$ is inclusion of the sets coded by $x,y$; $Q,U,P$ denote unordered pairing, union and power set. The functions $d,w,v$ name witnesses for extensionality, failure of inclusion and membership in a union, respectively. This choice allows the axioms to be universal, which is needed in Subsection \ref{II:subsec:ambient-logic}. The following clauses are universally closed:
\begin{align*}
 &\neg xEZ,\\
 &x\ne y\to(d(x,y)Ex\leftrightarrow\neg d(x,y)Ey),\\
 &zEQ(x,y)\leftrightarrow(z=x\lor z=y),\\
 &I(x,y)\land zEx\to zEy,\\
 &\neg I(x,y)\to w(x,y)Ex\land\neg w(x,y)Ey,\\
 &yEx\land zEy\to zEU(x),\\
 &zEU(x)\to v(z,x)Ex\land zEv(z,x),\\
 &zEP(x)\leftrightarrow I(z,x).
\end{align*}
For each pure membership-bounded formula $\phi$ and ordered list $\bar v$ containing its free variables, introduce $R_{\phi,\bar v}$. Use the grammar of equality, membership, negation, conjunction and bounded existential quantification. Require the list to have distinct entries, including every free variable. Bound variables must be pairwise distinct and disjoint from the entire list, including unused entries. In a bounded quantifier the bounding variable must be distinct from the bound variable and present in the current list (or, at a descendant, in the extended list). These conditions are decidable by elementary syntactic operations. We rename bound variables whenever necessary to meet them. For variables $a,b$ in the list, the atomic and Boolean clauses are
\begin{align*}
 R_{a=b,\bar v}(\bar v)&\leftrightarrow a=b, & R_{aEb,\bar v}(\bar v)&\leftrightarrow aEb,\\
 R_{\neg\psi,\bar v}(\bar v)&\leftrightarrow\neg R_{\psi,\bar v}(\bar v),\\
 R_{\psi\land\chi,\bar v}(\bar v)&\leftrightarrow R_{\psi,\bar v}(\bar v)\land R_{\chi,\bar v}(\bar v).
\end{align*}
The same list is retained at Boolean nodes. For $\phi=\exists x\in b\,\psi$, append $x$ to the list for the matrix and include
\begin{align*}
 xEb\land R_{\psi,(\bar v,x)}(\bar v,x)&\to R_{\phi,\bar v}(\bar v),\\
 R_{\phi,\bar v}(\bar v)&\to h_{\phi,\bar v}(\bar v)Eb\land R_{\psi,(\bar v,x)}(\bar v,h_{\phi,\bar v}(\bar v)).
\end{align*}
For separation include $zEF_{\phi,\bar v}(b,\bar v)\leftrightarrow zEb\land R_{\phi,(x,\bar v)}(z,\bar v)$. Here the parameter list has distinct entries, contains all free variables other than the distinguished variable $x$, and excludes $x$. The formula is admissible for the extended list $(x,\bar v)$, with all bound variables fresh for that list. Writing $\operatorname{Ord}(b,r)$ for the fixed bounded formula specified in Subsection \ref{II:subsec:order-predicate}, and $\operatorname{Least}(x,b,r)$ for its least-element test, include the universal clause
\[
 R_{\operatorname{Ord},(b,r)}(b,r)\to R_{\operatorname{Least},(x,b,r)}(m(b,r),b,r).
\] Kuratowski pairs in this formula are expressed by bounded membership tests on the relation code. Extraneous members of the relation code are ignored.

Adjoin constants $c_i$ for signed integers and inverse unary functions $s,t$. Include $st(x)=ts(x)=x$, $s(c_i)=c_{i+1}$, $s(Z)=Z$, commutation with every non-shift function (including every indexed witness and separation function) and preservation of every predicate (including every indexed compositional predicate), and $ZEc_i$, $I(P(c_i),c_{i+1})$. Include congruence for both shift symbols. We denote the resulting theory by $U_J^{\dagger}$.

\subsubsection{Finite iterations and Ackermann membership}\label{II:subsec:ambient-resources}
We represent expressions by binary strings with a leading sentinel, using prefix notation and recording the length of each symbol index. A symbol index records its kind, arity and, for indexed symbols, the formula and variable list. Finite lists use length-delimited entries. Parsing, substitution, recognition of the displayed schemes and postorder traversals are bounded scans of these strings. We use the ordinary one-sided sequence calculus of H\'ajek--Pudl\'ak \cite[Section V.5(d)]{II:hp}, with equality axioms as premises.

\begin{lemma} For each fixed elementary function $g(x,\bar p)$, $\EAp$ proves existence of its coded iteration sequence of arbitrary finite length.
\end{lemma}
\begin{proof} Choose a standard $k$ such that $g(x,\bar p)\leq \exp^{(k)}(B)$ when all arguments are at most $B$ above a fixed threshold. Choose $b$ above the threshold and all initial arguments. The tower computation through $J(b+kn)$ bounds the first $n$ iterates by $J(b+ki)$ at step $i$. Fixed-width binary blocks give an elementary bound for the sequence code in the tower value and $n$. Bounded induction constructs the sequence with this bound as parameter.
\end{proof}

\paragraph{Ackermann evaluation.} Numerically $xEy$ means that bit $x$ of $y$ is one. In particular, $Z=0$, and the intended inclusion and power-set operations are
\[
 I(a,b)\iff\forall i\le a\,(iEa\to iEb),\qquad
 P(b)=\sum_{a\le b,\ I(a,b)}2^a.
\]
For instance, $b=5$ codes $\{0,2\}$; its subset codes are $0,1,4,5$. The power-set code is therefore $2^0+2^1+2^4+2^5=51$. This illustrates why subset codes never exceed the original code. The numerical pairing and union operations are
\[
 Q(a,b)=\sum_{i\in\{a,b\}}2^i,\qquad
 U(a)=\sum_{i\le a:\,\exists j\le a\,(iEj\land jEa)}2^i.
\]
The sum for pairing counts a repeated coordinate only once. The power-set sum above ranges over subset codes, all at most the original code. Witnesses are least numerical witnesses when required, and zero otherwise. To find a least element of a nonempty coded linear order, examine its members in numerical order, retaining at each step the least member so far in the given linear order. Bounded induction proves that the final candidate is least. For indexed predicates use direct evaluation of membership-bounded formulas. Since $xEy$ implies $x<y$, assignments bounded by $B$ remain bounded by $B$ at every descendant. A formula of length $L$ has an expanded evaluation tree of at most $(B+3)^{L+2}$ nodes. We can therefore enumerate the entire tree and determine its truth values from the leaves upwards. Write $\epsilon(\psi,\alpha)\in\{0,1\}$ for the label at a node with formula $\psi$ and assignment $\alpha$. The recursion is
\begin{align*}
 \epsilon(x=y,\alpha)&=\mathbf1_{\alpha(x)=\alpha(y)},\\
 \epsilon(xEy,\alpha)&=\mathbf1_{\alpha(x)E\alpha(y)},\\
 \epsilon(\neg\psi,\alpha)&=1-\epsilon(\psi,\alpha),\\
 \epsilon(\psi\land\chi,\alpha)&=\epsilon(\psi,\alpha)\epsilon(\chi,\alpha),\\
 \epsilon(\exists x\in b\,\psi,\alpha)&=
 \max\bigl(\{0\}\cup\{\epsilon(\psi,\alpha[x\mapsto i]):iE\alpha(b)\}\bigr).
\end{align*}
In particular the empty witness set gives label zero. For the indexed separation function the numerical value is
\[
 F_{\phi,\bar v}(b,\bar a)=\sum_{iEb}2^i\epsilon(\phi,(i,\bar a)).
\]
Here assignments in the last display follow the ordered list $(x,\bar v)$. The syntax, assignments and Boolean labels have elementary block-code bounds; bounded induction verifies the compositional clauses and invariance under renaming and unused slots. Separation uses bounded binary comprehension and existential witnesses use bounded minimization. A common elementary majorant bounds these computations in the symbol code and arguments. The preceding iteration lemma now allows us to evaluate ground terms even when their depth is nonstandard.

\subsection{Consistency of the auxiliary theory}\label{II:subsec:ramsey}
The usual finite Ramsey theorem for each fixed arity would not suffice here: a coded deduction may involve nonstandardly many constants. We need a bound which can be constructed in $\EAp$ for arbitrary arities. For $q,m\geq1$ set $R_1=q(m-1)+1$. Given $L=R_r+1$, put $R_{r+1}=(L+1)(q+1)^{L^r+L}$. For $m\geq r+1$, select the least reservoir point successively, refining the remaining reservoir for each newly completed $r$-subset of selected points to a largest colour class for extensions by one point. After $h$ removals or refinements the reservoir has size at least $(L+1)(q+1)^{L^r+L-h}$. Indeed, if $A_h$ is the reservoir after $h$ operations and $M=L^r+L$, the invariant is
\[
 |A_h|\ge (L+1)(q+1)^{M-h}\qquad(0\le h\le M).
\]
A removal decreases its size by one; a refinement retains at least $\lceil |A_h|/q\rceil$ points. Either operation preserves the displayed lower bound at the next stage. There are at most $L^r+L$ operations. The first $L-1$ selected points carry the induced $r$-colouring obtained from the stabilized colours, and the last point supplies an extension for each $r$-subset. An $m$-element homogeneous subset for the induced colouring is homogeneous for the original colouring. The case $m<r$ requires only an interval of size $m$; the displayed bounds exceed or equal $m$.

Since the passage from $(r,R_r)$ to $(r+1,R_{r+1})$ is elementary, the iteration lemma of Subsection~\ref{II:subsec:ambient-resources} gives the sequence of bounds. Fix a bound $B$ on its entries. Colour tables for subsets of intervals of size at most $B$ have codes below $2^{(q+1)2^B}$ using fixed-width entries. Reservoirs and selected lists have elementary bounds in $B,q$. The assertion that every coded colouring on the current interval has a coded homogeneous subset is therefore bounded with these resources as parameters. Bounded induction on the arity proves the recurrence's correctness. 

\subsubsection{Ground valuations}\label{II:subsec:valuations}\index{ground valuations}
We now explain how homogeneity takes the place of an automorphism. First eliminate the shifts from ground terms, using the commutation and inverse axioms. For a signed integer $j$, define $N_j$ recursively as follows:
\begin{align*}
 N_j(c_i)&=c_{i+j},&N_j(Z)&=Z,\\
 N_j(F(\bar u))&=F(N_j(\bar u)),\\
 N_j(s(u))&=N_{j+1}(u),&N_j(t(u))&=N_{j-1}(u).
\end{align*}
Here $F$ ranges over all non-shift functions of positive arity, and the notation on tuples is coordinatewise. Thus $N_0(u)$ is the normalized form of $u$. The recursion visits each occurrence once, without duplicating subterms. For a finite list of ground instances, collect all normalized atoms and their ordered-support templates, replacing repeated constants by the same placeholder. Let $k$ be the number of templates, $r\geq1$ the maximum support size (or one), and $m$ the number of distinct constants. Colour increasing $r$-tuples by the truth values of each template on each coordinate selection of its arity. More explicitly, for a template $A$ with $a$ distinct placeholders and an increasing tuple $\bar u=(u_1,\ldots,u_r)$, the colour coordinate indexed by $(A,j_1,\ldots,j_a)$ is
\[
 \mathbf 1\{A(u_{j_1},\ldots,u_{j_a})\text{ holds numerically}\},\qquad 1\le j_1<\cdots<j_a\le r.
\]
There are at most $k2^r$ bits per colour, so $q=2^{k2^r}$ suffices. Obtain a homogeneous set of size $m+r$ and keep its first $m$ points; the final $r$ points permit padding smaller tuples. Indeed, for any two increasing $a$-tuples from the retained points, append the same $r-a$ discarded points to both. Their equal colours imply equality of the coordinate indexed by $A$ and the first $a$ positions. Empty supports need no padding.

Where shall we find the objects to which the constants are assigned? Consider the hierarchy $u_0=1$, $u_{i+1}=2^{u_i+1}-1$. Its length is the Ramsey bound. The iteration lemma gives its code and, applied to term evaluation, bounds the computations needed to determine the colours. The colour table thus exists by bounded comprehension. Here $u_{i+1}$ codes exactly the interval $[0,u_i]$. Every subset code of $u_i$ is at most $u_i$, hence is a member of $u_{i+1}$. The hierarchy is increasing under inclusion, so $I(P(u_i),u_j)$ holds for $i<j$. Each $u_i$ contains $Z$. Assign the signed constants in increasing order to the retained points.

We now check the axioms under this assignment. The two sides of each inverse or commutation identity have the same normal form. Preservation of predicates and congruence for either shift follow from homogeneity: simultaneous translation of the indices preserves the ordered-support template, including repetitions. Ordinary congruence follows from numerical functionality. The hierarchy clauses hold by the construction of the reservoir. Thus every coded finite list of ground instances has a satisfying propositional valuation, with the uniform coding conventions above.

\subsubsection{Application of Herbrand's theorem}\label{II:subsec:ambient-logic}
We can now pass from finite valuations to consistency. By H\'ajek--Pudl\'ak \cite[Theorems V.5.17(i), V.5.19]{II:hp}, cut elimination is available in $\EAp$, and cut-free and Herbrand provability coincide in $\EA$. The transformations extend to the indexed signature: each symbol name is treated as a single syntactic unit, arities are checked by parsing, and substitution acts on argument terms, not on formula indices inside names. The reductions in V.5.13--15 depend on logical rank, not arity. The regularization and copying in V.5.18 use elementary string operations. Thus the same resource bounds apply up to elementary recoding. The same argument therefore applies to the indexed signature.

\begin{proposition}\label{II:prop:herbrand-interface} For a universal theory in this presentation, absence of propositionally inconsistent coded finite ground instances implies ordinary consistency in $\EAp$.\end{proposition}
\begin{proof} Extract the finite list of universal premises of a contradiction deduction. Its conjunction has a provable negation. Rename variables apart and prenex the negation, obtaining a purely existential sentence. Apply V.5.17(i) and V.5.19 to obtain a propositionally valid Herbrand disjunction. Replace remaining free variables by $Z$. Negating its disjuncts yields a propositionally inconsistent finite collection of ground matrices of the original premises. All preparatory transformations are elementary; the cut-elimination step uses SuperExp.\end{proof}

\begin{proposition}[Ambient consistency]\label{II:prop:ambient-consistency} $\EAp\vdash\Con(U_J^\dagger)$.\end{proposition}
\begin{proof} Apply Proposition~\ref{II:prop:herbrand-interface} to the finite valuations of Subsection \ref{II:subsec:valuations}.\end{proof}

\subsubsection{The fixed order predicate}\label{II:subsec:order-predicate}
For ambient objects define $K_E(x,y)=Q(Q(x,x),Q(x,y))$. To express that an object $p$ is this pair in the pure bounded language, quantify $u,v\in p$, require $u$ to have exactly member $x$, $v$ to have exactly members $x,y$, and require every member of $p$ to equal $u$ or $v$. The relation on $b$ induced by $r$ is expressed by $\exists p\in r\;(p=K_E(x,y))$ with the preceding bounded expansion. Nonemptiness, irreflexivity, transitivity and totality on distinct elements of $b$ are all membership-bounded. The least-element predicate is membership in $b$ and absence of a predecessor in $b$. These definitions fix the indexed order predicates used in Subsection \ref{II:subsec:ambient-language}.

For a collapsed carrier $b$ and a collapsed relation $r$, the underlying carrier is the extension of $s(b)$. The pair calculation in Subsection \ref{II:subsec:winding-deductions} identifies the induced relation with that coded by $s^3(r)$. Thus a collapsed nonempty strict linear order gives an ambient nonempty strict linear order on $s(b)$. The ambient witness $m(s(b),s^3(r))$ belongs to the extension of $s(b)$ and is least in the collapsed order as well. This supplies the fixed mathematical derivation of negated Infinity; the fixed-proof argument is given in Subsection \ref{II:subsec:winding-deductions}.

\subsection{The interpretation of finite NFU}\label{II:subsec:second-order-framework}
Put $W=\mathsf{WKL}_0^*+\mathrm{SuperExp}$. Use the language and schemes of $U_J^\dagger$ in Subsection \ref{II:subsec:ambient-language}. Recall that the witness and separation symbols record both the formula and its ordered parameter list.  The variables in a list are distinct, though some need not occur in the formula. We use $t=s^{-1}$. Equality is governed by the universal equality axioms. All references to derivations below are to ordinary first-order derivations, not to external satisfaction of nonstandard formulae.

Work now in $W$ and assume $\Con(U_J^\dagger)$. The elementary axiom recognizer of Subsection~\ref{II:subsec:ambient-resources} supplies the axiom set by $\Delta^0_1$ comprehension. By Enayat--Wong \cite[Lemma 3.2, p.~1252]{I:EW}, there is a complete consistent extension $H$ of $U_J^\dagger$. If a coded deduction from sentences in $H$ concludes a sentence $\chi$, then $\chi\in H$: otherwise append $\neg\chi\in H$ and obtain a contradiction. This observation applies to internally finite deductions. This closure under deduction is all that we shall need from $H$.

\subsubsection{Coding and local derivations}\label{II:subsec:local-deductions}
We retain the syntactic conventions of Subsection~\ref{II:subsec:ambient-resources}. Let $n\geq2$ bound the length of the input formula and its variable indices in bits. Rename bound variables using fresh indices above the largest input index, allocating at most $n$ new indices. Form the graph of difference constraints on variables: equality gives difference zero, membership gives difference one, and primitive pairing (if not yet eliminated) gives the two-type displacement. A spanning forest assigns integer potentials; checking every edge detects inconsistency. Normalize each component at a chosen vertex, using the distinguished comprehension variable in its component. All absolute potentials are at most $n$. This procedure uses bounded scans and bounded integer arithmetic.

In the one-sided calculus the deductions below use cuts, universal instantiation (via the dual existential rule and cut), universal closure, and propositional rules. Combining $k$ domain restrictions requires at most polynomially many propositional inferences. Fresh variables are allocated by bounded scans. These local operations have elementary bounds; no full Hilbert-to-Gentzen translation is required.

A signed shift term has length polynomial in $n$. The translations below replace each input atom or quantifier by a bounded number of expressions of polynomial length. Formula indices contain the actual formula and its list, rather than recursively expanded indices of other predicates. Thus all intermediate formula strings have polynomial length in $n$ (a larger fixed polynomial accommodates closures and substitutions). Iterating a shift identity uses at most $O(n)$ applications of inverse, congruence and preservation axioms. Each deduction uses polynomially many instantiations and propositional inferences involving the domain restrictions. Even if a tree representation duplicates these local derivations, an elementary exponential bound suffices for each such deduction. This is a bound for local deductions from sentences already shown to belong to $H$, not for the expansion of an entire proof tree. A fixed elementary bound on the corresponding string codes permits bounded induction relative to $H$.

\subsubsection{Typed translation}\label{II:subsec:typed-translation}\index{typed translation}\index{winding-up construction}
Write $D_i(x)$ for $xEc_i$. The interpreted domain is $D_0$, which is nonempty since $ZEc_0$. Put
\[
 \operatorname{Set}_*(y)\equiv I(s(y),c_0),\qquad
 x\in_*y\equiv I(s(y),c_0)\land xEs(y).
\]
Relativize every quantifier to $D_0$. For a stratification $\sigma$, use a fresh typed variable $\widehat v$ for each variable $v$ of type $i$. Translate equality to equality of typed variables, and translate membership and sethood by
\[
 (v\in w)^\sigma\equiv \widehat w\subseteq c_i\land \widehat v E\widehat w,
 \qquad \operatorname{Set}(v)^\sigma\equiv\widehat v\subseteq c_{i-1},
\]
where $\sigma(w)=i+1$. Translate $\exists v$ to $\exists\widehat v\in c_i$. Expand inclusion as bounded universal quantification. Replace the finitely many domain constants by distinct parameter variables when forming the pure bounded formula index.

The inverse and preservation axioms yield, by iteration,
\[
 s^{-i}s^i(x)=x,\qquad s^i(c_j)=c_{i+j},\qquad
 D_j(x)\leftrightarrow D_{i+j}(s^i(x)).
\]
Here negative powers are iterates of $t$. Preservation by $t$ follows by instantiating preservation by $s$ at $t(x)$ and using the inverse identities.

We shall show that $H$ contains the universal closure of the following equivalence for each subformula $\psi$:
\[
 \bigwedge_{v\in\mathrm{FV}(\psi)}D_0(v)\ \longrightarrow\
 [\psi^*\leftrightarrow\psi^\sigma(s^{\sigma(\bar v)}\bar v)].
\]
For equality use injectivity of the common shift. For membership apply $s^i$ to both conjuncts in its interpreted definition; the second coordinate becomes $s^{i+1}(w)$. Sethood follows by applying $s^{i-1}$ to its defining inclusion. Boolean steps instantiate the immediate equivalences under the common guards. For an existential step, instantiate the matrix equivalence at the bound variable, then use $s^i(v)$ as witness in the forward direction and $s^{-i}(u)$ in the reverse direction. The domain identities justify both witnesses. Vacuous quantifiers cause no difficulty since every $D_i$ contains $Z$. For example, writing $i=\sigma(v)$ and $j=i+1=\sigma(w)$, the membership calculation is
\begin{align*}
 v\in_*w &\leftrightarrow I(s(w),c_0)\land vEs(w)\\
 &\leftrightarrow I(s^j(w),c_i)\land s^i(v)Es^j(w).
\end{align*}
For an existential node the matrix equivalence under the guards gives
\begin{align*}
 \exists v(D_0(v)\land\psi^*)
 &\leftrightarrow\exists v(D_0(v)\land\psi^\sigma(s^i(v),\ldots))\\
 &\leftrightarrow\exists u(D_i(u)\land\psi^\sigma(u,\ldots)).
\end{align*}
The omitted arguments are the shifted free parameters, unchanged in both lines. Enumerate the subformula occurrences so that proper subformulae precede the formula containing them. Let $E_j$ be the universally closed equivalence for occurrence $j$, and let $\ell$ be the number of occurrences. We prove by bounded induction that
\begin{equation}\label{II:eq:typed-invariant}
 \mathcal I(k):\quad\forall j<k\;(\ulcorner E_j\urcorner\in H),\qquad k\le\ell.
\end{equation}
With the code bounds of Subsection~\ref{II:subsec:local-deductions}, this is bounded relative to $H$. The initial case is vacuous, and the deductions just described give the induction step $\mathcal I(k)\to\mathcal I(k+1)$ for $k<\ell$. Hence $\mathcal I(\ell)$ holds.

\subsubsection{Disquotation and comprehension}\label{II:subsec:indexed-comprehension}
To establish stratified comprehension we must relate the predicates introduced in Subsection~\ref{II:subsec:ambient-language} to the formulae they represent. We show that $H$ contains the universal closure of $R_{\psi,\bar v}(\bar v)\leftrightarrow\psi(\bar v)$ for every indexed bounded formula $\psi$. At atomic and Boolean nodes use the defining biconditionals. At a bounded existential node use the matrix equivalence with the appended slot, the universal witness clause in the forward direction, and universal instantiation of the other defining clause in the reverse direction. For clarity, put $R=R_{\exists x\in b\,\chi,\bar v}$, $R'=R_{\chi,(\bar v,x)}$ and $h=h_{\exists x\in b\,\chi,\bar v}(\bar v)$. The two local deductions use
\begin{align*}
 R(\bar v)&\to hEb\land R'(\bar v,h)
 \to \exists x(xEb\land\chi),\\
 xEb\land\chi&\to xEb\land R'(\bar v,x)\to R(\bar v).
\end{align*}
The first line uses the matrix equivalence instantiated at $h$; the second uses it at $x$. Existential elimination in the second line yields the converse implication. Enumerating subformula occurrences $\psi_j$ as in Subsection~\ref{II:subsec:typed-translation}, with their corresponding lists $\bar v_j$, we prove by bounded induction that
\[
 \forall j<k\;\bigl(\ulcorner\forall\bar v_j
 (R_{\psi_j,\bar v_j}(\bar v_j)\leftrightarrow\psi_j)\urcorner\in H\bigr).
\]
Unused slots are retained throughout. The bounds of Subsection~\ref{II:subsec:local-deductions} again make this a bounded formula with parameter $H$.

Normalize the type of the comprehension variable $x$ to zero. For guarded parameters $\bar p$, let $b=F_{\varphi^\sigma}(c_0,\bar p^\sigma,\bar c)$, with the parameter list understood. Separation and disquotation, under the parameter guards, give $zEb\leftrightarrow D_0(z)\land\varphi^*(z,\bar p)$. Inclusion follows from its witness axiom: if $\neg I(b,c_0)$, then $w(b,c_0)Eb$ and $\neg w(b,c_0)Ec_0$, contradicting the displayed membership equivalence. The power-set axiom and $I(P(c_0),c_1)$ give $bEc_1$, so $a=t(b)$ belongs to $D_0$ and satisfies $\operatorname{Set}_*(a)$. Since $s(a)=b$, this term witnesses the interpreted comprehension instance. Universal closure over the guarded parameters gives the translated axiom in $H$.

\subsubsection{Fixed axioms and logical deductions}\label{II:subsec:winding-deductions}
Sethood and extensionality follow from the interpretation and ambient extensionality. For $x,y\in D_0$, accommodation puts $Q(x,y)$ in $D_1$, so $t(Q(x,y))$ is a collapsed set with exactly members $x,y$. Consequently $Q_*(x,y)=t(Q(x,y))$. Commutation of $t$ with $Q$ gives
\[
 K_*(x,y)=t^2(Q(Q(x,x),Q(x,y)))=t^2(K_E(x,y)).
\]

For negated Infinity, let $b,r$ be collapsed sets representing a nonempty strict linear order. Put $B=s(b)$ and $R=s^3(r)$. For nodes $x,y\in D_0$,
\[
 x\in_* b\leftrightarrow xEB,\qquad
 K_*(x,y)\in_*r\leftrightarrow K_E(x,y)ER.
\]
The second equivalence follows by applying $s^2$ to $t^2(K_E(x,y))Es(r)$. Since $B\subseteq c_0$, all members of $B$ belong to $D_0$. Thus the ambient induced relation on $B$ is a nonempty strict linear order. The fixed bounded order predicate of Subsection~\ref{II:subsec:order-predicate} and its witness clause supply $m(B,R)EB$ with no predecessor in $B$. The two equivalences transport this assertion back to the collapsed order. This proves the fixed translated finiteness axiom externally from $U_J^\dagger$; by completeness a fixed ordinary deduction exists, and its code can be used as a constant in the internal argument. No uniform generation of this particular deduction is necessary.

For a sequent $\Gamma=(A_0,\ldots,A_{m-1})$, put
\[
 G(\Gamma)=\forall\bar x\left(\bigwedge_{x\in\mathrm{FV}(\Gamma)}D_0(x)
 \to\bigvee_{i<m} A_i^*\right),
\]
where $\bar x$ enumerates the free variables. The empty disjunction is falsity. For a coded proof $(\Gamma_j)_{j<r}$ the bounded invariant is
\begin{equation}\label{II:eq:winding-invariant}
 \forall j<k\;(\ulcorner G(\Gamma_j)\urcorner\in H),\qquad k\le r.
\end{equation}
For instance, after instantiating the guards on the union of the free-variable lists, the cut rule is transported by the propositional inference
\[
 \frac{\bigvee\Gamma^*\lor A^*\qquad\bigvee\Delta^*\lor\neg A^*}
 {\bigvee\Gamma^*\lor\bigvee\Delta^*}.
\]
Taking the universal closure under the domain restrictions of the conclusion gives the desired sentence; variables absent from the conclusion can be instantiated at $Z$. The nonlogical axioms are handled in Subsections \ref{II:subsec:indexed-comprehension} and \ref{II:subsec:winding-deductions}. Boolean rules and cut commute with translation. For a universal rule with eigenvariable $v$ absent from the side formula $\Gamma$, the guarded premise yields $\forall v(D_0(v)\to(\Gamma^*\vee A^*(v)))$, hence $\Gamma^*\vee\forall v(D_0(v)\to A^*(v))$. Existential introduction uses the guard on the witness variable; disappearing variables can be instantiated by $Z$. Equality uses congruence. Thus a contradiction proof puts a contradiction in $H$. The resulting implication is $W\vdash\Con(U_J^\dagger)\to\Con(\mathsf{S})$.

\subsection{Second-order conservation}\label{II:subsec:conservation}\index{conservation}
\begin{proposition}\label{II:prop:conservation} $\mathsf{WKL}_0^*+\mathrm{SuperExp}$ is $\Pi_2$-conservative over $\EAp$.\end{proposition}
\begin{proof} Take a countable recursively saturated $\mathcal M\models\EAp+\neg\pi$ for a $\Pi_2$ sentence $\pi$ not provable in $\EAp$. Choose $d>4$ above a witnessing tuple for the $\Sigma_2$ sentence $\neg\pi$. Put $I=\sup\{J^n(d):n<\omega\}$, with external iteration. Recursive saturation makes this cut proper. Monotonicity of $J$ gives closure under $J$ and hence under exponentiation, addition and multiplication. A tower computation of length $x+1$ and maximum $J(x)$ has an elementary coding bound in these two parameters; thus for $x\in I$ its computation code belongs to $I$. Bounded absoluteness gives $\mathcal I\models\EAp+\neg\pi$. By Enayat--Wong, Proposition 2.6 \cite{I:EW}, $(\mathcal I,\operatorname{SSy}_I(\mathcal M))\models\mathsf{WKL}_0^*$, since $\mathcal M$ is a proper end extension satisfying $I\Delta_0$. This proves the claim.\end{proof}
This external conservation result suffices for our purpose, since $\Con(\mathsf{S})$ is a fixed $\Pi_1$ sentence.
\begin{theorem}[Upper consistency]\label{II:thm:upper}\[\EAp\vdash\Con(\mathsf{S}).\]\end{theorem}
\begin{proof} Proposition~\ref{II:prop:ambient-consistency} and the interpretation of deductions in Subsection~\ref{II:subsec:winding-deductions} give $W\vdash\Con(\mathsf{S})$. Proposition~\ref{II:prop:conservation} applies to this $\Pi_1$ sentence.\end{proof}
The uniformity requirements for this theorem are specified in Subsections~\ref{II:subsec:ambient-resources}, \ref{II:subsec:ambient-logic} and \ref{II:subsec:local-deductions}.

\Needspace{10\baselineskip}
\section{Separation of consistency statements}\label{II:sec:separation}\index{consistency!separation}
The aim of this section is to construct a model of
\[
 \EA+B\Sigma_1+\Con({\mathsf F})+\neg\Con(\mathsf{S}).
\]
We shall obtain such a model as a proper exponential cut of a larger model of elementary arithmetic. Put $\Theta(x)\equiv J^3(x)\downarrow$. We first obtain a model $N$ with a nonstandard $n$ satisfying $\Theta(n)$ but containing an alleged $\mathsf F$-proof of $\neg\Theta(\bar n)$ whose code is bounded by an elementary function of $n$. In the exponential cut generated by $n$, this proof survives. On the other hand, shortening and the transfer from SC to QC give an elementary function producing $\mathsf{S}$-proofs of $\Theta(\bar n)^\tau$. The two proofs contradict one another in the cut, whereas the larger model supplies the tower computations needed to exclude $\mathsf F$-contradiction proofs by the local consistency theorem (Subsection~\ref{II:subsec:lc-theorem}).

For this purpose we need only a weak form of inconsistency injection: an elementary bound on the code of the injected proof suffices. Two preliminary observations will be useful. The first concerns proofs of numerical instances of a fixed bounded formula; the second concerns the length of proofs of exponential equations.
\subsection{Numerical proofs and bounded diagonalization}\label{II:subsec:sep-certification}
\begin{lemma}\label{II:lem:sep-cert} Fix a finite axiomatization $\mathsf F$ deductively equivalent to elementary arithmetic and a fixed bounded formula $R(\vec x)$ in the exponential language. There are elementary functions $c^+,c^-$ such that elementary arithmetic verifies
\[
 R(\vec a)\to\Prf_{\mathsf F}(c^+(\vec a),\ulcorner R^{\mathrm{rel}}(\overline{\vec a})\urcorner),
\]
and
\[
 \neg R(\vec a)\to\Prf_{\mathsf F}(c^-(\vec a),\ulcorner\neg R^{\mathrm{rel}}(\overline{\vec a})\urcorner).
\] Here numeral substitution is a coded syntactic operation, and the usual elementary proof coding is assumed.
\end{lemma}
\begin{proof}
We argue by external induction on $R$, treating positive and negative instances simultaneously. For terms, use the arithmetic recursion equations to derive their numerical values. Unary intermediate numerals are permissible: all values of fixed terms have elementary bounds in the inputs. Atomic comparisons use numerical equations and order; Boolean steps use fixed propositional deductions. For a bounded existential with evaluated bound $v$, a positive certificate selects a witness by bounded search and appends existential introduction to its certificate. More explicitly, write $R(\bar x)=\exists y\le t(\bar x)\,A(y,\bar x)$ and $v=t(\bar a)$ (here $\bar a$ denotes the tuple of numerical inputs). If $A(i,\bar a)$ holds for some $i\le v$, the positive matrix certificate and the numerical bound certificate yield the existential conclusion. Otherwise, let $P_j$ be the deduction of the first $j$ negative instances. We require
\[
 \operatorname{Ded}_{\mathsf F}(P_j)\land
 \forall i<j\;\operatorname{Occurs}(P_j,
 \ulcorner\neg A^{\mathrm{rel}}(\bar i,\overline{\bar a})\urcorner),
 \qquad j\le v+1,
\]
where $\operatorname{Occurs}$ tests for a sentence already derived in the coded deduction. Since the matrix is fixed, the codes of these deductions have an elementary bound in the inputs. To derive the negated existential sentence, combine the negative instances for $0,\ldots,v$ with a proof of
\[
 \forall y(y\le\bar v\to\bigvee_{i=0}^{v}y=\bar i).
\]
The latter is generated by successive applications of discreteness, using equality substitution to combine the instances. Universal quantifiers follow by duality. The nesting depth is fixed, so the total code bound is elementary. Bounded induction on $j$ establishes the displayed assertion about the deductions. Only a fixed finite collection of supporting arithmetic theorems is used; replace their occurrences by fixed proofs in $\mathsf F$. For relational exponentiation use the fixed totality, functionality and recursion theorems, or the corresponding fixed definitional translation.
\end{proof}
We shall use this lemma in Subsection~\ref{II:subsec:sep-diagonal} and the positive introspection argument of Subsection~\ref{II:subsec:actual-sc}. It does not give a uniform generator for arbitrary bounded formulas. In D3 the fixed predicate is $R(p)=\Prf_{\mathsf{S}}(p,\overline{\ulcorner\varphi\urcorner})$; translating the positive certificate through the fixed finite interpretation $\sigma$ and appending interpreted existential introduction gives the required proof of $\Box_\sigma\varphi$. The numeral-domain deductions used here are described below.

\subsubsection{Short proofs of exponential equations}\label{II:subsec:sep-doubling}
\begin{lemma}\label{II:lem:sep-doubling} With binary Horner numerals, the numerical equation $2^{\bar n}=\overline{2^n}$ has an $\mathsf F$-proof of length polynomial in $n$ (not necessarily in $\log n$).
\end{lemma}
\begin{proof}
Use $B_0=0,B_1=1$, $B_{2m}=2\cdot B_m$, $B_{2m+1}=2\cdot B_m+1$ for $m>0$. Thus $B_{2^i}$ has length $O(i+1)$. Let $U_i$ be the unary successor numeral. Derive successively $\exp(U_i)=B_{2^i}$, starting with the fixed base equation and using the recursion equation and equality substitution. In the relational presentation the successive deductions have the form
\[
 G_e(U_0,B_1),\qquad
 G_e(U_i,B_{2^i})\ \Longrightarrow\ G_e(U_{i+1},B_{2^{i+1}}).
\]
The next right side is syntactically $2\cdot B_{2^i}$. By referring to earlier lines of the deduction we obtain a total symbol count $O((n+1)^2)$ for these steps, with at most a polynomial increase for the chosen encoding. Derive $U_i=B_i$ by successive binary increments: carry propagation uses the fixed identity $(2x+1)+1=2(x+1)$, with the base cases handled separately. There are at most $O(\log(i+2))$ carry steps per increment, with polynomially bounded expressions. Substitute $B_n$ for $U_n$. In the relational language generate $G_e(U_i,B_{2^i})$ using the fixed graph recursion theorem instead. All supporting theorems have fixed $\mathsf F$ proofs, so the polynomial bound survives replacement.
\end{proof}
The polynomial bound is needed only for the compactness argument in Subsection~\ref{II:subsec:sep-injection}; the certification bound in Lemma~\ref{II:lem:sep-cert} need not be polynomial.

\subsubsection{A bounded diagonal sentence}\label{II:subsec:sep-diagonal}
Fix an arithmetic formula $\theta(x)$ true of every standard natural number and put $T_n=\mathsf F+\theta(\bar n)$. Write $P(x,p,z)$ for the elementary proof recognizer for $T_x$, and $C(y)$ for an elementary bound on codes of proofs of length at most $y$ (with the string coding of Subsection~\ref{II:subsec:coding}). Let $G(x,y)$ be a fixed exponential-language bounded formula obtained by parameterized diagonalization (the coded diagonal instances are its ordinary-language relational translations), so that $\mathsf F$ proves
\[
G(x,y)\leftrightarrow\neg\exists p\,(\ell(p)\le y\land P(x,p,\operatorname{Sub}_G(x,y))).
\]
Here $\operatorname{Sub}_G(x,y)$ codes substitution of the canonical binary numerals for $x,y$. The existential is bounded by $C(y)$; the substitution graph is elementary. All occurrences of coding functions are abbreviations for fixed exponential-language bounded graphs; their relational translations are used in the actual proof strings. For standard $n,b$, a $T_n$ proof of $G(\bar n,\bar b)$ of length at most $b$ gives a contradiction: certify the proof-checking instance, introduce the existential, and use the diagonal equivalence. Since $T_n$ is true in the standard model, no such proof exists.

We now establish a corresponding implication in elementary arithmetic. Apply Lemma~\ref{II:lem:sep-cert} to the fixed bounded relation asserting that $p$ is a proof of the specified diagonal instance and has length at most $b$. Write
\[
 A(n,b,p)\equiv p\le C(b)\land\ell(p)\le b\land
 P(n,p,\operatorname{Sub}_G(n,b)).
\]
Combining the proof of this numerical instance with the diagonal equivalence and the original deduction gives a contradiction. In particular the elementary construction $d$ satisfies, in elementary arithmetic,
\[
 A(n,b,p)\to
 \bigl(P(n,d(n,b,p),\ulcorner0=1\urcorner)
 \land\ell(d(n,b,p))\le E(n+b)\bigr).
\]
The resulting proof establishes the relational instance of $A$; it does not appeal to the soundness of $T_n$. All codes have elementary bounds in $n+b$, since $p\le C(b)$. Thus for a fixed elementary majorant $E$ the syntactic construction yields
\begin{equation}\label{II:eq:finite-diag}
\EA\vdash \Con(T_n,E(n+b))\to G(n,b),
\end{equation}
where the second argument of consistency bounds length. The implication follows from the construction of a contradiction proof. Choose $E$ as an explicit fixed-height exponential majorant of the certificate construction, so its domination is provable in elementary arithmetic. No polynomial estimate is needed.

\subsection{The inconsistency injection}\label{II:subsec:sep-injection}\index{inconsistency injection}
We shall use two bounds: $b(n)$ for the length of a proof of the diagonal sentence, and $B(n)$ for the length of the contradiction proof obtained from it. Choose a fixed $d$ with $E(x)\le e(d,x+2)$, and put $b(n)=2^n$, $B(n)=e(d+4,n+2)$. elementary arithmetic proves the required comparison $E(n+b(n))\le B(n)$ for sufficiently large $n$. Consider the external theory
\[
\mathcal U=\mathsf F+\theta(u)+\{u>\bar m:m\in\mathbb N\}+\neg\Con(T_u,B(u)).
\]
If inconsistent, a fixed derivation gives $\Con(T_u,B(u))$ from $F+\theta(u)+u>\bar m_0$. Substitute a standard numeral $\bar n$ for $u$, with $n>m_0$, and discharge the numerical premise $\bar n>\bar m_0$ using a polynomial-length proof (successive unary increments up to $n$, followed by binary conversion as in Lemma~\ref{II:lem:sep-doubling}). The resulting proof has length polynomial in $n$. In particular, writing $L$ for the threshold graph introduced below, there are fixed standard $c,h$ such that for all sufficiently large standard $n$ there is a deduction $p_n$ with
\[
 \Prf_{T_n}(p_n,\ulcorner\forall B(L(\bar n,B)\to\Con(T_{\bar n},B))\urcorner),
 \qquad \ell(p_n)\le c(n+1)^h.
\]
Here $T_{\bar n}$ inside the consistency formula denotes the parameterized proof recognizer, not a new language symbol. More precisely, work throughout in the original language of $\mathsf F$: let $D(x,b)$ be the fixed exponential graph and let $L(x,B)$ be the fixed graph of the threshold $e(d+4,x+2)$, expressed using a fixed number of existential intermediate values. The compactness conclusion abbreviates $\forall B(L(u,B)\to\Con(T_u,B))$. The fixed comparison and (\ref{II:eq:finite-diag}), together with totality and uniqueness of these graphs, give a fixed $\mathsf F$-derivation of the implication from this conclusion to $\forall b(D(u,b)\to G(u,b))$. Substitute $\bar n$ into these fixed derivations. No elimination of a varying exponential-language proof is involved, and no numeral for the threshold is introduced. This yields a short proof of $\forall b(D(\bar n,b)\to G(\bar n,b))$. To invoke the diagonal lower bound we need the canonical numeral for $2^n$: its binary representation has $n+1$ bits, and the equation connecting it with $2^{\bar n}$ has a polynomial-size proof by $n$ successive doublings using binary numeral identities. This is the one efficient numerical calculation needed here. The relational doubling proof gives $D(\bar n,\overline{2^n})$ directly; universal instantiation and cut then give a polynomial-length proof of $G(\bar n,\overline{2^n})$, contrary to the lower bound $2^n$ for large $n$. Indeed the final deduction $q_n$ satisfies, for fixed standard $c',h'$,
\[
 \Prf_{T_n}(q_n,\operatorname{Sub}_G(n,2^n)),\qquad
 \ell(q_n)\le c'(n+1)^{h'}<2^n
\]
for all sufficiently large standard $n$, contradicting the diagonal equivalence in the standard model.

Compactness and downward L\"owenheim--Skolem now give a countable model of $\mathcal U$. The alleged contradiction proof in $T_n$ has length at most $B(n)$. Its code and the code obtained by the formalized deduction theorem are bounded by a fixed elementary function of $n$. We obtain the following weaker injection statement.
\begin{theorem}[Weak injection]\label{II:thm:weak-injection}
There is a countable $N\models\EA$ with nonstandard $n$ such that $N\models\theta(n)$ and $N\models\Prf_{{\mathsf F}}(p,\ulcorner\neg\theta(\bar n)\urcorner)$ for some $p<e(r,n)$ and fixed standard $r$.
\end{theorem}
Notice the different roles of Lemmas~\ref{II:lem:sep-doubling} and \ref{II:lem:sep-cert}: the compactness argument needs a polynomial bound in the former, but only an elementary bound in the latter.

\subsection{Shortening cuts and proofs of tower existence}\label{II:subsec:sep-shortening}\index{shortening cuts}
To obtain short enough proofs of tower existence, we use the following operation on cuts. Write $C$ for a nonempty successor-closed initial segment of a model of elementary arithmetic. Put\[ A_C(x)\equiv C(x)\land\forall y(C(y)\to C(x+y)),\qquad B_C(x)\equiv A_C(2^x).\] If $x\in A_C$ and $z\le x$, then $z\in C$ and for every $y\in C$, $z+y\le x+y\in C$. If $x\in A_C$, then $x+1\in C$ and $(x+1)+y=(x+y)+1\in C$ for every $y\in C$. Finally if $x,z\in A_C$, then $x+z\in C$ and $(x+z)+y=x+(z+y)\in C$ for every $y\in C$. Thus $A_C$ is an additive cut. Since $1\in A_C$, $B_C(0)$ holds; downward closure follows from monotonicity of exponentiation, and successor closure from $2^{x+1}=2^x+2^x$. Also $x\le 2^x$ gives $B_C(x)\to C(x)$. The argument uses no induction on a formula involving $C$. We may therefore substitute any formula defining a cut for the predicate $C$.

For a fixed standard $j$, iterating the implication $C_{i+1}(x)\to C_i(2^x)$ gives
\[
 C_j(x)\longrightarrow C_0(e(j,x)).
\]
The same applies to the starred sequence in Subsection~\ref{II:subsec:displacement}. This is a finite derivation, not a claim that the sequence of cuts is uniformly definable in the object arithmetic.

\subsubsection{From SC to QC}\label{II:subsec:sep-transfer}
Use the bounded computation predicate $Q(a,b,w)$ of Subsection~\ref{II:subsec:coding}. Its graph is functional in $b$, and elementary arithmetic verifies the successor and prefix rules. Theorem~\ref{I:thm:canonicaltail}(c) asserts $I\subsetneq\operatorname{dom}(J^N)$; it does not assert that $I$ is closed under $J$. For $a\in I$, choose the unique $b$ and the least $w$ satisfying $Q(a,b,w)$. Since $f$ preserves the arithmetic language and fixes $a$, it fixes both $b$ and $w$. The least witness exists by bounded minimization below an arbitrary witness. Hence $a,b,w\in H$, and bounded absoluteness gives $Q^H(a,b,w)$.

In particular the following fixed sentence has an $\mathsf{S}$-proof, by external completeness:
\[
 \forall a\bigl(\SC(a)\to \exists b,w\in\mathrm{QC}\ Q^\tau(a,b,w)\bigr).
\]
The notation means the relational translation of the fixed bounded computation predicate. If SC contains a witness to $J^2(n)$, the same witness is valid in QC. Apply the displayed theorem to the final SC value to obtain the third computation in QC. The resulting three computations witness the composition $J^3$. Thus external completeness gives a fixed proof in $\mathsf{S}$ of\begin{equation}\label{II:eq:sep-transfer} \forall x\bigl(\SC(x)\to ((J^2(x)\downarrow)^\sigma\to(J^3(x)\downarrow)^\tau)\bigr).\end{equation}

\subsubsection{Proofs of tower existence}\label{II:subsec:sep-positive}
Put $\Theta(x)=J^3(x)\downarrow$. In elementary arithmetic let $K_0(x)$ express $J(x)\downarrow$, and define $K_{i+1}(x)=A_{K_i}(2^x)$, where $A_C(z)=C(z)\land\forall y(C(y)\to C(z+y))$. The proof in Subsection~\ref{II:subsec:sep-shortening} uses no induction involving $C$. Hence substituting arbitrary cut formulas is legitimate. With fresh variables chosen systematically, the formula sizes are bounded by $2^{O(i+1)}$ up to elementary coding overhead. We obtain proofs of the successive cut properties by substituting the cut formulae in the shortening argument. Write $\operatorname{Cut}(C)$ for the conjunction of nonemptiness, downward closure and successor closure. The shortening argument gives
\[
 \operatorname{Cut}(C)\to\operatorname{Cut}(B_C),\qquad
 \operatorname{Cut}(C)\to\forall x(B_C(x)\to C(2^x)).
\]
Let $P_j$ be the deduction obtained after $j$ applications of shortening. We prove by bounded induction that
\begin{align*}
 &\operatorname{Ded}_{\mathsf F}(P_j)\land
 \forall i\le j\;\operatorname{Occurs}(P_j,\ulcorner\operatorname{Cut}(K_i)\urcorner)\\
 &\quad\land\forall i<j\;\operatorname{Occurs}(P_j,
 \ulcorner\forall x(K_{i+1}(x)\to K_i(2^x))\urcorner).
\end{align*}
The formula codes here are obtained by the elementary predicate-substitution recursion; the invariant is bounded in the exponential language. 

Starting with $K_n(1)$, we derive the sentences
\[
 H_i^{(n)}=\exists v,w\,(Q(\bar i,v,w)\land K_{n-i}(v)),
 \qquad 0\le i\le n.
\]
The initial sentence follows from $J(0)=1$. For $i<n$ we use the implications
\begin{align*}
 Q(\bar i,v,w)&\to\exists u\,Q(\overline{i+1},2^v,u),\\
 K_{n-i}(v)&\to K_{n-i-1}(2^v).
\end{align*}
Existential introduction and elimination give $H_i^{(n)}\to H_{i+1}^{(n)}$. The prefix invariant is $\operatorname{Ded}_{\mathsf F}(P)\land\forall i\le j\,\operatorname{Occurs}(P,\ulcorner H_i^{(n)}\urcorner)$ at stage $j$. The endpoints satisfy
\[
 H_0^{(n)}\leftrightarrow K_n(1),\qquad
 H_n^{(n)}\leftrightarrow J^2(\bar n)\downarrow.
\] Thus we obtain a proof of $J^2(\bar n)\downarrow$ without introducing numerals for the tower values. Translate through $\sigma$ using Proposition~\ref{II:prop:fixedinterpret}, and instantiate (\ref{II:eq:sep-transfer}) with the interpreted numeral, including its domain assertion. This gives an elementary function $h$ for which the required assertion is
\[\EA\vdash\forall n\,\Prf_{\mathsf{S}}(h(n),\ulcorner\Theta(\bar n)^\tau\urcorner).\]
Here an elementary bound on the proof code suffices, so the exponential growth of the shortened cut formulae presents no difficulty. The successor step uses the fixed binary increment identity to produce the canonical numeral for $i+1$. 

\begin{center}
\begin{tikzpicture}[x=1cm,y=1cm]
\draw[-{Stealth}] (0,0)--(10,0);\draw[very thick] (0,0)--(4,0);\draw[dashed] (4,-.35)--(4,.65);\node at (2,.45){$N_1$};\node at (7,.45){$N$};\foreach \x/\lab in {0/0,1.5/n,5.5/J(n),7.2/J^2(n),9/J^3(n)}{\fill (\x,0) circle(1.5pt);\node[below] at (\x,0){$\lab$};}
\node at (2,-.85){$p,h(n),t_\tau(p)\in N_1$};
\end{tikzpicture}

The exponential cut and the ambient tower values (schematic).
\end{center}
\subsection{The separating model}\label{II:subsec:sep-countermodel}
Apply Theorem~\ref{II:thm:weak-injection} to $\Theta$. In the resulting $N$ put
\[N_1=\bigcup_{j\in\mathbb N}[0,e(j,n)).\]
Here the union is external, over standard $j$. The bound $p<e(r,n)$ ensures $p\in N_1$, and $n<2^n$ ensures $n\in N_1$. For $x<e(j,n)$, monotonicity gives $2^x<e(j+1,n)$, proving exponential closure. This is an exponential initial segment containing $n,p$; it satisfies elementary arithmetic by bounded absoluteness and closure under the elementary operations. For each $q\in N_1$ and fixed $k$, $e(k,q)<J(n)$ in $N$: indeed $q<e(j,n)$ for some standard $j$, and $n$ is nonstandard, so $J(n-j-k)>n$. The latter inequality follows from the elementary lower bound on tower growth (for example $J(t)\ge 2^t$ for $t\ge1$), using the supplied tower computation. Explicitly, in $N$ the comparison is
\[
 e(k,q)<e(j+k,n)<e(j+k,J(n-j-k))=J(n).
\]
Since $J^3(n)$ exists, prefix restriction and monotonicity supply $J^2(e(k,q))$ in $N$. The local consistency lemma applied in $N$ excludes $q$ as an elementary arithmetic contradiction proof. Bounded absoluteness of proof checking transfers this exclusion to $N_1$. Notice that we do not need the large tower computation to exist in $N_1$ itself.

It remains to show that $N_1$ believes $\mathsf{S}$ to be inconsistent. Since $p$ belongs to $N_1$, we may translate its deduction through $\tau$ within $N_1$. The construction of Subsection~\ref{II:subsec:sep-positive} gives a proof of the opposite sentence in the same interpretation. Writing $z=\ulcorner\Theta(\bar n)^\tau\urcorner$ and $t_\tau$ for the fixed interpretation transformation, we have
\begin{align*}
 N_1&\models\Prf_{\mathsf{S}}(t_\tau(p),\operatorname{Neg}(z)),\\
 N_1&\models\Prf_{\mathsf{S}}(h(n),z).
\end{align*}
Here $\operatorname{Neg}$ forms the code of the negation. Elementary concatenation yields an $\mathsf{S}$ contradiction proof there. Hence
\[N_1\models\EA+\Con({\mathsf F})+\neg\Con(\mathsf{S}).\]
\begin{theorem}[Finite-presentation separation]\label{II:thm:separation}\[\EA+B\Sigma_1\nvdash\Con({\mathsf F})\to\Con(\mathsf{S}).\]\end{theorem}
\begin{proof} The cut $N_1$ just constructed is proper because $J(n)$ bounds it from outside. Lemma~\ref{II:lem:cutcollection} gives $B\Sigma_1$ in $N_1$. Its two consistency assertions prove the result.\end{proof}

\section{Structural limitations on strongly Cantorian arithmetic}\label{II:sec:structural}
By Chapter I, Theorem III, the arithmetic of the strongly Cantorian cardinals of a model of $\mathsf{S}$ satisfies $\EA+B\Sigma_1$. Is every countable model of this theory obtainable in this way? We give a negative answer in Subsections~\ref{II:subsec:sc-positive}--\ref{II:subsec:nonrealization}, using the local consistency theorem (Theorem~\ref{II:thm:lc-f}). Even among the arithmetic structures that do arise in this way, there are some which have no end extension satisfying total superexponentiation. We establish this in Subsection~\ref{II:subsec:actual-sc}, using Theorem~\ref{II:thm:upper} and the second incompleteness theorem.

\subsection{Nonrealizability of arithmetic structures}\label{II:subsec:sc-positive}
The argument originates in Solovay's letter of 6 October 2002, ``A counterexample'', transcription lines 1823--1872. We use the weaker local consistency estimate in his letter of 8 October, lines 1907--1913. The idea is to express a consequence of local consistency entirely in the arithmetic of the strongly Cantorian cardinals. Fix $k\ge1$ as in Theorem~\ref{II:thm:lc-f}. With the shortening operation $B_C$ of Subsection~\ref{II:subsec:sep-shortening}, put $C_0=\operatorname{dom}J$, $C_{i+1}=B_{C_i}$, and consider the sentence
\[
 \Phi_k=\forall p(C_k(p)\to\neg\Prf_{{\mathsf F}}(p,\ulcorner0=1\urcorner)).
\]
For every fixed standard $j$, the shortening calculation gives
\begin{equation}\label{II:eq:shortened-domain}
 \EA\vdash \forall x\bigl(C_j(x)\to J(e(j,x))\downarrow\bigr).
\end{equation}
Fix $\mathcal A\models \mathsf{S}$, and use the cuts $I,H$ of Lemma~\ref{II:lem:expcuts}. Suppose $I\models C_k(p)\land\Prf_{\mathsf F}(p,\ulcorner0=1\urcorner)$. By \eqref{II:eq:shortened-domain}, there are $a,b,w\in I$ with
\[
 a=e(k,p),\qquad I\models Q(a,b,w).
\]
By bounded absoluteness,
\[
 I\models Q(a,b,w)\ \Longrightarrow\ H\models Q(a,b,w),
 \qquad I\models\Prf_{\mathsf F}(p,\ulcorner0=1\urcorner)\ \Longrightarrow\ H\models\Prf_{\mathsf F}(p,\ulcorner0=1\urcorner).
\]
Although the second tower need not exist in $I$, Subsection~\ref{II:subsec:sep-transfer}, applied to $b\in I$, gives $c,u\in H$ with $H\models Q(b,c,u)$. Hence
\[
 H\models J^2(e(k,p))\downarrow\land\Prf_{\mathsf F}(p,\ulcorner0=1\urcorner),
\]
This contradicts Theorem~\ref{II:thm:lc-f}, since $H\models\EA$. Thus $I\models\Phi_k$.

\subsubsection{Cut incompleteness and displacement}\label{II:subsec:displacement}\index{cut displacement}\index{incompleteness}
To show that the sentence just obtained is not a consequence of collection and elementary arithmetic, we seek a model in which a code for a contradiction proof lies in the cut $C_k$. Pudl\'ak's theorem supplies a proof in a definable cut, but does not by itself supply collection in the ambient model. The idea is to pass to a proper exponential cut in which the domain of superexponentiation becomes precisely the first shortened cut of the original model.

Define, in elementary arithmetic,
\[
 E_0\equiv\forall x(C_0(x)\to C_0(2^x)),\qquad
 C^*(x)\equiv (\neg E_0\land C_0(x))\lor
 (E_0\land\exists b,w(Q(x,b,w)\land C_0(b))).
\]
If $E_0$ holds, successor closure follows from
\[
 Q(x,b,w)\land C_0(b)\ \Longrightarrow\
 \exists u\,(Q(x+1,2^b,u)\land C_0(2^b)).
\] Downward closure in this case follows by restricting the computation to an initial segment. If $E_0$ fails, $C^*$ is simply $C_0$. Thus elementary arithmetic proves that $C^*$ is a cut. Put $C^*_0=C^*$ and $C^*_{j+1}=B_{C^*_j}$. Apply Pudl\'ak's cut-incompleteness theorem \cite[Theorem 2.1, p.~428]{II:pudlak} to the fixed finite axiomatization $\mathsf F$ and the cut $C^*_{2k}$. The theorem applies to the ordinary calculus with cut and the elementary proof coding of Subsection~\ref{II:subsec:coding}, by \cite[Lemma 1.5 and pp.~427--428]{II:pudlak}. By completeness and downward L\"owenheim--Skolem, there are a countable $M\models\EA$ and $p\in M$ such that
\begin{equation}\label{II:eq:cut-proof}
 M\models C^*_{2k}(p)\land\Prf_{\mathsf F}(p,\ulcorner0=1\urcorner).
\end{equation} This application takes place in the metatheory, where elementary arithmetic is consistent.

If $M\models E_0$, the shortening implication of Subsection~\ref{II:subsec:sep-shortening} gives, in $M$,
\[
 C^*_{2k}(p)\ \Longrightarrow\ C^*_k(e(k,p))
 \ \Longrightarrow\ C^*(e(k,p))
 \ \Longrightarrow\ J^2(e(k,p))\downarrow.
\]
Together with \eqref{II:eq:cut-proof}, this contradicts Theorem~\ref{II:thm:lc-f}. Therefore $C^*=C_0$ in $M$. Since $C_1(x)$ implies $2^x\in C_0$, nonclosure implies $C_1\subsetneq C_0$. Form the external cut
\[
 K=\{x\in M:\exists y\in C_1^M\ (x<J^M(y))\}.
\]
To see that $K$ is exponentially closed and proper, note the following inequalities in $M$:
\[
 \begin{aligned}
 y\in C_1^M,\ x<J(y)&\Longrightarrow 2^x<J(y+1),\quad y+1\in C_1^M,\\
 z\in C_0^M\setminus C_1^M,\ y\in C_1^M&\Longrightarrow y<z\Longrightarrow J(y)<J(z).
 \end{aligned}
\] The definition gives downward closure, and exponential closure gives closure under successor, addition and multiplication. If $z\in C_0\setminus C_1$, then $J(z)$ bounds $K$ strictly from outside. Thus $K$ is a proper exponential cut, and Lemma~\ref{II:lem:cutcollection} yields $K\models\EA+B\Sigma_1$.

\begin{lemma}[Displacement]\label{II:lem:displacement}
For each fixed standard $j$, $C_j^K=C_{j+1}^M$ as subsets of $M$.
\end{lemma}
\begin{proof}
First $C_1^M\subseteq K$, since $y<J(y+1)$ for $y\in C_1$. If $y\in C_1$, its tower value belongs to $K$. For the usual binary block coding, a tower computation of length $y+1$ with entries at most $J(y)$ has a code bounded by a fixed elementary function of $y+J(y)$. By the coding bound of Subsection~\ref{II:subsec:coding}, a fixed $d$ suffices to bound such a code by $J(y+d)$, including for small $y$. The recoded computation belongs to $K$ since $y+d+1\in C_1$. More explicitly, with $b=J^M(y)$ the recoding gives
\[
 y\in C_1^M\ \Longrightarrow\ \exists w<J^M(y+d)\ Q^M(y,b,w)
 \ \Longrightarrow\ K\models J(y)\downarrow.
\]
Conversely, bounded absoluteness and strict monotonicity give
\[
 y\in C_0^K\ \Longrightarrow\ \exists z\in C_1^M\ (J^M(y)<J^M(z))
 \ \Longrightarrow\ y\in C_1^M.
\]
This proves $C_0^K=C_1^M$.

Suppose $C_j^K=C_{j+1}^M$. Both structures agree on addition and exponentiation on $K$. In the definition of $A_{C_j}$ the universal quantifier is effectively restricted to $C_j$, which by hypothesis is the same subset in both structures and lies in $K$. Thus for $x\in K$,
\[
\begin{aligned}
 x\in C_{j+1}^K
 &\iff 2^x\in C_j^K\land\forall y\in C_j^K\ (2^x+y\in C_j^K)\\
 &\iff 2^x\in C_{j+1}^M\land\forall y\in C_{j+1}^M\ (2^x+y\in C_{j+1}^M)\\
 &\iff x\in C_{j+2}^M.
\end{aligned}
\] The latter cut is contained in $C_{j+1}^M\subseteq K$, so the equality holds on all of $M$. This completes the external induction.
\end{proof}

Since $p\in C_{2k}^M\subseteq C_{k+1}^M=C_k^K$, bounded absoluteness preserves its alleged proof in $K$. Hence $K\models\neg\Phi_k$. 

\[
\begin{array}{c|cccc}
\text{In }K&C_0^K&C_1^K&C_2^K&\cdots\\
\hline
\text{In }M&C_1^M&C_2^M&C_3^M&\cdots
\end{array}
\]
The displacement shifts each shortened cut by one place.
\subsubsection{Nonrealizability}\label{II:subsec:nonrealization}\index{nonrealizability}
\Needspace{7\baselineskip}
\begin{theorem}[A separating arithmetic sentence]\label{II:thm:sc-sentence}\index{strongly Cantorian arithmetic!common theory}
Every strongly Cantorian arithmetic of a model of $\mathsf{S}$ satisfies $\Phi_k$, whereas some countable model of $\EA+B\Sigma_1$ satisfies $\neg\Phi_k$. It follows that $\Phi_k$ is not provable in $\EA+B\Sigma_1$.
\end{theorem}
\begin{proof} The positive assertion was proved in Subsection~\ref{II:subsec:sc-positive}. For the negative assertion take the countable model $M$ of \eqref{II:eq:cut-proof} and its cut $K$ constructed in Subsection~\ref{II:subsec:displacement}. By Lemma~\ref{II:lem:displacement}, $K\models\neg\Phi_k$, and by Lemma~\ref{II:lem:cutcollection}, $K\models\EA+B\Sigma_1$.\end{proof}

\begin{theorem}[Nonrealizability]\label{II:thm:nonrealization}\index{strongly Cantorian arithmetic!nonrealizability} Some countable model of $\EA+B\Sigma_1$ is not realizable as SC.\end{theorem}
\begin{proof} Take $K$ from Lemma~\ref{II:lem:displacement}, with $p\in C_k^K$ an alleged $\mathsf F$ contradiction proof. Then $a=e(k,p)$ and $b=J^K(a)$ belong to $K$. Suppose $K\subseteq_e N\models\EA$ and $K\subseteq\operatorname{dom}(J^N)$. Then
\[
\begin{aligned}
 K\models J(a)=b&\Longrightarrow N\models J(a)=b,\\
 b\in K&\Longrightarrow N\models J(b)\downarrow,\\
 K\models\Prf_{\mathsf F}(p,\ulcorner0=1\urcorner)&\Longrightarrow N\models\Prf_{\mathsf F}(p,\ulcorner0=1\urcorner).
\end{aligned}
\]
In particular $N\models J^2(e(k,p))\downarrow$. This contradicts Theorem~\ref{II:thm:lc-f}. If $K$ were SC, the canonical unrolling would be exactly such an extension by Proposition~\ref{I:prop:fixedidentities} and Theorems~\ref{I:thm:canonicaltail}(c) and~\ref{I:item:editorial-18}.\end{proof}
The application uses Pudl\'ak's cut incompleteness theorem \cite[Theorem 2.1]{II:pudlak}, with the elementary conversion and additional shortening specified in Subsection~\ref{II:subsec:displacement}. The two-sorted corollary follows from \cite[Proposition 2.6]{I:EW}: $(K,\operatorname{SSy}_K(M))$ is a countable model of WKL$_0^*$ not realizable as the two-sorted SC structure.
\subsection{Strongly Cantorian arithmetic and end extensions}\label{II:subsec:actual-sc}\index{interpreted incompleteness}\index{end extensions}
The argument follows Solovay's corrected letter of 8 October 2002, 10:57 PDT (\cite[lines 2019--2028]{I:Letters}). The idea is to use the second incompleteness theorem within $\mathsf{S}$, with provability interpreted on the strongly Cantorian cardinals. In a suitable model of $\mathsf{S}$ there will then be a code for an $\mathsf{S}$-contradiction proof among those cardinals. Such a code cannot survive in a model of $\EAp$, by Theorem~\ref{II:thm:upper}.

Let $\sigma$ be the interpretation of Proposition~\ref{II:prop:fixedinterpret}. For an $\mathsf{S}$-sentence $\varphi$, write
\[
 \Box_\sigma\varphi=(\exists p\,\Prf_{\mathsf{S}}(p,\overline{\ulcorner\varphi\urcorner}))^\sigma.
\]
\begin{lemma}\label{II:lem:derivability}
With the interpretation of Proposition~\ref{II:prop:fixedinterpret} and the proof construction of Lemma~\ref{II:lem:sep-cert}, the predicate $\Box_\sigma$ satisfies the Hilbert--Bernays--L\"ob derivability conditions.
\end{lemma}
\begin{proof}
If $\mathsf{S}\vdash\varphi$, a standard proof code $p$ gives a proof in elementary arithmetic of $\Prf_{\mathsf{S}}(\bar p,\overline{\ulcorner\varphi\urcorner})$. Translation through $\sigma$ and existential introduction give $\mathsf{S}\vdash\Box_\sigma\varphi$ (D1).

For fixed sentences $\varphi,\psi$, elementary proof combination gives a function $m$ satisfying
\[
\begin{aligned}
\EA\vdash\forall p,q\bigl(&\Prf_{\mathsf{S}}(p,\ulcorner\varphi\to\psi\urcorner)
 \land\Prf_{\mathsf{S}}(q,\ulcorner\varphi\urcorner)\\
 &\to\Prf_{\mathsf{S}}(m(p,q),\ulcorner\psi\urcorner)\bigr).
\end{aligned}
\] Translating its correctness through $\sigma$ gives (D2)
\[
 \mathsf{S}\vdash\Box_\sigma(\varphi\to\psi)\to(\Box_\sigma\varphi\to\Box_\sigma\psi).
\]
For D3 fix $\varphi$ and put $P(x)=\Prf_{\mathsf{S}}(x,\overline{\ulcorner\varphi\urcorner})$. By Lemma~\ref{II:lem:sep-cert} there is an elementary function $c$ such that
\[
 \EA\vdash P(p)\to\Prf_{\mathsf F}(c(p),\ulcorner P(\bar p)\urcorner).
\]
Here numeral substitution and relational translation are understood as in Subsection~\ref{II:subsec:coding}. Using the interpretation of Proposition~\ref{II:prop:fixedinterpret}, we obtain an $\mathsf{S}$-proof of $P(\bar p)^\sigma$ and then, by existential introduction on the interpreted domain, of $\Box_\sigma\varphi$. This yields an elementary function $g$ with
\[
 \EA\vdash P(p)\to\Prf_{\mathsf{S}}(g(p),\overline{\ulcorner\Box_\sigma\varphi\urcorner}).
\]
Translating this fixed arithmetic theorem through $\sigma$ and existentially quantifying gives
\[
 \mathsf{S}\vdash\Box_\sigma\varphi\to\Box_\sigma\Box_\sigma\varphi.
\]
The diagonal lemma uses the elementary substitution functions interpreted through $\sigma$. 
\end{proof}

\begin{theorem}[An obstruction to end extensions]\label{II:thm:actual-sc}\index{strongly Cantorian arithmetic!end-extension obstruction}\index{end extensions}\index{superexponentiation}
There is a countable $\mathcal A\models \mathsf{S}$ such that no $N\models\EAp$ end extends the arithmetic of $\SC(\mathcal A)$.
\end{theorem}
\begin{proof}
By Lemma~\ref{II:lem:derivability}, L\"ob's theorem applies. Since $\mathsf{S}$ is consistent, the following chain is impossible:
\[
 \mathsf{S}\vdash\Con(\mathsf{S})^\sigma\ \Longrightarrow\ \mathsf{S}\vdash\Box_\sigma\bot\to\bot
 \ \overset{\text{L\"ob}}{\Longrightarrow}\ \mathsf{S}\vdash\bot.
\]
Hence $\mathsf{S}\nvdash\Con(\mathsf{S})^\sigma$. Choose a countable model
\[
 \mathcal A\models \mathsf{S}+\neg\Con(\mathsf{S})^\sigma.
\]
Its strongly Cantorian arithmetic $K$ satisfies $\EA+B\Sigma_1$ by Theorem~\ref{I:item:editorial-43}, and contains $p$ with $K\models\Prf_{\mathsf{S}}(p,\bot)$. If $K\subseteq_e N\models\EAp$, then bounded absoluteness and Theorem~\ref{II:thm:upper} give respectively
\[
 K\models\Prf_{\mathsf{S}}(p,\bot)\ \Longrightarrow\ N\models\neg\Con(\mathsf{S}),
 \qquad N\models\EAp\ \Longrightarrow\ N\models\Con(\mathsf{S}).
\]
This is a contradiction.
\end{proof}

Theorem~\ref{II:thm:actual-sc} also implies that $\mathsf{S}$ does not prove total superexponentiation on SC, since the structure $K$ itself would then satisfy $\EAp$. 

\section*{Concluding remarks and open questions}\label{mon:conclusion}\index{common theory of strongly Cantorian arithmetic}\index{open questions}\markboth{Concluding remarks}{Concluding remarks}
The two chapters approach the connections between finite \textsf{NFU} and arithmetic from complementary directions. Chapter I establishes the equiconsistency results and develops the structural links afforded by unrolling and by automorphisms of arithmetic. Chapter II distinguishes these external consistency comparisons from the question of which arithmetical metatheories can establish the consistency implications. Its results on strongly Cantorian arithmetic also show why the common theory of the full unrollings does not settle the corresponding question for their greatest pointwise fixed initial segments.

The results of Chapter II reconstruct a substantial part of Solovay's proof-theoretic analysis of finite \textsf{NFU}. We conclude by identifying some differences between the results established here and those announced in the correspondence.

Under Axiom A the two Cantorian membership structures are canonically isomorphic, by Proposition~\ref{I:prop:cantorian-membership}; the fixed membership structure of the Zermelian unrolling is transitive. This identifies the finite set-theoretic characterization with the one obtained from Cantorian arithmetic.

\paragraph{Interpretability.} Proposition~\ref{I:prop:eva} establishes that elementary Visser arithmetic interprets $\mathsf S$ with parameters and supplies winding up in the given Ackermann universe. The reverse interpretation, parameter elimination, and the existence of a natural finite extension of $\mathsf S$ mutually interpretable with $\mathsf V_{\mathsf{EA}}$ remain open (Subsection~\ref{I:sec:eva}).

\paragraph{Finite and schematic axiomatizations.} Throughout we have used the fixed finite axiomatization $\mathsf F$ specified in Subsection~\ref{II:subsec:principal}. Although it is deductively equivalent to $\EA$, this external equivalence does not by itself give an equivalence of the two consistency predicates provable in $\EA$. In particular, the separation result
\[
 \EA+B\Sigma_1\nvdash\Con(\mathsf F)\to\Con(\mathsf S)
\]
does not by itself establish the analogous result for the full schematic presentation. In his letter of 11 October 2002 (\cite[lines 2264--2267]{I:Letters}), Solovay explicitly noted the additional difficulty of treating the full induction scheme.

\paragraph{Formalized conservation.} In his letter of 6 February 2002 (\cite[lines 97--103]{I:Letters}), following his tentative retraction of 5 February, Solovay announced that $\EAp$ proves agreement between $\EA$ and $\mathsf S$ on translated $\Pi_1$ theorems. In the notation of the earlier letter (\cite[lines 62--73]{I:Letters}), writing $\theta^\dagger$ for the cardinal-arithmetic translation described there, the assertion is the uniform arithmetization of
\[
 \Con(\EA+\neg\theta)\leftrightarrow
 \Con(\mathsf S+\neg\theta^\dagger),\qquad \theta\in\Pi_1.
\]
Our use of Enayat--Wong in Section~\ref{II:sec:upper} yields $\EAp\vdash\Con(\mathsf S)$ by way of second-order arithmetic and external conservation. It does not establish Solovay's uniform translated conservation assertion. The latter is a distinct problem, rather than a missing step in the proof of the upper consistency theorem.

\paragraph{Quantitative estimates.} In his letter of 8 October 2002 (\cite[lines 1902--1916]{I:Letters}), Solovay contrasted his earlier local consistency bound $J^2(8p)$ with the weaker bound $J^2(e(k,p))$ for a fixed standard $k$, noting that the latter suffices for separation. Theorem~\ref{II:thm:lc-f} uses the weaker bound for our finite presentation and proof coding. The two towers account respectively for the Herbrand reduction and the evaluation of its terms. In his letter of 17 February (\cite[lines 253--256]{I:Letters}), Solovay also announced a lower bound of $J(n)$ on the length of an arithmetic proof of $J^3(\bar n)\downarrow$, together with a polynomial upper bound in $n$ for the corresponding proof in $\mathsf S$. Our argument in Section~\ref{II:sec:separation} requires only elementary bounds on proof codes. Recovering these sharper estimates, with precise conventions for numerals and proof length, remains outside the scope of the present reconstruction.

\paragraph{The common arithmetic theory.} Put
\[
 T_{\rm SC}=\bigcap_{\mathcal A\models\mathsf S}
 \operatorname{Th}(\SC(\mathcal A)),
\]
where the strongly Cantorian domains carry their arithmetic structure. By Theorems~\ref{II:thm:sc-sentence} and~\ref{II:thm:nonrealization}, $\Phi_k\in T_{\rm SC}$ but $\EA+B\Sigma_1\nvdash\Phi_k$. Hence
\[
 \operatorname{Th}(\EA+B\Sigma_1)\subsetneq T_{\rm SC},
 \qquad \mathrm{Supexp}\notin T_{\rm SC},
\]
the latter assertion following from Theorem~\ref{II:thm:actual-sc}. The fixed interpretation $\sigma$ of Proposition~\ref{II:prop:fixedinterpret} gives, by completeness,
\[
 T_{\rm SC}=\{\varphi\in\operatorname{Sent}(L_1):\mathsf S\vdash\varphi^\sigma\}.
\]
Thus $T_{\rm SC}$ is recursively enumerable. Does it admit a natural axiomatization in purely arithmetical terms? This question is particularly interesting in light of Solovay's characterization of the common arithmetic theory of the canonical unrollings, established in Chapter I:
\[
 \bigcap_{\mathcal A\models\mathsf S}\operatorname{Th}(\mathcal N_{\mathcal A})
 =\operatorname{Th}(\EA).
\]
The corresponding problem for their greatest pointwise fixed initial segments remains open.

\Needspace{8\baselineskip}
\clearpage\renewcommand{\indexname}{Subject index}\printindex
\makeatletter\let\addresses\@empty\makeatother

\begin{thebibliography}{99}
\bibitem{I:Ackermann} W. Ackermann, Die Widerspruchsfreiheit der allgemeinen Mengenlehre, \emph{Mathematische Annalen} 114 (1937), 305--315.
\bibitem{I:Boffa} M. Boffa, ZFJ and the consistency problem for NF, \emph{Jahrbuch der Kurt G\"odel Gesellschaft} (1988), 102--106.
\bibitem{I:Letters} A. Enayat and R. M. Solovay, \emph{Solovay--Enayat correspondence from 2002}, transcribed, copy-edited and typeset by T. Forster, 8 January 2022 (unpublished transcription). References to line numbers use this transcription.
\bibitem{I:EW} A. Enayat and T. L. Wong, Unifying the model theory of first-order and second-order arithmetic via $\mathsf{WKL}_0^*$, \emph{Annals of Pure and Applied Logic} 168 (2017), 1247--1283. \href{https://doi.org/10.1016/j.apal.2016.12.003}{DOI}.
\bibitem{I:FM} A. Enayat, Automorphisms of models of bounded arithmetic, \emph{Fundamenta Mathematicae} 192 (2006), 37--65. \href{https://doi.org/10.4064/FM192-1-3}{DOI}.
\bibitem{I:Tehran} A. Enayat, From bounded arithmetic to second order arithmetic via automorphisms, in \emph{Logic in Tehran} (A. Enayat, I. Kalantari and M. Moniri, eds.), Lecture Notes in Logic 26 (2006), 87--113. \href{https://doi.org/10.1017/9781316755747.008}{DOI}.
\bibitem{I:EKM} A. Enayat, M. Kaufmann and Z. McKenzie, Iterated ultrapowers for the masses, \emph{Archive for Mathematical Logic} 57 (2018), 557--576. \href{https://doi.org/10.1007/s00153-017-0592-1}{DOI}.
\bibitem{I:GD} H. Gaifman and C. Dimitracopoulos, Fragments of Peano's arithmetic and the MRDP theorem, \emph{Logic and Algorithmic}, Monographies de L'Enseignement Math\'ematique 30 (1982), 187--206.
\bibitem{II:hp} P. H\'ajek and P. Pudl\'ak, \emph{Metamathematics of First-Order Arithmetic}, Springer, 1993.
\bibitem{I:Hinnion} R. Hinnion, \emph{On Quine's set theory}, doctoral thesis, English translation by T. Forster, \href{https://randall-holmes.github.io/Bibliography/hinnionthesis.pdf}{online translation}.
\bibitem{I:HolmesBook} M. R. Holmes, \emph{Elementary Set Theory with a Universal Set}, Cahiers du Centre de logique 10, Academia, 1998.
\bibitem{I:HolmesRecovery} M. R. Holmes, \emph{The usual model construction for NFU preserves information}, corrected manuscript dated 13 October 2014.
\bibitem{I:Jensen} R. B. Jensen, On the consistency of a slight (?) modification of Quine's New Foundations, \emph{Synthese} 19, 250--264 (1968/1969).
\bibitem{I:KayeWong} R. Kaye and T. L. Wong, On interpretations of arithmetic and set theory, \emph{Notre Dame Journal of Formal Logic} 48 (2007), 497--510.
\bibitem{II:pudlak} P. Pudl\'ak, Cuts, consistency statements and interpretations, \emph{Journal of Symbolic Logic} 50 (1985), 423--441.
\bibitem{I:Solovay} R. M. Solovay, \emph{The consistency strength of NFUB}, preliminary manuscript, \href{https://arxiv.org/abs/math/9707207}{arXiv:math/9707207}.
\bibitem{I:Specker} E. P. Specker, The axiom of choice in Quine's New Foundations for mathematical logic, \emph{Proceedings of the National Academy of Sciences} 39 (1953), 972--975. \href{https://doi.org/10.1073/pnas.39.9.972}{DOI}.
\bibitem{II:visser} A. Visser, An inside view of EXP, \emph{Journal of Symbolic Logic} 57 (1992), 131 ff., especially 3.4.6 and Appendix 7.1.
\end{thebibliography}
\end{document}